\documentclass[twoside,11pt]{article}

\usepackage[T1]{fontenc}
\usepackage[utf8]{inputenc}
\usepackage{amsmath,amsthm,amsfonts,amssymb,mathtools,bm,mathrsfs}
\usepackage{booktabs,enumitem,microtype,graphicx,nicefrac,dsfont,tabularx,placeins}
\usepackage[dvipsnames]{xcolor}
\usepackage{tikz}
\usetikzlibrary{arrows.meta}
\usepackage[preprint,nohyperref]{jmlr2e}
\usepackage{etoolbox}
\usepackage{hyperref}
\definecolor{linkblue}{RGB}{24,69,130}
\hypersetup{colorlinks=true,allcolors=linkblue,linktoc=all,
  bookmarksdepth=3,bookmarksnumbered=true,bookmarksopen=true,bookmarksopenlevel=1,
  pdftitle={Conditional Equivalence for Resolvent Statistics with Data-Dependent Probes},
  pdfauthor={Ethan Young, Guido Mont\'ufar, Rishi Sonthalia}}

\counterwithin{theorem}{section}

\newtheorem{assumption}[theorem]{Assumption}
\newtheorem{numberedexample}[theorem]{Example}

\renewenvironment{proof}[1][Proof]{%
  \par\pushQED{\qed}\normalfont
  \topsep6pt plus 2pt minus 2pt\trivlist
  \item[\hskip\labelsep\bfseries #1]\ignorespaces
}{\popQED\endtrivlist}
\makeatletter
\pretocmd{\@sict}{\NR@gettitle{#7}}{}{\PackageError{preprint}{JMLR section hook failed}{}}
\makeatother

\newcommand{\R}{\mathbb{R}}
\newcommand{\E}{\mathbb{E}}
\newcommand{\Var}{\operatorname{Var}}
\DeclareMathOperator{\rank}{rank}

\newcommand{\He}{\operatorname{He}}
\newcommand{\1}{\mathbf{1}}

\newcommand{\C}{\mathbb{C}}

\newcommand{\wick}[1]{\mathopen{:}#1\mathclose{:}}

\ShortHeadings{Asymptotic Equivalence of Resolvent Statistics}{Young, Mont\'ufar and Sonthalia}
\firstpageno{1}
\begin{document}
\raggedbottom
\setlength{\emergencystretch}{2em}

\title{Asymptotic Equivalence of Resolvent Statistics\\with Data-Dependent Probes}
\author{\name Ethan Young \email ethan.young@ucla.edu\\
        \addr Department of Statistics \& Data Science\\
        University of California, Los Angeles
        \AND
        \name Guido Mont\'ufar \email montufar@math.ucla.edu\\
        \addr Department of Mathematics and Department of Statistics \& Data Science\\
    University of California, Los Angeles; and\\
    \addr Max Planck Institute for Mathematics in the Sciences\\
Leipzig, Germany
        \AND
        \name Rishi Sonthalia \email rishi.sonthalia@bc.edu\\
        \addr Department of Mathematics\\
        Boston College}
\maketitle
\thispagestyle{plain}

\begin{abstract}
We establish a conditional equivalence theorem for two random matrix ensembles with general distributions. The result covers normalized weighted traces and bilinear forms of Gram resolvents for fixed-width column blocks. It also allows dependence across column blocks and replaces each block together with its contributions to the directions under study. We give two applications. First, we analyze the geometry of nonlinear transforms of a common Haar frame. Applying distinct odd Hermite polynomials of degree at least three entrywise yields asymptotically free Gram matrices, and the principal angles between the resulting column spaces have the same limiting distribution as those between independent uniform subspaces. We then study ridge regression on a polynomial approximation to the features of a two-layer network after one gradient step. When the operator norms of the hidden-unit factors are bounded in probability, generalized cross-validation on a mean-corrected Gaussian surrogate consistently estimates the conditional test error of the polynomial model at any fixed positive ridge penalty.
\end{abstract}

\clearpage
\setcounter{tocdepth}{2}
{\small\tableofcontents}
\clearpage

\section{Introduction}
In high-dimensional statistics and random matrix theory, a standard way to analyze a complicated data matrix $X$ is to replace it by a simpler reference matrix $Y$, such as a Gaussian matrix, whose properties are easier to compute. When the sample covariance matrices $\frac{1}{n}XX^\top$ and $\frac{1}{n}YY^\top$ converge to the same limiting eigenvalue distribution, we can use the reference model to compute any quantity determined by that limit. For instance, if $X\in\mathbb R^{p\times n}$ has independent mean-zero entries with common variance $\sigma^2\in(0,\infty)$ and uniformly bounded fourth moments, and a matrix $Y$ of the same size has i.i.d.\ $\mathcal N(0,\sigma^2)$ entries, then as $p,n\to\infty$ with $p/n\to c\in(0,\infty)$, the empirical eigenvalue distributions of $\frac{1}{n}XX^\top$ and $\frac{1}{n}YY^\top$ both converge to the Marchenko--Pastur law \citep{marchenko1967distribution,bai2008large}. Similar spectral equivalence results hold for general population covariances \citep{silverstein1995strong}, dependent coordinates within each column \citep{bai2008large,yaskov2016short}, and certain forms of dependence across columns \citep{yaskov2025spectra}.

However, many quantities of interest do not depend only on the eigenvalues of $\frac{1}{n}XX^\top$. They also depend on how its eigenvectors align with directions constructed from the data. Concretely, for a fixed ridge parameter $\lambda>0$, let 
\[
    R_X=\left(\frac{1}{n}XX^\top + \lambda I_p\right)^{-1}
\]
be the resolvent of $\frac{1}{n}XX^\top$, and consider bilinear forms $u^\top R_X v$ along directions (or \emph{probes}) of the form
\[
    u = \frac{1}{n}\sum_{j=1}^n w_j x_j,
\]
where $x_j$ is the $j$th column of $X$ and $w_j$ is a coefficient (or weight) associated with $x_j$. The normalization here uses the number of columns of $X$, whereas the general setup in Section~\ref{sec:setup} uses the number of rows. Such expressions arise in ridge regression, covariance shrinkage, and feature learning, where $w_j$ can be a response or a nonlinear function of $x_j$.

The distinction between spectral and directional equivalence can have substantial consequences for prediction. In Example~\ref{ex:network-mean-gcv}, we consider two Gaussian surrogates for a random feature model that differ by a rank-one correction. Their normalized Gram matrices have the same limiting eigenvalue distribution. At $\lambda=1/2$, the generalized cross-validation estimate for the corrected surrogate converges to $20/27$, the limiting test error of the original model. Without the correction, the estimate converges to $4/3$. The discrepancy arises because the rank-one correction captures a direction that is strongly correlated with the response.

Prior comparison theorems cover parts of this setting. For instance, \citet{yaskov2025spectra} compares normalized traces $p^{-1}\operatorname{Tr}(R_X)$ when columns are dependent, \citet{elkaroui2011geometric} compare directional quadratic forms when the weights $w_j$ are deterministic, and \citet{schroder2024asymptotics} obtain deterministic equivalents for independent observations when $w_j$ depends on $x_j$. Less is known about when these comparisons hold if the columns are \emph{both} dependent across indices (or grouped into coupled blocks) and paired with random weights $w_j$ that depend on their corresponding blocks and may change to $\widetilde w_j$ when we pass to the surrogate $Y$. 

We study two main questions:
\begin{enumerate}[label=(\roman*), leftmargin=2.2em]
    \item \emph{Under what conditional moment and concentration conditions do weighted traces and bilinear forms of the resolvents remain asymptotically equivalent?}
    \item \emph{How can such a conditional comparison be used when dependence is built into the geometry of the problem?}
\end{enumerate}
We address both questions by establishing a general equivalence theorem for resolvents and applying it to nonlinear Haar frames and to polynomial neural-network features after one gradient step. Our main contributions are as follows.

\begin{enumerate}[leftmargin=2em]
    \item \textbf{Conditional comparison for block resolvents.} We consider two random matrices $H$ and $\widetilde H$ formed from fixed-width column blocks and compare normalized weighted traces and bilinear forms of their resolvents (Theorem~\ref{thm:abstract-marked-ge}). The probes can be shared by both matrices or built from the blocks using random weights, called \emph{marks}, that depend on their own block and may change between $H$ and $\widetilde H$. By replacing one block at a time together with its marks, conditional on the remaining blocks and any shared randomness, we obtain quantitative bounds that hold simultaneously for any finite collection of such traces and bilinear forms. These bounds depend on three conditional moment differences: the second moments of each block, the cross moments between a block and its marks, and the mark-weighted second moments.
    \item \textbf{Asymptotic freeness and principal angles for nonlinear Haar frames.} In Section~\ref{sec:haar-application}, we apply fixed odd polynomials $f_1,\ldots,f_k$ entrywise to $\sqrt n\,O$, where $O\in\mathbb R^{n\times m}$ is a real Haar-distributed orthonormal frame with $m/n\to c\in(0,1)$. Although all of the transformed matrices come from the same frame, Theorem~\ref{thm:haar-joint} shows that normalized traces of ordered products of their Gram and cross-Gram matrices agree asymptotically with those of a Gaussian reference model, even when bounded deterministic matrices are inserted between factors. In this reference model, each transformed matrix is replaced by its linear component along $O$ plus a Gaussian matrix. When $f_1,\ldots,f_k$ are distinct odd Hermite polynomials of degree at least three, these Gaussian matrices are independent. Corollary~\ref{cor:haar-free} then shows that the Gram matrices are asymptotically free, as are the column-space projections, in each case jointly with $OO^\top$ and any fixed finite family of uniformly bounded deterministic matrices with convergent joint $*$-moments. As a result, Corollary~\ref{cor:haar-angles} proves that \emph{the principal angles between any two of their column spaces have the same limiting distribution as those between two independent uniform $m$-dimensional subspaces}. In particular, when $c=1/2$, the limiting angle distribution is uniform on $[0,\pi/2]$.

    This extends the principal-angle law for independent uniform subspaces \citep{collins2005product,aubrun2021principal} to nonlinear transforms of a single Haar frame in the proportional regime, where entrywise Gaussian approximations of Haar frames no longer apply \citep{jiang2006how}.
    
    \item \textbf{Mean-corrected Gaussian equivalence for polynomial neural-network features.} In Section~\ref{sec:network-application}, we study feature matrices of the form $F_B + UV^\top$ for spiked Gaussian input data with anisotropic bulk covariance. Theorem~5 of \citet{young2026features} gives this form for a fixed-degree polynomial approximation of the trained hidden-layer features of a neural network after one gradient step on the first-layer weights. We show via an explicit example in Section~\ref{subsec:network-comparison-prior} that \emph{a standard linear-plus-Gaussian surrogate can fail to match the conditional second moments of $F_B$ in operator norm}, even for smooth centered activation functions. Adding a shared input-dependent mean correction to the surrogate fixes this mismatch and preserves the dependence on the responses and polynomial terms. In Theorem~\ref{thm:gaussian-equivalence}, we use this corrected surrogate to establish joint equivalence for the normalized resolvent trace and for bilinear forms involving the responses, polynomial probes, and hidden-unit combinations. In particular, the surrogate preserves the optimal ridge objective, the normalized effective degrees of freedom, and the alignment of the training predictions with the polynomial coordinates.

    Our result complements prior Gaussian-equivalence results \citep{montanari2022universality,moniri2024theory,dandi2025random}. Within the setting of ridge regression with fixed-degree polynomial features, we allow anisotropic spiked inputs, noncentered activations, and general measurable teachers with additive noise and uniformly integrable squared responses. In the one-step feature-learning setting, we also allow proportional gradient batch sizes $n\asymp d$.
    
    \item \textbf{Surrogate generalized cross-validation (GCV) for ridge prediction.} Building on Theorem~\ref{thm:gaussian-equivalence}, we study prediction on a fresh observation for ridge regression fitted to $F_B + UV^\top$ at any fixed regularization parameter $\lambda>0$. We show that GCV computed on the mean-corrected Gaussian surrogate consistently estimates the conditional test error of the original ridge predictor. Theorem~\ref{thm:network-risk-transfer} covers bounded hidden-unit factors $V$. Section~\ref{app:network-risk-strength} extends the result to growing factors under a moment bound and stability of a fixed-dimensional inverse.

    Unlike prior GCV consistency results for linear ridge regression \citep{patil2021uniform} or for neural and kernel models under local-law or eigenfunction concentration assumptions \citep{wei2022more,misiakiewicz2024nonasymptotic}, our result applies directly to nonlinear polynomial feature maps $F_B + UV^\top$ at fixed $\lambda > 0$, links GCV on the Gaussian surrogate to the test error of the nonlinear features, and gives test-error equivalence directly from single-resolvent quantities.
\end{enumerate}

\section{Setup and Assumptions}\label{sec:setup}

We present the formal assumptions and definitions required to state our main result. 

\subsection{Warm-Up: The Scalar-Mark Case}
\label{subsec:scalar-warmup}

To build intuition before introducing the general block setup, consider two random matrices $H = [h_1,\ldots,h_m]$ and $\widetilde H = [\widetilde h_1,\ldots,\widetilde h_m]$ in $\mathbb R^{n\times m}$ with $m = \Theta(n)$. Fix $\lambda_n \ge 0$ and, whenever the inverses exist, define the resolvents
\[
    R_H = \left(\frac{1}{n}HH^\top + \lambda_n I_n\right)^{-1},
    \qquad
    R_{\widetilde H} = \left(\frac{1}{n}\widetilde H\widetilde H^\top + \lambda_n I_n\right)^{-1}.
\]
Suppose we also have scalar random weights $w_j, \widetilde w_j \in \mathbb R$ associated with each column. We form the data-dependent probes
\[
    z = \frac{1}{n}\sum_{j=1}^m w_j h_j,
    \qquad
    \widetilde z = \frac{1}{n}\sum_{j=1}^m \widetilde w_j \widetilde h_j.
\]
Our goal is to compare $z^\top R_H z$ with $\widetilde z^\top R_{\widetilde H}\widetilde z$.

We interpolate from $(H,z)$ to $(\widetilde H,\widetilde z)$ by replacing one column at a time together with its weight. At step $j$, let $H_{\langle j\rangle} = [\widetilde h_1,\ldots,\widetilde h_{j-1}, h_{j+1},\ldots,h_m]$ be the matrix with column $j$ removed, let
\[
    S_j = \left(\frac{1}{n}H_{\langle j\rangle}H_{\langle j\rangle}^\top + \lambda_n I_n\right)^{-1}
\]
be its leave-one-out resolvent, and let $y_j = \frac{1}{n}\sum_{i=1}^{j-1}\widetilde w_i \widetilde h_i + \frac{1}{n}\sum_{i=j+1}^m w_i h_i$ be the remaining probe. Before replacing column $j$, the resolvent is $R^{[j-1]} = (S_j^{-1} + \frac{1}{n}h_j h_j^\top)^{-1}$ and the probe is $z^{[j-1]} = y_j + \frac{1}{n}w_j h_j$. With $q_j(h_j) = \frac{1}{n}h_j^\top S_j h_j$, the Sherman--Morrison formula gives
\[
    R^{[j-1]} = S_j - \frac{\frac{1}{n}S_j h_j h_j^\top S_j}{1 + q_j(h_j)}
    \qquad\text{and}\qquad
    R^{[j-1]}h_j = \frac{1}{1 + q_j(h_j)} S_j h_j.
\]
Expanding $(y_j + \frac{1}{n}w_j h_j)^\top R^{[j-1]}(y_j + \frac{1}{n}w_j h_j)$ yields the exact identity
\begin{equation*}
\begin{aligned}
    (z^{[j-1]})^\top R^{[j-1]} z^{[j-1]} - y_j^\top S_j y_j
    &= \frac{1}{1 + q_j(h_j)}\biggl(
        -\frac{1}{n} y_j^\top S_j (h_j h_j^\top) S_j y_j \\
    &\qquad
        + \frac{2}{n} y_j^\top S_j (h_j w_j)
        + \frac{1}{n^2}\operatorname{Tr}\!\bigl(S_j\, h_j h_j^\top w_j^2\bigr)
    \biggr).
\end{aligned}
\end{equation*}
The same identity holds after replacing $(h_j,w_j)$ by $(\widetilde h_j,\widetilde w_j)$, with the identical baseline term $y_j^\top S_j y_j$.

This identity shows directly what we need to compare the two insertions. Let $\mathcal F_{j,n}$ be a sigma-field that fixes the columns and weights at all indices other than $j$, so that $S_j$ and $y_j$ are $\mathcal F_{j,n}$-measurable. If the quadratic form $q_j(h_j)$ concentrates around its conditional mean $\overline q_j(h_j) = \mathbb E[q_j(h_j)\mid\mathcal F_{j,n}]$, then we can replace the random denominator $1 + q_j(h_j)$ by the $\mathcal F_{j,n}$-measurable scalar $1 + \overline q_j(h_j)$. Once the denominator is fixed, taking conditional expectations given $\mathcal F_{j,n}$ leaves an expression that depends on $(h_j,w_j)$ only through three conditional moments:
\[
    \mathbb E[h_j h_j^\top \mid \mathcal F_{j,n}],
    \qquad
    \mathbb E[h_j w_j \mid \mathcal F_{j,n}],
    \qquad
    \mathbb E[h_j h_j^\top w_j^2 \mid \mathcal F_{j,n}].
\]
Note that $\overline q_j(h_j) = \frac{1}{n}\operatorname{Tr} \bigl(S_j\,\mathbb E[h_j h_j^\top \mid \mathcal F_{j,n}]\bigr)$ also depends only on the first of these moments. For normalized traces $\frac{1}{n}\operatorname{Tr}(A R_H)$ with $A$ fixed under conditioning, the Sherman--Morrison update involves only $h_j h_j^\top$. We therefore only need to match the conditional second moment $\mathbb E[h_j h_j^\top\mid\mathcal F_{j,n}]$. 

\subsection{General Comparison Setup}
\label{subsec:abstract-ge-setup}

Fix a block width $d\ge 1$ independent of $n$, and let $m=\Theta(n)$ be the number of blocks. On a common probability space, consider two random matrices
\[
    H=[h_1,\ldots,h_m],
    \qquad
    \widetilde H=[\widetilde h_1,\ldots,\widetilde h_m]
    \in\mathbb R^{n\times md},
\]
whose blocks satisfy $h_j,\widetilde h_j\in\mathbb R^{n\times d}$ for each $j\in[m]$. We call $H$ the \emph{original} matrix and $\widetilde H$ the \emph{surrogate} matrix.

Let $\mathscr G_n$ be a sigma-field containing the randomness shared across block indices. For each $j\in[m]$, let $\mathcal F_{j,n}$ be a sigma-field with $\mathscr G_n\subseteq\mathcal F_{j,n}$ representing the information held fixed when block $j$ is replaced. For example, if $(h_j,\widetilde h_j)$ is generated by $\mathscr G_n$ and a random element $\zeta_j$, with $\zeta_1,\ldots,\zeta_m$ conditionally independent given $\mathscr G_n$, then we may take
\[
    \mathcal F_{j,n}
    \coloneqq
    \mathscr G_n
    \vee
    \bigvee_{\substack{k\in[m]\\k\neq j}}\sigma(\zeta_k),
\]
where $\sigma(\zeta_k)$ denotes the sigma-field generated by $\zeta_k$. Conditioning on $\mathcal F_{j,n}$ fixes every block other than $j$ while preserving the conditional law of $\zeta_j$ given $\mathscr G_n$.

For a random matrix $Y$ and a sigma-field $\mathcal H$, write
\[
    \|Y\|_{L^p(\,\cdot\mid\mathcal H)}
    \coloneqq
    \mathbb E\bigl[\|Y\|_{\mathrm F}^p\mid\mathcal H\bigr]^{1/p},
\]
where $\|\cdot\|_{\mathrm F}$ is the Frobenius norm (replaced by the absolute value when $Y$ is scalar). We write $\|\cdot\|_2$ for the Euclidean norm of a vector or the operator norm of a matrix, and $\|B\|_*$ for the nuclear norm of a matrix $B$. Throughout, empty sums and maxima over empty index sets are defined to be zero.

\subsubsection{Resolvents and Testing Matrices}

For $B\in\mathbb R^{n\times p}$ and $\lambda\ge 0$, define its \emph{resolvent}
\[
    R_B(\lambda)
    \coloneqq
    \left(\frac{1}{n}BB^\top+\lambda I_n\right)^{-1}
\]
whenever the inverse exists. Fix a deterministic sequence $\lambda_n\ge 0$ and write $R_H\coloneqq R_H(\lambda_n)$ and $R_{\widetilde H}\coloneqq R_{\widetilde H}(\lambda_n)$.

We allow two kinds of testing matrices on the left and right of these resolvents. First, a \emph{common testing matrix} is a $\mathscr G_n$-measurable matrix $U\in\mathbb R^{n\times r}$ used for both $H$ and $\widetilde H$, normalized as $\overline U\coloneqq U/\sqrt n$. Second, given random coefficient matrices $w_j,\widetilde w_j\in\mathbb R^{r\times d}$ for $j\in[m]$, which we call the \emph{marks} of block $j$, we form a pair of \emph{block-dependent testing matrices} $Z,\widetilde Z\in\mathbb R^{n\times r}$ by
\[
    Z\coloneqq\frac{1}{n}\sum_{j=1}^m h_j w_j^\top,
    \qquad
    \widetilde Z\coloneqq\frac{1}{n}\sum_{j=1}^m \widetilde h_j \widetilde w_j^\top.
\]
A \emph{testing-matrix pair} is either $(\overline U,\overline U)$ for a common testing matrix $U$ or a block-dependent pair $(Z,\widetilde Z)$.

Using these testing matrices, we compare two types of resolvent quantities. A \emph{bilinear resolvent pair} takes the form
\[
    (\Psi,\widetilde\Psi)
    \coloneqq
    \bigl(P^\top R_H Q,\,\widetilde P^\top R_{\widetilde H}\widetilde Q\bigr),
\]
where $(P,\widetilde P)$ and $(Q,\widetilde Q)$ are testing-matrix pairs. A \emph{normalized trace resolvent pair} takes the form
\[
    (\Psi,\widetilde\Psi)
    \coloneqq
    \left(\frac{1}{n}\operatorname{Tr}(AR_H),\,\frac{1}{n}\operatorname{Tr}(AR_{\widetilde H})\right),
\]
where $A\in\mathbb R^{n\times n}$ is $\mathscr G_n$-measurable. Let $\mathcal E_n^{\mathrm{bil}}$ and $\mathcal E_n^{\mathrm{tr}}$ be finite collections of bilinear and normalized trace resolvent pairs, respectively, and set $\mathcal E_n\coloneqq\mathcal E_n^{\mathrm{bil}}\cup\mathcal E_n^{\mathrm{tr}}$. We index the finitely many block-dependent testing-matrix pairs appearing in $\mathcal E_n$ by a deterministic finite set $\mathcal I_n$, writing $r_a$, $w_{a,j}$, $\widetilde w_{a,j}$, $Z_a$, and $\widetilde Z_a$ for each $a\in\mathcal I_n$.

\subsubsection{Conditional Moments and Matching Errors}

As in the scalar warm-up of Section~\ref{subsec:scalar-warmup}, replacing block $j$ together with its marks requires three families of conditional moments given $\mathcal F_{j,n}$, generalizing $\mathbb E[h_j h_j^\top\mid\mathcal F_{j,n}]$, $\mathbb E[h_j w_j\mid\mathcal F_{j,n}]$, and $\mathbb E[h_j h_j^\top w_j^2\mid\mathcal F_{j,n}]$.

First, for $\alpha,\beta\in[d]$, define the conditional second moments between columns of block $j$ by
\begin{equation}
\label{eq:abstract-ge-column-second-moments}
\begin{aligned}
    \Gamma_{j;\alpha\beta}
    &\coloneqq
    \mathbb E\!\left[
       (h_j)_{:,\alpha}(h_j)_{:,\beta}^{\top}
       \,\middle|\,\mathcal F_{j,n}
    \right],\\
    \widetilde\Gamma_{j;\alpha\beta}
    &\coloneqq
    \mathbb E\!\left[
       (\widetilde h_j)_{:,\alpha}(\widetilde h_j)_{:,\beta}^{\top}
       \,\middle|\,\mathcal F_{j,n}
    \right].
\end{aligned}
\end{equation}
Assemble these $n\times n$ blocks into the $nd\times nd$ matrices $\Gamma_j\coloneqq[\Gamma_{j;\alpha\beta}]_{\alpha,\beta=1}^d$ and $\widetilde\Gamma_j\coloneqq[\widetilde\Gamma_{j;\alpha\beta}]_{\alpha,\beta=1}^d$, and define the local second-moment matching error and its root-mean-square average by
\begin{equation}
\label{eq:abstract-ge-raw-matching-error}
    \varepsilon_{j,n}\coloneqq\|\Gamma_j-\widetilde\Gamma_j\|_2,
    \qquad
    \varepsilon_n
    \coloneqq
    \left(
       \frac{1}{m}\sum_{j=1}^m
       \mathbb E[\varepsilon_{j,n}^2\mid\mathscr G_n]
    \right)^{1/2}.
\end{equation}

\medskip

Second, to record the coupling between a block and its marks, define for each probe label $a\in\mathcal I_n$ and $\alpha,\gamma\in[d]$ the $n\times r_a$ matrices
\begin{align*}
    M_{a,j;\alpha\gamma}
    &\coloneqq
    \mathbb E\!\left[
       (h_j)_{:,\alpha}(w_{a,j})_{:,\gamma}^{\top}
       \,\middle|\,\mathcal F_{j,n}
    \right],\\
    \widetilde M_{a,j;\alpha\gamma}
    &\coloneqq
    \mathbb E\!\left[
       (\widetilde h_j)_{:,\alpha}(\widetilde w_{a,j})_{:,\gamma}^{\top}
       \,\middle|\,\mathcal F_{j,n}
    \right].
\end{align*}
Collect these blocks into the $nd\times r_a d$ matrices $M_{a,j}\coloneqq[M_{a,j;\alpha\gamma}]_{\alpha,\gamma=1}^d$ and $\widetilde M_{a,j}\coloneqq[\widetilde M_{a,j;\alpha\gamma}]_{\alpha,\gamma=1}^d$. The local first marked moment-matching error and its root-mean-square average are
\begin{equation}
\label{eq:abstract-ge-first-matching-error}
    \Delta_{1,j,n}
    \coloneqq
    \max_{a\in\mathcal I_n}\|M_{a,j}-\widetilde M_{a,j}\|_{\mathrm F},
    \qquad
    \Delta_{1,n}
    \coloneqq
    \left(
       \frac{1}{m}\sum_{j=1}^m
       \mathbb E[\Delta_{1,j,n}^2\mid\mathscr G_n]
    \right)^{1/2}.
\end{equation}

\medskip

Third, when two block-dependent probes appear in the same bilinear pair, we also need their joint mark-weighted second moments. For $a,b\in\mathcal I_n$, $\alpha,\beta,\gamma,\delta\in[d]$, and $s,t\in[n]$, define the $r_a\times r_b$ blocks
\begin{align}
    [\mathcal T_{a,b,j;\alpha\beta;\gamma\delta}]_{s,t}
    &\coloneqq
    \mathbb E\!\left[
       (h_j)_{s,\alpha}(h_j)_{t,\beta}
       (w_{a,j})_{:,\gamma}(w_{b,j})_{:,\delta}^{\top}
       \,\middle|\,\mathcal F_{j,n}
    \right],
    \notag\\
    [\widetilde{\mathcal T}_{a,b,j;\alpha\beta;\gamma\delta}]_{s,t}
    &\coloneqq
    \mathbb E\!\left[
       (\widetilde h_j)_{s,\alpha}(\widetilde h_j)_{t,\beta}
       (\widetilde w_{a,j})_{:,\gamma}(\widetilde w_{b,j})_{:,\delta}^{\top}
       \,\middle|\,\mathcal F_{j,n}
    \right].
    \label{eq:abstract-ge-second-coefficient-moment-surrogate}
\end{align}
Assemble these into the $nd^2 r_a\times nd^2 r_b$ block matrices $\mathcal T_{a,b,j}$ and $\widetilde{\mathcal T}_{a,b,j}$ with entries
\begin{align*}
    [\mathcal T_{a,b,j}]_{(s,\alpha,\gamma),(t,\beta,\delta)}
    &\coloneqq
    [\mathcal T_{a,b,j;\alpha\beta;\gamma\delta}]_{s,t},\\
    [\widetilde{\mathcal T}_{a,b,j}]_{(s,\alpha,\gamma),(t,\beta,\delta)}
    &\coloneqq
    [\widetilde{\mathcal T}_{a,b,j;\alpha\beta;\gamma\delta}]_{s,t},
\end{align*}
ordered lexicographically in the block indices. Define the local second marked moment-matching error and its root-mean-square average by
\begin{equation}
\label{eq:abstract-ge-second-matching-error}
\begin{aligned}
    \Delta_{2,j,n}
    \coloneqq
    \frac{1}{\sqrt n}
    \max_{a,b\in\mathcal I_n}
    \|\mathcal T_{a,b,j}-\widetilde{\mathcal T}_{a,b,j}\|_{\mathrm F}, \quad
    \Delta_{2,n}
    \coloneqq
    \left(
       \frac{1}{m}\sum_{j=1}^m
       \mathbb E[\Delta_{2,j,n}^2\mid\mathscr G_n]
    \right)^{1/2}.
\end{aligned}
\end{equation}
The local errors $\varepsilon_{j,n}$, $\Delta_{1,j,n}$, and $\Delta_{2,j,n}$ are $\mathcal F_{j,n}$-measurable and may depend on the other blocks, while averaging their conditional second moments given $\mathscr G_n$ produces $\mathscr G_n$-measurable error scales $\varepsilon_n$, $\Delta_{1,n}$, and $\Delta_{2,n}$.

\subsubsection{Block-by-Block Interpolation and Fluctuation Quantities}

For $j\in\{0,\ldots,m\}$, let $H^{[j]}$ be the matrix obtained after replacing the first $j$ blocks of $H$ by their surrogate counterparts,
\[
    H^{[j]}\coloneqq[\widetilde h_1,\ldots,\widetilde h_j, h_{j+1},\ldots,h_m],
\]
so that $H^{[0]}=H$ and $H^{[m]}=\widetilde H$. Similarly, for each $a\in\mathcal I_n$ and $j\in\{0,\ldots,m\}$, define the interpolated testing matrix
\begin{equation}
\label{eq:abstract-ge-probe-interpolation}
    Z_a^{[j]}
    \coloneqq
    \frac{1}{n}
    \left(
       \sum_{i=1}^j \widetilde h_i\widetilde w_{a,i}^{\top}
       +
       \sum_{i=j+1}^m h_i w_{a,i}^{\top}
    \right),
\end{equation}
so that $Z_a^{[0]}=Z_a$ and $Z_a^{[m]}=\widetilde Z_a$, while each normalized common probe $\overline U=U/\sqrt n$ stays fixed. Omitting the $j$th block gives
\[
    Y_{a,j}
    \coloneqq
    \frac{1}{n}
    \left(
       \sum_{i=1}^{j-1}\widetilde h_i\widetilde w_{a,i}^{\top}
       +
       \sum_{i=j+1}^m h_i w_{a,i}^{\top}
    \right),
\]
so that at step $j\in[m]$ we have the following updates of rank at most $d$
\begin{equation}
\label{eq:abstract-ge-current-testing-decomposition}
    Z_a^{[j-1]} = Y_{a,j} + \frac{1}{n}h_j w_{a,j}^{\top},
    \qquad
    Z_a^{[j]} = Y_{a,j} + \frac{1}{n}\widetilde h_j \widetilde w_{a,j}^{\top}.
\end{equation}

For any resolvent pair $(\Psi,\widetilde\Psi)\in\mathcal E_n$, let $\Psi^{[j]}$ denote the quantity obtained by replacing $H$ with $H^{[j]}$ and each block-dependent testing matrix $Z_a$ with $Z_a^{[j]}$. Then
\begin{equation}
\label{eq:abstract-ge-endpoint-interpolation}
    \Psi^{[0]}=\Psi,
    \qquad
    \Psi^{[m]}=\widetilde\Psi.
\end{equation}
To control the fluctuations of the endpoints around their conditional means given $\mathscr G_n$, define $\omega_n\ge 0$ by
\begin{equation}
\label{eq:abstract-ge-endpoint-concentration}
\begin{aligned}
    \omega_n^2
    \coloneqq{}
    \sum_{(\Psi,\widetilde\Psi)\in\mathcal E_n}
    \mathbb E\!\left[
       \bigl\|\Psi-\mathbb E[\Psi\mid\mathscr G_n]\bigr\|_{\mathrm F}^2
       \,\middle|\,\mathscr G_n
    \right] +
    \sum_{(\Psi,\widetilde\Psi)\in\mathcal E_n}
    \mathbb E\!\left[
       \bigl\|\widetilde\Psi-\mathbb E[\widetilde\Psi\mid\mathscr G_n]\bigr\|_{\mathrm F}^2
       \,\middle|\,\mathscr G_n
    \right].
\end{aligned}
\end{equation}

At step $j\in[m]$, removing the $j$th block from either $H^{[j-1]}$ or $H^{[j]}$ leaves the common matrix
\[
    H_{\langle j\rangle}
    \coloneqq
    [\widetilde h_1,\ldots,\widetilde h_{j-1}, h_{j+1},\ldots,h_m]
\]
and its leave-one-block-out resolvent
\[
    S_j
    \coloneqq
    \left(
       \frac{1}{n}H_{\langle j\rangle}H_{\langle j\rangle}^\top
       +\lambda_n I_n
    \right)^{-1}.
\]
Define the local resolvent envelope and local testing-matrix size envelope by
\begin{equation}
\label{eq:abstract-ge-local-resolvent-envelope}
    \rho_{j,n}\coloneqq 1\vee\|S_j\|_2
\end{equation}
and
\begin{equation}
\label{eq:abstract-ge-local-size-envelope}
    L_{j,n}
    \coloneqq
    1
    +\max_U\frac{\|U\|_{\mathrm F}}{\sqrt n}
    +\max_A\|A\|_2
    +\max_{a\in\mathcal I_n}\|Y_{a,j}\|_{\mathrm F},
\end{equation}
where the first two maxima range over the common testing matrices $U$ and trace weight matrices $A$ appearing in $\mathcal E_n$. For $p\in\{2,3\}$, combine these into the averaged resolvent-size envelope
\begin{equation}
\label{eq:abstract-ge-averaged-resolvent-size}
    \mathfrak R_{p,n}
    \coloneqq
    \left(
       \frac{1}{m}\sum_{j=1}^m
       \mathbb E\!\left[
          L_{j,n}^4\rho_{j,n}^{2p}
          \,\middle|\,\mathscr G_n
       \right]
    \right)^{1/2}.
\end{equation}

Finally, for $x\in\mathbb R^{n\times d}$, define the $d\times d$ matrix quadratic form
\begin{equation}
\label{eq:abstract-ge-current-quadratic-form}
    q_j(x)
    \coloneqq
    \frac{1}{n}x^\top S_j x.
\end{equation}
For $h\in\{h_j,\widetilde h_j\}$, write $\overline q_j(h)\coloneqq\mathbb E[q_j(h)\mid\mathcal F_{j,n}]$ and $\delta q_j(h)\coloneqq q_j(h)-\overline q_j(h)$, noting that both $q_j(h)$ and $\overline q_j(h)$ are symmetric positive semidefinite. Define the local quadratic-form fluctuation error and its root-mean-square average by
\begin{equation}
\label{eq:abstract-ge-pointwise-denominator-concentration}
    \chi_{j,n}
    \coloneqq
    \max\left\{
       \|\delta q_j(h_j)\|_{L^2(\,\cdot\mid\mathcal F_{j,n})},
       \|\delta q_j(\widetilde h_j)\|_{L^2(\,\cdot\mid\mathcal F_{j,n})}
    \right\}
\end{equation}
and
\begin{equation}
\label{eq:abstract-ge-denominator-concentration}
    \chi_n
    \coloneqq
    \left(
       \frac{1}{m}\sum_{j=1}^m
       \mathbb E[\chi_{j,n}^2\mid\mathscr G_n]
    \right)^{1/2}.
\end{equation}

Table~\ref{tab:error-quantities} summarizes these six $\mathscr G_n$-measurable quantities.
\begin{table}[t]
    \centering
    \caption{Summary of the $\mathscr G_n$-measurable error and stability quantities entering Theorem~\ref{thm:abstract-marked-ge}.}
    \label{tab:error-quantities}
    \begin{tabularx}{\textwidth}{@{}llX@{}}
        \toprule
        Quantity & Equation & Role in the comparison \\
        \midrule
        $\varepsilon_n$ & \eqref{eq:abstract-ge-raw-matching-error} & Conditional second-moment mismatch between $h_j$ and $\widetilde h_j$ \\
        $\Delta_{1,n}$ & \eqref{eq:abstract-ge-first-matching-error} & Conditional block-mark cross-moment mismatch \\
        $\Delta_{2,n}$ & \eqref{eq:abstract-ge-second-matching-error} & Conditional joint mark-weighted second-moment mismatch \\
        $\chi_n$ & \eqref{eq:abstract-ge-denominator-concentration} & Quadratic-form fluctuation of $\frac{1}{n}h^\top S_j h$ around its conditional mean \\
        $\mathfrak R_{p,n}$ & \eqref{eq:abstract-ge-averaged-resolvent-size} & Averaged leave-one-block-out resolvent and probe size envelope ($p=2,3$) \\
        $\omega_n$ & \eqref{eq:abstract-ge-endpoint-concentration} & Endpoint fluctuation of $(\Psi,\widetilde\Psi)$ around conditional means given $\mathscr G_n$ \\
        \bottomrule
    \end{tabularx}
\end{table}

\subsubsection{Assumptions}

We now state the assumptions needed for our comparison theorem. Because we allow $\lambda_n = 0$, we include explicit invertibility and integrability conditions in \ref{item:abstract-ge-cc1} and \ref{item:abstract-ge-cc3}. When $\lambda_n > 0$ is fixed, invertibility is automatic, and the integrability conditions follow from \ref{item:abstract-ge-cc2} together with finite moments of the common probes $U$ and trace weights $A$.

\begin{assumption}[Conditional comparison assumptions]
\label{def:abstract-ge-assumptions}
Conditions \ref{item:abstract-ge-cc1}--\ref{item:abstract-ge-cc3} give the quantitative comparison bounds, while \ref{item:abstract-ge-cc4}--\ref{item:abstract-ge-cc6} ensure that those bounds vanish.

\begin{enumerate}[label=\textnormal{(CC\arabic*)},leftmargin=3em]

\item \label{item:abstract-ge-cc1} \textbf{One-block measurability, invertibility, and integrability.} For every \(j\in[m]\), the matrix
    \[
        \frac{1}{n}
        H_{\langle j\rangle}H_{\langle j\rangle}^{\top}
        +\lambda_n I_n
    \]
is positive definite almost surely. Moreover, \(H_{\langle j\rangle}\) and every \(Y_{a,j}\) are \(\mathcal F_{j,n}\)-measurable.

For every \((\Psi,\widetilde\Psi)\in\mathcal E_n\), assume that each interpolated quantity is conditionally integrable:
    \begin{equation*}
        \mathbb E[
            \|\Psi^{[j]}\|_{\mathrm F}\mid\mathscr G_n
        ]<\infty,
        \qquad j\in\{0,\ldots,m\},
    \end{equation*}
almost surely. Assume additionally that the two endpoints are conditionally square-integrable:
    \begin{equation*}
        \mathbb E\!\left[
            \|\Psi\|_{\mathrm F}^2
            +\|\widetilde\Psi\|_{\mathrm F}^2
            \,\middle|\,\mathscr G_n
        \right]<\infty
    \end{equation*}
almost surely. In particular, \(\omega_n\) is well defined and finite almost surely.

\item \label{item:abstract-ge-cc2} \textbf{Conditional moment bounds.} There is a deterministic constant \(C_{\mathrm{mom}}\), independent of \(n\) but allowed to depend on the fixed block width \(d\), such that, uniformly over \(j\in[m]\),
    \begin{align}
        \|h_j\|_{L^8(\,\cdot\mid\mathcal F_{j,n})}
        +\|\widetilde h_j\|_{L^8(\,\cdot\mid\mathcal F_{j,n})}
        &\leq C_{\mathrm{mom}}\sqrt n,
        \label{eq:abstract-ge-column-moments}\\
        \|u^\top h_j\|_{L^8(\,\cdot\mid\mathcal F_{j,n})}
        +\|u^\top\widetilde h_j\|_{L^8(\,\cdot\mid\mathcal F_{j,n})}
        &\leq C_{\mathrm{mom}}\|u\|_2
        \label{eq:abstract-ge-directional-moments}
    \end{align}
almost surely for every \(\mathcal F_{j,n}\)-measurable random vector \(u\in\mathbb R^n\). Uniformly over probe labels \(a\) and \(j\in[m]\), the following bound holds almost surely:
    \begin{equation}
        \label{eq:abstract-ge-coefficient-moments}
        \|w_{a,j}\|_{L^8(\,\cdot\mid\mathcal F_{j,n})}
        +\|\widetilde w_{a,j}\|_{L^8(\,\cdot\mid\mathcal F_{j,n})}
        \leq C_{\mathrm{mom}}.
    \end{equation}

\item \label{item:abstract-ge-cc3} \textbf{Averaged resolvent stability.} There is a deterministic sequence \(t_n\geq1\) such that \(\mathfrak R_{2,n}\) and \(\mathfrak R_{3,n}\) are finite almost surely and
    \[
        \mathfrak R_{2,n}=O_P(t_n^2),
        \qquad
        \mathfrak R_{3,n}=O_P(t_n^3).
    \]

\item \label{item:abstract-ge-cc4} \textbf{Rate-adjusted conditional moment matching.}
    \[
        t_n^3
        \left(
            \varepsilon_n+\Delta_{1,n}+\Delta_{2,n}
        \right)
        \xrightarrow{P}0.
    \]

\item \label{item:abstract-ge-cc5} \textbf{Rate-adjusted quadratic-form concentration.}
    \[
        t_n^2\chi_n\xrightarrow{P}0.
    \]

\item \label{item:abstract-ge-cc6} \textbf{Endpoint concentration.}
    \[
        \omega_n\xrightarrow{P}0.
    \]
\end{enumerate}
\end{assumption}

\medskip

Under \ref{item:abstract-ge-cc1}, for every $j\in[m]$ and $h\in\{h_j,\widetilde h_j\}$, the matrix $S_j^{-1}+\frac{1}{n}hh^\top$ is positive definite almost surely, so every interpolated resolvent and every $\Psi^{[j]}$ is well defined and $\omega_n$ is finite almost surely.

For a sequence of nonnegative random variables $r_n$, we write $X_n=O_P(r_n)$ if for every $\epsilon>0$ there is a deterministic $K<\infty$ such that $\limsup_{n\to\infty}\mathbb P(|X_n|>K r_n)\le\epsilon$. All random bounds $r_n$ used below are $\mathscr G_n$-measurable.

\section{Main Result}\label{sec:proof} 

We are now ready to state our conditional comparison theorem for block resolvent statistics.

\begin{theorem}[Conditional equivalence for block resolvent statistics]
    \label{thm:abstract-marked-ge}
Fix a block width \(d\) independent of \(n\). Suppose that \ref{item:abstract-ge-cc1}--\ref{item:abstract-ge-cc3} in Assumption~\ref{def:abstract-ge-assumptions} hold, with \(t_n\) denoting the deterministic sequence in \ref{item:abstract-ge-cc3}. Then
    \begin{equation}
    \label{eq:abstract-ge-pairing}
        \max_{(\Psi,\widetilde\Psi)\in\mathcal E_n^{\mathrm{bil}}}
        \|\Psi-\widetilde\Psi\|_{\mathrm F}
        =
        O_P\!\left(
           t_n^3(\varepsilon_n+\Delta_{1,n}+\Delta_{2,n})
           +t_n^2\chi_n
           +\omega_n
        \right),
    \end{equation}
and
    \begin{equation}
    \label{eq:abstract-ge-trace}
        \max_{(\Psi,\widetilde\Psi)\in\mathcal E_n^{\mathrm{tr}}}
        |\Psi-\widetilde\Psi|
        =
        O_P\!\left(
           t_n^3\varepsilon_n+t_n^2\chi_n+\omega_n
        \right).
    \end{equation}
For each $\epsilon>0$, the constants in the $O_P$ bounds may depend on $\epsilon$, the fixed block width, the moment bound in \ref{item:abstract-ge-cc2}, the upper bound on $m/n$, and the tightness bounds for $\mathfrak R_{p,n}/t_n^p$ ($p=2,3$) in \ref{item:abstract-ge-cc3}. If \ref{item:abstract-ge-cc4}--\ref{item:abstract-ge-cc6} also hold, then
    \begin{equation}
    \label{eq:abstract-ge-uniform-conclusion}
        \max_{(\Psi,\widetilde\Psi)\in\mathcal E_n}
        \|\Psi-\widetilde\Psi\|_{\mathrm F}
        \xrightarrow{P}0.
    \end{equation}
\end{theorem}

\begin{proof}[Proof sketch]
    We give the full details in Appendix~\ref{app:abstract-ge-proof}. The argument proceeds as follows.
    \paragraph*{Replace a block together with its probe contributions} We interpolate between the two models by replacing one block at a time, together with its contribution to every block-dependent testing matrix. Conditional on \(\mathcal F_{j,n}\), deleting the current block leaves the same resolvent and the same remaining probe contributions in both models. The Woodbury identity expresses the effect of inserting either block through the small matrix \((I_d+h^\top S_jh/n)^{-1}\) and its interactions with the probes. Subtracting the two insertions cancels the common deleted statistic and reduces the comparison to the conditional moments and fluctuations of the current block.

\paragraph*{Compare the insertions conditionally} We first replace the matrix quadratic form inside the Woodbury inverse by its conditional mean. The inverse map \(Q\mapsto(I_d+Q)^{-1}\) is Lipschitz on positive semidefinite matrices, so quadratic-form concentration and the moment bounds control the resulting error. Once this inverse factor is fixed under conditioning, the remaining terms depend only on the conditional second moments, cross moments between blocks and marks, and joint weighted second moments defined in the setup. Matching these moments therefore compares the two insertions. The conditional second moments also control the difference between the inverse factors evaluated at the two conditional means. For normalized traces, the required matching conditions concern the conditional second moments.

\paragraph*{Sum the replacements and control the endpoints} The tower property transfers each local comparison to conditioning on \(\mathscr G_n\). Summing over the blocks then telescopes to the difference of the conditional endpoint means. The averaged resolvent stability assumption controls the accumulated errors. Finally, each endpoint statistic differs from its conditional mean by a fluctuation controlled by \(\omega_n\). Combining these fluctuation estimates with the conditional mean comparison gives the quantitative bounds in the theorem. Under \ref{item:abstract-ge-cc4}--\ref{item:abstract-ge-cc6}, all errors vanish in probability, yielding equivalence jointly over the chosen family.
\end{proof}

\begin{remark}[Conditional $L^1$ bounds and uniformity]
\label{rem:abstract-ge-l1}
Under \ref{item:abstract-ge-cc1}--\ref{item:abstract-ge-cc3}, Lemma~\ref{lem:abstract-ge-telescoping} bounds the conditional mean difference $\|\mathbb E[\widetilde\Psi - \Psi \mid \mathscr G_n]\|_{\mathrm F}$ with a deterministic constant $C$ depending only on $d$ and $C_{\mathrm{mom}}$. Combining that bound with the triangle inequality and conditional Cauchy--Schwarz on the endpoint fluctuations \eqref{eq:abstract-ge-endpoint-concentration} gives, almost surely,
\[
    \mathbb E\bigl[\|\Psi - \widetilde\Psi\|_{\mathrm F} \mid \mathscr G_n\bigr]
    \le C\frac{m}{n}\Bigl(\mathfrak R_{3,n}(\varepsilon_n + \Delta_{1,n} + \Delta_{2,n}) + \mathfrak R_{2,n}\chi_n\Bigr)
       + \sqrt{2}\,\omega_n
\]
for every $(\Psi,\widetilde\Psi)\in\mathcal E_n^{\mathrm{bil}}$, and the same inequality without $\Delta_{1,n} + \Delta_{2,n}$ for every $(\Psi,\widetilde\Psi)\in\mathcal E_n^{\mathrm{tr}}$. In particular, when $\mathscr G_n$ is trivial and $\mathfrak R_{2,n},\mathfrak R_{3,n}$ are uniformly bounded, we get an unconditional $L^1$ rate with constants uniform over any range of regularization parameters where \ref{item:abstract-ge-cc2} and \ref{item:abstract-ge-cc3} hold uniformly.
\end{remark}

\begin{remark}[Growing block widths]
\label{rem:abstract-ge-growing-width}
The assumption that the block width $d$ is fixed can be relaxed. Suppose that $d=d_n$ grows with $n$ and that \ref{item:abstract-ge-cc1}--\ref{item:abstract-ge-cc3} hold with the moment constant $C_{\mathrm{mom}}$ in \ref{item:abstract-ge-cc2} uniform in $d$. Keeping the factors of $d$ from Lemmas~\ref{lem:abstract-ge-conditional-numerators} and~\ref{lem:abstract-ge-one-column-comparison} explicit in the telescoping argument of Lemma~\ref{lem:abstract-ge-telescoping} and then applying Lemma~\ref{lem:abstract-ge-endpoint-upgrade} gives
\[
\begin{aligned}
    &\max_{(\Psi,\widetilde\Psi)\in\mathcal E_n^{\mathrm{bil}}}
        \|\Psi-\widetilde\Psi\|_{\mathrm F}\\
    &\qquad\qquad\qquad=O_P\!\left(
        t_n^3\bigl(d\varepsilon_n+\sqrt d\,\Delta_{1,n}+d\Delta_{2,n}\bigr)
        +t_n^2\chi_n+\omega_n
    \right).
\end{aligned}
\]
The same bound holds for normalized weighted traces with the two marked errors omitted. Consequently, joint asymptotic equivalence continues to hold whenever these bounds vanish in probability. For example, if $t_n=O(1)$ and
\[
    \varepsilon_n+\Delta_{1,n}+\Delta_{2,n}+\chi_n+\omega_n
    =O_P(n^{-1/2}),
\]
then any block width $d=o(\sqrt n)$ is admissible. More generally, the permissible growth rate depends on how the matching errors, concentration estimates and resolvent stability bound vary with $d$.
\end{remark}

\subsection*{Comparison with Related Results}
\label{subsec:comparison-prior-results}

We compare Theorem~\ref{thm:abstract-marked-ge} with the closest resolvent comparison theorems in the literature, expressed in our notation (adjusting normalizations where needed), and then place it alongside related local-law and universality methods.

\paragraph*{Resolvent statistics with deterministic probe coefficients}
Theorems~3.2, 3.3, and~3.6 of \citet{elkaroui2011geometric} compare the scalar resolvent statistics
\[
    \overline U^\top R_H\overline U,
    \qquad
    Z^\top R_H Z,
    \qquad
    \overline U^\top R_H Z
\]
(as well as certain two-resolvent forms) for individual columns $h_j,\widetilde h_j\in\mathbb R^n$ ($d=1$) with zero mean and exactly matching unconditional second moments:
\[
    \mathbb E[h_j] = \mathbb E[\widetilde h_j] = 0,
    \qquad
    \mathbb E[h_j h_j^\top] = \mathbb E[\widetilde h_j \widetilde h_j^\top].
\]
In that setting, $\overline U\in\mathbb R^n$ is deterministic, and the probes $Z=\frac{1}{n}\sum_{j=1}^m h_j w_j$ and $\widetilde Z=\frac{1}{n}\sum_{j=1}^m\widetilde h_j w_j$ use the same deterministic scalar weights $w_j\in\mathbb R$. Their comparison bounds require directional fourth moments and second moments of quadratic-form fluctuations.

Theorem~\ref{thm:abstract-marked-ge} relaxes these assumptions in several directions. First, we allow fixed-width blocks $h_j,\widetilde h_j\in\mathbb R^{n\times d}$ without requiring their conditional or unconditional means to vanish. Instead of exact unconditional covariance equality, we compare the raw conditional second moments $\Gamma_j$ and $\widetilde\Gamma_j$ given $\mathcal F_{j,n}$ (which include conditional mean contributions), allowing approximate matching quantified by $\varepsilon_n$. Second, common testing matrices $\overline U$ may be $\mathscr G_n$-measurable, and the marks $w_{a,j},\widetilde w_{a,j}\in\mathbb R^{r_a\times d}$ in $(Z_a,\widetilde Z_a)$ may be random, may depend on their associated blocks, and need not coincide between the two models. Because of this dependence, matching block second moments alone is no longer enough. We also need the single-mark and two-mark moments $M_{a,j}$ and $\mathcal T_{a,b,j}$, with matching errors $\Delta_{1,n}$ and $\Delta_{2,n}$. To accommodate these extensions, \ref{item:abstract-ge-cc2} imposes conditional eighth-moment bounds on the blocks, their projections, and the marks.

\paragraph*{Spectral comparison under conditional concentration}
\citet[Theorem~4.2]{yaskov2025spectra} considers dependent, noncentered columns $H=[h_1,\ldots,h_m]\in\mathbb R^{n\times m}$ with $m\asymp n$ and random positive semidefinite matrices $C_1,\ldots,C_m$ defined jointly with $H$. Setting 
\[
    \mathcal H_j=\sigma(\{h_i:i<j\}\cup\{C_i:i>j\}),
\]
Yaskov assumes two unconditional truncated conditions:
\[
    \frac{1}{m}\sum_{j=1}^m
    \max_{\substack{
        0\preceq B\preceq I_n\\
        B\text{ is }\mathcal H_j\text{-measurable}
    }}
    \mathbb E\!\left[
        \min\left\{
            1,\,
            \frac{|h_j^\top B h_j-\operatorname{Tr}(BC_j)|}{n}
        \right\}
    \right]
    \longrightarrow 0
\]
and
\[
    \frac{1}{m}\sum_{j=1}^m
    \mathbb E\!\left[
        \min\left\{1,\,\frac{\operatorname{Tr}(C_j^2)}{n^2}\right\}
    \right]
    \longrightarrow 0.
\]
Here $C_j$ approximates the quadratic forms of $h_j$, and the surrogate is the Gaussian matrix $\widetilde H=[C_1^{1/2}g_1,\ldots,C_m^{1/2}g_m]$, where $g_1,\ldots,g_m\sim\mathcal N(0,I_n)$ are mutually independent and independent of $(H,C_1,\ldots,C_m)$. Under these conditions, \citet[Theorem~4.2]{yaskov2025spectra} proves that for every fixed $z$ with $\operatorname{Im}z>0$ (using the $1/m$ Gram normalization of that paper),
\begin{equation*}
\begin{aligned}
    &\mathbb E\!\left[
        \frac{1}{n}\operatorname{Tr}
        \left(\frac{HH^\top}{m}-zI_n\right)^{-1}
    \right]  -
    \mathbb E\!\left[
        \frac{1}{n}\operatorname{Tr}
        \left(\frac{\widetilde H\widetilde H^\top}{m}-zI_n\right)^{-1}
    \right]
    \longrightarrow 0.
\end{aligned}
\end{equation*}
Although the test matrices $B$ enter the concentration assumption, the conclusion compares only the expectations of unweighted traces and gives no convergence rate.

Neither theorem requires independent or centered original columns. However, Theorem~\ref{thm:abstract-marked-ge} extends the comparison beyond unweighted traces to weighted traces $\frac{1}{n}\operatorname{Tr}(AR_H)$ and matrix-valued bilinear forms with $\mathscr G_n$-measurable and block-dependent probes. For real $\lambda_n\ge 0$, \ref{item:abstract-ge-cc1}--\ref{item:abstract-ge-cc3} give explicit stochastic error bounds. If \ref{item:abstract-ge-cc4}--\ref{item:abstract-ge-cc6} also hold, we obtain joint convergence in probability. Theorem~\ref{thm:abstract-marked-ge} also allows more general surrogates. Conditional on $(C_1,\ldots,C_m)$, the columns of Yaskov's surrogate are independent centered Gaussians, which forces their cross moments to vanish whenever integrable. By contrast, our surrogate blocks may be non-Gaussian and noncentered, with nonzero cross moments within each block and dependence across blocks.

These extensions come with a trade-off in the moment and concentration assumptions. Condition \ref{item:abstract-ge-cc2} imposes conditional eighth-moment bounds on the blocks, their directional projections, and the marks, and \ref{item:abstract-ge-cc5} measures quadratic-form concentration in conditional $L^2$ norm. On the other hand, \ref{item:abstract-ge-cc5} requires concentration only for the specific leave-one-block-out resolvents $S_j$ conditional on $\mathcal F_{j,n}$, whereas Yaskov's condition caps each error at $1$ but requires uniformity over all $\mathcal H_j$-measurable matrices satisfying $0\preceq B\preceq I_n$.

\paragraph*{Deterministic equivalents with correlated probes}
\citet[Proposition~A.4]{schroder2024asymptotics} study resolvent statistics with data-dependent probes generated from independent observations, including
\[
    h_j = \varphi(x_j)\in\mathbb R^n,
    \qquad
    w_j = \frac{\theta_*^\top\varphi_*(x_j)}{\sqrt k},
\]
with $Z=\frac{1}{n}\sum_{j=1}^m h_j w_j$, where $\varphi_*(x_j)\in\mathbb R^k$ and $\theta_*$ is deterministic. Here $h_j$ and $w_j$ may be dependent because both are functions of the same observation $x_j$. Their Assumptions~2.2--2.3 require independent observations, centered feature maps, uniformly bounded population covariances, and uniform sub-Gaussian concentration for all scalar Lipschitz functions of the feature matrices, with $m\asymp n\asymp k$. With $\Omega=\mathbb E[h_j h_j^\top]$, their Proposition~A.4 gives explicit deterministic equivalents (expressed through population second moments, with quantitative stochastic error bounds) for quantities including
\[
    \overline U^\top R_H Z
    \qquad\text{and}\qquad
    Z^\top R_H\Omega R_H Z
\]
with deterministic $\overline U$, yielding their prediction-error formula at a fixed positive ridge penalty \citep[Theorem~3.1]{schroder2024asymptotics}.

Theorem~\ref{thm:abstract-marked-ge} relaxes the assumptions on both independence and concentration. We do not require independent observations or centered blocks. We allow $\mathscr G_n$-measurable common probes, and the marks need not come from a fixed teacher feature map and may change between $H$ and $\widetilde H$. On the concentration side, we do not assume sub-Gaussian concentration for every Lipschitz function of the feature matrices. Instead, we require the conditional eighth-moment bounds in \ref{item:abstract-ge-cc2}, quadratic-form concentration for the deleted resolvents $S_j$ in \ref{item:abstract-ge-cc5}, and endpoint concentration for the chosen statistics in \ref{item:abstract-ge-cc6}, together with conditional moment matching and resolvent stability.

The two results are therefore complementary. Their Proposition~A.4 computes explicit deterministic equivalents and covers specific two-resolvent expressions that lie outside our single-resolvent setup. Theorem~\ref{thm:abstract-marked-ge} does not compute a deterministic equivalent directly, but provides quantitative comparison bounds across a broader class of block and probe dependence structures, allowing any deterministic equivalent known for the surrogate to be transferred to the original model.

\paragraph*{Augmented resolvents and changing marks}
One natural alternative for handling a data-dependent probe is to append the row $w^\top$ to $H$, as in \citet[Definition~4.1]{dandi2025random}. For $d=1$ and scalar marks $w_j$, write $w=(w_1,\ldots,w_m)^\top$ and set $Z=\frac{1}{n}Hw$ and $c_w=\frac{1}{n}w^\top w$. For a fixed $\lambda>0$, this gives the augmented matrix
\[
    K
    = \frac{1}{n}\begin{bmatrix}H\\w^\top\end{bmatrix}
      \begin{bmatrix}H^\top & w\end{bmatrix} + \lambda I_{n+1}
    = \begin{bmatrix}R_H^{-1} & Z\\[0.5ex]Z^\top & \lambda+c_w\end{bmatrix}.
\]
Let $g=e_{n+1}^\top K^{-1}e_{n+1}$. Taking the Schur complement of $R_H^{-1}$ gives $g^{-1}=\lambda+c_w-Z^\top R_H Z$, and hence
\[
    Z^\top R_H Z - \widetilde Z^\top R_{\widetilde H}\widetilde Z
    = c_w - c_{\widetilde w} + \frac{g-\widetilde g}{g\widetilde g}.
\]
If both models use the same marks ($w=\widetilde w$), then $c_w=c_{\widetilde w}$, so these terms cancel. Showing $g-\widetilde g\xrightarrow{P}0$ is enough to compare $Z^\top R_H Z$ with $\widetilde Z^\top R_{\widetilde H}\widetilde Z$ whenever $c_w=O_P(1)$.

However, this approach can fail when the marks change between $H$ and $\widetilde H$, because $c_w$ and $c_{\widetilde w}$ need not have the same limit. For example, take $m=n$, fix a deterministic unit vector $u\in\mathbb R^n$, let $x_j,\xi_j$ be independent Rademacher random variables, and set
\[
    h_j=\widetilde h_j=x_j u,
    \qquad
    w_j=x_j,
    \qquad
    \widetilde w_j=x_j(1+\xi_j).
\]
Writing $\bar\xi=\frac{1}{n}\sum_{j=1}^n\xi_j$, we have $Z=u$, $\widetilde Z=(1+\bar\xi)u$, and $\frac{1}{n}HH^\top=uu^\top$. Therefore, both $Z^\top R_H Z$ and $\widetilde Z^\top R_{\widetilde H}\widetilde Z$ converge in probability to $(1+\lambda)^{-1}$. On the other hand, $c_w=1$ while $c_{\widetilde w}=2(1+\bar\xi)\xrightarrow{P}2$, so $\widetilde g^{-1}-g^{-1}\xrightarrow{P}1$, and $g$ and $\widetilde g$ do not have the same limit. Under Theorem~\ref{thm:abstract-marked-ge}, conditioning on all other indices gives $\varepsilon_n=\Delta_{1,n}=0$, while the conditional second marked moments are $uu^\top$ and $2uu^\top$, which yields $\Delta_{2,n}=n^{-1/2}\to 0$. As a result, Theorem~\ref{thm:abstract-marked-ge} still applies directly.

\paragraph*{Other resolvent and universality methods}
A related body of work derives explicit deterministic equivalents and local laws directly for specific models. For noncentered Gram matrices with separable variance profiles, \citet{hachem2013bilinear} give moment bounds for bilinear forms in deterministic directions. At finer spectral scales, \citet{pillai2014universality} use Green-function comparison for edge universality and \citet{knowles2017anisotropic} use Gaussian comparison to prove anisotropic local laws. For independent columns with dependent coordinates, \citet{fan2026anisotropic} and \citet{ma2026anisotropic} establish anisotropic laws from quadratic-form concentration together with cumulant or regularity conditions. Separately, Lindeberg replacement \citep{lindeberg1922,chatterjee2006generalization} and Gaussian interpolation have been used to prove universality directly for statistical objectives, including random-feature training and test errors \citep{hu2023universality}, nonconvex empirical risk minimization \citep{montanari2022universality}, regularized regression \citep{han2023universality}, block-dependent designs \citep{lahiry2024universality}, and linearly dependent samples \citep{moniri2025dependent}. \emph{Theorem~\ref{thm:abstract-marked-ge} provides a block-replacement tool at the resolvent level, so that limits or deterministic equivalents proved for a simpler surrogate transfer jointly across traces and data-dependent bilinear forms.}

In the next two sections, we apply Theorem~\ref{thm:abstract-marked-ge} to two problems that use different parts of the theorem. Section~\ref{sec:haar-application} uses blocks of width $r$ for products of length $r$. Exact orthogonality creates strong cross-block dependence. We use the uniform $L^1$ trace bound in Remark~\ref{rem:abstract-ge-l1} with no marks and a trivial shared sigma-field. Section~\ref{sec:network-application} instead uses single-column blocks ($d=1$) that are conditionally independent given the network initialization and the data used for the gradient step, and relies on nontrivial shared conditioning $\mathscr G_n$ and bilinear forms with data-dependent marks.

\section{Application: Nonlinear Haar Frames}
\label{sec:haar-application}

In our first application, we study the joint spectral and geometric structure of nonlinear transformations of a single random orthonormal frame. Specifically, let $O \in \mathbb R^{n\times m}$ be Haar distributed on the real Stiefel manifold in the proportional regime $m/n \to c \in (0,1)$, rescale it to $V = \sqrt{n}\,O$ so that its entries have unit scale, and apply fixed odd polynomials $f_1,\ldots,f_k$ entrywise to form the matrices $A_a = n^{-1/2}f_a(V)$. Because all of these matrices are deterministic functions of the same frame $O$, they are coupled both across transforms and across columns through the orthogonality constraint $O^\top O = I_m$. We analyze how much of this dependence survives in the high-dimensional limit. Specifically, we determine how the Gram matrices $A_a A_a^\top$ interact, and how their column spaces are positioned relative to one another and to the column space $\operatorname{ran}(O)$.

We show that, for normalized traces of ordered Gram and cross-Gram products, each nonlinear image behaves asymptotically like its linear component along $O$ plus a Gaussian matrix capturing the nonlinear residual. When $f_1,\ldots,f_k$ are distinct odd Hermite polynomials of degree at least three, the linear components vanish and the Gaussian matrices are independent. As a result, the Gram matrices are asymptotically free, as are the corresponding column-space projections. The principal angles between any two of these column spaces have the same limiting distribution as those between independent uniform $m$-dimensional subspaces.

\subsection{The Joint Comparison}

We now formalize the setup and define the Gaussian reference model. Let $m=m_n$ satisfy
\begin{equation}\label{eq:haar-aspect}
    c_n \coloneqq \frac{m}{n} \longrightarrow c \in (0,1),
\end{equation}
and let $O = O_n \in \mathbb R^{n\times m}$ be Haar distributed on the real Stiefel manifold $\{O\in\mathbb R^{n\times m}:O^\top O=I_m\}$. Fix odd real polynomials $f_1,\ldots,f_k$, with $k$ and the polynomials independent of $n$, and set $f_0(x)=x$. Define
\begin{equation}\label{eq:haar-images}
    V = \sqrt{n}\,O,
    \qquad
    A_a = \frac{1}{\sqrt{n}}f_a(V),
    \qquad 0 \leq a \leq k,
\end{equation}
where each polynomial is applied entrywise. For $g\sim\mathcal N(0,1)$, set
\begin{equation}\label{eq:haar-coefficients}
    \alpha_a = \mathbb E[g f_a(g)],
    \qquad
    K_{ab}
    = \mathbb E\bigl[(f_a(g)-\alpha_a g)(f_b(g)-\alpha_b g)\bigr]
    = \mathbb E[f_a(g)f_b(g)] - \alpha_a\alpha_b.
\end{equation}
Here $\alpha_a$ is the coefficient of the linear Gaussian component of $f_a$, and $K$ is the covariance matrix of the nonlinear residuals $f_a(g)-\alpha_a g$. Note that $K$ is positive semidefinite, $\alpha_0 = 1$, and $K_{0b} = K_{b0} = 0$. For each $(i,j)\in[n]\times[m]$, draw
\[
    \bigl((G_0)_{ij},\ldots,(G_k)_{ij}\bigr)^\top \sim \mathcal N(0,K),
\]
independently across positions $(i,j)$ and independently of $O$. Thus each $G_a$ has i.i.d.\ $\mathcal N(0,K_{aa})$ entries, with cross-covariances $\operatorname{Cov}((G_a)_{ij},(G_b)_{ij}) = K_{ab}$. Define the reference matrices by
\begin{equation}\label{eq:haar-reference}
    \widetilde A_a
    = \alpha_a O + \frac{1}{\sqrt{n}}G_a,
    \qquad 0 \leq a \leq k.
\end{equation}
The matrix $K$ may be singular. Since $K_{00}=0$ and $\alpha_0=1$, we have $G_0=0$ almost surely and $\widetilde A_0 = A_0 = O$.

\begin{theorem}[Ordered joint comparison for nonlinear Haar frames]
\label{thm:haar-joint}
Assume \eqref{eq:haar-aspect}--\eqref{eq:haar-reference}. Fix a positive integer $r$, labels $a_i,b_i\in\{0,\ldots,k\}$, and deterministic matrices $D_{i,n}\in\R^{n\times n}$, $1\leq i\leq r$, satisfying
\[
    \sup_n\max_{1\leq i\leq r}\|D_{i,n}\|_2<\infty.
\]
Then
\begin{equation}\label{eq:haar-joint-comparison}
    \E\left[
        \left|
            \frac1n\operatorname{Tr}\!\left(
                \prod_{i=1}^r D_{i,n}A_{a_i}A_{b_i}^\top
            \right)
            -
            \frac1n\operatorname{Tr}\!\left(
                \prod_{i=1}^r
                D_{i,n}\widetilde A_{a_i}\widetilde A_{b_i}^\top
            \right)
        \right|
    \right]
    \longrightarrow0.
\end{equation}
The factors in each product appear from left to right in increasing order of $i$.
For all sufficiently large $n$, the expectation in \eqref{eq:haar-joint-comparison} is bounded by $C_r n^{-1/(2(r+2))}(\log n)^{C_r}$, where $C_r$ depends only on $r$, the fixed polynomials, $c$ and the uniform bound on the operator norms of the $D_{i,n}$.

\end{theorem}

Theorem~\ref{thm:haar-joint} compares normalized traces of arbitrary ordered products of the Gram and cross-Gram matrices $A_a A_b^\top$, allowing bounded deterministic matrices $D_{i,n}$ between factors. For example, taking $D_{i,n}=I_n$, we can compare
\[
    \frac{1}{n}\operatorname{Tr}\bigl((A_aA_a^\top)^r\bigr)
    \qquad\text{and}\qquad
    \frac{1}{n}\operatorname{Tr}\bigl(A_aA_a^\top A_bA_b^\top\bigr)
\]
with the corresponding reference traces. The first gives the moments of the empirical eigenvalue distribution of $A_aA_a^\top$, while the second equals $n^{-1}\|A_a^\top A_b\|_{\mathrm F}^2$ and measures the overlap between the columns of $A_a$ and $A_b$. Inserting deterministic matrices $D_{i,n}$ further allows us to weight or restrict these comparisons to selected row coordinates.

\begin{proof}[Proof sketch]
We give the full proof in Section~\ref{app:haar:jl:section}. We outline here how Theorem~\ref{thm:haar-joint} reduces to the dependent-block, trace-only case of Theorem~\ref{thm:abstract-marked-ge}.

Write $B_i \coloneqq D_{i,n} A_{a_i} A_{b_i}^\top$, so that our target is $T_n = \frac{1}{n}\operatorname{Tr}(B_1 B_2 \cdots B_r)$. We describe the cycle for $r\ge3$. The proof of Lemma~\ref{lem:haar-ordered-traces} in Section~\ref{app:haar:jl:ordered-words} treats $r=1$ and $r=2$ separately. Think of $B_1 \cdots B_r$ as the weight of one full walk around the $r$-cycle $1 \to 2 \to \cdots \to r \to 1$ in Figure~\ref{fig:haar-cycle}, where edge $i \to i+1$ carries $B_i$ and the reverse edge carries $B_i^\top$. Because the trace of the $r$th power of an adjacency matrix sums over all closed walks of length $r$, we read off $T_n$ from $\operatorname{Tr}(M^r)$ for an appropriate matrix $M$. 

To filter out extra walks, we introduce scalar edge tags $x_1,y_1,\ldots,x_r,y_r$ and form the $r\times r$ block matrix (with $n\times m$ blocks)
\[
    \mathcal A(x,y)
    =
    \begin{bmatrix}
        x_1 D_{1,n} A_{a_1} & 0 & \cdots & y_r A_{b_r} \\
        y_1 A_{b_1} & x_2 D_{2,n} A_{a_2} & \cdots & 0 \\
        \vdots & \ddots & \ddots & \vdots \\
        0 & \cdots & y_{r-1} A_{b_{r-1}} & x_r D_{r,n} A_{a_r}
    \end{bmatrix}
    \in \mathbb R^{rn\times rm}
\]
for $r\ge 2$ (and $\mathcal A(x,y) = x_1 D_{1,n} A_{a_1} + y_1 A_{b_1}$ for $r=1$), setting $M(x,y) = \mathcal A(x,y)\mathcal A(x,y)^\top$ and defining $\widetilde{\mathcal A}(x,y)$ and $\widetilde M = \widetilde{\mathcal A}\widetilde{\mathcal A}^\top$ analogously from $\widetilde A_a$.

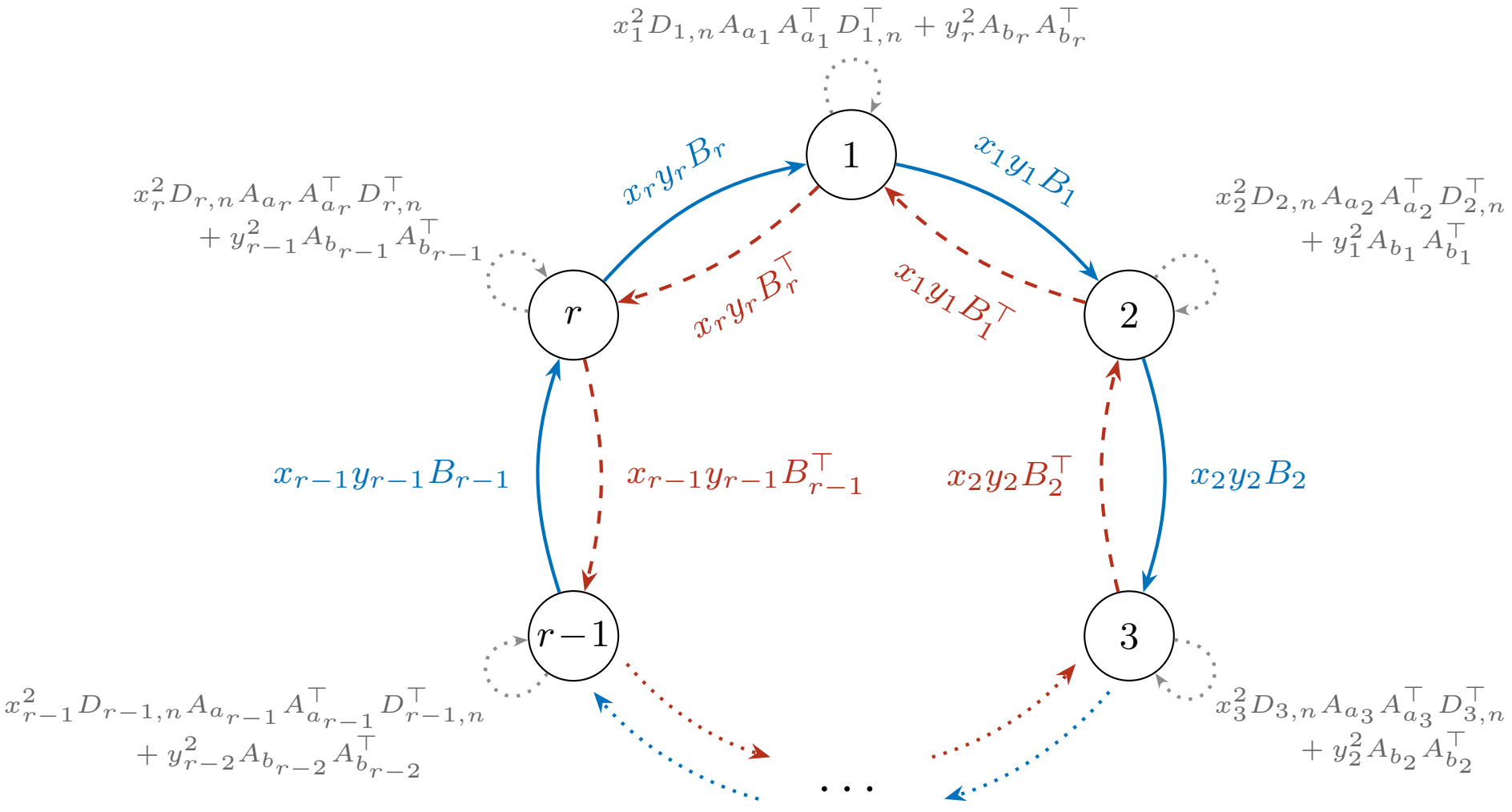
\begin{figure}[t]
    \centering
    \begin{tikzpicture}[
        vtx/.style={circle, draw=black, fill=white, minimum size=21pt, inner sep=1pt, font=\footnotesize\bfseries},
        cw/.style={-{Stealth[length=5pt]}, thick, RoyalBlue},
        ccw/.style={-{Stealth[length=5pt]}, thick, BrickRed, dashed},
        selfloop/.style={-{Stealth[length=3.5pt]}, thick, gray!90, dotted},
        looplbl/.style={font=\tiny, text=gray!80!black, inner sep=1.5pt}
    ]
        \node[vtx] (1)   at (90:2.65)   {$1$};
        \node[vtx] (2)   at (30:2.65)   {$2$};
        \node[vtx] (3)   at (-30:2.65)  {$3$};
        \node[vtx] (rm1) at (-150:2.65) {$r\!-\!1$};
        \node[vtx] (r)   at (150:2.65)  {$r$};

        \draw[selfloop] (1) to[out=115, in=65, looseness=5.2]
            node[looplbl, above=1pt, align=center]
            {$x_1^2 D_{1,n} A_{a_1} A_{a_1}^\top D_{1,n}^\top + y_r^2 A_{b_r} A_{b_r}^\top$} (1);
        \draw[selfloop] (2) to[out=55, in=5, looseness=5.2]
            node[looplbl, above right=-1pt, align=right]
            {$x_2^2 D_{2,n} A_{a_2} A_{a_2}^\top D_{2,n}^\top$\\${}+ y_1^2 A_{b_1} A_{b_1}^\top\quad$} (2);
        \draw[selfloop] (3) to[out=-5, in=-55, looseness=5.2]
            node[looplbl, below right=-1pt, align=right]
            {$x_3^2 D_{3,n} A_{a_3} A_{a_3}^\top D_{3,n}^\top$\\${}+ y_2^2 A_{b_2} A_{b_2}^\top\quad$} (3);
        \draw[selfloop] (rm1) to[out=-125, in=-175, looseness=5.2]
            node[looplbl, below left=-1pt, align=right]
            {$x_{r-1}^2 D_{r-1,n} A_{a_{r-1}} A_{a_{r-1}}^\top D_{r-1,n}^\top$\\${}+ y_{r-2}^2 A_{b_{r-2}} A_{b_{r-2}}^\top\qquad$} (rm1);
        \draw[selfloop] (r) to[out=175, in=125, looseness=5.2]
            node[looplbl, above left=-1pt, align=right]
            {$x_r^2 D_{r,n} A_{a_r} A_{a_r}^\top D_{r,n}^\top\qquad$\\${}+ y_{r-1}^2 A_{b_{r-1}} A_{b_{r-1}}^\top$} (r);

        \draw[cw] (1)   to[bend left=18] node[midway, above=2pt, sloped, font=\scriptsize] {$x_1 y_1 B_1$} (2);
        \draw[cw] (2)   to[bend left=18] node[midway, right=2pt, font=\scriptsize] {$x_2 y_2 B_2$} (3);
        \draw[cw] (rm1) to[bend left=18] node[midway, left=2pt, font=\scriptsize] {$x_{r-1} y_{r-1} B_{r-1}$} (r);
        \draw[cw] (r)   to[bend left=18] node[midway, above=2pt, sloped, font=\scriptsize] {$x_r y_r B_r$} (1);

        \draw[ccw] (2)   to[bend left=14] node[midway, below=2pt, sloped, font=\scriptsize] {$x_1 y_1 B_1^\top$} (1);
        \draw[ccw] (3)   to[bend left=14] node[midway, left=2pt, font=\scriptsize] {$x_2 y_2 B_2^\top$} (2);
        \draw[ccw] (r)   to[bend left=14] node[midway, right=2pt, font=\scriptsize] {$x_{r-1} y_{r-1} B_{r-1}^\top$} (rm1);
        \draw[ccw] (1)   to[bend left=14] node[midway, below=2pt, sloped, font=\scriptsize] {$x_r y_r B_r^\top$} (r);

        \draw[cw, dotted]  (-40:2.78) arc[start angle=-40,  end angle=-74,  radius=2.78];
        \draw[cw, dotted]  (-106:2.78) arc[start angle=-106, end angle=-140, radius=2.78];
        \draw[ccw, dotted] (-140:2.42) arc[start angle=-140, end angle=-106, radius=2.42];
        \draw[ccw, dotted] (-74:2.42)  arc[start angle=-74,  end angle=-40,  radius=2.42];
        \node[font=\large] at (-90:2.60) {$\cdots$};
    \end{tikzpicture}
    \caption{The matrix-weighted adjacency graph of $M = \mathcal A(x,y)\mathcal A(x,y)^\top$ on vertices $\{1,\ldots,r\}$ for $r\ge3$, where $B_i \coloneqq D_{i,n} A_{a_i} A_{b_i}^\top$. Dotted gray self-loops show the diagonal blocks $M_{i,i} = x_i^2 D_{i,n} A_{a_i} A_{a_i}^\top D_{i,n}^\top + y_{i-1}^2 A_{b_{i-1}} A_{b_{i-1}}^\top$ (indices modulo $r$). The off-diagonal blocks form an $r$-cycle with clockwise edge weights $x_i y_i B_i$ (solid blue) and counterclockwise weights $x_i y_i B_i^\top$ (dashed red).}
    \label{fig:haar-cycle}
\end{figure}

For $r\ge3$, every self-loop in Figure~\ref{fig:haar-cycle} carries only squared variables ($x_i^2$ or $y_{i-1}^2$), and every undirected edge between $i$ and $i+1$ carries the tag $x_i y_i$. Consequently, any length-$r$ closed walk that uses a self-loop or bounces back and forth across an edge picks up a squared variable and cannot produce the monomial $x_1 y_1 \cdots x_r y_r$. Thus the coefficient of $x_1 y_1 \cdots x_r y_r$ in $\frac{1}{n}\operatorname{Tr}(M^r)$ is exactly $2r\,T_n$. Since every term in $\frac{1}{n}\operatorname{Tr}(M^r)$ has total degree $2r$, every monomial other than $x_1y_1\ldots x_r y_r$ omits at least one variable. Thus
\[
    \sum_{(x,y) \in \{0,1\}^{2r}} (-1)^{2r-\sum_{i=1}^r(x_i+y_i)} \frac{1}{n}\operatorname{Tr}\left(M(x,y)^r\right) = 2r T_n.
\]
Because $r$ is fixed, the triangle inequality shows that it suffices to compare $\frac{1}{rn}\operatorname{Tr}(M^r)$ and $\frac{1}{rn}\operatorname{Tr}(\widetilde M^r)$ for each fixed $(x,y)\in\{0,1\}^{2r}$.

Now fix $(x,y)\in\{0,1\}^{2r}$. We first compare the resolvents $(M + \lambda I_{rn})^{-1}$ and $(\widetilde M + \lambda I_{rn})^{-1}$ for $\lambda \ge 1$. Notice that each column $O_{:,j}$ of the Haar frame appears in one column of each of the $r$ block columns of $\mathcal A(x,y)$. We group these $r$ columns of $\sqrt{rn}\,\mathcal A(x,y)$ into a single block $h_j \in \mathbb R^{rn\times r}$, and form $\widetilde h_j$ from $\widetilde{\mathcal A}(x,y)$ in the same way. Then
\[
    M = \frac{1}{rn}\sum_{j=1}^m h_j h_j^\top,
    \qquad
    \widetilde M = \frac{1}{rn}\sum_{j=1}^m \widetilde h_j \widetilde h_j^\top.
\]
We now apply Theorem~\ref{thm:abstract-marked-ge} to $H = [h_1,\ldots,h_m]$ and $\widetilde H = [\widetilde h_1,\ldots,\widetilde h_m]$. Here the row dimension is $rn$, the block width is $r$, the shared sigma-field $\mathscr G_n$ is trivial, and we have only a single trace statistic with $A = I_{rn}$ and no marks (so $\Delta_{1,n} = \Delta_{2,n} = 0$). Let $\mathcal F_j$ fix all columns of $O$ and $G_a$ except column $j$. Given $\mathcal F_j$, the vector $V_{:,j} = \sqrt{n}\,O_{:,j}$ is uniform on the sphere of radius $\sqrt{n}$ in the orthogonal complement of $O_{:,-j}$. This conditional law gives $\varepsilon_n=O(\sqrt{(\log n)/n})$ and $\chi_n=O(n^{-1/2})$ (Lemma~\ref{lem:haar-block-resolvents}). Applying the Haar and Gaussian Poincar\'e inequalities to the full resolvent traces gives $\omega_n=O((\log n)^{(D-1)/2}/n)$ (Lemma~\ref{app:haar:he:endpoint}), where $D$ is the maximum degree of $f_0,\ldots,f_k$. These bounds hold uniformly for $\lambda\ge1$. Hence Remark~\ref{rem:abstract-ge-l1} gives an $L^1$ resolvent error of $O(\sqrt{(\log n)/n})$, uniformly over $\lambda \ge 1$.

Finally, we pass from resolvents to the $r$th moment $\frac{1}{rn}\operatorname{Tr}(M^r)$. Specifically, we expand $(M + \lambda I_{rn})^{-1}$ in powers of $\lambda^{-1}$ at $r+1$ growing parameters $\lambda_i = s_i \Lambda$, where $\Lambda = n^{1/(2(r+2))}$ and $s_0,\ldots,s_r\ge1$ are fixed and distinct. We take a fixed Vandermonde linear combination to cancel the lower powers $I_{rn}, M, \ldots, M^{r-1}$. Because the resolvent bound is uniform in $\lambda \ge 1$, the errors vanish and we get $\mathbb E\bigl|\frac{1}{rn}\operatorname{Tr}(M^r - \widetilde M^r)\bigr| \to 0$. Combining this over the $2^{2r}$ binary choices of $(x,y)$ proves \eqref{eq:haar-joint-comparison}.
\end{proof}

\subsection{Free Limits and Principal Angles}

In this subsection, we apply Theorem~\ref{thm:haar-joint} to distinct odd Hermite polynomials of degree at least three. In this case, Hermite orthogonality makes the Gaussian reference matrices independent, which lets us determine both the limiting spectra of the Gram matrices and the geometry of their column spaces relative to one another and to $\operatorname{ran}(O)$.

Let $\He_\ell^1$ denote the probabilists' Hermite polynomial of degree $\ell$ (orthogonal under $\mathcal N(0,1)$). Pick distinct fixed odd degrees $\ell_1,\ldots,\ell_k\geq3$ and set
\begin{equation}
\label{eq:haar-hermite}
    f_a=\frac{\He_{\ell_a}^1}{\sqrt{\ell_a!}},
    \qquad S_a=A_aA_a^\top,
    \qquad 1\leq a\leq k.
\end{equation}
Because the Hermite polynomials are orthogonal under $\mathcal N(0,1)$, we have $\alpha_a=0$ and $K_{ab}=\1_{\{a=b\}}$ for $1\leq a,b\leq k$. Thus the reference matrices simplify to
\[
    \widetilde A_0=O,
    \qquad \widetilde A_a=\frac1{\sqrt n}G_a,
    \qquad 1\leq a\leq k,
\]
where $G_1,\ldots,G_k$ are independent standard Gaussian matrices, independent of $O$. We write $P=OO^\top$ for the orthogonal projection onto the range of $O$ ($\operatorname{ran}(O)$) and $Q_a=A_aA_a^\dagger$ for the projection onto the range of $A_a$, where $A_a^\dagger$ is the Moore--Penrose pseudoinverse.

For each $1\le a\le k$, the reference Gram matrix $G_aG_a^\top/n$ has limiting eigenvalue distribution $\pi_c$, where for any rate $r>0$, the free-Poisson law with jump size one is given by
\begin{equation}
\label{eq:haar-free-poisson}
\begin{aligned}
    \pi_r(\mathrm dx)
    &=\max\{1-r,0\}\delta_0(\mathrm dx)
    +\frac{\sqrt{(r_+-x)(x-r_-)}}{2\pi x}
       \1_{(r_-,r_+)}(x)\,\mathrm dx,
    \\ r_\pm&=(1\pm\sqrt r)^2.
\end{aligned}
\end{equation}
Here $\delta_0$ denotes the point mass at zero. Note that $\pi_r$ has mean $r$. See Section~\ref{app:haar-preliminaries} for the conversion to the mean-one Marchenko--Pastur law.

To describe how the matrices $P$, $S_1,\ldots,S_k$, and $Q_1,\ldots,Q_k$ sit relative to one another, we use asymptotic freeness, which can be stated directly in terms of the normalized trace $\tau_n(B) = \frac{1}{n}\operatorname{Tr}(B)$. Consider $t$ families of $n\times n$ real matrices $\mathcal X_{1,n},\ldots,\mathcal X_{t,n}$. We say that a family $\mathcal X_{i,n}$ has \emph{convergent limiting moments} if $\tau_n(p(\mathcal X_{i,n}))$ converges in probability to a deterministic limit for every fixed noncommutative polynomial $p$ in the matrices of $\mathcal X_{i,n}$ and their transposes. (For a single symmetric matrix $X_n$, this just means that every spectral moment $\tau_n(X_n^j)$ converges in probability to a deterministic limit.) We say that $\mathcal X_{1,n},\ldots,\mathcal X_{t,n}$ are \emph{asymptotically free} (in probability) if each family has convergent limiting moments and, for every $\ell \ge 1$, every sequence of indices $i_1,\ldots,i_\ell \in \{1,\ldots,t\}$ with consecutive indices distinct ($i_j \neq i_{j+1}$ for $1 \le j < \ell$), and any fixed noncommutative polynomials $p_1,\ldots,p_\ell$ in the matrices of $\mathcal X_{i_j,n}$ and their transposes, setting $B_j = p_j(\mathcal X_{i_j,n})$, we have
\begin{equation}\label{eq:haar-asymp-free}
    \tau_n\!\left(
        \bigl(B_1 - \tau_n(B_1)I_n\bigr)
        \bigl(B_2 - \tau_n(B_2)I_n\bigr)
        \cdots
        \bigl(B_\ell - \tau_n(B_\ell)I_n\bigr)
    \right)
    \xrightarrow{P} 0.
\end{equation}
For $\ell=2$, \eqref{eq:haar-asymp-free} reduces to trace factorization, $\tau_n(B_1 B_2) - \tau_n(B_1)\tau_n(B_2) \xrightarrow{P} 0$. In general, writing $B_j = (B_j - \tau_n(B_j)I_n) + \tau_n(B_j)I_n$ and inducting on $\ell$ shows that \eqref{eq:haar-asymp-free} uniquely determines the limit in probability of $\tau_n(B_1 \cdots B_\ell)$ for every mixed product from the limiting moments of the individual families alone. For orthogonal projections $Q_a^2 = Q_a$, every polynomial in $Q_a$ is a linear combination of $I_n$ and $Q_a$, so centering simply replaces $p(Q_a)$ by a multiple of $Q_a - \tau_n(Q_a)I_n$.

Using Theorem~\ref{thm:haar-joint}, we transfer the joint moments of the Gaussian reference Gram matrices and $P$ to $(P,S_1,\ldots,S_k)$. Passing from Gram moments to column-space projections then gives the following corollary.

\begin{corollary}[Asymptotic freeness of Gram matrices and column-space projections]
\label{cor:haar-free}
Assume \eqref{eq:haar-aspect} and \eqref{eq:haar-hermite}. Then the following hold.
\begin{enumerate}[label=\textnormal{(\roman*)}, leftmargin=2.2em]
    \item For every integer $j \ge 1$, $\tau_n(P^j) = m/n \to c$, and for each $1 \le a \le k$ and every $j \ge 0$,
    \[
        \tau_n(S_a^j) \xrightarrow{P} \int x^j\,\pi_c(\mathrm dx).
    \]
    Moreover, $P, S_1, \ldots, S_k$ are asymptotically free in probability.

    \item For each $1 \le a \le k$ and every integer $j \ge 1$, $\tau_n(Q_a^j) \xrightarrow{P} c$. Moreover, $P, Q_1, \ldots, Q_k$ are asymptotically free in probability.
\end{enumerate}
Furthermore, let $\mathcal D_n = \{D_{1,n},\ldots,D_{s,n}\}$ be any fixed finite family of deterministic $n\times n$ matrices satisfying $\sup_n \|D_{b,n}\|_2 < \infty$ for each $1 \le b \le s$. Assume also that $\mathcal D_n$ has convergent joint $*$-moments. Then $P, S_1, \ldots, S_k, \mathcal D_n$ are asymptotically free in probability, and so are $P, Q_1, \ldots, Q_k, \mathcal D_n$.
\end{corollary}

From Corollary~\ref{cor:haar-free}, we can read off the limiting normalized traces of mixed products of the Gram matrices and projections. For example, setting $Q_0 = P$, part~\textnormal{(ii)} at $\ell = 2$ gives $\tau_n(Q_a Q_b) \xrightarrow{P} c^2$ for any distinct $a,b \in \{0,\ldots,k\}$, so the average squared overlap $\frac{1}{m}\operatorname{Tr}(Q_a Q_b) = \frac{n}{m}\tau_n(Q_a Q_b)$ converges in probability to $c$. Proposition~\ref{prop:haar-polynomial-spectra} in Section~\ref{app:haar:consequences} determines all limiting spectral moments of any fixed symmetric polynomial in $P, S_1, \ldots, S_k$ and $\mathcal D_n$. For instance, when $k \ge 2$, the empirical eigenvalue distribution of $S_1 + S_2$ converges weakly in probability to $\pi_{2c}$. We introduce the operator-algebraic framework in a tracial von Neumann algebra in Section~\ref{app:haar-preliminaries} and prove Corollary~\ref{cor:haar-free} in Section~\ref{supp:proof-gram-freeness}.

We next translate projection moments into principal angles. Set $Q_0=P$. For two $m$-dimensional subspaces with projections $Q_a$ and $Q_b$, the principal angles $0\leq\theta_1\leq\cdots\leq\theta_m\leq\pi/2$ have squared cosines equal to the eigenvalues of $Q_aQ_bQ_a$ restricted to the first subspace. An angle of zero represents a shared direction, and an angle of $\pi/2$ represents a direction perpendicular to the second subspace. For every integer $\ell\geq1$,
\[
    \frac1m\sum_{i=1}^m\cos^{2\ell}\theta_i
    =\frac nm\,\tau_n\!\left[(Q_aQ_bQ_a)^\ell\right].
\]
The factor $n/m$ converts the ambient normalized trace into an average over the $m$ principal angles. Corollary~\ref{cor:haar-free} determines the limit of each such moment. Since the squared cosines lie in $[0,1]$, these moments determine their limiting probability measure.

\begin{corollary}[Principal angles between nonlinear images of one frame]
\label{cor:haar-angles}
Assume \eqref{eq:haar-aspect} and \eqref{eq:haar-hermite}. The column spaces
\[
    \operatorname{ran}(O),\quad
    \operatorname{ran}(A_1),\quad\ldots,\quad
    \operatorname{ran}(A_k)
\]
each have dimension $m$ almost surely for all sufficiently large $n$.

Choose any two different members of this list, and let $\theta_{1,n},\ldots,\theta_{m,n}$ be their principal angles. Then
\[
    \frac1m\sum_{i=1}^m
        \delta_{\cos^2\theta_{i,n}}
\]
converges weakly in probability to
\begin{equation}
\label{eq:haar-angle-law}
    \nu_c(\mathrm dx)
    =
    \frac{\sqrt{x[4c(1-c)-x]}}{2\pi c\,x(1-x)}
    \1_{(0,\,4c(1-c))}(x)\,\mathrm dx
    +
    \frac{\max\{2c-1,0\}}{c}\,
    \delta_1(\mathrm dx),
\end{equation}
where $\delta_1$ is the point mass at one. When $c=1/2$, the empirical distribution of the angles themselves,
\[
    \frac1m\sum_{i=1}^m\delta_{\theta_{i,n}},
\]
converges weakly in probability to the uniform distribution on $[0,\pi/2]$.
\end{corollary}

Notice that the atom at $1$ in \eqref{eq:haar-angle-law} gives the fraction of zero principal angles in the limit. When $c>1/2$, any two $m$-dimensional subspaces of $\R^n$ must intersect in at least $2m-n$ dimensions. As $m/n\to c$, this fraction approaches $(2c-1)/c$, which is precisely the mass of the atom. At $c=1/2$, the squared cosines have density $1/(\pi\sqrt{x(1-x)})$. Substituting $x=\cos^2\theta$ yields the constant density $2/\pi$ on $[0,\pi/2]$, so the principal angles are asymptotically uniform.

The measure $\nu_c$ is the same limiting law that arises for two independent uniform $m$-dimensional subspaces at aspect ratio $c$ \citep[Section~3.1]{collins2005product}, and the uniform angle law at $c=1/2$ also appears in \citet[Corollary~3.2]{aubrun2021principal}. Corollary~\ref{cor:haar-angles} shows that applying distinct higher odd Hermite polynomials to a single shared Haar frame produces subspaces with this same empirical angle limit. We give the proof in Section~\ref{supp:proof-angles}.

\subsection{Related Work}

\paragraph*{Nonlinear orthogonal and random-feature designs}
\citet{yu2016orthogonal} use scaled random orthogonal projections to approximate the Gaussian kernel and quantify how orthogonality reduces the variance of the kernel estimate. For nonlinear rectangular products, \citet{pennington2017nonlinear} study the limiting Gram spectrum, and \citet{benigni2021eigenvalue} prove spectral limits for $f(WX)$ when $W$ and $X$ are independent rectangular matrices with independent centered entries, under their tail and activation assumptions.

\paragraph*{Joint nonlinear matrix limits}
Prior work has also studied several nonlinear matrix transforms jointly. \citet[Theorem~14 and its proof]{speicher2024entrywise} derive the cumulant structure of entrywise nonlinear functions of correlated, jointly orthogonally invariant symmetric matrices. \citet[Theorem~3.1]{dabo2024traffic} obtain a joint equivalent for odd-polynomial families of profiled Pennington--Worah matrices, with independent Gaussian matrices representing the higher-order Hermite components. Under their joint-limit assumption, \citet[Theorem~4.1]{collins2023asymptotic} show that Haar orthogonal layer weights are asymptotically free from the associated diagonal activation Jacobians. Our setting differs because the matrices are built from a single rectangular Haar frame $O\in\R^{n\times m}$ with $m/n\to c\in(0,1)$, and we allow bounded deterministic matrices $D_{i,n}$ between the Gram and cross-Gram factors.

\paragraph*{Gaussian couplings of Haar frames}
One might try to prove Theorem~\ref{thm:haar-joint} by coupling $\sqrt n\,O$ directly to an i.i.d.\ Gaussian matrix. However, the maximum-entry Gram--Schmidt coupling of \citet[Theorem~3]{jiang2006how} only has vanishing error for $o(n/\log n)$ columns. Since we work in the proportional regime $m/n\to c\in(0,1)$, this coupling does not apply. Instead, we keep the exact orthogonality of $O$ and replace columns conditionally on the residual sphere using Theorem~\ref{thm:abstract-marked-ge}.

\paragraph*{Principal angles between random subspaces}
For two independent uniform $m$-dimensional subspaces, \citet{absil2006largest} derive finite-dimensional formulas for the largest principal angle. In the proportional regime, \citet{aubrun2021principal} connects the principal angles to polynomials in two free projections and gives the limiting angle law, including the uniform law at $c=1/2$. In our proof, real-Haar asymptotic freeness \citep[Theorem~5.2]{collins2006integration} gives the joint limit of the Gaussian reference, and the law of two free projections \citep[Section~3.1]{collins2005product} yields its principal-angle distribution. Corollary~\ref{cor:haar-angles} transfers this same limiting angle law to distinct higher odd Hermite transforms of a single shared Haar frame.

\section{Application: Neural-Network Features}
\label{sec:network-application}\label{sec:gauss-equiv-main}

In our second application, we study the test error of ridge regression on polynomial features that approximate those of a two-layer neural network after one gradient step on the first-layer weights. In a two-stage procedure, we first update the first layer using a feature-learning sample and then fit the outer layer by ridge regression on an independent regression sample. We focus on spiked Gaussian inputs and a fixed-degree Hermite truncation of the activation. In this setting, \citet[Theorem~5]{young2026features} show that the trained feature matrix is well approximated by a matrix of the form $F_B + UV^\top$, with an operator-norm error of $o_P(\sqrt n)$. Here $F_B$ is a bulk random-feature matrix, and $UV^\top$ is a finite-rank matrix of polynomial features determined by the input spike and the first-stage residuals.

We replace the bulk feature matrix $F_B$ by a mean-corrected Gaussian surrogate $\widetilde F_B$ while keeping $UV^\top$ unchanged. We connect this replacement to the test error through generalized cross-validation (GCV), which depends only on resolvent statistics of the regression training data. Specifically, we show that GCV computed on the surrogate $\widetilde F_B + UV^\top$ consistently estimates the test error of ridge regression on $F_B + UV^\top$, and that the two models have the same asymptotic test error. 

We prove this equivalence using Theorem~\ref{thm:abstract-marked-ge}, taking the shared sigma-field $\mathscr G_n$ to be generated by the initialization and the feature-learning training data. Conditioning on $\mathscr G_n$ fixes $V$ and the learned directions, so the regression training observations are conditionally independent. We then apply Theorem~\ref{thm:abstract-marked-ge} to the scaled transposes of the centered feature matrix, using the rows of $U$ and the clipped regression training responses as data-dependent marks.

\subsection{Polynomial Feature Model}\label{subsec:network-model}

We consider feature matrices of the form
\[
    F = F_B + UV^\top,
    \qquad F_B \in \mathbb R^{n\times m},
    \quad U \in \mathbb R^{n\times r},
    \quad V \in \mathbb R^{m\times r},
\]
with $n$ regression training observations, $m$ hidden units, and fixed $r \ge 0$. Let $\mathscr G_n$ be a sigma-field containing the first-stage information used to construct $U$ and $V$. We impose the following scaling and sampling assumptions.

\begin{assumption}[Proportional spiked data and responses]
\label{assumption:network-data}
Let $d$ be the input dimension. As $d \to \infty$, the sample size $n$ and the number of hidden units $m$ satisfy 
\begin{equation}
\label{eq:proportional}
    \frac{n}{d} \longrightarrow \psi_1 \in (0,\infty),
    \qquad
    \frac{m}{d} \longrightarrow \psi_2 \in (0,\infty).
\end{equation}
\begin{equation}
\label{eq:proportional}
    \frac{n}{d} \longrightarrow \psi_1 \in (0,\infty),
    \qquad
    \frac{m}{d} \longrightarrow \psi_2 \in (0,\infty).
\end{equation}
To construct $F_B$, we use the initial first-layer weight matrix $W_0\in\mathbb R^{m\times d}$. Its rows $(w_j^{(0)})^\top$ are independent and uniform on $\mathbb S^{d-1}$, and $W_0$ is $\mathscr G_n$-measurable. 

For each regression training or test observation $a$, let $(\widetilde x_{B,a},\widetilde z_a,\widetilde\varepsilon_a)$ be its latent triple.  The triples are i.i.d.\ across observations, and the entire collection is independent of $\mathscr G_n$.  The three components of each triple are mutually independent. We generate the inputs and responses from these triples as follows. 
\begin{enumerate}[label=\textnormal{(\roman*)}, leftmargin=2.2em]
    \item Each input has the form $\widetilde x_a = \widetilde x_{B,a} + \zeta \widetilde z_a q$, with $\widetilde x_{B,a} \sim \mathcal N(0,\Sigma_B)$ and $\widetilde z_a \sim \mathcal N(0,1)$, deterministic $q \in \mathbb S^{d-1}$, $\zeta = n^\nu$ for some $0 \le \nu < 1/2$, and deterministic bulk covariance satisfying
    \begin{equation}
    \label{eq:bulk-covariance-bound}
        \Sigma_B \succeq 0,
        \qquad
        \|\Sigma_B\|_2 = O(1).
    \end{equation}
    \item Each response has the form $\widetilde y_a = f_{\star,n}(\widetilde x_a) + \widetilde\varepsilon_a$, where $f_{\star,n} : \mathbb R^d \to \mathbb R$ is deterministic and measurable. The squared responses satisfy
    \begin{equation}
    \label{eq:response-uniform-integrability}
        \lim_{M\to\infty}\limsup_{n\to\infty}
        \mathbb E\!\left[\widetilde y_1^{\,2}\mathbf 1_{\{|\widetilde y_1|>M\}}\right] = 0.
    \end{equation}
\end{enumerate}
\end{assumption}

Under Assumption~\ref{assumption:network-data}, the full input covariance is $\Sigma = \Sigma_B + \zeta^2 q q^\top$. For the regression training sample, let $\widetilde X_B\in\mathbb R^{n\times d}$ have rows $\widetilde x_{B,a}^\top$ and write $\widetilde y=(\widetilde y_a)_{a=1}^n$.

\paragraph*{Reference features}
Let $\sigma : \mathbb R \to \mathbb R$ be the activation function and $L \ge 1$ be a truncation degree.  We use the Hermite expansion of \citet{young2026features}. For $\tau > 0$, let $\operatorname{He}_k^\tau(t) = \tau^k \operatorname{He}_k^1(t/\tau)$ denote the generalized probabilists' Hermite polynomial, with $\operatorname{He}_k^0(t) = t^k$. For $Z \sim \mathcal N(0,\tau^2)$, set
\[
    c_k^\tau = \frac{\mathbb E[\sigma(Z)\operatorname{He}_k^\tau(Z)]}{k!\tau^{2k}},
    \qquad
    \sigma_L^\tau(t) = \sum_{k=0}^L c_k^\tau \operatorname{He}_k^\tau(t).
\]
Since $\Sigma_B$ can be singular, preactivation variances can approach zero, so we assume the following regularity on $\sigma$, $L$, and a deterministic scaling parameter $\rho$.

\begin{assumption}[Activation and Hermite regularity]
\label{assumption:activation}
The truncation degree $L \ge 1$ is fixed independently of $n$, and the deterministic scaling $\rho$ satisfies $|\rho| = O(1)$. The activation $\sigma : \mathbb R \to \mathbb R$ is continuously differentiable with $\|\sigma'\|_\infty + \operatorname{Lip}(\sigma') < \infty$, and the limits $\lim_{\tau\downarrow 0} c_k^\tau$ exist and are finite for $2 \le k \le L$.
\end{assumption}

We define $c_k^0$ by continuous extension (note that the smoothness of $\sigma$ in Assumption~\ref{assumption:activation} already gives $c_0^0 = \sigma(0)$ and $c_1^0 = \sigma'(0)$). Define the full-input and bulk preactivation variances by
\[
    \tau_j^2=(w_j^{(0)})^\top\Sigma w_j^{(0)},\qquad
    \bar\tau_j^2=\rho^2(w_j^{(0)})^\top\Sigma_Bw_j^{(0)}.
\]
Our reference features are the truncated bulk features of \citet{young2026features}:
\begin{equation}
\label{eq:reference-feature-matrix}
    (F_B)_{a,j}=\sigma_L^{\tau_j}\!\left(\rho\widetilde x_{B,a}^\top w_j^{(0)}\right).
\end{equation}
Notice that $\sigma_L^{\tau_j}$ is expanded in the Hermite basis orthogonal under $\mathcal N(0,\tau_j^2)$, whereas its argument $\rho \widetilde x_{B,a}^\top w_j^{(0)}$ has conditional distribution $\mathcal N(0,\bar\tau_j^2)$ given $\mathscr G_n$. Since $\bar\tau_j^2 \neq \tau_j^2$ in general, the terms $\operatorname{He}_k^{\tau_j}(\rho \widetilde x_{B,a}^\top w_j^{(0)})$ need not be mutually orthogonal, and terms of positive even degree can have nonzero conditional means. Rewriting $\sigma_L^{\tau_j}$, a polynomial of degree at most $L$, in the basis $\{\operatorname{He}_k^{\bar\tau_j}\}_{k=0}^L$ matched to $\bar\tau_j^2$ gives unique coefficients $\widetilde c_{k,j}$ satisfying
\begin{equation}
\label{eq:main-variance-matched-reference}
    \sigma_L^{\tau_j}(t) = \sum_{k=0}^L \widetilde c_{k,j} \operatorname{He}_k^{\bar\tau_j}(t),
    \qquad t \in \mathbb R.
\end{equation}
In this basis, the terms $\operatorname{He}_k^{\bar\tau_j}(\rho \widetilde x_{B,a}^\top w_j^{(0)})$ are orthogonal conditional on $\mathscr G_n$, so $\widetilde c_{0,j}$ is the conditional mean of $(F_B)_{a,j}$ and $\widetilde c_{1,j}$ is its linear coefficient. See Section~\ref{app:network-coefficients} for the explicit formula for $\widetilde c_{k,j}$ and its continuity properties.

\subsection{Surrogate, Probes, and Comparison Theorem}
\label{subsec:network-comparison}

\paragraph*{The corrected surrogate}
We now build the Gaussian surrogate $\widetilde F_B$ from the variance-matched expansion \eqref{eq:main-variance-matched-reference}. For each hidden unit $j$, we keep the conditional mean $\widetilde c_{0,j}$ and the linear term $\rho\widetilde c_{1,j}\widetilde x_{B,a}^\top w_j^{(0)}$, and we replace the higher-degree terms ($k \ge 2$) by independent Gaussian noise with matching variance
\[
    \widetilde c_{>1,j}^{\,2}
    = \sum_{k=2}^L k!\,\bar\tau_j^{2k}\,\widetilde c_{k,j}^{\,2},
\]
where $\widetilde c_{>1,j} \ge 0$. However, this standard linear-plus-Gaussian surrogate is not enough on its own. Even for smooth centered activations, the higher even-degree terms can create a shared dependence on the input $x_B$ across hidden units. Omitting this component can prevent the surrogate from matching the covariance in operator norm and the mixed moments with the responses (see Section~\ref{subsec:network-comparison-prior} for an explicit example). 

We fix this by adding an input-dependent mean correction $\mu(x_B)$, defined as the expected centered activation of a random hidden unit evaluated at $x_B$,
\[
    \mu(x_B)
    = \mathbb E\!\left[
        (F_B)_{1,1} - \widetilde c_{0,1}
        \,\middle|\, \widetilde x_{B,1} = x_B
      \right]
    = \sum_{\substack{2 \le k \le L \\ k \text{ even}}}
      \mathbb E\!\left[
        \widetilde c_{k,1}\,\operatorname{He}_k^{\bar\tau_1}(\rho x_B^\top w_1^{(0)})
      \right].
\]
Here the expectation on the right averages over $w_1^{(0)} \sim \operatorname{Unif}(\mathbb S^{d-1})$ with $x_B$ fixed, and all odd terms cancel by symmetry under $w_1^{(0)} \mapsto -w_1^{(0)}$. In particular, $\mu(x_B) = 0$ whenever $\sigma$ is odd. Let $z_1,\ldots,z_m \stackrel{\mathrm{i.i.d.}}{\sim} \mathcal N(0,I_n)$ be independent of the sigma-field generated by $\mathscr G_n$ and all regression training and test triples in Assumption~\ref{assumption:network-data}. We define the corrected surrogate $\widetilde F_B \in \mathbb R^{n\times m}$ entrywise by
\[
    (\widetilde F_B)_{a,j}
    = \widetilde c_{0,j}
      + \rho\widetilde c_{1,j}\widetilde x_{B,a}^\top w_j^{(0)}
      + \widetilde c_{>1,j}(z_j)_a
      + \mu(\widetilde x_{B,a}).
\]
Write $c_0=(\widetilde c_{0,j})_{j=1}^m$ and $\boldsymbol\mu_n=(\mu(\widetilde x_{B,a}))_{a=1}^n$. The term $\mathbf 1_n c_0^\top$ repeats each unit's mean across inputs, while $\boldsymbol\mu_n\mathbf 1_m^\top$ repeats each input's correction across units. Evaluating $\mu$ on the same bulk input as the response preserves their dependence. Conditional on $\mathscr G_n$ and the bulk inputs, $\widetilde F_B$ is Gaussian. Given $\mathscr G_n$ alone, the nonlinear correction can make its rows non-Gaussian.

\paragraph*{Resolvents and probe classes}
Fix $\lambda > 0$, and define the bulk resolvents
\[
    R_0 = \left(\frac{1}{n} F_B F_B^\top + \lambda I_n\right)^{-1},
    \qquad
    \widetilde R_0 = \left(\frac{1}{n} \widetilde F_B \widetilde F_B^\top + \lambda I_n\right)^{-1}.
\]
We compare bilinear forms of $R_0$ and $\widetilde R_0$ against a finite collection of probe pairs (with cardinality bounded independently of $n$) drawn from the following three classes.

\begin{enumerate}[leftmargin=2em]
    \item \textbf{Polynomial probes.} Let $b_n \in \mathbb R^d$ be $\mathscr G_n$-measurable. We take $U \in \mathbb R^{n\times r}$ (with $r$ fixed) so that each entry $U_{a,k}$ is a polynomial of bounded degree in the three coordinates
    \begin{equation}\label{eq:network-polynomial-coordinates}
        \widetilde z_a,
        \qquad
        \widetilde x_{B,a}^\top q,
        \qquad
        \frac{\widetilde x_{B,a}^\top b_n}{1 + \|\Sigma_B^{1/2} b_n\|_2}.
    \end{equation}
    The polynomial coefficients are $\mathscr G_n$-measurable and uniformly bounded in probability across all entries and monomials. This class includes the constant polynomial as well as powers and products of the three coordinates above. We form the shared probe pair $(U/\sqrt n, U/\sqrt n)$. Conditional on $\mathscr G_n$, the coordinates in \eqref{eq:network-polynomial-coordinates} are jointly centered Gaussian with $O(1)$ variances (the last has variance at most one), so
    \begin{equation}\label{eq:ge-polynomial-probe-size}
        \frac{\|U\|_{\mathrm F}}{\sqrt n} = O_P(1).
    \end{equation}
    \item \textbf{Feature-generated probes.} For fixed $s$, we form the probe pair $(F_B B/n,\widetilde F_B B/n)$ using a $\mathscr G_n$-measurable matrix $B\in\mathbb R^{m\times s}$ satisfying $\|B\|_{\mathrm F}/\sqrt m=O_P(1)$.
    \item \textbf{Response probes.} Under \eqref{eq:response-uniform-integrability}, we include the shared pair $(\widetilde y/\sqrt n, \widetilde y/\sqrt n)$.
\end{enumerate}

Since $b_n$ can depend on $W_0$ through $\mathscr G_n$, we assume that it does not align too closely with any hidden unit $w_j^{(0)}$.

\begin{assumption}[Direction delocalization]
\label{assumption:network-overlap}
The $\mathscr G_n$-measurable vector $b_n \in \mathbb R^d$ satisfies, with probability $1 - o(1)$,
\begin{equation}\label{eq:ge-fresh-probe-overlap}
    \max_{j \le m}
    \frac{|\rho (w_j^{(0)})^\top \Sigma_B b_n|}{1 + \|\Sigma_B^{1/2} b_n\|_2}
    \le n^{-1/2 + o(1)}.
\end{equation}
\end{assumption}

For the deterministic spike $q$, the analogous bound $\max_{j\le m}|\rho (w_j^{(0)})^\top \Sigma_B q| \le n^{-1/2+o(1)}$ holds automatically by spherical concentration.

\begin{theorem}[Conditional Gaussian equivalence for the reference features]
\label{thm:gaussian-equivalence}
Suppose that Assumptions~\ref{assumption:network-data}--\ref{assumption:network-overlap} hold. Fix $\lambda > 0$ and a finite family $\mathcal P_n$ of probe pairs from the three classes above, with $|\mathcal P_n|$ bounded independently of $n$. Then
\[
    \max_{(P,\widetilde P),\, (Q,\widetilde Q) \in \mathcal P_n}
    \left\|
        P^\top R_0 Q - \widetilde P^\top \widetilde R_0 \widetilde Q
    \right\|_{\mathrm F}
    \xrightarrow{P} 0,
    \qquad
    \frac{1}{n}\operatorname{Tr}(R_0 - \widetilde R_0)
    \xrightarrow{P} 0.
\]
\end{theorem}

Both $R_0$ and $\widetilde R_0$ use the same regression training inputs and initialization $W_0$. The two models also share $U$, $B$, and $\widetilde y$ in the bilinear forms. Only the surrogate uses the additional Gaussian noise vectors $z_1,\ldots,z_m$. Thus Theorem~\ref{thm:gaussian-equivalence} shows that the corresponding statistics are close on the same sample.

\begin{proof}[Proof sketch]
We give the proof in Section~\ref{app:network-equivalence-proof} of Appendix~\ref{app:network-proofs}. Sections~\ref{app:supp-moment-bounds}--\ref{supp:fresh-comparison-inputs} provide the supporting estimates and verify the comparison assumptions.

\paragraph*{Step 1. Setting up Theorem~\ref{thm:abstract-marked-ge}}
We first subtract the shared featurewise mean $\mathbf 1_n c_0^\top$ from both matrices, setting $F_B^\circ = F_B - \mathbf 1_n c_0^\top$ and $\widetilde F_B^\circ = \widetilde F_B - \mathbf 1_n c_0^\top$. For the response probe, we also clip each $\widetilde y_a$ at a fixed level $M > 0$ so that it has finite eighth moments. We then define $H = \sqrt{m/n}\,(F_B^\circ)^\top$ and $\widetilde H = \sqrt{m/n}\,(\widetilde F_B^\circ)^\top$, so that each column corresponds to one regression training observation and the columns are conditionally independent given $\mathscr G_n$. In this setup, the matrices $B/\sqrt m$ are the $\mathscr G_n$-measurable common probes, while the rows of $U$ and the clipped responses are the data-dependent marks (which are identical for $H$ and $\widetilde H$).

\paragraph*{Step 2. Applying Theorem~\ref{thm:abstract-marked-ge}}
Fix $\varepsilon > 0$, and restrict to a $\mathscr G_n$-measurable event $E_{n,\varepsilon}$ with $\limsup_{n\to\infty}\mathbb P(E_{n,\varepsilon}^c) \le \varepsilon$ on which the conditional covariances and probe sizes are uniformly bounded. We apply Theorem~\ref{thm:abstract-marked-ge} to $H$ and $\widetilde H$ under $\mathbb P(\,\cdot \mid E_{n,\varepsilon})$ with $t_n = 1$. Here \ref{item:abstract-ge-cc1}--\ref{item:abstract-ge-cc3} follow from $\lambda > 0$ and Gaussian hypercontractivity, \ref{item:abstract-ge-cc4} follows since $\mu(\widetilde x_{B,a})$ matches the degree-two rank-one covariance term and centers the response contractions (while Assumption~\ref{assumption:network-overlap} controls the polynomial marks), and \ref{item:abstract-ge-cc5}--\ref{item:abstract-ge-cc6} follow from Gaussian Poincar\'e and a leave-one-out martingale bound. This gives joint equivalence for all centered, clipped resolvent pairings on $E_{n,\varepsilon}$.

\paragraph*{Step 3. Returning to observation space}
Letting $\varepsilon\downarrow0$ gives unconditional convergence in probability. For $F=F_B^\circ$, Step 2 compares pairings of $D=(F^\top F/n+\lambda I_m)^{-1}$. The identity $\lambda R_F(\lambda)=I_n-FDF^\top/n$ recovers the pairings and trace in observation space. We restore $\mathbf1_n c_0^\top$ using Woodbury's identity and the inverse bound in Lemma~\ref{lem:ge-degree-zero-inverse}. Finally, \eqref{eq:response-uniform-integrability} lets us remove clipping as $M\to\infty$.
\end{proof}

\subsection{Application to One-Step Feature Learning}\label{subsec:network-one-step}

We now show how the one-step trained features of \citet{young2026features} fit into the model of Section~\ref{subsec:network-model}. Consider the two-layer network $f_W(x) = \gamma_m a_{\mathrm{out}}^\top \sigma(Wx)$, where $W_0$ is initialized as in Assumption~\ref{assumption:network-data} and $a_{\mathrm{out}} \in \{-1,1\}^m$ has independent Rademacher entries, independent of $W_0$ and of all data. We take either NTK scaling ($\gamma_m \asymp m^{-1/2}$) or mean-field scaling ($\gamma_m \asymp m^{-1}$), and we keep $a_{\mathrm{out}}$ fixed during the first-layer update.

We draw a batch of feature-learning training data $(X, y)$ of size $n$ from the same spiked Gaussian distribution as in Assumption~\ref{assumption:network-data}, writing $X = X_B + \zeta z q^\top$ and $y_a = f_{\star,n}(x_a) + \varepsilon_a$. These feature-learning training data are independent of $(W_0, a_{\mathrm{out}})$ and of the regression training and test observations. For a differentiable loss $\ell$, define the first-stage sigma-field, residuals, and bulk gradient direction by
\[
    \mathscr G_n = \sigma(X, X_B, y, W_0, a_{\mathrm{out}}),
    \qquad
    r_a = -\partial_2 \ell(y_a, f_{W_0}(x_a)),
    \qquad
    b_n = \frac{1}{n} X_B^\top r_{\mathrm{tr}},
\]
where $r_{\mathrm{tr}} = (r_a)_{a=1}^n$ (note that $\mathscr G_n$ also fixes $z = \zeta^{-1}(X - X_B)q$). Writing $\mathcal R_n(W) = n^{-1}\sum_{a=1}^n \ell(y_a, f_W(x_a))$, we take one gradient step with deterministic learning rate $\eta$ and weight decay $\lambda_{\mathrm{wd}}$,
\[
    W_1 = \rho W_0 - \eta \nabla_W \mathcal R_n(W_0),
    \qquad
    \rho = 1 - \eta \lambda_{\mathrm{wd}},
    \qquad
    |\rho| = O(1).
\]

\citet{young2026features} introduce a single threshold exponent $\kappa$ that combines the scaling $\gamma_m$, the spike exponent $\nu$, and the learning rate $\eta$ (with $\kappa = 0$ corresponding to maximal-update $\mu\mathrm{P}$ scaling). In the subcritical regime $\kappa > 0$, under the assumptions of \citet[Theorem~5]{young2026features} (which in particular require $\psi_1 \in (0,1)$), the transpose of the truncated trained feature matrix decomposes as
\[
    (F_1^{(L,\tau)})^\top = F_B + UV^\top + E_n,
    \qquad
    \|E_n\|_2 = o_P(\sqrt n).
\]
Here $F_B$ is the bulk matrix \eqref{eq:reference-feature-matrix}. The finite-rank terms coming from the spike and the bulk gradient step are polynomials of bounded degree in the three coordinates \eqref{eq:network-polynomial-coordinates}, so we can take the columns of $U$ to be monomials in \eqref{eq:network-polynomial-coordinates} (including the constant) and collect all $\mathscr G_n$-measurable coefficients and the normalization of $b_n$ into $V$. The number of columns $r$ stays fixed. For $\kappa>1/2$, we may take $r=0$. In this regime, the scale condition $|\rho|n^{\nu-1/2}\log n\le n^{-\kappa+o(1)}$ in the cited theorem requires $|\rho|$ to decay.

Under Assumptions~\ref{assumption:network-data} and~\ref{assumption:activation}, the only remaining condition for Theorem~\ref{thm:gaussian-equivalence} is the delocalization bound in Assumption~\ref{assumption:network-overlap} for $b_n = n^{-1} X_B^\top r_{\mathrm{tr}}$. We verify it under the following Lipschitz condition on the loss derivative.

\begin{assumption}[Loss regularity]\label{assumption:loss}
There exists $C_\ell < \infty$ such that
\[
    |\partial_2 \ell(y,t) - \partial_2 \ell(y,t')| \le C_\ell |t - t'|
    \qquad\text{for all } y, t, t'.
\]
\end{assumption}

Under the one-step model above and Assumption~\ref{assumption:loss}, Lemma~\ref{lem:ge-fresh-direction-overlap} in Section~\ref{supp:probe-geometry} shows that $b_n$ satisfies Assumption~\ref{assumption:network-overlap}. The proof uses a leave-one-neuron-out argument. Removing hidden unit $j$ from $f_{W_0}$ makes $w_j^{(0)}$ independent of the resulting residual direction, so spherical concentration bounds that overlap by $n^{-1/2+o(1)}$. Restoring hidden unit $j$ changes $f_{W_0}(x_a)$ by $\gamma_m (a_{\mathrm{out}})_j \sigma(x_a^\top w_j^{(0)})$, and Assumption~\ref{assumption:loss} controls the resulting change in $b_n$. Hence Theorem~\ref{thm:gaussian-equivalence} applies directly to the bulk features $F_B$ together with these one-step polynomial probes and responses.

\subsection{Ridge Regression and Prediction Analysis}
\label{subsec:network-ridge-prediction}

We now apply Theorem~\ref{thm:gaussian-equivalence} to ridge regression, first on the regression training data and then for out-of-sample test error.

\paragraph*{Regression training-sample quantities}
For fixed $\lambda > 0$, let $\widehat b_0 = \frac{1}{n} F_B^\top R_0 \widetilde y$ be the ridge estimator fitted to $(F_B, \widetilde y)$, and let $\widehat y_0 = F_B \widehat b_0 = (I_n - \lambda R_0)\widetilde y$ be its predictions on the regression training data. The optimal ridge objective and the normalized effective degrees of freedom are
\[
    \frac{\lambda}{n}\,\widetilde y^\top R_0 \widetilde y
    \qquad\text{and}\qquad
    1 - \frac{\lambda}{n}\operatorname{Tr}(R_0).
\]
By Theorem~\ref{thm:gaussian-equivalence}, replacing $F_B$ by the surrogate $\widetilde F_B$ changes both quantities by $o_P(1)$.

We also get equivalence for how the predictions and the ridge weights align with structured directions. On the prediction side, the empirical inner product between $\widehat y_0$ and the polynomial coordinates in $U$ satisfies
\[
    \frac{1}{n} U^\top \widehat y_0
    = \frac{1}{n} U^\top \widetilde y
      - \lambda \left(\frac{U}{\sqrt n}\right)^\top R_0 \left(\frac{\widetilde y}{\sqrt n}\right).
\]
The first term $U^\top \widetilde y / n$ is identical in both models, and Theorem~\ref{thm:gaussian-equivalence} shows that the second term changes by $o_P(1)$ when we replace $R_0$ by $\widetilde R_0$. Thus the surrogate preserves how well the regression training predictions align with polynomial features such as linear and quadratic functions of the projection along $b_n$. On the weight side, for any feature-generated probe matrix $B \in \mathbb R^{m\times s}$ as in Section~\ref{subsec:network-comparison}, we can write
\[
    \frac{1}{\sqrt n} B^\top \widehat b_0
    = \left(\frac{1}{n} F_B B\right)^\top R_0 \left(\frac{\widetilde y}{\sqrt n}\right).
\]
Theorem~\ref{thm:gaussian-equivalence} again shows that replacing $(F_B, R_0)$ by $(\widetilde F_B, \widetilde R_0)$ changes this quantity by $o_P(1)$, so weighted linear combinations of the estimated ridge weights $\widehat b_0$ are also preserved. For instance, taking $B = \sqrt n\,e_j$ tracks the individual weight $(\widehat b_0)_j$ of a single hidden unit, while taking $B = \mathbf 1_m$ tracks the normalized sum of all weights.

\paragraph*{Test error and GCV}
Using Theorem~\ref{thm:gaussian-equivalence}, we can also go beyond regression training quantities and determine the out-of-sample test error of ridge regression on $F_B + UV^\top$. In fact, we can analyze a fixed finite family of paired feature matrices
\[
    F_j = F_B + U_j V_j^\top,
    \qquad
    \widetilde F_j = \widetilde F_B + U_j V_j^\top
\]
jointly, which also lets us compare the test error across different polynomial feature maps. For each map $j$, let $u_j \in \mathbb R^{r_j}$ (with fixed $r_j \ge 0$) be a vector of polynomial coordinates in the three projections \eqref{eq:network-polynomial-coordinates} with $\mathscr G_n$-measurable coefficients, using the same polynomials on every regression training and test observation. Let $U_j \in \mathbb R^{n\times r_j}$ collect these rows across the regression training data, and let $V_j \in \mathbb R^{m\times r_j}$ be $\mathscr G_n$-measurable. Taking $r_j = 0$ gives the bulk model $F_B$ and its surrogate $\widetilde F_B$. Taking a single quadratic coordinate $u = (x_B^\top b_n)^2 / (1 + \|\Sigma_B^{1/2} b_n\|_2)^2$ and a vector $v \in \mathbb R^m$ adds $uv$ to the hidden-unit feature vector on each observation. If $u_a$ denotes this coordinate on observation $a$, the column $U=(u_a)_{a=1}^n\in\mathbb R^{n\times 1}$ gives the correction $Uv^\top$ on the regression training sample.

For either regression training matrix $F$, let $(f_{\mathrm{te}}, y_{\mathrm{te}})$ denote the feature vector and response on a fresh test observation drawn independently from the same conditional law given $\mathscr G_n$. Here both models share the same test input and response, while the surrogate evaluates $\mu$ on that input and draws an independent standard Gaussian vector for its higher-degree noise. Let $\mathscr D_n$ be the sigma-field generated by $\mathscr G_n$, the regression training triples $(\widetilde x_{B,a},\widetilde z_a,\widetilde\varepsilon_a)_{a=1}^n$, and the regression-sample surrogate noise. Holding the features and responses fixed, we define the following functions of $a > 0$.
\[
    R_F(a) = \left(\frac{1}{n} FF^\top + a I_n\right)^{-1},
    \qquad
    r_F(a) = \frac{1}{n}\operatorname{Tr}(R_F(a)),
    \qquad
    T_F(a) = \frac{1}{n}\,\widetilde y^\top R_F(a)\widetilde y.
\]
Let $\widehat b_\lambda(F) = \frac{1}{n} F^\top R_F(\lambda)\widetilde y$ be the ridge estimator. The conditional test error is $\mathcal R_\lambda(F) = \mathbb E[(y_{\mathrm{te}} - f_{\mathrm{te}}^\top \widehat b_\lambda(F))^2 \mid \mathscr D_n]$. Recall that generalized cross-validation (GCV) divides the mean squared regression training residual $\|\lambda R_F(\lambda)\widetilde y\|_2^2 / n$ by the square of the mean diagonal entry $(\frac{\lambda}{n}\operatorname{Tr} R_F(\lambda))^2$ of the ridge residual matrix $\lambda R_F(\lambda)$ \citep{golub1979generalized}. Canceling the factors of $\lambda$ gives
\[
    \operatorname{GCV}_\lambda(F)
    = \frac{\|R_F(\lambda)\widetilde y\|_2^2}{n\,r_F(\lambda)^2}
    = \frac{-T_F'(\lambda)}{r_F(\lambda)^2}.
\]

\begin{theorem}[Conditional test error from the Gaussian surrogate]
\label{thm:network-risk-transfer}
Suppose that Assumptions~\ref{assumption:network-data}--\ref{assumption:network-overlap} hold. Fix $\lambda > 0$ and consider a fixed finite family of paired feature matrices $F_j = F_B + U_j V_j^\top$ and $\widetilde F_j = \widetilde F_B + U_j V_j^\top$ as above. For each nonempty correction, assume $\|V_j\|_2 = O_P(1)$ and require $U_j$ to belong to the polynomial probe class of Section~\ref{subsec:network-comparison}. In particular, the polynomial degrees are bounded independently of $n$, and the $\mathscr G_n$-measurable coefficients are uniformly bounded in probability across all maps, coordinates, and monomials. Then, jointly over the family,
\begin{equation}\label{eq:network-risk-gcv-transfer}
\begin{aligned}
    \mathcal R_\lambda(F_j)
    &= \operatorname{GCV}_\lambda(F_j) + o_P(1),\\
    \mathcal R_\lambda(F_j)
    &= \operatorname{GCV}_\lambda(\widetilde F_j) + o_P(1),\\
    \mathcal R_\lambda(F_j) - \mathcal R_\lambda(\widetilde F_j)
    &\xrightarrow{P} 0.
\end{aligned}
\end{equation}
Moreover, for any two maps in the family, the difference in conditional test error satisfies
\begin{equation}\label{eq:network-risk-gain}
    \mathcal R_\lambda(F_1) - \mathcal R_\lambda(F_2)
    = \frac{T_{\widetilde F_2}'(\lambda) - T_{\widetilde F_1}'(\lambda)}{r_{\widetilde F_B}(\lambda)^2} + o_P(1).
\end{equation}
\end{theorem}

In \eqref{eq:network-risk-gain}, both surrogate fits share the same asymptotic denominator $r_{\widetilde F_B}(\lambda)^2$, since adding a fixed-rank matrix $U_j V_j^\top$ changes the normalized trace $r_F(\lambda)$ by only $O(n^{-1})$. Consequently, the change in test error between two feature maps (for instance, between the bulk model $F_B$ and $F_B + Uv^\top$) is determined directly by the difference $T_{\widetilde F_2}'(\lambda) - T_{\widetilde F_1}'(\lambda)$.

Theorem~\ref{thm:network-risk-transfer} generalizes prior high-dimensional GCV consistency results in two directions. For linear ridge regression, \citet{patil2021uniform} prove uniform consistency of GCV over a range of regularization parameters (including $\lambda = 0$) for a single linear model with linearly transformed independent-entry features. For neural representations and kernel ridge regression, \citet{wei2022more} prove GCV consistency under an assumed local random matrix law, and \citet{misiakiewicz2024nonasymptotic} prove non-asymptotic uniform GCV consistency under kernel spectral and eigenfunction concentration conditions. Our result works at fixed $\lambda > 0$ rather than uniformly down to zero, but it does not assume a linear model, a local law, or eigenfunction concentration. Instead, we prove GCV consistency directly for nonlinear polynomial feature maps $F_B + U_j V_j^\top$ with general measurable targets and first-stage learned directions, and we transfer GCV from the nonlinear features to the Gaussian surrogate $\widetilde F_j$ using only the single-resolvent equivalence of Theorem~\ref{thm:gaussian-equivalence}.

Section~\ref{app:network-risk-strength} extends Theorem~\ref{thm:network-risk-transfer} to growing $V_j$ under a conditional second-moment bound on $V_j u_j$ and a stability bound on a fixed-dimensional Woodbury inverse. Section~\ref{app:network-risk-proof} proves both results.

To apply Theorem~\ref{thm:network-risk-transfer} to the truncated trained network $F_1^{(L,\tau)}$ in Section~\ref{subsec:network-one-step}, one must also show that omitting the remainder $E_n$ changes the conditional ridge test error by $o_P(1)$.

\subsection{Comparison with Related Equivalence Results}
\label{subsec:network-comparison-prior}

We compare Theorem~\ref{thm:gaussian-equivalence} with the closest Gaussian-equivalence results in the literature, give an explicit example showing why the input-dependent mean correction $\mu(x_B)$ is needed, and then place our results alongside broader work on random features and one-step feature learning.

\paragraph*{Augmented resolvents for one-step features}
Writing $p$ for the network width, \citet[Definition~4.1 and Theorem~4.5]{dandi2025random} derive deterministic equivalents for quantities including
\[
    \frac{1}{p}\,y^\top R_c y
    \qquad\text{and}\qquad
    \frac{1}{p}\,M_q^\top R_c y.
\]
Here neurons sharing the same initial outer weight form a group $q$, $(M_q)_i$ is the mean activation of group $q$ on input $i$ after one gradient step, $F_c$ is the group-centered feature matrix, and $R_c = (F_c F_c^\top / p + \lambda I_n)^{-1}$. They append $y$ and the group means to $F_c$ and extract these pairings through a Schur complement. As we discussed in Section~\ref{sec:proof}, this augmentation trick relies on the appended marks having matching norms across models, whereas Theorem~\ref{thm:abstract-marked-ge} compares bilinear forms directly without augmenting the Gram matrix. Their analysis also assumes isotropic Gaussian inputs, an odd activation, a single-index teacher, squared loss, a gradient batch of size $\Omega(d^{1+\epsilon})$, and a learning rate proportional to $d$.

Theorem~\ref{thm:gaussian-equivalence} relaxes these structural restrictions in several directions. We allow an anisotropic (possibly singular) bulk covariance with a rank-one spike of strength $n^{2\nu}$ ($0 \le \nu < 1/2$), noncentered activations with even Hermite terms, and any measurable teacher with independent additive noise and uniformly integrable squared responses. In the one-step verification of Section~\ref{subsec:network-one-step}, a proportional feature-learning batch $n \asymp d$ suffices, the loss enters only through Assumption~\ref{assumption:loss}, and we cover weight decay as well as both NTK and mean-field scalings. Moreover, we compare pairings against fixed-degree polynomials in the three coordinates defined in \eqref{eq:network-polynomial-coordinates}, including the normalized projection along $b_n$. These polynomials must satisfy the coefficient bounds in Section~\ref{subsec:network-comparison}. We also allow linear combinations of hidden units with $\mathscr G_n$-measurable coefficients $B$ satisfying $\|B\|_{\mathrm F}/\sqrt m=O_P(1)$. The trade-off is that within their isotropic single-index model, \citet{dandi2025random} obtain explicit deterministic equivalents and closed-form asymptotic formulas, whereas Theorem~\ref{thm:gaussian-equivalence} gives a comparison theorem transferring resolvent limits to the corrected Gaussian surrogate.

\paragraph*{Gaussian equivalence for empirical risk minimization}
For centered random features $h(x) = \sigma(W_0 x)$ on isotropic Gaussian inputs, Corollary~2 of the full version of the paper by \citet{montanari2022universality} compares the minimum empirical risk with that of Gaussian features having the exact conditional covariance
\[
    g \mid W_0 \sim \mathcal N(0, \Sigma_{W_0}),
    \qquad
    \Sigma_{W_0} = \mathbb E[h(x)h(x)^\top \mid W_0].
\]
Under their assumptions, if the minimum empirical risk converges in probability to a constant in either model, it converges to the same constant in the other. Their result covers nonconvex losses, the full activation $\sigma$ (including even terms), and labels generated from a fixed number of projections (with linear input projections included by appending the input to the feature vector, as in Remark~3.1 of the full version). On the other hand, their random-feature corollary restricts the predictor and teacher directions $\theta$ to satisfy $\|\theta\|_2 \le R$ and the delocalization condition $\|\theta\|_\infty \le R m^{-\alpha}$ for some $\alpha > 0$.

Theorem~\ref{thm:gaussian-equivalence} specializes to ridge regression and fixed-degree truncated polynomial features, where the optimal training objective is $\lambda \widetilde y^\top R_0 \widetilde y / n$. However, within this ridge setting we allow noncentered features, anisotropic spiked inputs, arbitrary measurable teachers with realized additive noise, and probes chosen from the feature-learning training data with no delocalization condition on $B$ (for instance, a probe supported on a single hidden unit). Moreover, we compare the optimal objective and mixed pairings such as $U^\top R_0 \widetilde y / n$ and $(F_B B / n)^\top R_0 (\widetilde y / \sqrt n)$ jointly on the same sample. Let $Y$ denote the scalar response paired with the feature vector $g$ on one observation. The mixed pairings can also depend on the cross moment $\mathbb E[gY\mid W_0]$, so matching $\Sigma_{W_0}$ alone need not suffice. Our surrogate evaluates $\mu(x_B)$ on the same bulk input as the response.

\paragraph*{Role of the mean correction}
Standard Gaussian surrogates for random features replace the nonlinear part of $\sigma(Xw)$ by independent noise matching the marginal variance (as in \citet{moniri2024theory}, who keep polynomial terms along the learned direction and replace the bulk features by a linear-plus-independent-noise surrogate). When $\sigma$ has a nonzero Hermite coefficient of positive even degree, the nonlinear terms can share a dependence on the input norm across hidden units. The next example shows that the operator norm of the conditional second-moment discrepancy between the original features and an uncorrected surrogate need not converge to zero in probability, even for a smooth centered activation. For the quadratic truncation, we also show that the mean correction restores the missing mixed moment with the response exactly.

Let $x_1,\ldots,x_n$ be independent $\mathcal N(0,I_d)$ vectors and let $X\in\mathbb R^{n\times d}$ have rows $x_i^\top$. Draw $w$ independently and uniformly from $\mathbb S^{d-1}$ and take
\[
    \sigma(t) = t + b(t),
    \qquad
    b(t) = \cos t - e^{-1/2}.
\]
This activation is centered under $\mathcal N(0,1)$ with first Hermite coefficient one, bounded derivatives of all orders, and factorially decaying Hermite coefficients. For a generic $x\sim\mathcal N(0,I_d)$, set $Y(x) = (\|x\|_2^2 - d)/\sqrt{2d}$. For any fixed unit vector $w$, conditioning on $G = w^\top x$ gives $\mathbb E[\|x\|_2^2 - d \mid G] = G^2 - 1$, and hence
\[
    a_d \coloneqq \mathbb E[Y(x)\sigma(w^\top x)]
    = \frac{\mathbb E[(G^2 - 1)\cos G]}{\sqrt{2d}}
    = -\frac{e^{-1/2}}{\sqrt{2d}}.
\]
For the uncorrected surrogate $\widetilde g = Xw + \sqrt v\,z$, where $v = \mathbb E[b(G)^2]$ and $z \sim \mathcal N(0,I_n)$ is independent, both the linear term and the independent noise have zero mixed moment with $Y$. Across $m$ hidden units, the mixed-moment discrepancy therefore has Euclidean norm $\sqrt{m/(2ed)}$, which stays positive when $m \asymp d$.

Here we condition on the input matrix $X$ to compare the second moments of feature columns. Lemma~\ref{lem:ge-fresh-covariance} in Section~\ref{supp:spherical-covariance} conditions on $\mathscr G_n$ to compare the covariances of feature rows. With $g = \sigma(Xw)$, symmetry under $w \mapsto -w$ gives
\[
    D_X
    \coloneqq \mathbb E[gg^\top - \widetilde g\widetilde g^\top \mid X]
    = \mathbb E[b(Xw)b(Xw)^\top \mid X] - v I_n.
\]
Take $n = 2k$, set $s_i = Y(x_i)/\sqrt k$ on the first half of the sample and zero elsewhere, and define $t$ in the same way on the second half. Then $\|s\|_2, \|t\|_2 \xrightarrow{P} 1$, and their disjoint supports remove the diagonal term $-vI_n$. Using independence of the two halves at fixed $w$, we get
\[
    \mathbb E[s^\top D_X t] = k a_d^2 = \frac{n}{4ed}.
\]
Moreover, at fixed $w$, each normalized half-sum of $Y(x_i)b(w^\top x_i)$ has bounded variance and mean $\sqrt k\,a_d = O(1)$, so independence of the halves and Jensen's inequality imply that $s^\top D_X t$ has uniformly bounded second moments. If $\|D_X\|_2 \xrightarrow{P} 0$, then $s^\top D_X t \xrightarrow{P} 0$ and uniform integrability would force $\mathbb E[s^\top D_X t] \to 0$, contradicting $n/d \to \psi_1 > 0$.

For the degree-two Hermite truncation in this isotropic example, our shared correction is
\[
    \mu_2(x) = -\frac{e^{-1/2}}{2}\left(\frac{\|x\|_2^2}{d} - 1\right).
\]
Notice that $\mathbb E[Y(x)\mu_2(x)] = a_d$, so $\mu_2(x)$ restores the missing mixed moment exactly. By contrast, an independent copy of $\mu_2(x)$ has the same marginal law but zero mixed moment with $Y(x)$, which is why we evaluate $\mu(x_B)$ on the same input as the response.

\begin{numberedexample}[Effect of the mean correction on prediction error]
\label{ex:network-mean-gcv}
To isolate the effect of the even component, take $n=m=d$, $\Sigma_B=I_d$, $\nu=0$, $\rho=1$ and $L=2$, with $b_n=0$ and no learned coordinates. Use the activation and noiseless response
\[
    \sigma(t)=\sqrt{2}\,(1-\sqrt e\cos t),
    \qquad y=\frac{\|x\|_2^2-d-1}{\sqrt{2d}}.
\]
Here $x=x_B+zq$, so $\mathbb E\|x\|_2^2=d+1$. Let $F^-=\widetilde F_B-\boldsymbol\mu_n\mathbf 1_d^\top$ denote the surrogate obtained by removing only the input-dependent mean. At $\lambda=1/2$,
\[
    \mathcal R_\lambda(F_B),\ \operatorname{GCV}_\lambda(F_B),\
    \operatorname{GCV}_\lambda(\widetilde F_B)
       \xrightarrow{P}\frac{20}{27},
    \qquad \operatorname{GCV}_\lambda(F^-)\xrightarrow{P}\frac43.
\]
Thus omitting the mean overestimates the limiting test error by $16/27$. The rank-one correction leaves the limiting spectral distribution unchanged. Its effect on prediction is visible along $\mathbf 1_d/\sqrt d$, where the correction contributes $\sqrt d\,\mu(x_B)=y+O_{L^2}(d^{-1/2})$ on each observation.
\end{numberedexample}

\begin{figure}[t]
\centering
\begin{tikzpicture}[x=53pt,y=74pt,font=\small,
    every node/.style={inner sep=1pt},
    whisker/.style={line width=.9pt,line cap=round},
    guide/.style={black!55,dash pattern=on 3pt off 2pt,line width=.6pt}]
  \definecolor{gcvBlue}{RGB}{37,77,139}
  \definecolor{gcvTeal}{RGB}{0,131,115}
  \definecolor{gcvOrange}{RGB}{194,74,15}
  \foreach \h in {-.4,.4,.8,1.2}
    \draw[black!13,line width=.4pt] (-.5,\h)--(5.5,\h);
  \foreach \h/\tick in {-.4/-0.4,0/0,.4/0.4,.8/0.8,1.2/1.2}
    \node[anchor=east] at (-.58,\h) {$\tick$};
  \foreach \pos/\dimension in {0/32,1/64,2/128,3/256,4/512,5/1024}{
    \node[anchor=north] at (\pos,-.46) {$\dimension$};
  }
  \node[rotate=90] at (-1.27,.475) {GCV $-$ test error};
  \node at (2.5,-.74) {Dimension $d=n=m$};
  \draw[guide] (-.5,0)--(5.5,0) node[anchor=west,xshift=2pt,text=black] {$0$};
  \draw[guide] (-.5,{16/27})--(5.5,{16/27})
    node[anchor=west,xshift=2pt,text=black] {$16/27$};
  \newcommand{\gcvRange}[4]{%
    \draw[whisker,#1] (#2,#3)--(#2,#4);
    \draw[whisker,#1] ([xshift=-1.7pt]#2,#3)--([xshift=1.7pt]#2,#3);
    \draw[whisker,#1] ([xshift=-1.7pt]#2,#4)--([xshift=1.7pt]#2,#4);}
  \newcommand{\gcvOriginal}[1]{\fill[gcvBlue] #1 circle[radius=2.1pt];}
  \newcommand{\gcvCorrected}[1]{\fill[gcvTeal] #1 ++(0,2.9pt)--++(2.6pt,-2.9pt)
    --++(-2.6pt,-2.9pt)--++(-2.6pt,2.9pt)--cycle;}
  \newcommand{\gcvUncorrected}[1]{\fill[gcvOrange] #1 ++(0,2.9pt)--++(2.9pt,-5pt)
    --++(-5.8pt,0)--cycle;}
  \gcvOriginal{(-.34,1.53)}
  \node[anchor=west] at (-.21,1.53) {Original features};
  \gcvCorrected{(1.45,1.53)}
  \node[anchor=west] at (1.58,1.53) {Corrected surrogate};
  \gcvUncorrected{(3.56,1.53)}
  \node[anchor=west] at (3.69,1.53) {Uncorrected surrogate};
  \foreach \pos/\avg/\lo/\hi in {
      0/-0.02967/-0.30162/0.28341,
      1/-0.01056/-0.20918/0.22013,
      2/-0.00650/-0.15731/0.14552,
      3/-0.00542/-0.11248/0.09519,
      4/-0.00153/-0.07878/0.07125,
      5/0.00247/-0.04927/0.05234}{
    \pgfmathsetmacro{\xp}{\pos-.145}
    \gcvRange{gcvBlue}{\xp}{\lo}{\hi}
    \gcvOriginal{(\xp,\avg)}
  }
  \foreach \pos/\avg/\lo/\hi in {
      0/0.02670/-0.32633/0.41315,
      1/0.02835/-0.19460/0.28510,
      2/0.00710/-0.14702/0.18281,
      3/0.01135/-0.10661/0.12405,
      4/0.00500/-0.07683/0.09436,
      5/0.00180/-0.05711/0.05964}{
    \pgfmathsetmacro{\xp}{\pos}
    \gcvRange{gcvTeal}{\xp}{\lo}{\hi}
    \gcvCorrected{(\xp,\avg)}
  }
  \foreach \pos/\avg/\lo/\hi in {
      0/0.62154/0.01332/1.29247,
      1/0.61087/0.15657/1.07717,
      2/0.59970/0.29379/0.91260,
      3/0.59449/0.38474/0.82626,
      4/0.60156/0.43881/0.76447,
      5/0.59658/0.49942/0.70488}{
    \pgfmathsetmacro{\xp}{\pos+.145}
    \gcvRange{gcvOrange}{\xp}{\lo}{\hi}
    \gcvUncorrected{(\xp,\avg)}
  }
\end{tikzpicture}
\caption{GCV minus the conditional test error of the original features in Example~\ref{ex:network-mean-gcv}. Markers show means over 500 independent runs at each dimension. Bars span the 10th to 90th percentiles across runs. The dashed lines show the predicted limits of zero and $16/27$.}
\label{fig:network-mean-gcv}
\end{figure}
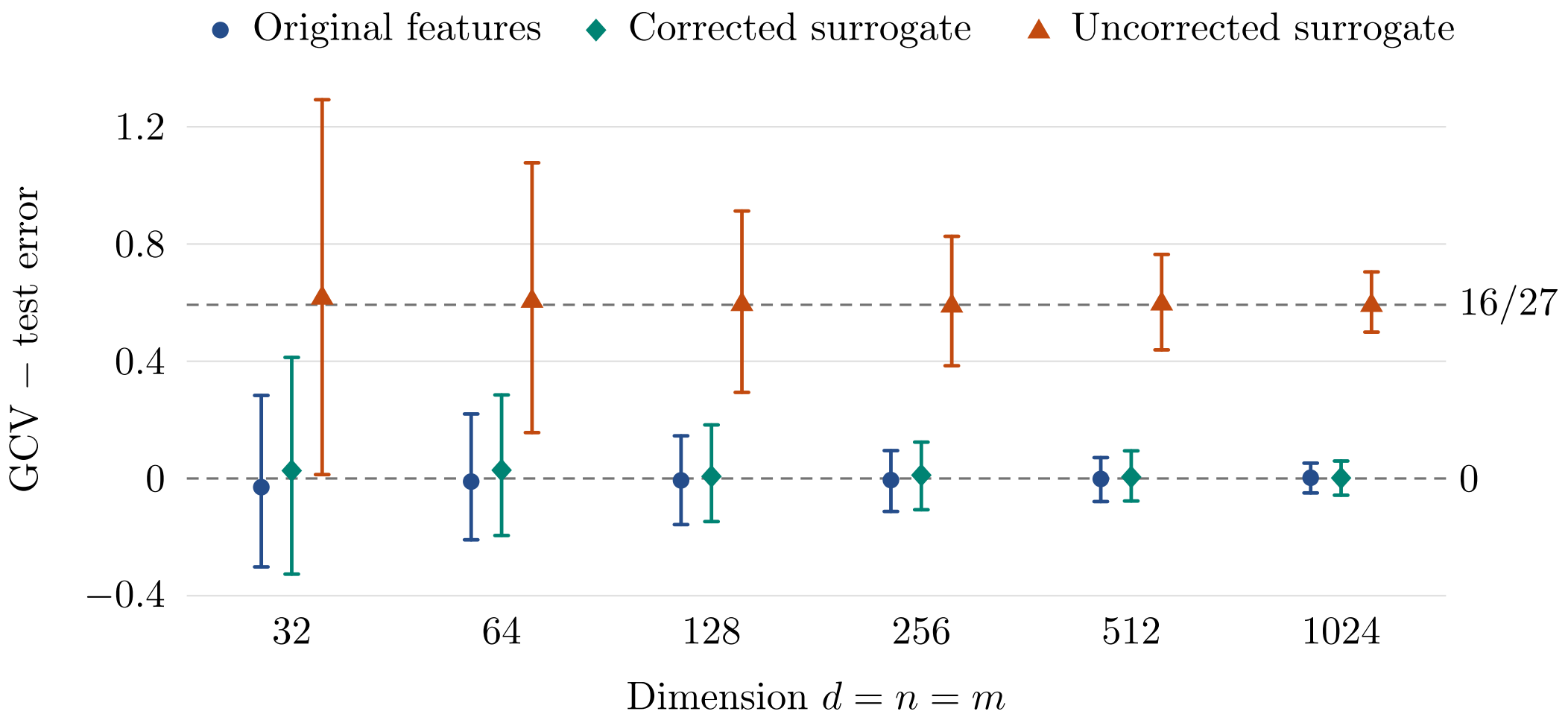

Figure~\ref{fig:network-mean-gcv} compares all three GCV estimates with the conditional test error of the original features. At $d=1024$, the average test error was $0.743$. Mean GCV was $0.746$ for the original features, $0.745$ for the corrected surrogate and $1.340$ for the uncorrected surrogate. We give the proof and simulation details for Example~\ref{ex:network-mean-gcv} in Section~\ref{app:mean-example}.

\paragraph*{Other random-feature and feature-learning results}
For Gaussian inputs, \citet{goldt2022gaussian} study joint feature and input projections in fixed predictor and teacher directions, and \citet{gerace2020generalisation} use Gaussian equivalence in replica calculations. For random-feature regression, \citet{mei2022generalizationb} derive sharp ridge-risk asymptotics, and \citet{hu2023universality} prove training- and test-error universality. For fixed input matrices of bounded operator norm and Lipschitz activations, \citet{louart2018random} derive deterministic equivalents for expected Gram resolvents that keep feature means. \citet{schroder2023deterministic} and
\citet{schroder2024asymptotics} develop resolvent deterministic equivalents for deep random features and correlated teacher--predictor maps. In anisotropic settings, \citet{mel2022anisotropic} study how Gaussian linearization tracks target alignment with the input covariance, and \citet{wang2024nonlinear} characterize outlier eigenvalues and eigenvectors in nonlinear spiked covariance models.

For one-step feature learning, \citet{ba2022high} prove prediction-risk equivalence at a constant learning rate, \citet[Theorem~12 and Appendix~C]{dandi2024how} compare training and generalization errors after a large gradient step under norm and delocalization conditions on the output weights, and \citet{cui2024asymptotics} use conditional replacement in replica calculations. Recent work also goes beyond linear Gaussian surrogates. At quadratic sample and width scaling, \citet{wen2025when} keep low-dimensional non-Gaussian coordinates to get training- and test-error asymptotics. For proportional spiked inputs with an isotropic bulk, a single-index teacher, and an odd activation, \citet{demir2026input} obtain noisy polynomial equivalents whose Hermite degrees depend on spike strength and input--label alignment.

\section{Discussion and Conclusions}\label{sec:conclusion}

In this paper, we establish a conditional comparison result for weighted traces and bilinear forms of Gram resolvents. Our theorem gives conditions for joint asymptotic equivalence by replacing each block together with its contributions to the probes. This connects conditional spectral comparison for dependent data \citep{yaskov2025spectra} with directional statistics used in high-dimensional inference \citep{elkaroui2011geometric,schroder2024asymptotics}. Once equivalence is established, the reference model can be analyzed with tools suited to the problem, and its limits or deterministic equivalents can be transferred to the original statistics.

Several open directions remain. First, in Section~\ref{sec:network-application}, we use sample splitting so that the learned first-stage direction $b_n$ and coefficient matrices $V_j$ are fixed by $\mathscr G_n$ independently of the regression training sample. \citet[Section~6]{moniri2024theory} leave the case of learning the representation and fitting the outer ridge predictor on the same sample for future work. In this setting, changing one observation alters the learned representation of all other observations, breaking this conditional independence. It remains to extend our block-replacement framework to same-sample and multi-step training procedures.

Second, our GCV transfer in Theorem~\ref{thm:network-risk-transfer} holds at any fixed $\lambda > 0$. Using surrogate GCV to select the ridge penalty requires uniform comparison across a range of candidate penalties, as in linear and kernel ridge regression \citep{patil2021uniform,misiakiewicz2024nonasymptotic}. As $\lambda \downarrow 0$, the averaged resolvent envelope in \ref{item:abstract-ge-cc3} depends on the smallest eigenvalues of the leave-one-out Gram matrices, so the sequence $t_n$ can grow unless the smallest singular values are controlled. Extending our comparison uniformly down to $\lambda = 0$ would allow surrogate GCV to guide regularization selection for nonlinear feature models as well.

\clearpage
\section*{Funding}
\addcontentsline{toc}{section}{Funding}
EY was supported as an RTG Graduate Fellow under NSF grant 2446222. GM was supported in part by the DARPA Artificial Intelligence Quantified (AIQ) program under grant HR00112520014 and by the NSF under grants 2446222 (RTG), DMS-2522495 (AIMing), CCF-2212520 (MoDL), and DMS-2145630 (CAREER). GM was also supported by the DFG under project 464109215 within the Priority Programme SPP 2298, ``Theoretical Foundations of Deep Learning'', and by the BMFTR through DAAD project 57616814 (SECAI).

\section*{Statement on AI Use}
\addcontentsline{toc}{section}{Statement on AI Use} 
We formulated the research questions and developed the overall mathematical framework and proof strategies. OpenAI's GPT Sol (5.6, 6, and 6.2) and Astra (6 and 6.2) helped us formulate and prove auxiliary results, establish estimates, perform calculations, identify gaps in arguments, and explore alternative proof strategies. Sol proposed the input-dependent mean correction for the Gaussian surrogate in Section~\ref{subsec:network-comparison} and identified the results needed to justify it. We used OpenAI's Codex to help draft and check proofs, develop Example~\ref{ex:network-mean-gcv}, write and run the simulation code, and produce Figure~\ref{fig:network-mean-gcv}.

Google's Gemini 4 Neon and Anthropic's Claude Fable 5.2 helped us organize and edit the text and standardize the notation. Fable and Sol also assisted with literature searches and reference checks. We manually verified all references and citations and take full responsibility for the manuscript and its appendices, including the mathematical arguments, calculations, and numerical results.

\clearpage
\appendix
\makeatletter
\pretocmd{\@sict}{\NR@gettitle{#7}}{}{\PackageError{preprint}{JMLR section hook failed}{}}
\makeatother
\section*{Notation}
\addcontentsline{toc}{section}{Notation}
\begingroup
\small
\renewcommand{\arraystretch}{1.10}
\noindent
\begin{tabularx}{\linewidth}{@{}l>{\raggedright\arraybackslash}X@{}}
\toprule
Symbol & Meaning \\
\midrule
\multicolumn{2}{@{}l}{\textbf{General conventions}}\\
$[n],\, I_n,\, \mathbf 1_n$ & $\{1,\ldots,n\}$, the identity matrix and the vector of ones. \\
$\tau_n(B),\,B^\dagger$ & Normalized trace $\operatorname{Tr}(B)/n$ and Moore--Penrose pseudoinverse. \\
$\|\cdot\|_2$ & Euclidean norm for vectors and operator norm $\|\cdot\|_{\mathrm{op}}$ for matrices. \\
$\|\cdot\|_{\mathrm F},\,\|\cdot\|_*$ & Frobenius and nuclear norms. \\
$\sigma(X)$ & The $\sigma$-field generated by $X$. \\
$\|Y\|_{L^p(\cdot\mid\mathcal H)}$ & $(\E[\|Y\|_{\mathrm F}^p\mid\mathcal H])^{1/p}$ for a random matrix $Y$. \\
$R_B(\lambda)$ & $(BB^\top/n+\lambda I_n)^{-1}$ for $B$ with $n$ rows, whenever the inverse exists. \\
\addlinespace
\multicolumn{2}{@{}l}{\textbf{Conditional comparison}\quad Sections~\ref{sec:setup}--\ref{sec:proof} and Appendix~\ref{app:ge-proof}}\\
$H,\,\widetilde H$ & Original and surrogate matrices with $m$ blocks each, denoted by $h_j,\widetilde h_j\in\R^{n\times d}$, respectively. The width $d$ is fixed. \\
$\mathscr G_n,\,\mathcal F_{j,n}$ & Shared information and the information held fixed when replacing block $j$. Write $\E_j[\cdot]=\E[\cdot\mid\mathcal F_{j,n}]$. \\
$\overline U$ & Common probe $U/\sqrt n$ with $U$ measurable with respect to $\mathscr G_n$. \\
$w_{a,j},\, Z_a$ & Mark $w_{a,j}\in\R^{r_a\times d}$ and probe $Z_a=n^{-1}\sum_{j=1}^m h_jw_{a,j}^\top$ for index $a\in\mathcal I_n$. \\
$P,\,Q,\,A$ & Left and right probes and the weight in a normalized trace. \\
$\Psi,\,\widetilde\Psi$ & A statistic $P^\top R_H Q$ or $\tau_n(AR_H)$ and its surrogate, with $R_H=R_H(\lambda_n)$. \\
$\mathcal E_n^{\mathrm{bil}},\,\mathcal E_n^{\mathrm{tr}}$ & Collections of bilinear and weighted trace pairs. Their union is $\mathcal E_n$. \\
$H^{[j]},\, Z_a^{[j]}$ & Matrix and probe after replacing the first $j$ blocks and their marks. \\
$H_{\langle j\rangle},\,Y_{a,j},\,S_j$ & Matrix, probe and resolvent with block $j$ deleted at step $j$. \\
$U,\,d_U$ & In Appendix~\ref{app:ge-proof}, $U+hd_U^\top/n$ uses the normalized common probe with $d_U=0$, or $U=Y_{a,j}$ with $d_U=w_{a,j}$. \\
$q_j(h),\,\overline q_j(h),\,\delta q_j(h)$ & $h^\top S_jh/n$, its conditional mean under $\E_j$ and its deviation from that mean. \\
$\Gamma_j,\,M_{a,j},\,\mathcal T_{a,b,j}$ & Conditional second moments of block entries, cross-moments with marks and second moments weighted by pairs of marks. \\
$\varepsilon_n,\,\Delta_{1,n},\,\Delta_{2,n}$ & Matching errors for these three moment arrays (Table~\ref{tab:error-quantities}). \\
$\chi_n,\,\omega_n$ & Quadratic-form and endpoint fluctuations, respectively. \\
$\mathfrak R_{p,n},\,t_n$ & Averaged bound on resolvent and probe sizes, with $\mathfrak R_{p,n}=O_P(t_n^p)$ for $p=2,3$ and deterministic $t_n\ge1$. \\
\addlinespace
\multicolumn{2}{@{}l}{\textbf{Nonlinear Haar frames}\quad Section~\ref{sec:haar-application} and Appendix~\ref{app:haar-proofs}}\\
$O,\,V,\,c_n$ & Haar frame $O\in\R^{n\times m}$, $V=\sqrt n\,O$ and $c_n=m/n\to c\in(0,1)$. \\
$f_a,\,A_a$ & Odd polynomial and entrywise image $A_a=f_a(V)/\sqrt n$, with $f_0(x)=x$. \\
$\alpha_a,\,K_{ab}$ & For $g\sim\mathcal N(0,1)$, $\alpha_a=\E[g f_a(g)]$ and $K_{ab}=\E[f_a(g)f_b(g)]-\alpha_a\alpha_b$. \\
$G_a,\,\widetilde A_a$ & Reference $\widetilde A_a=\alpha_a O+G_a/\sqrt n$. The vectors $\bigl((G_a)_{ij}\bigr)_{a=0}^k$ have law $\mathcal N(0,K)$ independently across positions and independently of $O$. \\
$\Pi_j,\,\Sigma_j$ & $\Pi_j=I_n-O_{:,-j}O_{:,-j}^\top$ and $\Sigma_j=n\Pi_j/(n-m+1)$, the covariance of $V_{:,j}$ given the other columns. \\
$\mathcal A,\,\widetilde{\mathcal A}$ & Block matrix $\mathcal A=[\sum_a L_{uv,a}A_a]_{u,v}\in\R^{dn\times em}$ and its reference. \\
$S_a,\,Q_a,\,P$ & Gram matrix $A_aA_a^\top$ and range projection $A_aA_a^\dagger$, with $P=Q_0=OO^\top$. \\
$p,\,s_a,\,q_a,\,d_i$ & Joint $*$-moment limits of $P,S_a,Q_a$ and the deterministic matrices $D_{i,n}$ in the Hermite case. Here $q_a=\mathbf 1_{(0,\infty)}(s_a)$ for $a\ge1$. \\
$\pi_r,\,\nu_c$ & Free-Poisson law of rate $r$ with unit jumps and limiting law of the squared cosines of the principal angles, respectively. \\
\bottomrule
\end{tabularx}
\par\newpage

\section*{Notation (continued)}
\smallskip
\noindent
\begin{tabularx}{\linewidth}{@{}l>{\raggedright\arraybackslash}X@{}}
\toprule
Symbol & Meaning \\
\midrule
\multicolumn{2}{@{}l}{\textbf{Neural-network features}\quad Section~\ref{sec:network-application} and Appendix~\ref{app:network-proofs}}\\
$n,\,m,\,d$ & Sample size, width and input dimension, with $n/d\to\psi_1$, $m/d\to\psi_2$. \\
$(X,y),\,(\widetilde x_a,\widetilde y_a)$ & Feature-learning sample and an independent regression observation. \\
$\mathscr G_n$ & First-stage information (initialization and feature-learning data). \\
$\widetilde x_{B,a},\,\widetilde z_a,\,q$ & Gaussian bulk input, standard Gaussian spike coordinate and unit spike direction in $\widetilde x_a=\widetilde x_{B,a}+\zeta\widetilde z_a q$, with $\zeta=n^\nu$. \\
$\Sigma_B,\,\Sigma$ & Bulk and full input covariances, with $\Sigma=\Sigma_B+\zeta^2qq^\top$. \\
$f_{\star,n},\,\widetilde\varepsilon_a$ & Target function and noise in $\widetilde y_a=f_{\star,n}(\widetilde x_a)+\widetilde\varepsilon_a$. \\
$W_0,\,w_j^{(0)}$ & Initial weight matrix in $\R^{m\times d}$ with row $j$ equal to $(w_j^{(0)})^\top$. \\
\addlinespace
\multicolumn{2}{@{}l}{\textbf{Bulk features and Gaussian surrogate}\quad Sections~\ref{subsec:network-model}--\ref{subsec:network-comparison}}\\
$\He_k^\tau,\,c_k^\tau,\,\sigma_L^\tau$ & Hermite basis for variance $\tau^2$, coefficients and degree-$L$ expansion $\sigma_L^\tau=\sum_{k=0}^L c_k^\tau\He_k^\tau$ of the activation $\sigma$. \\
$\tau_j^2,\,\bar\tau_j^2$ & Variances of $(w_j^{(0)})^\top\widetilde x_a$ and $\rho(w_j^{(0)})^\top\widetilde x_{B,a}$ given $\mathscr G_n$. \\
$F_B,\,\widetilde c_{k,j}$ & Bulk feature $(F_B)_{a,j}=\sigma_L^{\tau_j}(\rho\widetilde x_{B,a}^\top w_j^{(0)})$ and coefficients of the same polynomial in the basis $\{\He_k^{\bar\tau_j}\}_{k=0}^L$. \\
$c_0,\,F_B^\circ$ & Conditional mean vector $c_0=(\widetilde c_{0,j})_{j=1}^m$ and centered features $F_B^\circ=F_B-\mathbf 1_n c_0^\top$. Both models subtract the same mean. \\
$\mu(x_B),\,\boldsymbol\mu_n$ & Mean of a centered feature over a random hidden unit at fixed $x_B$ and vector $\boldsymbol\mu_n=(\mu(\widetilde x_{B,a}))_{a=1}^n$. \\
$\widetilde c_{>1,j},\,z_j$ & Noise standard deviation $\bigl(\sum_{k=2}^L k!\,\bar\tau_j^{2k}\widetilde c_{k,j}^2\bigr)^{1/2}$ and independent Gaussian vector $z_j\sim\mathcal N(0,I_n)$. \\
$\widetilde F_B$ & Surrogate retaining the mean and linear term, with noise $\widetilde c_{>1,j}z_j$ in column $j$ and correction $\boldsymbol\mu_n\mathbf 1_m^\top$. \\
\addlinespace
\multicolumn{2}{@{}l}{\textbf{Probes and one-step feature learning}\quad Sections~\ref{subsec:network-comparison}--\ref{subsec:network-one-step}}\\
$a_{\mathrm{out}},\,\gamma_m$ & Output signs and scale in $f_W(x)=\gamma_m a_{\mathrm{out}}^\top\sigma(Wx)$. \\
$W_1,\,\eta,\,\rho$ & Updated weights, learning rate and shrinkage factor $\rho=1-\eta\lambda_{\mathrm{wd}}$. \\
$r_{\mathrm{tr}},\,b_n$ & First-stage residuals and bulk gradient direction $b_n=X_B^\top r_{\mathrm{tr}}/n\in\R^d$. \\
$U,\,V,\,r$ & Polynomial features $U\in\R^{n\times r}$ and loadings $V\in\R^{m\times r}$ for fixed $r$. \\
$\mathcal P_n,\,B$ & Probe pairs built from $U/\sqrt n$, $F_B B/n$ and $\widetilde y/\sqrt n$, with $B\in\R^{m\times s}$ fixed given $\mathscr G_n$. The surrogate replaces $F_B$ by $\widetilde F_B$. \\
$H,\,\mathcal Q_0^\circ$ & Transposed design $H=\sqrt{m/n}\,(F_B^\circ)^\top$ with $n$ blocks of width one and its resolvent $(HH^\top/m+\lambda I_m)^{-1}$. \\
\addlinespace
\multicolumn{2}{@{}l}{\textbf{Ridge regression and test error}\quad Section~\ref{subsec:network-ridge-prediction} and Section~\ref{app:network-risk-proof}}\\
$F_j,\,\widetilde F_j$ & $F_B+U_jV_j^\top$ and $\widetilde F_B+U_jV_j^\top$ for feature map $j$. \\
$R_0,\,\widetilde R_0$ & Bulk resolvents $R_{F_B}(\lambda)$ and $R_{\widetilde F_B}(\lambda)$ on the $n$ observations. \\
$r_F(a),\,T_F(a)$ & $\tau_n(R_F(a))$ and $\widetilde y^\top R_F(a)\widetilde y/n$ for $a>0$. \\
$\widehat b_\lambda(F)$ & Ridge coefficients $F^\top R_F(\lambda)\widetilde y/n$ for $\lambda>0$. \\
$\mathscr D_n$ & $\mathscr G_n$ plus the regression training triples and their surrogate noise. \\
$\mathcal R_\lambda(F)$ & Conditional test error $\E[(y_{\mathrm{te}}-f_{\mathrm{te}}^\top\widehat b_\lambda(F))^2\mid\mathscr D_n]$. \\
$\operatorname{GCV}_\lambda(F)$ & Generalized cross-validation statistic $-T_F'(\lambda)/r_F(\lambda)^2$. \\
\bottomrule
\end{tabularx}
\par
\endgroup
\newpage

\section[Proof of Theorem~\ref*{thm:abstract-marked-ge}]{Proof of Theorem~\ref{thm:abstract-marked-ge}}\label{app:ge-proof}\label{app:abstract-ge-proof}

In this appendix, we prove Theorem~\ref{thm:abstract-marked-ge}. The proof is divided into eight lemmas. The first five establish the block identity and the conditional contraction, inverse-factor, insertion-size, and insertion-matching estimates used at a single replacement step. The sixth combines those estimates into a one-block comparison, the seventh telescopes and averages the blockwise bounds, and the eighth passes from conditional means to the random resolvent quantities.

\begin{lemma}[Block resolvent calculus]
\label{lem:abstract-ge-affine-resolvent}
Fix \(j\in[m]\), let \(S_j\in\mathbb R^{n\times n}\) be symmetric positive definite, and fix positive integers \(d,r_U,r_V\). Let
\[
    h\in\mathbb R^{n\times d},
    \qquad
    U\in\mathbb R^{n\times r_U},
    \qquad
    V\in\mathbb R^{n\times r_V},
    \qquad
    d_U\in\mathbb R^{r_U\times d},
    \qquad
    d_V\in\mathbb R^{r_V\times d}.
\]
Then
\begin{equation}
\label{eq:abstract-ge-affine-resolvent-identity}
\begin{aligned}
&\left(U+\frac1n h d_U^\top\right)^\top
 \left(S_j^{-1}+\frac1n hh^\top\right)^{-1}
 \left(V+\frac1n h d_V^\top\right)\\
&\quad\quad\quad=U^\top S_jV
+\frac1n\Bigl(
   d_U(I_d+q_j(h))^{-1}h^\top S_jV
   +U^\top S_jh(I_d+q_j(h))^{-1}d_V^\top\\
&\hspace{7em}
   -U^\top S_jh(I_d+q_j(h))^{-1}h^\top S_jV
   +d_Uq_j(h)(I_d+q_j(h))^{-1}d_V^\top
\Bigr).
\end{aligned}
\end{equation}
For every \(A\in\mathbb R^{n\times n}\),
\begin{equation}
\label{eq:abstract-ge-trace-identity}
\begin{aligned}
    \frac1n\operatorname{Tr}\!\left(
       A\left(S_j^{-1}+\frac1nhh^\top\right)^{-1}
    \right)
    &=
    \frac1n\operatorname{Tr}(AS_j)\\
    &\qquad-\frac1{n^2}\operatorname{Tr}\!\left(
       (I_d+q_j(h))^{-1}h^\top S_jAS_jh
    \right).
\end{aligned}
\end{equation}
\end{lemma}
\begin{proof}
Fix \(j\) and \(h\). Since \(S_j\) is positive definite, \(S_j^{-1}\) is positive definite, while \(n^{-1}hh^\top\) is positive semidefinite. Their sum is therefore positive definite, so the inverse appearing in the statement exists and is symmetric.

The Woodbury identity states that
\[
    (B+xy^\top)^{-1}
    =
    B^{-1}
    -
    B^{-1}x(I_d+y^\top B^{-1}x)^{-1}y^\top B^{-1},
\]
whenever the displayed inverses exist. Apply it with
\[
    B=S_j^{-1},
    \qquad
    x=y=\frac h{\sqrt n}.
\]
Then \(B^{-1}=S_j\), and
\[
    y^\top B^{-1}x
    =
    \frac1nh^\top S_jh
    =
    q_j(h).
\]
Since \(S_j\) is positive definite, \(q_j(h)\) is symmetric positive semidefinite, and hence \(I_d+q_j(h)\) is positive definite. Thus, the inverse in the Woodbury formula exists. Substitution gives
\[
    \left(S_j^{-1}+\frac1nhh^\top\right)^{-1}
    =
    S_j-\frac1n
    S_jh(I_d+q_j(h))^{-1}h^\top S_j.
\]

Multiplying this identity by \(h\) on the right, and using \(n^{-1}h^\top S_jh=q_j(h)\), gives
\[
\begin{aligned}
    \left(S_j^{-1}+\frac1nhh^\top\right)^{-1}h
    &=
    S_jh
    -
    \frac1nS_jh(I_d+q_j(h))^{-1}h^\top S_jh\\
    &=
    S_jh
    -
    S_jh(I_d+q_j(h))^{-1}q_j(h)\\
    &=
    S_jh(I_d+q_j(h))^{-1}.
\end{aligned}
\]
For the last equality, we used
\[
\begin{aligned}
    I_d-(I_d+q_j(h))^{-1}q_j(h)
    &=
    (I_d+q_j(h))^{-1}
       \bigl(I_d+q_j(h)-q_j(h)\bigr)\\
    &=
    (I_d+q_j(h))^{-1}.
\end{aligned}
\]
We now transpose the identity obtained by multiplying on the right by \(h\). Since both inverses and \(S_j\) are symmetric, we obtain
\[
    h^\top\left(S_j^{-1}+\frac1nhh^\top\right)^{-1}
    =
    (I_d+q_j(h))^{-1}h^\top S_j.
\]

Distributivity gives the four-term expansion
\begin{align*}
&\left(U+\frac1n h d_U^\top\right)^\top
 \left(S_j^{-1}+\frac1nhh^\top\right)^{-1}
 \left(V+\frac1n h d_V^\top\right)\\
&\qquad\qquad=
    U^\top\left(S_j^{-1}+\frac1nhh^\top\right)^{-1}V
    +\frac1n d_Uh^\top
       \left(S_j^{-1}+\frac1nhh^\top\right)^{-1}V\\
&\qquad\qquad\qquad\quad+
    \frac1n U^\top
       \left(S_j^{-1}+\frac1nhh^\top\right)^{-1}h d_V^\top
    +\frac1{n^2}
       d_Uh^\top
       \left(S_j^{-1}+\frac1nhh^\top\right)^{-1}h d_V^\top.
\end{align*}
We now simplify these four terms separately. First,
\[
\begin{aligned}
    U^\top\left(S_j^{-1}+\frac1nhh^\top\right)^{-1}V
    &=
    U^\top S_jV
    -\frac1n
       U^\top S_jh(I_d+q_j(h))^{-1}h^\top S_jV.
\end{aligned}
\]
Next,
\begin{align*}
    \frac1n d_Uh^\top
       \left(S_j^{-1}+\frac1nhh^\top\right)^{-1}V
    &=
    \frac1n d_U(I_d+q_j(h))^{-1}h^\top S_jV,\\
    \frac1n U^\top
       \left(S_j^{-1}+\frac1nhh^\top\right)^{-1}h d_V^\top
    &=
    \frac1n U^\top S_jh(I_d+q_j(h))^{-1}d_V^\top.
\end{align*}
Finally,
\[
\begin{aligned}
    h^\top\left(S_j^{-1}+\frac1nhh^\top\right)^{-1}h
    &=
    h^\top S_jh(I_d+q_j(h))^{-1}\\
    &=
    nq_j(h)(I_d+q_j(h))^{-1},
\end{aligned}
\]
so
\[
\begin{aligned}
    \frac1{n^2}
    d_Uh^\top
       \left(S_j^{-1}+\frac1nhh^\top\right)^{-1}h d_V^\top
    &=
    \frac1n d_Uq_j(h)(I_d+q_j(h))^{-1}d_V^\top.
\end{aligned}
\]
Substituting these four identities into the four-term expansion and collecting the terms with prefactor \(1/n\) proves \eqref{eq:abstract-ge-affine-resolvent-identity}.

For the trace identity, multiply the Woodbury formula above by \(A\) on the left, take the trace, and divide by \(n\):
\[
\begin{aligned}
    \frac1n\operatorname{Tr}\!\left(
       A\left(S_j^{-1}+\frac1nhh^\top\right)^{-1}
    \right)
    &=
    \frac1n\operatorname{Tr}(AS_j)
    -\frac1{n^2}\operatorname{Tr}\!\left(
       AS_jh(I_d+q_j(h))^{-1}h^\top S_j
    \right)\\
    &=
    \frac1n\operatorname{Tr}(AS_j)
    -\frac1{n^2}\operatorname{Tr}\!\left(
       (I_d+q_j(h))^{-1}h^\top S_jAS_jh
    \right).
\end{aligned}
\]
For the second equality, cyclicity of the trace gives
\[
    \operatorname{Tr}\!\left(
       AS_jh(I_d+q_j(h))^{-1}h^\top S_j
    \right)
    =
    \operatorname{Tr}\!\left(
       (I_d+q_j(h))^{-1}h^\top S_jAS_jh
    \right).
\]
This proves \eqref{eq:abstract-ge-trace-identity}.
\end{proof}

\begin{lemma}[Conditional moment contractions]
\label{lem:abstract-ge-conditional-contractions}
Assume \ref{item:abstract-ge-cc1} and \ref{item:abstract-ge-cc2}, and fix \(j\in[m]\). Then, for every \(\alpha,\beta,\gamma,\delta\in[d]\) and every pair of probe labels \(a,b\),
\begin{align}
    [\overline q_j(h_j)]_{\alpha,\beta}
    =\frac1n\operatorname{Tr}(S_j\Gamma_{j;\beta\alpha}),\qquad[\overline q_j(\widetilde h_j)]_{\alpha,\beta}
    =\frac1n\operatorname{Tr}
        (S_j\widetilde\Gamma_{j;\beta\alpha}),
    \label{eq:abstract-ge-conditional-denominator-traces}\\
    \mathbb E\!\left[
       [q_j(h_j)]_{\alpha,\beta}
       (w_{a,j})_{:,\gamma}(w_{b,j})_{:,\delta}^{\top}
       \ \middle|\ \mathcal F_{j,n}
    \right]
    =\frac1n\sum_{s,t=1}^n
       (S_j)_{s,t}
       [\mathcal T_{a,b,j;\alpha\beta;\gamma\delta}]_{s,t},
    \notag\\
    \mathbb E\!\left[
       [q_j(\widetilde h_j)]_{\alpha,\beta}
       (\widetilde w_{a,j})_{:,\gamma}
       (\widetilde w_{b,j})_{:,\delta}^{\top}
       \ \middle|\ \mathcal F_{j,n}
    \right]
    =\frac1n\sum_{s,t=1}^n
       (S_j)_{s,t}
       [\widetilde{\mathcal T}_{a,b,j;\alpha\beta;\gamma\delta}]_{s,t}.
    \label{eq:abstract-ge-two-coefficient-contraction-surrogate}
\end{align}
Moreover, for every \(\mathcal F_{j,n}\)-measurable matrix \(A\in\mathbb R^{n\times n}\) and every \(\alpha,\beta\in[d]\),
\begin{align*}
    \mathbb E\!\left[
       [h_j^\top S_jAS_jh_j]_{\alpha,\beta}
       \ \middle|\ \mathcal F_{j,n}
    \right]
    &=\operatorname{Tr}(S_jAS_j\Gamma_{j;\beta\alpha}),\\
    \mathbb E\!\left[
       [\widetilde h_j^\top S_jAS_j\widetilde h_j]_{\alpha,\beta}
       \ \middle|\ \mathcal F_{j,n}
    \right]
    &=\operatorname{Tr}(S_jAS_j\widetilde\Gamma_{j;\beta\alpha}).
\end{align*}
\end{lemma}
\begin{proof}
By \ref{item:abstract-ge-cc1}, \(H_{\langle j\rangle}\) is \(\mathcal F_{j,n}\)-measurable and the matrix defining \(S_j\) is positive definite almost surely. Matrix inversion is continuous on the positive-definite cone, so \(S_j\) is also \(\mathcal F_{j,n}\)-measurable. The conditional moment bounds in \ref{item:abstract-ge-cc2} ensure that all products below are conditionally integrable. For the weighted products, this follows from conditional H\"older's inequality.

Fix \(\alpha,\beta,\gamma,\delta\in[d]\) and probe labels \(a,b\). By the definition of \(\overline q_j\),
\[
\begin{aligned}
[\overline q_j(h_j)]_{\alpha,\beta}
&=\frac1n
  \mathbb E\!\left[
     (h_j)_{:,\alpha}^{\top}S_j(h_j)_{:,\beta}
     \ \middle|\ \mathcal F_{j,n}
  \right]\\
&=\frac1n
  \mathbb E\!\left[
     \operatorname{Tr}\!\left(
        S_j(h_j)_{:,\beta}(h_j)_{:,\alpha}^{\top}
     \right)
     \ \middle|\ \mathcal F_{j,n}
  \right]\\
&=\frac1n\operatorname{Tr}\!\left(
     S_j\mathbb E\!\left[
        (h_j)_{:,\beta}(h_j)_{:,\alpha}^{\top}
        \ \middle|\ \mathcal F_{j,n}
     \right]
  \right)\\
&=\frac1n\operatorname{Tr}(S_j\Gamma_{j;\beta\alpha}).
\end{aligned}
\]
Here the second equality uses
\[
    (h_j)_{:,\alpha}^{\top}S_j(h_j)_{:,\beta}
    =
    \operatorname{Tr}\!\left(
       S_j(h_j)_{:,\beta}(h_j)_{:,\alpha}^{\top}
    \right),
\]
and the third uses the \(\mathcal F_{j,n}\)-measurability of \(S_j\). Replacing \(h_j\) by \(\widetilde h_j\) and using the definition of \(\widetilde\Gamma_{j;\beta\alpha}\) gives
\[
    [\overline q_j(\widetilde h_j)]_{\alpha,\beta}
    =
    \frac1n\operatorname{Tr}
       (S_j\widetilde\Gamma_{j;\beta\alpha}),
\]
which completes \eqref{eq:abstract-ge-conditional-denominator-traces}.

Next, expand the \((\alpha,\beta)\) entry coordinatewise:
\[
    [q_j(h_j)]_{\alpha,\beta}
    (w_{a,j})_{:,\gamma}(w_{b,j})_{:,\delta}^{\top}
    =
    \frac1n\sum_{s,t=1}^n
       (S_j)_{s,t}(h_j)_{s,\alpha}(h_j)_{t,\beta}
       (w_{a,j})_{:,\gamma}(w_{b,j})_{:,\delta}^{\top}.
\]
Because the sum is finite and every entry of \(S_j\) is \(\mathcal F_{j,n}\)-measurable, conditional expectation gives
\[
\begin{aligned}
&\mathbb E\!\left[
   [q_j(h_j)]_{\alpha,\beta}
   (w_{a,j})_{:,\gamma}(w_{b,j})_{:,\delta}^{\top}
   \ \middle|\ \mathcal F_{j,n}
\right]\\
&\qquad\qquad\qquad=
   \frac1n\sum_{s,t=1}^n(S_j)_{s,t}
   \mathbb E\!\left[
      (h_j)_{s,\alpha}(h_j)_{t,\beta}
      (w_{a,j})_{:,\gamma}(w_{b,j})_{:,\delta}^{\top}
      \ \middle|\ \mathcal F_{j,n}
   \right]\\
&\qquad\qquad\qquad=
   \frac1n\sum_{s,t=1}^n
      (S_j)_{s,t}
      [\mathcal T_{a,b,j;\alpha\beta;\gamma\delta}]_{s,t},
\end{aligned}
\]
where the last equality is the definition of \(\mathcal T_{a,b,j;\alpha\beta;\gamma\delta}\). The same coordinate expansion with the tilded block and weights gives
\[
\begin{aligned}
&\mathbb E\!\left[
   [q_j(\widetilde h_j)]_{\alpha,\beta}
   (\widetilde w_{a,j})_{:,\gamma}
   (\widetilde w_{b,j})_{:,\delta}^{\top}
   \ \middle|\ \mathcal F_{j,n}
\right]\\
&\qquad\qquad\qquad=
   \frac1n\sum_{s,t=1}^n(S_j)_{s,t}
   \mathbb E\!\left[
      (\widetilde h_j)_{s,\alpha}(\widetilde h_j)_{t,\beta}
      (\widetilde w_{a,j})_{:,\gamma}
      (\widetilde w_{b,j})_{:,\delta}^{\top}
      \ \middle|\ \mathcal F_{j,n}
   \right]\\
&\qquad\qquad\qquad=
   \frac1n\sum_{s,t=1}^n
      (S_j)_{s,t}
      [\widetilde{\mathcal T}_{a,b,j;\alpha\beta;\gamma\delta}]_{s,t}.
\end{aligned}
\]
This proves \eqref{eq:abstract-ge-two-coefficient-contraction-surrogate}.

Finally, each entry of the matrix quadratic form may be written as a trace:
\[
\begin{aligned}
\mathbb E\!\left[
   [h_j^\top S_jAS_jh_j]_{\alpha,\beta}
   \ \middle|\ \mathcal F_{j,n}
\right]
&=
\mathbb E\!\left[
   (h_j)_{:,\alpha}^{\top}S_jAS_j(h_j)_{:,\beta}
   \ \middle|\ \mathcal F_{j,n}
\right]\\
&=
\mathbb E\!\left[
   \operatorname{Tr}\!\left(
      S_jAS_j(h_j)_{:,\beta}(h_j)_{:,\alpha}^{\top}
   \right)
   \ \middle|\ \mathcal F_{j,n}
\right]\\
&=
\operatorname{Tr}\!\left(
   S_jAS_j
   \mathbb E\!\left[
      (h_j)_{:,\beta}(h_j)_{:,\alpha}^{\top}
      \ \middle|\ \mathcal F_{j,n}
   \right]
\right)\\
&=
\operatorname{Tr}(S_jAS_j\Gamma_{j;\beta\alpha}).
\end{aligned}
\]
The second equality uses the scalar identity \(u^\top Bv=\operatorname{Tr}(Bvu^\top)\), which holds for general \(B\). The third equality uses the \(\mathcal F_{j,n}\)-measurability of \(S_j\) and \(A\). Replacing \(h_j\) by \(\widetilde h_j\) gives
\[
\begin{aligned}
\mathbb E\!\left[
   [\widetilde h_j^\top S_jAS_j\widetilde h_j]_{\alpha,\beta}
   \ \middle|\ \mathcal F_{j,n}
\right]
&=
\operatorname{Tr}\!\left(
   S_jAS_j
   \mathbb E\!\left[
      (\widetilde h_j)_{:,\beta}
      (\widetilde h_j)_{:,\alpha}^{\top}
      \ \middle|\ \mathcal F_{j,n}
   \right]
\right)\\
&=
\operatorname{Tr}(S_jAS_j\widetilde\Gamma_{j;\beta\alpha}),
\end{aligned}
\]
which proves the remaining trace identity.
\end{proof}

\begin{lemma}[Conditional inverse-factor comparison]
\label{lem:abstract-ge-random-denominators}
Let \(\mathcal H\) be a sigma-field, and let \(Q,R\in\mathbb R^{d\times d}\) be symmetric positive semidefinite random matrices. Write
\[
    B(Q)=(I_d+Q)^{-1},
    \qquad B(R)=(I_d+R)^{-1}.
\]
Then
\[
    \|B(Q)\|_2\leq1,
    \qquad
    \|B(Q)-B(R)\|_2\leq\|Q-R\|_{\mathrm F}.
\]
Suppose \(\mathcal L\) is a random linear map from \(\mathbb R^{d\times d}\) to a finite-dimensional matrix space and \(K\geq0\) is a random variable such that
\[\|\mathcal L(B)\|_{\mathrm F}\leq K\|B\|_2\]
for every \(B\in\mathbb R^{d\times d}\) almost surely. If \(\|K\|_{L^2(\,\cdot\mid\mathcal H)}\) and \(\|Q-R\|_{L^2(\,\cdot\mid\mathcal H)}\) are finite almost surely, then
\begin{equation}
\label{eq:abstract-ge-generic-denominator-replacement}
\left\|
    \mathbb E\!\left[
        \mathcal L\bigl(B(Q)-B(R)\bigr)
        \,\middle|\,\mathcal H
    \right]
\right\|_{\mathrm F}
\leq
\|K\|_{L^2(\,\cdot\mid\mathcal H)}
\|Q-R\|_{L^2(\,\cdot\mid\mathcal H)}.
\end{equation}
The map \(\mathcal L\) may depend on \(Q\) and \(R\). In particular, one may take \(R=\mathbb E[Q\mid\mathcal H]\) when this conditional mean is finite and \(\|Q-\mathbb E[Q\mid\mathcal H]\|_{L^2(\,\cdot\mid\mathcal H)}<\infty\) almost surely.
\end{lemma}

\begin{proof}
Positive semidefiniteness implies \(0\prec B(Q),B(R)\preceq I_d\). The inverse identity gives
\[
    B(Q)-B(R)=B(Q)(R-Q)B(R).
\]
Consequently,
\[
    \|B(Q)-B(R)\|_2
    \leq\|Q-R\|_2
    \leq\|Q-R\|_{\mathrm F}.
\]
The conditional Jensen and Cauchy--Schwarz inequalities now yield
\[
\begin{aligned}
    \left\|\mathbb E\!\left[
        \mathcal L\bigl(B(Q)-B(R)\bigr)
        \,\middle|\,\mathcal H
    \right]\right\|_{\mathrm F}
    &\leq
    \mathbb E[K\|Q-R\|_{\mathrm F}\mid\mathcal H]\\
    &\leq
    \|K\|_{L^2(\,\cdot\mid\mathcal H)}
    \|Q-R\|_{L^2(\,\cdot\mid\mathcal H)}.
\end{aligned}
\]
The assumed conditional norms also ensure conditional integrability of the product.
\end{proof}

\begin{lemma}[Conditional sizes of block insertion terms]
\label{lem:abstract-ge-conditional-numerator-sizes}
Assume \ref{item:abstract-ge-cc1} and \ref{item:abstract-ge-cc2}, and fix \(j\in[m]\). Let \(U\in\mathbb R^{n\times r_U}\) and \(V\in\mathbb R^{n\times r_V}\) be \(\mathcal F_{j,n}\)-measurable, with \(\|U\|_{\mathrm F},\|V\|_{\mathrm F}\leq L_{j,n}\). For \(x\in\mathbb R^{n\times d}\), \(e_U\in\mathbb R^{r_U\times d}\), \(e_V\in\mathbb R^{r_V\times d}\), and \(B\in\mathbb R^{d\times d}\), define
\begin{equation}
\label{eq:abstract-ge-block-numerator-definition}
\begin{aligned}
    \mathcal N_j(x;e_U,e_V;B)
    \coloneqq{}&e_UBx^\top S_jV
       +U^\top S_jxBe_V^\top\\
       &\qquad\qquad-U^\top S_jxBx^\top S_jV
       +e_Uq_j(x)Be_V^\top.
\end{aligned}
\end{equation}
For fixed \(x,e_U,e_V\), this expression is linear in \(B\). Define its size envelope by
\[
\begin{aligned}
    K_j(x;e_U,e_V)
    \coloneqq{}&\|e_U\|_{\mathrm F}\|V^\top S_jx\|_{\mathrm F}
       +\|U^\top S_jx\|_{\mathrm F}\|e_V\|_{\mathrm F}\\
       &\qquad\qquad+\|U^\top S_jx\|_{\mathrm F}\|V^\top S_jx\|_{\mathrm F}
       +\|e_U\|_{\mathrm F}\|q_j(x)\|_{\mathrm F}\|e_V\|_{\mathrm F}.
\end{aligned}
\]
Then, pointwise for every \(B\),
\begin{equation}
\label{eq:abstract-ge-block-numerator-envelope}
    \|\mathcal N_j(x;e_U,e_V;B)\|_{\mathrm F}
    \leq K_j(x;e_U,e_V)\|B\|_2.
\end{equation}

Let \(d_U,d_V\) each be either the zero matrix of the appropriate size or a coefficient matrix \(w_{a,j}\) of compatible size, and make the corresponding tilded choices \(\widetilde d_U,\widetilde d_V\). For every \(\mathcal F_{j,n}\)-measurable \(D\in\mathbb R^{n\times s}\),
\begin{equation}
\label{eq:abstract-ge-projected-column-size}
    \|D^\top h_j\|_{L^4(\,\cdot\mid\mathcal F_{j,n})}
    +\|D^\top\widetilde h_j\|_{L^4(\,\cdot\mid\mathcal F_{j,n})}
    \leq C\|D\|_{\mathrm F}.
\end{equation}
Moreover,
\begin{equation}
\label{eq:abstract-ge-quadratic-form-size}
    \|q_j(h_j)\|_{L^4(\,\cdot\mid\mathcal F_{j,n})}
    +\|q_j(\widetilde h_j)\|_{L^4(\,\cdot\mid\mathcal F_{j,n})}
    \leq C\rho_{j,n},
\end{equation}
and
\begin{equation}
\label{eq:abstract-ge-affine-numerator-size}
\begin{aligned}
    \|K_j(h_j;d_U,d_V)\|_{L^2(\,\cdot\mid\mathcal F_{j,n})}
       +\|K_j(\widetilde h_j;\widetilde d_U,\widetilde d_V)
         \|_{L^2(\,\cdot\mid\mathcal F_{j,n})}\leq C L_{j,n}^2\rho_{j,n}^2.
\end{aligned}
\end{equation}
In particular, the same bound holds for the sum of the conditional \(L^2\) norms of the two insertion terms \(\mathcal N_j\) whenever their inverse factors \(B\) have operator norm at most one, even if those factors depend on the current blocks.

For an \(\mathcal F_{j,n}\)-measurable matrix \(A\) with \(\|A\|_2\leq L_{j,n}\), set
\[
    W_j(x;A)=\frac1{n^2}x^\top S_jAS_jx.
\]
Then
\begin{equation}
\label{eq:abstract-ge-trace-numerator-size}
    \|W_j(h_j;A)\|_{L^2(\,\cdot\mid\mathcal F_{j,n})}
    +\|W_j(\widetilde h_j;A)\|_{L^2(\,\cdot\mid\mathcal F_{j,n})}
    \leq\frac{C L_{j,n}\rho_{j,n}^2}{n}.
\end{equation}
The constants depend only on \(C_{\mathrm{mom}}\). In particular, they are independent of the block width \(d\) whenever \ref{item:abstract-ge-cc2} holds uniformly in \(d\).
\end{lemma}

\begin{proof}
The pointwise bound \eqref{eq:abstract-ge-block-numerator-envelope} follows by applying \(\|ABC\|_{\mathrm F}\leq\|A\|_{\mathrm F}\|B\|_2\|C\|_{\mathrm F}\) to each term in \eqref{eq:abstract-ge-block-numerator-definition}.

Write \(D=[u_1,\ldots,u_s]\). Conditional Minkowski, monotonicity of conditional moments, and \ref{item:abstract-ge-cc2} give
\[
\begin{aligned}
    \|D^\top h_j\|_{L^4(\,\cdot\mid\mathcal F_{j,n})}^2
    &=\left\|\sum_{i=1}^s\|u_i^\top h_j\|_2^2
        \right\|_{L^2(\,\cdot\mid\mathcal F_{j,n})}\\
    &\leq\sum_{i=1}^s
        \|u_i^\top h_j\|_{L^4(\,\cdot\mid\mathcal F_{j,n})}^2
    \\
    &\leq C\sum_{i=1}^s\|u_i\|_2^2
    \\&=C\|D\|_{\mathrm F}^2.
\end{aligned}
\]
The same argument applies to \(\widetilde h_j\), proving \eqref{eq:abstract-ge-projected-column-size}. Since
\[
    \|q_j(h_j)\|_{\mathrm F}
    \leq\frac{\rho_{j,n}}n\|h_j\|_{\mathrm F}^2,
\]
the conditional eighth-moment bound for \(h_j\) yields \(\|q_j(h_j)\|_{L^4(\,\cdot\mid\mathcal F_{j,n})}\leq C\rho_{j,n}\). The tilded estimate follows in the same way, proving \eqref{eq:abstract-ge-quadratic-form-size}.

Applying \eqref{eq:abstract-ge-projected-column-size} with \(D=S_jU,S_jV\) gives
\begin{equation}
\label{eq:projected-column-bound}
\begin{aligned}
    &\|U^\top S_jh_j\|_{L^4(\,\cdot\mid\mathcal F_{j,n})}
     +\|V^\top S_jh_j\|_{L^4(\,\cdot\mid\mathcal F_{j,n})}\\
    &\qquad\qquad+\|U^\top S_j\widetilde h_j\|_{L^4(\,\cdot\mid\mathcal F_{j,n})}
     +\|V^\top S_j\widetilde h_j\|_{L^4(\,\cdot\mid\mathcal F_{j,n})}
    \leq C L_{j,n}\rho_{j,n}.
\end{aligned}
\end{equation}
For brevity, write \(\|\cdot\|_{p,j}=\|\cdot\|_{L^p(\,\cdot\mid\mathcal F_{j,n})}\) in the remaining estimates. Each chosen coefficient matrix has conditional \(L^8\) norm at most \(C\). Conditional H\"older's inequality gives the following bounds on the conditional \(L^2\) norms of the four summands of \(K_j(h_j;d_U,d_V)\).
\[
\begin{aligned}
    \bigl\|\|d_U\|_{\mathrm F}\|V^\top S_jh_j\|_{\mathrm F}\bigr\|_{2,j}
    &\leq\|d_U\|_{4,j}\|V^\top S_jh_j\|_{4,j}
      \leq C L_{j,n}\rho_{j,n},\\
    \bigl\|\|U^\top S_jh_j\|_{\mathrm F}\|d_V\|_{\mathrm F}\bigr\|_{2,j}
    &\leq C L_{j,n}\rho_{j,n},\\
    \bigl\|\|U^\top S_jh_j\|_{\mathrm F}\|V^\top S_jh_j\|_{\mathrm F}\bigr\|_{2,j}
    &\leq C L_{j,n}^2\rho_{j,n}^2,\\
    \bigl\|\|d_U\|_{\mathrm F}\|q_j(h_j)\|_{\mathrm F}\|d_V\|_{\mathrm F}\bigr\|_{2,j}
    &\leq\|d_U\|_{8,j}\|q_j(h_j)\|_{4,j}\|d_V\|_{8,j}
      \leq C\rho_{j,n}.
\end{aligned}
\]
These inequalities allow dependence among all factors. Since \(L_{j,n},\rho_{j,n}\geq1\), their sum is bounded by \(C L_{j,n}^2\rho_{j,n}^2\). The same estimates for the tilded block prove \eqref{eq:abstract-ge-affine-numerator-size}, and its assertion about random inverse factors follows directly from the pointwise envelope.

Finally,
\[
    \|W_j(h_j;A)\|_{\mathrm F}
    \leq\frac{L_{j,n}\rho_{j,n}^2}{n^2}\|h_j\|_{\mathrm F}^2.
\]
Taking conditional \(L^2\) norms and using \(\|h_j\|_{4,j}^2\leq Cn\) gives the original-block estimate in \eqref{eq:abstract-ge-trace-numerator-size}. The tilded estimate is identical.
\end{proof}

\begin{lemma}[Matching the conditional block insertion terms]
\label{lem:abstract-ge-conditional-numerators}
Assume \ref{item:abstract-ge-cc1} and \ref{item:abstract-ge-cc2}, and fix \(j\in[m]\). Let \(U,V\) satisfy the measurability and size conditions of Lemma~\ref{lem:abstract-ge-conditional-numerator-sizes}. Choose each coefficient pair \((d_U,\widetilde d_U)\) and \((d_V,\widetilde d_V)\) to be either a pair of zero matrices or the corresponding pair \((w_{a,j},\widetilde w_{a,j})\) for a compatible probe label. For every \(\mathcal F_{j,n}\)-measurable \(B\in\mathbb R^{d\times d}\),
\begin{equation}
\label{eq:abstract-ge-affine-numerator-comparison}
\begin{aligned}
    &\frac1n\left\|\mathbb E\!\left[
        \mathcal N_j(h_j;d_U,d_V;B)
        -\mathcal N_j(\widetilde h_j;\widetilde d_U,\widetilde d_V;B)
        \,\middle|\,\mathcal F_{j,n}
    \right]\right\|_{\mathrm F}\\
    &\qquad\leq\frac{\|B\|_2}{n}
    \left(
        d L_{j,n}^2\rho_{j,n}^2\varepsilon_{j,n}
        +2\sqrt d\,L_{j,n}\rho_{j,n}\Delta_{1,j,n}
        +d\rho_{j,n}\Delta_{2,j,n}
    \right).
\end{aligned}
\end{equation}
For every \(\mathcal F_{j,n}\)-measurable \(A\) with \(\|A\|_2\leq L_{j,n}\),
\begin{equation}
\label{eq:abstract-ge-trace-numerator-comparison}
    \left\|\mathbb E\!\left[
        W_j(h_j;A)-W_j(\widetilde h_j;A)
        \,\middle|\,\mathcal F_{j,n}
    \right]\right\|_2
    \leq\frac{L_{j,n}\rho_{j,n}^2\varepsilon_{j,n}}{n}.
\end{equation}
\end{lemma}

\begin{proof}
Write \(\mathbb E_j[\cdot]=\mathbb E[\cdot\mid\mathcal F_{j,n}]\), \(L=L_{j,n}\) and \(\rho=\rho_{j,n}\). We compare the four terms in \eqref{eq:abstract-ge-block-numerator-definition} according to the number of marks they contain. The distinction matters because we measure the discrepancy in the unmarked second moments in operator norm and the two marked discrepancies in Frobenius norm.

\paragraph*{The term without marks}
Let \(D^\Gamma=\Gamma_j-\widetilde\Gamma_j\), with \(n\times n\) blocks \(D^\Gamma_{\alpha\beta}\). Conditioning fixes \(B\), so expanding the product by columns gives
\[
    \mathbb E_j[h_jBh_j^\top-\widetilde h_j B\widetilde h_j^\top]
    =\sum_{\alpha,\beta=1}^d B_{\alpha\beta}D^\Gamma_{\alpha\beta}
    \eqqcolon \mathcal C_j(B).
\]
We first bound this sum for a rank-one matrix \(B=uv^\top\), where \(u,v\in\mathbb R^d\) are unit vectors. Block multiplication gives
\[
    \mathcal C_j(uv^\top)
    =(u^\top\otimes I_n)D^\Gamma(v\otimes I_n).
\]
Both outside factors have operator norm one, so
\(\|\mathcal C_j(uv^\top)\|_2\leq\|D^\Gamma\|_2=\varepsilon_{j,n}\).
For general \(B\), take a singular value decomposition
\(B=\sum_{\ell=1}^d s_\ell u_\ell v_\ell^\top\).
Linearity and the rank-one bound give
\[
\begin{aligned}
    \|\mathcal C_j(B)\|_2
    &\leq\sum_{\ell=1}^d s_\ell
          \|\mathcal C_j(u_\ell v_\ell^\top)\|_2\\
    &\leq\|B\|_*\,\varepsilon_{j,n}
     \leq d\|B\|_2\,\varepsilon_{j,n}.
\end{aligned}
\]
Since \(U,V,S_j\) are fixed under the conditioning, the contribution of the unmarked term, before division by \(n\), is bounded by
\[
    \|U^\top S_j\mathcal C_j(B)S_jV\|_{\mathrm F}
    \leq\|S_jU\|_{\mathrm F}\|\mathcal C_j(B)\|_2\|S_jV\|_{\mathrm F}
    \leq d\|B\|_2 L^2\rho^2\varepsilon_{j,n}.
\]

\paragraph*{The two terms with one mark}
Suppose first that \(d_U=w_{a,j}\), and write
\(D^M_{a;\alpha\gamma}=M_{a,j;\alpha\gamma}-\widetilde M_{a,j;\alpha\gamma}\).
Expanding the left mark and the block by columns gives
\[
    \mathbb E_j[d_UBh_j^\top S_jV
        -\widetilde d_UB\widetilde h_j^\top S_jV]
    =\sum_{\gamma,\alpha=1}^d
        B_{\gamma\alpha}(D^M_{a;\alpha\gamma})^\top S_jV.
\]
The blocks \(D^M_{a;\alpha\gamma}\) partition the entries of \(M_{a,j}-\widetilde M_{a,j}\). Hence Cauchy--Schwarz over the two column indices bounds the Frobenius norm of this sum by
\[
\begin{aligned}
    \|B\|_{\mathrm F}
    \left(\sum_{\alpha,\gamma=1}^d
       \|D^M_{a;\alpha\gamma}\|_{\mathrm F}^2\right)^{1/2}
    \|S_jV\|_{\mathrm F}
    &\leq\|B\|_{\mathrm F}\Delta_{1,j,n}L\rho\\
    &\leq\sqrt d\,\|B\|_2 L\rho\,\Delta_{1,j,n}.
\end{aligned}
\]
For \(d_V=w_{b,j}\), the right mark gives the sum
\[
    \sum_{\alpha,\delta=1}^d
        B_{\alpha\delta}U^\top S_jD^M_{b;\alpha\delta}.
\]
The same argument uses \(\|S_jU\|_{\mathrm F}\leq L\rho\) and gives the same bound. Each absent mark makes its term zero, so the sum of the two bounds is at most \(2\sqrt d\,\|B\|_2 L\rho\,\Delta_{1,j,n}\).

\paragraph*{The term with two marks}
This term vanishes if either mark is absent. Otherwise, let \(a,b\) be the two labels and put
\[
    D^T_{\alpha\beta;\gamma\delta}(s,t)
    =[\mathcal T_{a,b,j;\alpha\beta;\gamma\delta}
       -\widetilde{\mathcal T}_{a,b,j;\alpha\beta;\gamma\delta}]_{s,t}.
\]
The column index \(\gamma\) of the left mark is also the row index of \(q_j(h_j)\). We keep the quadratic form and both marks inside the conditional expectation and apply Lemma~\ref{lem:abstract-ge-conditional-contractions} to obtain
\[
\begin{aligned}
    &\mathbb E_j[d_Uq_j(h_j)Bd_V^\top
       -\widetilde d_Uq_j(\widetilde h_j)B\widetilde d_V^\top]\\
    &\qquad=\frac1n\sum_{s,t=1}^n
        \sum_{\gamma,\beta,\delta=1}^d
        (S_j)_{s,t} B_{\beta\delta}
        D^T_{\gamma\beta;\gamma\delta}(s,t).
\end{aligned}
\]
The squared coefficients in the sum, before the factor \(1/n\), add up to
\[
    \sum_{s,t,\gamma,\beta,\delta}
        |(S_j)_{s,t}B_{\beta\delta}|^2
    =d\|S_j\|_{\mathrm F}^2\|B\|_{\mathrm F}^2,
\]
since the coefficient is the same for each of the \(d\) choices of \(\gamma\). The blocks of \(D^T\) in the sum form a subset of the blocks of the full moment difference. Cauchy--Schwarz therefore bounds the Frobenius norm of the conditional expectation by
\[
\begin{aligned}
    \frac{\sqrt d}{n}\|S_j\|_{\mathrm F}\|B\|_{\mathrm F}
        \|\mathcal T_{a,b,j}-\widetilde{\mathcal T}_{a,b,j}\|_{\mathrm F}
    &\leq\frac{\sqrt d}{n}(\sqrt n\,\rho)
        (\sqrt d\,\|B\|_2)(\sqrt n\,\Delta_{2,j,n})\\
    &=d\|B\|_2\rho\,\Delta_{2,j,n}.
\end{aligned}
\]
Here the last factor in the first line uses the normalization in \eqref{eq:abstract-ge-second-matching-error}. Adding the four estimates and dividing by \(n\) proves \eqref{eq:abstract-ge-affine-numerator-comparison}.

\paragraph*{The trace term}
Set \(D^W=\mathbb E_j[W_j(h_j;A)-W_j(\widetilde h_j;A)]\). By Lemma~\ref{lem:abstract-ge-conditional-contractions},
\[
    D^W_{\alpha\beta}
    =\frac1{n^2}\operatorname{Tr}(S_jAS_jD^\Gamma_{\beta\alpha}).
\]
Since \(A\) need not be symmetric, we test \(D^W\) against two arbitrary unit vectors \(u,v\in\mathbb R^d\). The reversed indices in \(D^\Gamma_{\beta\alpha}\) give
\[
    u^\top D^Wv
    =\frac1{n^2}\operatorname{Tr}\bigl(S_jAS_j\mathcal C_j(vu^\top)\bigr).
\]
The rank-one bound above and trace duality yield
\[
    |u^\top D^Wv|
    \leq\frac{\|S_jAS_j\|_*}{n^2}\,\varepsilon_{j,n}
    \leq\frac{L\rho^2}{n}\,\varepsilon_{j,n},
\]
where \(\|S_jAS_j\|_*\leq n\|S_jAS_j\|_2\leq nL\rho^2\). Taking the supremum over \(u,v\) proves \eqref{eq:abstract-ge-trace-numerator-comparison}.
\end{proof}

\begin{lemma}[One-block conditional comparison]
\label{lem:abstract-ge-one-column-comparison}
Assume \ref{item:abstract-ge-cc1} and \ref{item:abstract-ge-cc2}. Then, for every \(j\in[m]\),
\begin{equation}
\label{eq:abstract-ge-one-column-bilinear-bound}
\begin{aligned}
    &\max_{(\Psi,\widetilde\Psi)\in\mathcal E_n^{\mathrm{bil}}}
    \left\|\mathbb E\!\left[
        \Psi^{[j]}-\Psi^{[j-1]}
        \,\middle|\,\mathcal F_{j,n}
    \right]\right\|_{\mathrm F}\\
    &\qquad\leq\frac{C L_{j,n}^2}{n}
    \left[
        \rho_{j,n}^3\bigl(d\varepsilon_{j,n}
             +\sqrt d\,\Delta_{1,j,n}+d\Delta_{2,j,n}\bigr)
        +\rho_{j,n}^2\chi_{j,n}
    \right].
\end{aligned}
\end{equation}
For the trace quantities,
\begin{equation}
\label{eq:abstract-ge-one-column-trace-bound}
\begin{aligned}
    &\max_{(\Psi,\widetilde\Psi)\in\mathcal E_n^{\mathrm{tr}}}
    \left|\mathbb E\!\left[
        \Psi^{[j]}-\Psi^{[j-1]}
        \,\middle|\,\mathcal F_{j,n}
    \right]\right|\\
    &\qquad\leq\frac{C L_{j,n}^2}{n}
        \left(d\rho_{j,n}^3\varepsilon_{j,n}
              +\rho_{j,n}^2\chi_{j,n}\right).
\end{aligned}
\end{equation}
In both bounds \(C\) depends only on \(C_{\mathrm{mom}}\). In particular, \(C\) is independent of \(d\) when \ref{item:abstract-ge-cc2} holds uniformly in the block width.
\end{lemma}

\begin{proof}
Fix \(j\) and write \(\mathbb E_j[\cdot]=\mathbb E[\cdot\mid\mathcal F_{j,n}]\), \(\|\cdot\|_{p,j}=\|\cdot\|_{L^p(\,\cdot\mid\mathcal F_{j,n})}\), \(L=L_{j,n}\) and \(\rho=\rho_{j,n}\). Deleting block \(j\) leaves the same resolvent and the same probe contributions at steps \(j-1\) and \(j\). We compare the two insertions by first replacing each quadratic form in the inverse factor by its conditional mean. This separates the cost of the fluctuations from the cost of matching the conditional moments.

\paragraph*{Comparison of the inverse factors}
Set
\[
\begin{aligned}
    Q&=q_j(h_j),&\quad \widetilde Q&=q_j(\widetilde h_j),\\
    \overline Q&=\mathbb E_j[Q],&
    \widetilde{\overline Q}&=\mathbb E_j[\widetilde Q],\\
    B_h&=(I_d+Q)^{-1},&
    B_{\widetilde h}&=(I_d+\widetilde Q)^{-1},\\
    B_0&=(I_d+\overline Q)^{-1},&
    B_1&=(I_d+\widetilde{\overline Q})^{-1}.
\end{aligned}
\]
The quadratic forms and their conditional means are positive semidefinite, so all four inverse factors have operator norm at most one. The definition of \(\chi_{j,n}\) gives
\[
    \|Q-\overline Q\|_{2,j}
    \vee
    \|\widetilde Q-\widetilde{\overline Q}\|_{2,j}
    \leq\chi_{j,n}.
\]
To compare the two conditional means, we use the rank-one estimate from the proof of Lemma~\ref{lem:abstract-ge-conditional-numerators}. For any unit vectors \(u,v\in\mathbb R^d\), Lemma~\ref{lem:abstract-ge-conditional-contractions} gives
\[
\begin{aligned}
    u^\top(\overline Q-\widetilde{\overline Q})v
    &=\frac1n\operatorname{Tr}\!\left[
        S_j\sum_{\alpha,\beta=1}^d
        u_\alpha v_\beta(\Gamma_{j;\beta\alpha}-\widetilde\Gamma_{j;\beta\alpha})
      \right]\\
    &=\frac1n\operatorname{Tr}\bigl(S_j\mathcal C_j(vu^\top)\bigr).
\end{aligned}
\]
Since \(\|\mathcal C_j(vu^\top)\|_2\leq\varepsilon_{j,n}\) and \(\|S_j\|_*\leq n\rho\), trace duality bounds the last expression in absolute value by \(\rho\varepsilon_{j,n}\). Taking the supremum over \(u,v\) and using the identity
\(B_1-B_0=B_1(\overline Q-\widetilde{\overline Q})B_0\) gives
\begin{equation}
\label{eq:abstract-ge-mean-inverse-comparison}
    \|B_1-B_0\|_2
    \leq\|\overline Q-\widetilde{\overline Q}\|_2
    \leq\rho\varepsilon_{j,n}.
\end{equation}

\paragraph*{Bilinear quantities}
Fix a bilinear pair. Its left testing matrices at the two adjacent steps have the forms
\[
    U+\frac1nh_jd_U^\top,
    \qquad
    U+\frac1n\widetilde h_j\widetilde d_U^\top,
\]
where \(U\) is the normalized common testing matrix and \(d_U=\widetilde d_U=0\), or \(U=Y_{a,j}\) and \((d_U,\widetilde d_U)=(w_{a,j},\widetilde w_{a,j})\). Define \(V,d_V,\widetilde d_V\) in the same way on the right. These deleted testing matrices are \(\mathcal F_{j,n}\)-measurable and satisfy \(\|U\|_{\mathrm F},\|V\|_{\mathrm F}\leq L_{j,n}\).

Abbreviate the linear insertion maps by
\[
    N_h(B)=\mathcal N_j(h_j;d_U,d_V;B),
    \qquad
    N_{\widetilde h}(B)
       =\mathcal N_j(\widetilde h_j;\widetilde d_U,\widetilde d_V;B).
\]
Lemma~\ref{lem:abstract-ge-affine-resolvent} gives the exact identities
\[
    \Psi^{[j-1]}=U^\top S_jV+\frac1nN_h(B_h),
    \qquad
    \Psi^{[j]}=U^\top S_jV+\frac1nN_{\widetilde h}(B_{\widetilde h}).
\]
The common term cancels. To compare the remaining conditional expectations, use
\begin{equation}
\label{eq:abstract-ge-block-insertion-decomposition}
\begin{aligned}
    N_{\widetilde h}(B_{\widetilde h})-N_h(B_h)
    ={}&N_{\widetilde h}(B_{\widetilde h})-N_{\widetilde h}(B_1)\\
       &\qquad+N_{\widetilde h}(B_1)-N_{\widetilde h}(B_0)\\
       &\qquad+N_{\widetilde h}(B_0)-N_h(B_0)\\
       &\qquad+N_h(B_0)-N_h(B_h).
\end{aligned}
\end{equation}
The first and fourth lines account for the fluctuations of the quadratic forms. To see how the width enters these estimates, write \(K_h=K_j(h_j;d_U,d_V)\) and define \(K_{\widetilde h}\) analogously. The proof of Lemma~\ref{lem:abstract-ge-conditional-numerator-sizes} gives
\[
    \|K_h\|_{2,j}+\|K_{\widetilde h}\|_{2,j}\leq C L^2\rho^2
\]
with \(C\) depending only on \(C_{\mathrm{mom}}\). Indeed, \ref{item:abstract-ge-cc2} bounds the full vectors \(u^\top h_j\) and the full mark matrices. Thus \eqref{eq:abstract-ge-projected-column-size} sums over the columns of the testing matrix, and \(\|q_j(h_j)\|_{\mathrm F}\leq \rho\|h_j\|_{\mathrm F}^2/n\) uses the norm of the whole block. Neither step introduces a further factor of \(d\).

Applying Lemma~\ref{lem:abstract-ge-random-denominators} to the fourth line gives
\[
    \|\mathbb E_j[N_h(B_0)-N_h(B_h)]\|_{\mathrm F}
    \leq\|K_h\|_{2,j}\|Q-\overline Q\|_{2,j}
    \leq C L^2\rho^2\chi_{j,n}.
\]
The first line satisfies the same bound with \(K_{\widetilde h}\) and
\(\widetilde Q-\widetilde{\overline Q}\). In the second line the difference of the two inverse factors is fixed under the conditioning. Linearity in \(B\) and \eqref{eq:abstract-ge-mean-inverse-comparison} therefore give
\[
\begin{aligned}
    \|\mathbb E_j[N_{\widetilde h}(B_1)-N_{\widetilde h}(B_0)]\|_{\mathrm F}
    &\leq\mathbb E_j[K_{\widetilde h}]\,\|B_1-B_0\|_2\\
    &\leq C L^2\rho^3\varepsilon_{j,n}.
\end{aligned}
\]
In the third line both models use \(B_0\). This is the only line in which we compare two different blocks at a common inverse factor. Applying \eqref{eq:abstract-ge-affine-numerator-comparison} with \(\|B_0\|_2\leq1\) yields
\[
\begin{aligned}
    &\|\mathbb E_j[N_{\widetilde h}(B_0)-N_h(B_0)]\|_{\mathrm F}\\
    &\qquad\leq dL^2\rho^2\varepsilon_{j,n}
        +2\sqrt d\,L\rho\,\Delta_{1,j,n}
        +d\rho\,\Delta_{2,j,n}.
\end{aligned}
\]
After division by \(n\), the two terms involving \(\varepsilon_{j,n}\) are together bounded by \(C d L^2\rho^3\varepsilon_{j,n}/n\), since \(d,\rho\geq1\). Using \(L,\rho\geq1\) for the marked terms and adding the two fluctuation bounds proves \eqref{eq:abstract-ge-one-column-bilinear-bound}.

\paragraph*{Trace quantities}
Fix a trace pair with matrix \(A\). Define the random linear functionals
\[
    T_h(B)=\operatorname{Tr}(B W_j(h_j;A)),
    \qquad
    T_{\widetilde h}(B)
       =\operatorname{Tr}(B W_j(\widetilde h_j;A)).
\]
The trace identity in Lemma~\ref{lem:abstract-ge-affine-resolvent} gives
\[
    \Psi^{[j-1]}=\frac1n\operatorname{Tr}(AS_j)-T_h(B_h),
    \qquad
    \Psi^{[j]}=\frac1n\operatorname{Tr}(AS_j)
        -T_{\widetilde h}(B_{\widetilde h}).
\]
We again use the four differences in \eqref{eq:abstract-ge-block-insertion-decomposition}, with \(T\) in place of \(N\) and an overall minus sign. To control the first and fourth differences, we use trace duality in the form
\[
    |T_h(B)|\leq\|B\|_2\,\|W_j(h_j;A)\|_*.
\]
This avoids the factor \(\sqrt d\) that would arise from bounding \(\|B\|_{\mathrm F}\) by \(\sqrt d\,\|B\|_2\). Indeed, the inequality \(\|X^\top Y\|_*\leq\|X\|_{\mathrm F}\|Y\|_{\mathrm F}\) gives
\[
\begin{aligned}
    \|W_j(h_j;A)\|_*
    &=\frac1{n^2}\|(S_jh_j)^\top A(S_jh_j)\|_*\\
    &\leq\frac1{n^2}\|S_jh_j\|_{\mathrm F}\|AS_jh_j\|_{\mathrm F}
     \leq\frac{L\rho^2}{n^2}\|h_j\|_{\mathrm F}^2.
\end{aligned}
\]
Write \(J_h=\|W_j(h_j;A)\|_*\) and \(J_{\widetilde h}=\|W_j(\widetilde h_j;A)\|_*\). Taking conditional \(L^2\) norms and applying \ref{item:abstract-ge-cc2} gives
\[
    \|J_h\|_{2,j}+\|J_{\widetilde h}\|_{2,j}
    \leq\frac{L\rho^2}{n^2}
        \bigl(\|h_j\|_{4,j}^2+\|\widetilde h_j\|_{4,j}^2\bigr)
    \leq\frac{C L\rho^2}{n}.
\]
We can therefore use \(J_h\) and \(J_{\widetilde h}\) as the envelopes in Lemma~\ref{lem:abstract-ge-random-denominators}. In particular,
\[
    |\mathbb E_j[T_h(B_0)-T_h(B_h)]|
    \leq \|J_h\|_{2,j}\|Q-\overline Q\|_{2,j}
    \leq\frac{C L\rho^2}{n}\chi_{j,n},
\]
and the same estimate holds for the first difference in the surrogate model. For the second difference, \eqref{eq:abstract-ge-mean-inverse-comparison} gives
\[
    |\mathbb E_j[T_{\widetilde h}(B_1)-T_{\widetilde h}(B_0)]|
    \leq\mathbb E_j[J_{\widetilde h}]\,\|B_1-B_0\|_2
    \leq\frac{C L\rho^3}{n}\varepsilon_{j,n}.
\]

For the third difference, \(B_0\) is fixed under the conditioning, so we can take the conditional expectation of the two \(W_j\) matrices before bounding the trace. We now use the operator-norm estimate \eqref{eq:abstract-ge-trace-numerator-comparison} for their mean difference and the nuclear-norm bound \(\|B_0\|_*\leq d\|B_0\|_2\leq d\). This gives
\[
\begin{aligned}
    &|\mathbb E_j[T_{\widetilde h}(B_0)-T_h(B_0)]|\\
    &\qquad\leq\|B_0\|_*\,
        \|\mathbb E_j[W_j(\widetilde h_j;A)-W_j(h_j;A)]\|_2
    \leq\frac{d L\rho^2}{n}\varepsilon_{j,n}.
\end{aligned}
\]
Thus the factor \(d\) enters only when matching the conditional means of the two trace numerators. Summing the four estimates yields
\[
    |\mathbb E_j[\Psi^{[j]}-\Psi^{[j-1]}]|
    \leq\frac{C L}{n}
        \bigl((\rho^3+d\rho^2)\varepsilon_{j,n}
              +\rho^2\chi_{j,n}\bigr).
\]
Since \(d,L,\rho\geq1\), this implies \eqref{eq:abstract-ge-one-column-trace-bound}. All estimates are uniform over the selected pairs. For the fixed width in Theorem~\ref{thm:abstract-marked-ge}, the factors \(d\) and \(\sqrt d\) can be absorbed into the constant when summing the bounds in Lemma~\ref{lem:abstract-ge-telescoping}.
\end{proof}

\begin{lemma}[Telescoping the conditional means]
\label{lem:abstract-ge-telescoping}
Assume \ref{item:abstract-ge-cc1}--\ref{item:abstract-ge-cc3}.  Then
\begin{equation}
\label{eq:abstract-ge-bilinear-conditional-mean-bound}
\begin{aligned}
\max_{(\Psi,\widetilde\Psi)\in\mathcal E_n^{\mathrm{bil}}}
\left\|
   \mathbb E[
      \widetilde\Psi-\Psi
      \mid\mathscr G_n
   ]
\right\|_{\mathrm F}
&\leq
C\frac mn
\left[
   \mathfrak R_{3,n}
   (\varepsilon_n+\Delta_{1,n}+\Delta_{2,n})
   +\mathfrak R_{2,n}\chi_n
\right]\\
&=
O_P\!\left(
   t_n^3(\varepsilon_n+\Delta_{1,n}+\Delta_{2,n})
   +t_n^2\chi_n
\right),
\end{aligned}
\end{equation}
and
\begin{equation}
\label{eq:abstract-ge-trace-conditional-mean-bound}
\begin{aligned}
    \max_{(\Psi,\widetilde\Psi)\in\mathcal E_n^{\mathrm{tr}}}
    \left|
       \mathbb E[
          \widetilde\Psi-\Psi
          \mid\mathscr G_n
       ]
    \right|
    &\leq
    C\frac mn
    \left(
       \mathfrak R_{3,n}\varepsilon_n
       +\mathfrak R_{2,n}\chi_n
    \right)\\
    &=
    O_P\!\left(
       t_n^3\varepsilon_n+t_n^2\chi_n
    \right).
\end{aligned}
\end{equation}
The constant may depend on \(d\) and \(C_{\mathrm{mom}}\).
\end{lemma}

\begin{proof}
We first check finiteness of the scales and justify the identities under the stated conditional moment assumptions. The conditional Jensen and H\"older inequalities, together with \ref{item:abstract-ge-cc2}, give
\[
\begin{aligned}
    \|\Gamma_j\|_2+\|\widetilde\Gamma_j\|_2&\leq Cn,\\
    \|M_{a,j}\|_{\mathrm F}+\|\widetilde M_{a,j}\|_{\mathrm F}&\leq C\sqrt n,\\
    \|\mathcal T_{a,b,j}\|_{\mathrm F}
       +\|\widetilde{\mathcal T}_{a,b,j}\|_{\mathrm F}&\leq Cn.
\end{aligned}
\]
For the first bound, \(\Gamma_j\) is the conditional second-moment matrix of the stacked columns of \(h_j\), so its operator norm is at most \(\mathbb E[\|h_j\|_{\mathrm F}^2\mid\mathcal F_{j,n}]\). For the second, the norm of the corresponding outer product is \(\|h_j\|_{\mathrm F}\|w_{a,j}\|_{\mathrm F}\). For the third, it is \(\|h_j\|_{\mathrm F}^2\|w_{a,j}\|_{\mathrm F}\|w_{b,j}\|_{\mathrm F}\). These estimates are uniform over the labels, and the same arguments apply to the surrogate. Consequently,
\[
    \varepsilon_{j,n}\leq Cn,
    \qquad
    \Delta_{1,j,n}+\Delta_{2,j,n}\leq C\sqrt n.
\]
Lemma~\ref{lem:abstract-ge-conditional-numerator-sizes} and conditional Jensen's inequality also give \(\chi_{j,n}\leq C\rho_{j,n}\). Since \(L_{j,n},\rho_{j,n}\geq1\), finiteness of \(\mathfrak R_{2,n}\) and \(\mathfrak R_{3,n}\) implies that \(\chi_n\) and all conditional error products averaged below are finite almost surely. In particular, all matching and fluctuation scales in this lemma are finite.

For fixed \(n\), define the finite, \(\mathscr G_n\)-measurable variable
\[
    \mathcal J_n
    =\mathfrak R_{2,n}^2+\mathfrak R_{3,n}^2
     +\sum_{(\Psi,\widetilde\Psi)\in\mathcal E_n}
       \sum_{\ell=0}^m
       \mathbb E[\|\Psi^{[\ell]}\|_{\mathrm F}\mid\mathscr G_n].
\]
Its finiteness follows from \ref{item:abstract-ge-cc1} and \ref{item:abstract-ge-cc3}. On the increasing \(\mathscr G_n\)-measurable events \(E_{n,k}=\{\mathcal J_n\leq k\}\), all interpolation quantities are integrable after multiplication by \(\mathbf1_{E_{n,k}}\). The local insertion envelopes are also integrable there by \eqref{eq:abstract-ge-affine-numerator-size}, \eqref{eq:abstract-ge-trace-numerator-size}, and the envelope moments in \(\mathcal J_n\). Thus ordinary conditional linearity, the tower property, and conditional Jensen's inequality apply on each \(E_{n,k}\). Because \(\mathscr G_n\subseteq\mathcal F_{j,n}\), the same indicator can be taken through both levels of conditioning. Letting \(k\to\infty\) justifies the identities below on the full probability space in the generalized conditional sense. The argument uses the conditional inverse-moment bounds in the assumptions and also applies when \(\lambda_n=0\).

Fix \((\Psi,\widetilde\Psi)\in\mathcal E_n\).  The endpoint identities \eqref{eq:abstract-ge-endpoint-interpolation} give
\[
    \widetilde\Psi-\Psi
    =
    \sum_{j=1}^m
    \bigl(
       \Psi^{[j]}-\Psi^{[j-1]}
    \bigr).
\]
Taking conditional expectation with respect to \(\mathscr G_n\) and using linearity over the finite sum gives
\[
\begin{aligned}
\mathbb E[
   \widetilde\Psi-\Psi
   \mid\mathscr G_n
]
&=
\sum_{j=1}^m
\mathbb E[
   \Psi^{[j]}-\Psi^{[j-1]}
   \mid\mathscr G_n
].
\end{aligned}
\]
The setup gives \(\mathscr G_n\subseteq\mathcal F_{j,n}\).  Hence the tower property implies
\[
\begin{aligned}
\mathbb E[
   \Psi^{[j]}-\Psi^{[j-1]}
   \mid\mathscr G_n
]
&=
\mathbb E\!\left[
   \mathbb E[
      \Psi^{[j]}-\Psi^{[j-1]}
      \mid\mathcal F_{j,n}
   ]
   \ \middle|\ \mathscr G_n
\right].
\end{aligned}
\]
Substituting this identity into the preceding sum yields
\[
\begin{aligned}
\mathbb E[
   \widetilde\Psi-\Psi
   \mid\mathscr G_n
]
&=
\sum_{j=1}^m
\mathbb E\!\left[
   \mathbb E[
      \Psi^{[j]}-\Psi^{[j-1]}
      \mid\mathcal F_{j,n}
   ]
   \ \middle|\ \mathscr G_n
\right].
\end{aligned}
\]

\paragraph*{Bilinear quantities}
Suppose first that \((\Psi,\widetilde\Psi)\in\mathcal E_n^{\mathrm{bil}}\). The triangle inequality gives
\[
\begin{aligned}
\left\|
   \mathbb E[
      \widetilde\Psi-\Psi
      \mid\mathscr G_n
   ]
\right\|_{\mathrm F}
&\leq
\sum_{j=1}^m
\left\|
\mathbb E\!\left[
   \mathbb E[
      \Psi^{[j]}-\Psi^{[j-1]}
      \mid\mathcal F_{j,n}
   ]
   \ \middle|\ \mathscr G_n
\right]
\right\|_{\mathrm F}.
\end{aligned}
\]
Conditional Jensen's inequality, applied to each summand, gives
\[
\begin{aligned}
&\left\|
\mathbb E\!\left[
   \mathbb E[
      \Psi^{[j]}-\Psi^{[j-1]}
      \mid\mathcal F_{j,n}
   ]
   \ \middle|\ \mathscr G_n
\right]
\right\|_{\mathrm F}\leq
\mathbb E\!\left[
   \left\|
      \mathbb E[
         \Psi^{[j]}-\Psi^{[j-1]}
         \mid\mathcal F_{j,n}
      ]
   \right\|_{\mathrm F}
   \ \middle|\ \mathscr G_n
\right].
\end{aligned}
\]
The bound \eqref{eq:abstract-ge-one-column-bilinear-bound} in Lemma~\ref{lem:abstract-ge-one-column-comparison} therefore yields
\[
\begin{aligned}
\left\|
   \mathbb E[
      \widetilde\Psi-\Psi
      \mid\mathscr G_n
   ]
\right\|_{\mathrm F}
&\leq
\frac Cn\sum_{j=1}^m
\mathbb E\!\left[
   L_{j,n}^2\rho_{j,n}^3
   \bigl(
      \varepsilon_{j,n}
      +\Delta_{1,j,n}
      +\Delta_{2,j,n}
   \bigr)\right.\\
&\hspace{10em}\left.
   +L_{j,n}^2\rho_{j,n}^2\chi_{j,n}
   \ \middle|\ \mathscr G_n
\right].
\end{aligned}
\]

We next bound the four sums on the right.  For the term containing \(\varepsilon_{j,n}\), conditional Cauchy--Schwarz gives, for each \(j\),
\[
\begin{aligned}
\mathbb E[
   L_{j,n}^2\rho_{j,n}^3\varepsilon_{j,n}
   \mid\mathscr G_n
]
&\leq
\mathbb E[
   L_{j,n}^4\rho_{j,n}^6
   \mid\mathscr G_n
]^{1/2}
\mathbb E[
   \varepsilon_{j,n}^2
   \mid\mathscr G_n
]^{1/2}.
\end{aligned}
\]
Summing this inequality over \(j\) and applying Cauchy--Schwarz to the two resulting sequences gives
\[
    \begin{aligned}
        \frac1n\sum_{j=1}^m
        \mathbb E[
           L_{j,n}^2\rho_{j,n}^3\varepsilon_{j,n}
           \mid\mathscr G_n
        ]
        &\leq
        \frac1n\sum_{j=1}^m
        \mathbb E[
           L_{j,n}^4\rho_{j,n}^6
           \mid\mathscr G_n
        ]^{1/2}
        \mathbb E[
           \varepsilon_{j,n}^2
           \mid\mathscr G_n
        ]^{1/2}\\
        &\leq
        \frac1n
        \left(
           \sum_{j=1}^m
           \mathbb E[
              L_{j,n}^4\rho_{j,n}^6
              \mid\mathscr G_n
           ]
        \right)^{1/2}
        \left(
           \sum_{j=1}^m
           \mathbb E[
              \varepsilon_{j,n}^2
              \mid\mathscr G_n
           ]
        \right)^{1/2}.
    \end{aligned}
\]
By \eqref{eq:abstract-ge-averaged-resolvent-size} and \eqref{eq:abstract-ge-raw-matching-error}, the right-hand side is
\[
    \frac mn\mathfrak R_{3,n}\varepsilon_n.
\]
The same calculation, with \(\varepsilon_{j,n}\) replaced first by \(\Delta_{1,j,n}\) and then by \(\Delta_{2,j,n}\), gives
\[
    \frac1n\sum_{j=1}^m
    \mathbb E[
       L_{j,n}^2\rho_{j,n}^3\Delta_{1,j,n}
       \mid\mathscr G_n
    ]
    \leq
    \frac mn\mathfrak R_{3,n}\Delta_{1,n},
\]
and
\[
    \frac1n\sum_{j=1}^m
    \mathbb E[
       L_{j,n}^2\rho_{j,n}^3\Delta_{2,j,n}
       \mid\mathscr G_n
    ]
    \leq
    \frac mn\mathfrak R_{3,n}\Delta_{2,n}.
\]
Finally, applying the same two Cauchy--Schwarz inequalities with \(\rho_{j,n}^2\chi_{j,n}\) in place of \(\rho_{j,n}^3\varepsilon_{j,n}\), and using \eqref{eq:abstract-ge-denominator-concentration}, gives
\[
    \frac1n\sum_{j=1}^m
    \mathbb E[
       L_{j,n}^2\rho_{j,n}^2\chi_{j,n}
       \mid\mathscr G_n
    ]
    \leq
    \frac mn\mathfrak R_{2,n}\chi_n.
\]
Substituting the four bounds into the bilinear estimate and then taking the maximum over \(\mathcal E_n^{\mathrm{bil}}\) proves the first inequality in \eqref{eq:abstract-ge-bilinear-conditional-mean-bound}.

\paragraph*{Trace quantities}
Suppose now that \((\Psi,\widetilde\Psi)\in\mathcal E_n^{\mathrm{tr}}\). The tower-property calculation above, followed by the scalar triangle inequality and conditional Jensen's inequality, gives
\[
\begin{aligned}
\left|
   \mathbb E[
      \widetilde\Psi-\Psi
      \mid\mathscr G_n
   ]
\right|
&\leq
\sum_{j=1}^m
\mathbb E\!\left[
   \left|
      \mathbb E[
         \Psi^{[j]}-\Psi^{[j-1]}
         \mid\mathcal F_{j,n}
      ]
   \right|
   \ \middle|\ \mathscr G_n
\right].
\end{aligned}
\]
The bound \eqref{eq:abstract-ge-one-column-trace-bound} in Lemma~\ref{lem:abstract-ge-one-column-comparison} then gives
\[
\begin{aligned}
\left|
   \mathbb E[
      \widetilde\Psi-\Psi
      \mid\mathscr G_n
   ]
\right|
&\leq
\frac Cn\sum_{j=1}^m
\mathbb E\!\left[
   L_{j,n}^2\rho_{j,n}^3\varepsilon_{j,n}
   +L_{j,n}^2\rho_{j,n}^2\chi_{j,n}
   \ \middle|\ \mathscr G_n
\right].
\end{aligned}
\]
The two corresponding averaging bounds proved above therefore yield
\[
\left|
   \mathbb E[
      \widetilde\Psi-\Psi
      \mid\mathscr G_n
   ]
\right|
\leq
C\frac mn
\left(
   \mathfrak R_{3,n}\varepsilon_n
   +\mathfrak R_{2,n}\chi_n
\right).
\]
Taking the maximum over \(\mathcal E_n^{\mathrm{tr}}\) proves the first inequality in \eqref{eq:abstract-ge-trace-conditional-mean-bound}.

It remains to derive the two \(O_P\) bounds.  Since \(m=O(n)\), \(m/n=O(1)\), while \ref{item:abstract-ge-cc3} gives
\[
    \mathfrak R_{3,n}=O_P(t_n^3),
    \qquad
    \mathfrak R_{2,n}=O_P(t_n^2).
\]
Substituting these estimates into the two almost-sure bounds just proved gives the \(O_P\) relations in \eqref{eq:abstract-ge-bilinear-conditional-mean-bound} and \eqref{eq:abstract-ge-trace-conditional-mean-bound}.
\end{proof}

\begin{lemma}[Conditional endpoint upgrade]
\label{lem:abstract-ge-endpoint-upgrade}
Let \(\mathcal E\) be a finite collection of pairs \((\Psi,\widetilde\Psi)\) of conditionally square-integrable random matrices with matching dimensions, and let \(\mathscr G\) be a sigma-field.  Choose \(\mathscr G\)-measurable versions of the conditional expectations below, and define the nonnegative quantities \(\mu\) and \(\omega\) by
\[
    \mu
    \coloneqq
    \max_{(\Psi,\widetilde\Psi)\in\mathcal E}
    \left\|
       \mathbb E[\Psi-\widetilde\Psi\mid\mathscr G]
    \right\|_{\mathrm F}
\]
and
\[
    \begin{aligned}
        \omega^2
        \coloneqq{}
        \sum_{(\Psi,\widetilde\Psi)\in\mathcal E}
        \mathbb E\!\left[
           \left\|
              \Psi-\mathbb E[\Psi\mid\mathscr G]
           \right\|_{\mathrm F}^2
           \,\middle|\,\mathscr G
        \right] +
        \sum_{(\Psi,\widetilde\Psi)\in\mathcal E}
        \mathbb E\!\left[
           \left\|
              \widetilde\Psi
              -\mathbb E[\widetilde\Psi\mid\mathscr G]
           \right\|_{\mathrm F}^2
           \,\middle|\,\mathscr G
        \right].
    \end{aligned}
\]
Then \(\mu\) and \(\omega\) are \(\mathscr G\)-measurable. For every \(\mathscr G\)-measurable random variable \(t > 0\),
\begin{equation}
    \label{eq:abstract-ge-endpoint-upgrade}
    \mathbb P\!\left(
       \max_{(\Psi,\widetilde\Psi)\in\mathcal E}
       \|\Psi-\widetilde\Psi\|_{\mathrm F}
       >\mu+t
       \,\middle|\,\mathscr G
    \right)
    \leq
    \frac{2\omega^2}{t^2}.
\end{equation}
\end{lemma}

\begin{proof}
Because the collection is finite and the endpoints are conditionally square-integrable, the chosen versions show that \(\mu\) and \(\omega\) are finite and \(\mathscr G\)-measurable. If unconditional second moments are infinite, localize on \(\mathscr G\)-measurable events where the sum of the conditional endpoint second moments is bounded. The endpoints restricted to each such event are square-integrable, so the conditional identities below follow there from the usual ones, and then hold on the full space as the probabilities of these increasing events tend to one.

Fix \((\Psi,\widetilde\Psi)\in\mathcal E\).  Separating the endpoint difference into its conditional mean and its two centered fluctuations gives
\[
    \begin{aligned}
        \Psi-\widetilde\Psi
        =
        \mathbb E[\Psi-\widetilde\Psi\mid\mathscr G]+
        \bigl(\Psi-\mathbb E[\Psi\mid\mathscr G]\bigr)
        -
        \bigl(
           \widetilde\Psi
           -\mathbb E[\widetilde\Psi\mid\mathscr G]
        \bigr).
    \end{aligned}
\]
Since the Frobenius norm of the first term is at most \(\mu\), the triangle inequality implies that
\[
    \begin{aligned}
        \|\Psi-\widetilde\Psi\|_{\mathrm F}
        \leq{}&
        \mu
        +
        \left\|
           \bigl(\Psi-\mathbb E[\Psi\mid\mathscr G]\bigr)
           -
           \bigl(
              \widetilde\Psi
              -\mathbb E[\widetilde\Psi\mid\mathscr G]
           \bigr)
        \right\|_{\mathrm F}.
    \end{aligned}
\]
Consequently,
\[
    \begin{aligned}
    &\left\{
       \max_{(\Psi,\widetilde\Psi)\in\mathcal E}
       \|\Psi-\widetilde\Psi\|_{\mathrm F}>\mu+t
    \right\}\\
    &\qquad\qquad\qquad\qquad\subseteq
    \bigcup_{(\Psi,\widetilde\Psi)\in\mathcal E}
    \left\{
       \left\|
          \bigl(\Psi-\mathbb E[\Psi\mid\mathscr G]\bigr)
          -
          \bigl(
             \widetilde\Psi
             -\mathbb E[\widetilde\Psi\mid\mathscr G]
          \bigr)
       \right\|_{\mathrm F}>t
    \right\}.
    \end{aligned}
\]

Taking conditional probabilities in the preceding event inclusion and applying the union bound first gives
\[
    \begin{aligned}
    &\mathbb P\!\left(
        \max_{(\Psi,\widetilde\Psi)\in\mathcal E}
        \|\Psi-\widetilde\Psi\|_{\mathrm F}>\mu+t
        \,\middle|\,\mathscr G
    \right)\\
    &\qquad\qquad\qquad\qquad\leq
    \sum_{(\Psi,\widetilde\Psi)\in\mathcal E}
    \mathbb P\!\left(
       \left\|
          \bigl(\Psi-\mathbb E[\Psi\mid\mathscr G]\bigr)
          -
          \bigl(
             \widetilde\Psi
             -\mathbb E[\widetilde\Psi\mid\mathscr G]
          \bigr)
       \right\|_{\mathrm F}>t
       \,\middle|\,\mathscr G
    \right).
    \end{aligned}
\]
Now fix one pair \((\Psi,\widetilde\Psi)\in\mathcal E\).  Since \(t\) is strictly positive, the event in its summand can be written as
\[
    \begin{aligned}
    &\left\{
       \left\|
          \bigl(\Psi-\mathbb E[\Psi\mid\mathscr G]\bigr)
          -
          \bigl(
             \widetilde\Psi
             -\mathbb E[\widetilde\Psi\mid\mathscr G]
          \bigr)
       \right\|_{\mathrm F}>t
    \right\}\\
    &\qquad\qquad\qquad\qquad=
    \left\{
       \left\|
          \bigl(\Psi-\mathbb E[\Psi\mid\mathscr G]\bigr)
          -
          \bigl(
             \widetilde\Psi
             -\mathbb E[\widetilde\Psi\mid\mathscr G]
          \bigr)
       \right\|_{\mathrm F}^2>t^2
    \right\}.
    \end{aligned}
\]
The threshold \(t^2\) is \(\mathscr G\)-measurable and is therefore fixed after conditioning on \(\mathscr G\). Markov's inequality gives
\[
    \begin{aligned}
    &\mathbb P\!\left(
       \left\|
          \bigl(\Psi-\mathbb E[\Psi\mid\mathscr G]\bigr)
          -
          \bigl(
             \widetilde\Psi
             -\mathbb E[\widetilde\Psi\mid\mathscr G]
          \bigr)
       \right\|_{\mathrm F}>t
       \,\middle|\,\mathscr G
    \right)\\
    &\qquad\qquad\qquad\qquad\leq
    \frac1{t^2}
    \mathbb E\!\left[
       \left\|
          \bigl(\Psi-\mathbb E[\Psi\mid\mathscr G]\bigr)
          -
          \bigl(
             \widetilde\Psi
             -\mathbb E[\widetilde\Psi\mid\mathscr G]
          \bigr)
       \right\|_{\mathrm F}^2
       \,\middle|\,\mathscr G
    \right].
    \end{aligned}
\]
Substituting this bound into every summand of the union bound yields
\[
    \begin{aligned}
    &\mathbb P\!\left(
        \max_{(\Psi,\widetilde\Psi)\in\mathcal E}
        \|\Psi-\widetilde\Psi\|_{\mathrm F}>\mu+t
        \,\middle|\,\mathscr G
    \right)\\
    &\qquad\qquad\qquad\qquad\leq
    \frac1{t^2}
    \sum_{(\Psi,\widetilde\Psi)\in\mathcal E}
    \mathbb E\!\left[
       \left\|
          \bigl(\Psi-\mathbb E[\Psi\mid\mathscr G]\bigr)
          -
          \bigl(
             \widetilde\Psi
             -\mathbb E[\widetilde\Psi\mid\mathscr G]
          \bigr)
       \right\|_{\mathrm F}^2
       \,\middle|\,\mathscr G
    \right].
    \end{aligned}
\]
For any matrices \(A\) and \(B\) with matching dimensions,
\[
    \|A-B\|_{\mathrm F}^2
    \leq
    2\|A\|_{\mathrm F}^2+2\|B\|_{\mathrm F}^2.
\]
Applying this inequality inside each conditional expectation in the preceding probability bound and then summing over the pairs gives
\[
    \mathbb P\!\left(
       \max_{(\Psi,\widetilde\Psi)\in\mathcal E}
       \|\Psi-\widetilde\Psi\|_{\mathrm F}>\mu+t
       \,\middle|\,\mathscr G
    \right)
    \leq
    \frac{2\omega^2}{t^2},
\]
which is \eqref{eq:abstract-ge-endpoint-upgrade}.
\end{proof}

\begin{proof}[Proof of Theorem~\ref{thm:abstract-marked-ge}]
\leavevmode
\paragraph*{Bilinear quantities}
We first bound the quantity on the left-hand side of \eqref{eq:abstract-ge-pairing}:
\[
    \max_{(\Psi,\widetilde\Psi)\in\mathcal E_n^{\mathrm{bil}}}
    \|\Psi-\widetilde\Psi\|_{\mathrm F}.
\]
Applying the bilinear bound \eqref{eq:abstract-ge-bilinear-conditional-mean-bound} in Lemma~\ref{lem:abstract-ge-telescoping} gives
\begin{equation}
\label{eq:abstract-ge-theorem-bilinear-mu}
    \max_{(\Psi,\widetilde\Psi)\in\mathcal E_n^{\mathrm{bil}}}
    \left\|\mathbb{E}\left[\Psi-\widetilde\Psi \mid \mathscr{G}_n\right] \right\|_{\mathrm F}
    = O_P\!\left(
   t_n^3(\varepsilon_n+\Delta_{1,n}+\Delta_{2,n})
   +t_n^2\chi_n
\right).
\end{equation}
We now apply Lemma~\ref{lem:abstract-ge-endpoint-upgrade} with
\[
    \mathcal E=\mathcal E_n^{\mathrm{bil}},
    \qquad
    \mathscr G=\mathscr G_n.
\]
For this application, the parameter \(\mu\) is exactly the quantity in \eqref{eq:abstract-ge-theorem-bilinear-mu}, while \(\omega^2 \le \omega_n^2\) by \eqref{eq:abstract-ge-endpoint-concentration}. Therefore, for every strictly positive \(\mathscr G_n\)-measurable random variable \(t\),
\begin{equation*}
    \begin{aligned}
        \mathbb P\!\left(
           \max_{(\Psi,\widetilde\Psi)\in\mathcal E_n^{\mathrm{bil}}}
           \|\Psi-\widetilde\Psi\|_{\mathrm F}
           >\mu+t
           \,\middle|\,\mathscr G_n
        \right) \leq
        \frac{2\omega_n^2}{t^2}.
    \end{aligned}
\end{equation*}
We distinguish the cases \(\omega_n=0\) and \(\omega_n>0\). On the event \(\{\omega_n=0\}\), every conditional second moment in \eqref{eq:abstract-ge-endpoint-concentration} is zero.  Hence each endpoint equals its conditional expectation almost surely, and therefore, for every \(t\geq0\),
\[
    \mathbb P\!\left(
       \max_{(\Psi,\widetilde\Psi)\in\mathcal E_n^{\mathrm{bil}}}
       \|\Psi-\widetilde\Psi\|_{\mathrm F}
       >\mu+t
       \,\middle|\,\mathscr G_n
    \right)
    =0.
\]
For \(K>0\), apply \eqref{eq:abstract-ge-endpoint-upgrade} with the everywhere-positive, \(\mathscr G_n\)-measurable threshold
\[
    t_K=K\omega_n+\mathbf1_{\{\omega_n=0\}}.
\]
On the event \(\{\omega_n>0\}\), this threshold equals \(K\omega_n\), giving
\[
    \begin{aligned}
        &\mathbb P\!\left(
           \max_{(\Psi,\widetilde\Psi)\in\mathcal E_n^{\mathrm{bil}}}
           \|\Psi-\widetilde\Psi\|_{\mathrm F}
           >\mu+K\omega_n
           \,\middle|\,\mathscr G_n
        \right) \leq
        \frac{2\omega_n^2}{K^2\omega_n^2}
        =
        \frac2{K^2}.
    \end{aligned}
\]
Combining the two cases gives
\[
    \mathbb P\!\left(
       \max_{(\Psi,\widetilde\Psi)\in\mathcal E_n^{\mathrm{bil}}}
       \|\Psi-\widetilde\Psi\|_{\mathrm F}
       >\mu+K\omega_n
       \,\middle|\,\mathscr G_n
    \right)
    \leq
    \frac2{K^2}
\]
almost surely. Taking expectation with respect to the ambient probability measure \(\mathbb P\) and applying the tower property gives
\[
    \begin{aligned}
        &\mathbb P\!\left(
           \max_{(\Psi,\widetilde\Psi)\in\mathcal E_n^{\mathrm{bil}}}
           \|\Psi-\widetilde\Psi\|_{\mathrm F}
           >\mu+K\omega_n
        \right)
        \\
        &\qquad\qquad\qquad=
        \mathbb E_{\mathbb P}\!\left[
           \mathbf 1\!\left\{
              \max_{(\Psi,\widetilde\Psi)\in\mathcal E_n^{\mathrm{bil}}}
              \|\Psi-\widetilde\Psi\|_{\mathrm F}
              >\mu+K\omega_n
           \right\}
        \right]\\
        &\qquad\qquad\qquad=
        \mathbb E_{\mathbb P}\!\left[
           \mathbb E_{\mathbb P}\!\left[
              \mathbf 1\!\left\{
                 \max_{(\Psi,\widetilde\Psi)\in\mathcal E_n^{\mathrm{bil}}}
                 \|\Psi-\widetilde\Psi\|_{\mathrm F}
                 >\mu+K\omega_n
              \right\}
              \,\middle|\,\mathscr G_n
           \right]
        \right]\\
        &\qquad\qquad\qquad=
        \mathbb E_{\mathbb P}\!\left[
           \mathbb P\!\left(
              \max_{(\Psi,\widetilde\Psi)\in\mathcal E_n^{\mathrm{bil}}}
              \|\Psi-\widetilde\Psi\|_{\mathrm F}
              >\mu+K\omega_n
              \,\middle|\,\mathscr G_n
           \right)
        \right]\\
        &\qquad\qquad\qquad\leq
        \mathbb E_{\mathbb P}\!\left[
           \frac{2}{K^2}
        \right] \\
        &\qquad\qquad\qquad= \frac{2}{K^2}.
    \end{aligned}
\]
Here the outer expectations are taken over the full probability space under \(\mathbb P\).  The inner conditional expectation averages over the randomness remaining after conditioning on \(\mathscr G_n\).  Its value is \(\mathscr G_n\)-measurable, so the outer expectation then averages over the randomness carried by \(\mathscr G_n\).

To obtain the stated bound with a possibly vanishing random scale, set
\[
\begin{aligned}
    a_n&=t_n^3(\varepsilon_n+\Delta_{1,n}+\Delta_{2,n})
          +t_n^2\chi_n,\\
    X_n&=\max_{(\Psi,\widetilde\Psi)\in\mathcal E_n^{\mathrm{bil}}}
          \|\Psi-\widetilde\Psi\|_{\mathrm F}.
\end{aligned}
\]
For every \(K>0\), the event inclusion
\[
    \{X_n>K(a_n+\omega_n)\}
    \subseteq
    \{\mu>Ka_n\}\cup\{X_n>\mu+K\omega_n\}
\]
and the preceding probability bound imply
\[
    \mathbb P(X_n>K(a_n+\omega_n))
    \leq\mathbb P(\mu>Ka_n)+\frac2{K^2}.
\]
Since \(\mu=O_P(a_n)\) by \eqref{eq:abstract-ge-theorem-bilinear-mu}, choosing \(K\) sufficiently large proves the required \(O_P\) bound under the definition in Section~\ref{sec:setup}. These probability bounds also cover the event \(a_n+\omega_n=0\). Therefore,
\[
    \begin{aligned}
        \max_{(\Psi,\widetilde\Psi)\in\mathcal E_n^{\mathrm{bil}}}
        \|\Psi-\widetilde\Psi\|_{\mathrm F}
        =
        O_P\!\left(
           t_n^3(\varepsilon_n+\Delta_{1,n}+\Delta_{2,n})
           +t_n^2\chi_n+\omega_n
        \right),
    \end{aligned}
\]
which proves \eqref{eq:abstract-ge-pairing}.

\paragraph*{Trace quantities} The trace bound \eqref{eq:abstract-ge-trace-conditional-mean-bound} in Lemma~\ref{lem:abstract-ge-telescoping} gives
\[
    \max_{(\Psi,\widetilde\Psi)\in\mathcal E_n^{\mathrm{tr}}}
    \left|
       \mathbb E[\Psi-\widetilde\Psi\mid\mathscr G_n]
    \right|
    =
    O_P\!\left(
       t_n^3\varepsilon_n+t_n^2\chi_n
    \right).
\]
Applying Lemma~\ref{lem:abstract-ge-endpoint-upgrade} with \(\mathcal E=\mathcal E_n^{\mathrm{tr}}\) and \(\mathscr G=\mathscr G_n\) and using \(\omega^2\leq\omega_n^2\), we obtain
\[
    \max_{(\Psi,\widetilde\Psi)\in\mathcal E_n^{\mathrm{tr}}}
    |\Psi-\widetilde\Psi|
    =
    O_P\!\left(
       t_n^3\varepsilon_n+t_n^2\chi_n+\omega_n
    \right),
\]
which proves \eqref{eq:abstract-ge-trace}.

\paragraph*{Uniform convergence}
Now assume \ref{item:abstract-ge-cc4}--\ref{item:abstract-ge-cc6}.  These conditions imply
\[
    t_n^3(\varepsilon_n+\Delta_{1,n}+\Delta_{2,n})
    +t_n^2\chi_n+\omega_n
    \xrightarrow{P}0.
\]
Hence \eqref{eq:abstract-ge-pairing} gives
\[
    \max_{(\Psi,\widetilde\Psi)\in\mathcal E_n^{\mathrm{bil}}}
    \|\Psi-\widetilde\Psi\|_{\mathrm F}
    \xrightarrow{P}0.
\]
The rate in \eqref{eq:abstract-ge-trace} is no larger, so
\[
    \max_{(\Psi,\widetilde\Psi)\in\mathcal E_n^{\mathrm{tr}}}
    |\Psi-\widetilde\Psi|
    \xrightarrow{P}0.
\]
Since
\[
    \mathcal E_n
    =
    \mathcal E_n^{\mathrm{bil}}
    \cup
    \mathcal E_n^{\mathrm{tr}},
\]
the maximum over \(\mathcal E_n\) also converges to zero in probability. This proves \eqref{eq:abstract-ge-uniform-conclusion}.
\end{proof}

\newpage

\section[Proofs for Section~\ref*{sec:haar-application}]{Proofs for Section~\ref{sec:haar-application}}
\label{app:haar-proofs}

The proofs follow the progression from conditional column estimates to joint matrix limits and then to subspace geometry. Throughout, $\tau_N=N^{-1}\operatorname{Tr}$ on $N\times N$ matrices, $\|\cdot\|_2$ denotes the operator norm for matrices and the Euclidean norm for vectors, and $\|\cdot\|_{\mathrm F}$ denotes the Frobenius norm. As \(n\to\infty\), we keep fixed the number and degrees of the polynomials \(f_0,\ldots,f_k\), the auxiliary block dimensions, and the number of factors in each ordered matrix product. Constants may depend on these quantities and on the stated uniform deterministic norm bounds. Their values may change from one display to the next. Every regularization parameter in this appendix is deterministic.

\subsection{Free-Probability Preliminaries}
\label{app:haar-preliminaries}

We begin by recalling definitions from free probability. This specifies the operator framework for the joint limits in Section~\ref{sec:haar-application}.

\begin{definition}[Tracial von Neumann algebra]
Let $\mathcal H$ be a complex Hilbert space. A von Neumann algebra $\mathcal M$ is a unital $*$-subalgebra of the bounded operators on $\mathcal H$ that is closed in the weak operator topology. Thus it is closed under linear combinations, products, adjoints, and weak operator limits. Weak operator convergence $b_\alpha\to b$ means
\[
    \langle b_\alpha u,v\rangle\longrightarrow\langle bu,v\rangle
    \qquad\text{for all }u,v\in\mathcal H.
\]
We equip $\mathcal M$ with a normalized faithful normal trace $\tau:\mathcal M\to\C$. This is a linear map satisfying
\[
    \tau(1)=1,\qquad \tau(b_1b_2)=\tau(b_2b_1),
    \qquad \tau(b^*b)\geq0.
\]
Faithfulness means that $\tau(b^*b)=0$ implies $b=0$. Normality means $\tau(b_\alpha)\uparrow\tau(b)$ for every increasing net of positive operators $b_\alpha$ with least upper bound $b$ in $\mathcal M$. Here $1$ is the identity and $*$ is the adjoint.
\end{definition}

\paragraph*{Operator laws and projections}
The law of a self-adjoint operator $s\in\mathcal M$ is the unique compactly supported probability measure $\mu_s$ on $\R$ satisfying
\[
    \tau(s^\ell)=\int x^\ell\,\mu_s(\mathrm dx),
    \qquad \ell=0,1,\ldots\,.
\]
It is the spectral measure of $s$ evaluated by $\tau$. An orthogonal projection satisfies $p^*=p=p^2$. Its trace is a number in $[0,1]$, and its law is $(1-\tau(p))\delta_0+\tau(p)\delta_1$. Thus $\tau(p)=c$ is the operator counterpart of the matrix rank fraction $n^{-1}\operatorname{rank}(P)$. Bounded Borel functional calculus defines spectral projections such as $\1_{(0,\infty)}(s)$ for a positive operator $s$, and this projection belongs to the von Neumann algebra generated by $s$ and the identity.

A word in \(X_1,\ldots,X_t\) and their adjoints is an ordered product
\[
w(X_1,\ldots,X_t)=B_1\cdots B_\ell,
\qquad B_j\in\{X_1,\ldots,X_t,X_1^*,\ldots,X_t^*\}.
\]
We call \(\ell\) the length of the word. The empty word has length zero and represents the identity.

\begin{definition}[Convergence in joint $*$-moments]
For each $n$, let $X_{1,n},\ldots,X_{t,n}$ be random $n\times n$ matrices, with $t$ fixed. Let $x_1,\ldots,x_t\in\mathcal M$ be fixed operators in the tracial setting above. The matrix family converges in joint $*$-moments in probability to the operator family if
\[
    \frac1n\operatorname{Tr}\!\left(w(X_{1,n},\ldots,X_{t,n})\right)
    \xrightarrow{P}
    \tau\!\left(w(x_1,\ldots,x_t)\right)
\]
for every fixed word \(w\) in the indicated arguments and their adjoints. For real matrices, the adjoint is the transpose. Each limiting trace is deterministic.
\end{definition}

\begin{definition}[Free independence]
Let $\mathcal M_1,\ldots,\mathcal M_t$ be von Neumann subalgebras of $\mathcal M$ with the same identity. They are freely independent with respect to $\tau$ if, for every $\ell\geq1$,
\[
    \tau(b_1\cdots b_\ell)=0
\]
whenever each $b_j\in\mathcal M_{i_j}$ is centered ($\tau(b_j)=0$) and $i_j\neq i_{j+1}$ for $1\leq j<\ell$. Consecutive factors therefore come from different subalgebras, although the same subalgebra may occur again later in the product. Families of operators are freely independent when the von Neumann algebras generated by the respective families and the identity satisfy this condition.
\end{definition}

In the notation for limiting traces introduced in Section~\ref{app:haar:geo:section}, the operators $d_1,\ldots,d_s$ have the limiting joint $*$-moments of the deterministic family $D_{1,n},\ldots,D_{s,n}$. They generate a single von Neumann subalgebra. This subalgebra and those generated separately by $p,s_1,\ldots,s_k$ are freely independent. Since each support projection $q_a=\1_{(0,\infty)}(s_a)$ belongs to the von Neumann algebra generated by $s_a$ and the identity, the same freeness holds when the $s_a$ are replaced by the $q_a$.

\begin{definition}[Marchenko--Pastur distribution]
For $r>0$, set $r_\pm=(1\pm\sqrt r)^2$. We use the mean-one convention
\[
    \mathrm{MP}_r(\mathrm dx)
    =\max\{1-r^{-1},0\}\delta_0(\mathrm dx)
    +\frac{\sqrt{(r_+-x)(x-r_-)}}{2\pi r x}
       \1_{(r_-,r_+)}(x)\,\mathrm dx.
\]
\end{definition}

\paragraph*{Gram normalization and the free-Poisson law}
For every $r>0$, changing variables in this density gives
\[
    X\sim\mathrm{MP}_{1/r}
    \quad\Longrightarrow\quad rX\sim\pi_r,
\]
where $\pi_r$ is defined in \eqref{eq:haar-free-poisson}. The atom at zero has mass $\max\{1-r,0\}$, the mean becomes $r$, and the endpoints of the continuous part of the support become $r(1\pm\sqrt{1/r})^2=(1\pm\sqrt r)^2$. For an $n\times m$ standard Gaussian matrix $G$ with $m/n\to r$, the Marchenko--Pastur theorem gives the limiting eigenvalue law $\mathrm{MP}_{1/r}$ for $GG^\top/m$. The identity $GG^\top/n=(m/n)(GG^\top/m)$ then gives the law $\pi_r$ used for the reference Gram matrices. The parameter $r>0$ also covers the sum law $\pi_{2c}$ in Section~\ref{app:haar:consequences}.

\subsection{Conditional Estimates for Nonlinear Haar Columns}
\label{app:haar:he:section}

The results proved here are the inputs for the block resolvent comparison in Section~\ref{app:haar:jl:resolvents}. Lemma~\ref{app:haar:he:covariance} gives a root-mean-square conditional covariance error of order $\sqrt{\log n/n}$. Lemma~\ref{app:haar:he:hypercontractivity} bounds the conditional moments of projections onto unit vectors, and Lemma~\ref{app:haar:he:conditional-quadratic-forms} gives conditional $L^2$ fluctuations of order $n^{-1/2}$ for normalized quadratic and cross forms with bounded testing matrices.

We use the notation of Section~\ref{sec:haar-application}. Let $D$ be the largest degree among the nonzero polynomials $f_0,\ldots,f_k$. Since $m/n\to c<1$, for all sufficiently large $n$,
\[
    n-m+1\geq\max\left\{2,\frac{1-c}{2}\,n\right\}.
\]
Throughout this subsection, constants may depend on the fixed polynomials and $c$ and are uniform in $n$ and the column index $j$. Polynomial indices range from $0$ to $k$ unless another range is specified.

\subsubsection{Residual Geometry and Sphere Moments}

For $j\in[m]$, define
\[
    \mathcal F_j
    =
    \sigma\bigl(
        O_{:,\ell},(G_a)_{:,\ell}:
        \ell\ne j,\ 0\leq a\leq k
    \bigr).
\]
This field fixes every original and reference column except those with index $j$.

Let $O_{:,-j}\in\R^{n\times(m-1)}$ denote $O$ with column $j$ removed. Its columns are orthonormal, so $O_{:,-j}O_{:,-j}^\top$ projects onto their $(m-1)$-dimensional span. Consequently,
\[
    \Pi_j=I_n-O_{:,-j}O_{:,-j}^\top
    \in\R^{n\times n}
\]
projects onto the orthogonal complement of this span and has rank
\[
    q=n-(m-1)=n-m+1.
\]
The remaining column $V_{:,j}$ lies in this subspace. Set
\[
    \Sigma_j=\frac nq\Pi_j.
\]
The following lemma identifies the conditional distribution of $V_{:,j}$. The subsequent sphere moment calculation identifies $\Sigma_j$ as its conditional covariance and relates its polynomial moments to Gaussian moments.

\begin{lemma}[Conditional law of a Haar column]
\label{app:haar:he:conditional-law}
Conditional on $\mathcal F_j$, the vector $V_{:,j}$ is uniform on the sphere of radius $\sqrt n$ in $\operatorname{ran}(\Pi_j)$.
\end{lemma}

\begin{proof}
Any rotation or reflection within $\operatorname{ran}(\Pi_j)$ leaves the other frame columns unchanged. By Haar invariance, the conditional law of $O_{:,j}$ is unchanged by all such transformations, so it is uniform on the unit sphere in this subspace. The Gaussian matrices in the definition of $\mathcal F_j$ are independent of $O$, so conditioning additionally on their columns with indices different from $j$ leaves this law unchanged. Multiplying by $\sqrt n$ gives the stated conditional law of $V_{:,j}$.
\end{proof}

\begin{lemma}[Sphere and Gaussian moments]
\label{app:haar:he:sphere-moments}
Let $\Pi\in\R^{n\times n}$ be a rank-$q$ orthogonal projection, with $q\geq1$, and set
\[
    \Sigma=\frac nq\Pi.
\]
Let $X$ be uniform on the sphere of radius $\sqrt n$ in $\operatorname{ran}(\Pi)$, and let $Z\sim\mathcal N(0,\Sigma)$. For every integer $s\geq0$ and every homogeneous polynomial $p$ of degree $2s$,
\begin{equation}\label{app:haar:he:radial-factor}
    \E[p(X)]
    =\rho_{s,q}\E[p(Z)],
    \qquad
    \rho_{s,q}
    =\prod_{t=0}^{s-1}
        \left(1+\frac{2t}{q}\right)^{-1}.
\end{equation}
The empty product is interpreted as one. For each fixed $s$, $|1-\rho_{s,q}|\leq M_s/q$, where $M_s$ depends only on $s$. Odd homogeneous moments vanish.
\end{lemma}

\begin{proof}
Choose an orthonormal basis for $\operatorname{ran}(\Pi)$ and collect its vectors as the columns of $T\in\R^{n\times q}$. Then
\[
    T^\top T=I_q,
    \qquad
    TT^\top=\Pi.
\]
Let $g\sim\mathcal N(0,I_q)$ and write
\[
    R=\|g\|_2,
    \qquad
    \Theta=\frac{g}{\|g\|_2}.
\]
The direction $\Theta$ is uniform on the unit sphere in $\R^q$ and is independent of the length $R$. We can write $X$ and $Z$ on a common probability space as
\[
    X=\sqrt n\,T\Theta,
    \qquad
    Z=\sqrt{\frac nq}\,Tg.
\]
The vector $X$ is uniform on the sphere, while $Z$ is centered Gaussian with covariance
\[
    \frac nqTT^\top=\frac nq\Pi=\Sigma.
\]
Since $g=R\Theta$, this construction gives
\[
    Z=\frac R{\sqrt q}\,X,
\]
where $R$ is independent of $X$. Homogeneity and independence therefore imply
\[
    \E[p(Z)]
    =
    \E\left[\left(\frac R{\sqrt q}\right)^{2s}\right]
    \E[p(X)].
\]
Since $R^2$ has the chi-square distribution with $q$ degrees of freedom,
\[
    \E[R^{2s}]=q(q+2)\cdots(q+2s-2),
\]
with the empty product equal to one when $s=0$. Consequently,
\[
    \E\left[\left(\frac R{\sqrt q}\right)^{2s}\right]
    =
    \prod_{t=0}^{s-1}\left(1+\frac{2t}{q}\right)
    =\rho_{s,q}^{-1}.
\]
Substituting this identity and solving for $\E[p(X)]$ proves \eqref{app:haar:he:radial-factor}.

Each factor in $\rho_{s,q}$ belongs to $(0,1]$. Using $1-\prod_t a_t\leq\sum_t(1-a_t)$ for $a_t\in[0,1]$, we obtain
\[
\begin{aligned}
    0\leq1-\rho_{s,q}
    &\leq
    \sum_{t=0}^{s-1}
        \left(1-\frac{q}{q+2t}\right)\\
    &=
    \sum_{t=0}^{s-1}\frac{2t}{q+2t}\\
    &\leq
    \frac1q\sum_{t=0}^{s-1}2t
    =\frac{s(s-1)}q.
\end{aligned}
\]
Thus one may take $M_s=s(s-1)$.

Finally, both $X$ and $Z$ have distributions invariant under multiplication by $-1$. A homogeneous polynomial of odd degree changes sign under this transformation, so its expectation under either law is zero.
\end{proof}

\begin{lemma}[Entrywise concentration of the conditional covariances]
\label{app:haar:he:projection-event}
Let
\[
    \eta_n
    =
    \max_{j\in[m]}\max_{i\in[n]}
        |(\Sigma_j)_{ii}-1|
    +
    \max_{j\in[m]}\max_{\substack{i,u\in[n]\\i\ne u}}
        |(\Sigma_j)_{iu}|.
\]
There are constants $A,B,M_*>0$, depending only on $c$, such that, for all sufficiently large $n$ and every $t>0$,
\begin{equation}\label{app:haar:he:projection-tail}
    \mathbb P(\eta_n>t)
    \leq A n^3\exp(-Bn t^2).
\end{equation}
Consequently,
\begin{equation}\label{app:haar:he:projection-mean}
    \E[\eta_n]
    \leq \bigl(\E[\eta_n^2]\bigr)^{1/2}
    \leq M_*\sqrt{\frac{\log n}{n}}.
\end{equation}
\end{lemma}

\begin{proof}
Work with $n$ sufficiently large that $m<n$, $n\geq4$, and $q/n\geq(1-c)/2$. For each fixed $j$, the projection $\Pi_j$ has the same distribution as $\mathcal O\Pi_0\mathcal O^\top$, where $\Pi_0=\operatorname{diag}(I_q,0)$ and $\mathcal O$ is Haar distributed on the orthogonal group. For any deterministic unit vector $v$, the vector $\mathcal O^\top v$ is uniform on the unit sphere in $\R^n$. Consequently, \( v^\top\Pi_jv \) has the same distribution as
\[
    \Theta^\top\Pi_0\Theta,
    \qquad
    \Theta\sim\operatorname{Unif}(\mathbb S^{n-1}).
\]
The function $F(x)=x^\top\Pi_0x$ is $2$-Lipschitz on the unit sphere. Since $\Pi_0$ is an orthogonal projection, $\|\Pi_0\|_2=1$. For unit vectors $x,y$, the triangle inequality and Cauchy--Schwarz give
\[
\begin{aligned}
    |F(x)-F(y)|
    &=
    |(x-y)^\top\Pi_0x+y^\top\Pi_0(x-y)|\\
    &\leq
    |(x-y)^\top\Pi_0x|
    +|y^\top\Pi_0(x-y)|\\
    &\leq
    \|x-y\|_2\|\Pi_0x\|_2
    +\|y\|_2\|\Pi_0(x-y)\|_2\\
    &\leq
    \|x-y\|_2\|x\|_2
    +\|y\|_2\|x-y\|_2\\
    &=2\|x-y\|_2.
\end{aligned}
\]
Moreover, $\E[\Theta\Theta^\top]=I_n/n$, so
\[
    \E[F(\Theta)]
    =\frac1n\operatorname{Tr}(\Pi_0)
    =\frac qn.
\]
Applying concentration of Lipschitz functions \citep[Theorem~5.1.4]{vershynin2018high}, rescaled to the unit sphere, gives
\[
    \mathbb P\left(
        \left|v^\top\Pi_jv-\frac qn\right|>t
    \right)
    \leq2\exp(-b_0nt^2)
\]
for an absolute constant $b_0>0$.

Since $\Sigma_j=(n/q)\Pi_j$ and $q/n\geq(1-c)/2$, there is a constant $b>0$, depending only on $c$, such that
\[
    \mathbb P\left(
        |v^\top\Sigma_jv-1|>t
    \right)
    \leq2\exp(-bnt^2).
\]
Taking $v=e_i$ gives the diagonal-entry bound. For $i\ne u$, set
\[
    v_\pm=\frac{e_i\pm e_u}{\sqrt2}.
\]
Then
\[
    (\Sigma_j)_{iu}
    =\frac12\left[
        (v_+^\top\Sigma_jv_+-1)
        -(v_-^\top\Sigma_jv_--1)
    \right].
\]
If $|(\Sigma_j)_{iu}|>t$, at least one of $|v_+^\top\Sigma_jv_+-1|$ and $|v_-^\top\Sigma_jv_--1|$ must exceed $t$. Applying the preceding tail bound to each term and taking a union bound gives
\[
    \mathbb P\bigl(|(\Sigma_j)_{iu}|>t\bigr)
    \leq4\exp(-bnt^2).
\]
If $\eta_n>t$, either a diagonal deviation or an off-diagonal entry exceeds $t/2$ in absolute value. A union bound over $m\leq n$ column indices and at most $n^2$ entries therefore gives
\[
    \mathbb P(\eta_n>t)
    \leq A n^3\exp(-Bn t^2),
\]
which proves \eqref{app:haar:he:projection-tail}.

To bound the second moment, set $t_0=L\sqrt{\log n/n}$, with $BL^2\geq3$. Integrating the tail gives
\[
\begin{aligned}
    \E[\eta_n^2]
    &=\int_0^\infty
        2t\,\mathbb P(\eta_n>t)\,\mathrm dt\\
    &\leq t_0^2
        +2An^3\int_{t_0}^\infty
            t\exp(-Bnt^2)\,\mathrm dt\\
    &=t_0^2+\frac{An^2}{B}\exp(-Bnt_0^2)\\
    &\leq L^2\frac{\log n}{n}+\frac{A}{Bn} \\
    &\leq M_*^2\frac{\log n}{n}.
\end{aligned}
\]
Finally, Cauchy--Schwarz gives $\E[\eta_n]\leq(\E[\eta_n^2])^{1/2}$, proving \eqref{app:haar:he:projection-mean}.
\end{proof}

\subsubsection{Cross-Polynomial Covariance in Operator Norm}

We next compare the conditional second moments of the original and reference columns. The comparison includes different polynomial labels $a,b$, since these cross moments enter the block second-moment matrices in Theorem~\ref{thm:abstract-marked-ge}.

\begin{lemma}[Deterministic second-moment estimates]
\label{app:haar:he:deterministic-covariance}
Fix $c\in(0,1)$ and odd real polynomials $f_0,\ldots,f_k$, independent of $n$. Let $\alpha_a$ and $K_{ab}$ be defined by \eqref{eq:haar-coefficients}.

Let $\Pi\in\R^{n\times n}$ be a deterministic rank-$q$ orthogonal projection satisfying
\[
    \frac qn\geq\frac{1-c}{2},
\]
and set $\Sigma=(n/q)\Pi$. Let $X$ be uniform on the sphere of radius $\sqrt n$ in $\operatorname{ran}(\Pi)$. Define
\[
    \Gamma_{ab}
    =\E[f_a(X)f_b(X)^\top],
    \qquad 0\leq a,b\leq k,
\]
and
\[
    \eta
    =
    \max_i|\Sigma_{ii}-1|
    +\max_{i\ne u}|\Sigma_{iu}|.
\]
Then
\begin{equation}
\label{app:haar:he:deterministic-covariance-bound}
    \max_{0\leq a,b\leq k}\|\Gamma_{ab}\|_2=O(1),
\end{equation}
and
\begin{equation}
\label{app:haar:he:deterministic-covariance-error}
    \max_{0\leq a,b\leq k}
    \|\Gamma_{ab}-\alpha_a\alpha_b\Sigma-K_{ab}I_n\|_2
    =O(q^{-1}+\eta).
\end{equation}
The implicit constants depend only on the fixed polynomials and $c$, and are uniform over $n$, $q$, and all projections satisfying the stated conditions.
\end{lemma}
\begin{proof}
Let $\Pi$ be a deterministic rank-$q$ orthogonal projection, set $\Sigma=(n/q)\Pi$, and let $X$ and $Z$ have the sphere and Gaussian laws in Lemma~\ref{app:haar:he:sphere-moments}. Write
\[
    \Gamma_{ab}=\E[f_a(X)f_b(X)^\top],
    \qquad
    v_i=\Sigma_{ii}.
\]
For all sufficiently large $n$,
\[
    \|\Sigma\|_2=\frac nq\leq\frac{2}{1-c}.
\]
All implicit constants below depend only on $c$ and the fixed polynomials.

\paragraph*{Gaussian moment bounds}
Expand each polynomial in the Hermite basis matched to variance $v$. Since the generalized Hermite polynomials are monic and have the parity of their degree (Proposition~16 of \citet{young2026features}), an odd polynomial has an expansion in odd degrees:
\[
    f_a(x)
    =
    \sum_{\substack{1\leq\ell\leq D\\
                    \ell\ \mathrm{odd}}}
        c_{a,\ell}^{\sqrt v}\He_\ell^{\sqrt v}(x).
\]
Lemma~18 of \citet{young2026features} shows that the map $v\mapsto c_{a,\ell}^{\sqrt v}$ is polynomial. Consequently, this map and its derivative with respect to $v$ are bounded on $[0,2/(1-c)]$.

For each coordinate $i$, write $v_i=\Sigma_{ii}=\operatorname{Var}(Z_i)$. Collect the Hermite coefficients matched to these coordinate variances in the diagonal matrix
\[
    \mathsf C_{a,\ell}
    =
    \operatorname{diag}
    \bigl(c_{a,\ell}^{\sqrt{v_1}},\ldots,
          c_{a,\ell}^{\sqrt{v_n}}\bigr).
\]
Proposition~17 of \citet{young2026features} gives
\begin{equation}\label{app:haar:he:gaussian-derivative-expansion}
    \E[f_a(Z)f_b(Z)^\top]
    =
    \sum_{\substack{1\leq\ell\leq D\\
                    \ell\ \mathrm{odd}}}
        \ell!\,
        \mathsf C_{a,\ell}
        \Sigma^{\circ\ell}
        \mathsf C_{b,\ell},
\end{equation}
where $\Sigma^{\circ\ell}$ denotes the entrywise power. The factor $\ell!$ comes from the unnormalized Hermite polynomials. The identity extends to zero marginal variances by continuity.

Since $\Sigma$ is positive semidefinite, $\max_i\Sigma_{ii}\leq\|\Sigma\|_2$. Moreover, $\Sigma=(n/q)\Pi$, where $\Pi$ is an orthogonal projection, so $\|\Sigma\|_2=n/q\leq2/(1-c)$. Repeated application of Lemma~34 of \citet{young2026features} yields
\begin{equation}\label{app:haar:he:schur-bound}
    \|\Sigma^{\circ\ell}\|_2
    \leq
    \bigl(\max_i\Sigma_{ii}\bigr)^{\ell-1}\|\Sigma\|_2
    \leq
    \left(\frac{2}{1-c}\right)^\ell.
\end{equation}
Each coefficient $c_{a,\ell}^{\sqrt v}$ is bounded uniformly over $v\in[0,2/(1-c)]$. Hence, since $\mathsf C_{a,\ell}$ is diagonal,
\[
    \|\mathsf C_{a,\ell}\|_2
    =
    \max_{1\leq i\leq n}
        |c_{a,\ell}^{\sqrt{v_i}}|
    =O(1).
\]
Using \eqref{app:haar:he:gaussian-derivative-expansion} and \eqref{app:haar:he:schur-bound}, we obtain
\[
\begin{aligned}
    \|\E[f_a(Z)f_b(Z)^\top]\|_2
    &\leq
    \sum_{\substack{1\leq\ell\leq D\\
                    \ell\ \mathrm{odd}}}
        \ell!\,
        \|\mathsf C_{a,\ell}\|_2
        \|\Sigma^{\circ\ell}\|_2
        \|\mathsf C_{b,\ell}\|_2\\
    &=
    O\!\left(
        \sum_{\substack{1\leq\ell\leq D\\
                        \ell\ \mathrm{odd}}}
            \ell!\left(\frac{2}{1-c}\right)^\ell
    \right)
    =O(1).
\end{aligned}
\]
Since $D$ is fixed, the sum on the right is a constant independent of $n$, the projection $\Pi$, and the polynomial labels $a,b$.

\paragraph*{Sphere--Gaussian comparison}
For each pair of odd monomials $x^r,x^s$ of degree at most $D$, the radial identity in Lemma~\ref{app:haar:he:sphere-moments} relates the spherical and Gaussian moment matrices by a scalar factor that depends on the total degree $r+s$ and the dimension $q$. Applying the preceding operator norm bound to these monomials gives
\[
    \left\|
        \bigl[\E[Z_i^rZ_u^s]\bigr]_{i,u=1}^n
    \right\|_2
    =O(1).
\]
By \eqref{app:haar:he:radial-factor} in Lemma~\ref{app:haar:he:sphere-moments},
\[
    \E[X_i^rX_u^s]
    =
    \rho_{(r+s)/2,q}\E[Z_i^rZ_u^s].
\]
Since $\He_r^0(x)=x^r$, the expansion at variance zero gives
\[
    f_a(x)
    =
    \sum_{\substack{1\leq r\leq D\\r\ \mathrm{odd}}}
        c_{a,r}^{0}x^r.
\]
In the double sums below, $r$ and $s$ range over the odd integers between $1$ and $D$. Expanding both polynomials and applying the preceding radial identity entry by entry gives
\[
    \Gamma_{ab}
    =
    \sum_{r,s}
        c_{a,r}^{0}c_{b,s}^{0}
        \rho_{(r+s)/2,q}
        \bigl[\E[Z_i^rZ_u^s]\bigr]_{i,u=1}^n.
\]
For each pair $(r,s)$, the radial factor is independent of the coordinate indices $i,u$, so it multiplies the entire Gaussian moment matrix. The triangle inequality, the preceding operator-norm bound, and $0<\rho_{(r+s)/2,q}\leq1$ therefore yield
\[
\begin{aligned}
    \|\Gamma_{ab}\|_2
    &\leq
    \sum_{r,s}
        |c_{a,r}^{0}c_{b,s}^{0}|
        \rho_{(r+s)/2,q}
        \left\|
            \bigl[\E[Z_i^rZ_u^s]\bigr]_{i,u=1}^n
        \right\|_2\\
    &=
    O\!\left(\sum_{r,s}|c_{a,r}^{0}c_{b,s}^{0}|\right)
    =O(1).
\end{aligned}
\]
The last bound is uniform over $a,b$, because the polynomial family and its coefficients are fixed. Thus $\max_{a,b}\|\Gamma_{ab}\|_2=O(1)$.

For fixed coordinate indices $i,u\in[n]$, substitute the monomial expansions of $f_a$ and $f_b$:
\[
\begin{aligned}
    \E[f_a(Z_i)f_b(Z_u)]
    &=
    \E\left[
        \left(\sum_r c_{a,r}^{0}Z_i^r\right)
        \left(\sum_s c_{b,s}^{0}Z_u^s\right)
    \right]\\
    &=
    \E\left[
        \sum_{r,s}
            c_{a,r}^{0}c_{b,s}^{0}Z_i^rZ_u^s
    \right]\\
    &=
    \sum_{r,s}
        c_{a,r}^{0}c_{b,s}^{0}\E[Z_i^rZ_u^s].
\end{aligned}
\]
The second equality distributes the product over the two finite sums, and the third uses linearity of expectation. Since this identity holds for every entry $(i,u)$,
\[
    \E[f_a(Z)f_b(Z)^\top]
    =
    \sum_{r,s}
        c_{a,r}^{0}c_{b,s}^{0}
        \bigl[\E[Z_i^rZ_u^s]\bigr]_{i,u=1}^n.
\]

Both this matrix and $\Gamma_{ab}$ are therefore linear combinations of the same Gaussian monomial moment matrices. For each pair $(r,s)$, their coefficients differ by $c_{a,r}^{0}c_{b,s}^{0}(\rho_{(r+s)/2,q}-1)$. Subtracting the two finite sums term by term gives
\[
\begin{aligned}
    \Gamma_{ab}-\E[f_a(Z)f_b(Z)^\top]
    &=
    \sum_{r,s}
        c_{a,r}^{0}c_{b,s}^{0}\rho_{(r+s)/2,q}
        \bigl[\E[Z_i^rZ_u^s]\bigr]_{i,u=1}^n\\
    &\quad-
    \sum_{r,s}
        c_{a,r}^{0}c_{b,s}^{0}
        \bigl[\E[Z_i^rZ_u^s]\bigr]_{i,u=1}^n\\
    &=
    \sum_{r,s}
        c_{a,r}^{0}c_{b,s}^{0}
        \bigl(\rho_{(r+s)/2,q}-1\bigr)
        \bigl[\E[Z_i^rZ_u^s]\bigr]_{i,u=1}^n.
\end{aligned}
\]
Since $(r+s)/2\leq D$ and $D$ is fixed, Lemma~\ref{app:haar:he:sphere-moments} gives $|\rho_{(r+s)/2,q}-1|=O(q^{-1})$ uniformly over these pairs. Consequently,
\begin{equation}\label{app:haar:he:sphere-gaussian-covariance}
\begin{aligned}
    \left\|
        \Gamma_{ab}-\E[f_a(Z)f_b(Z)^\top]
    \right\|_2
    &\leq
    \sum_{r,s}
        |c_{a,r}^{0}c_{b,s}^{0}|
        |\rho_{(r+s)/2,q}-1|
        \left\|
            \bigl[\E[Z_i^rZ_u^s]\bigr]_{i,u=1}^n
        \right\|_2\\
    &=
    O\!\left(
        \frac1q\sum_{r,s}|c_{a,r}^{0}c_{b,s}^{0}|
    \right)
    =O(q^{-1}).
\end{aligned}
\end{equation}

\paragraph*{Hermite comparison}
We now compare the Gaussian moment matrix with $\alpha_a\alpha_b\Sigma+K_{ab}I_n$. The linear Hermite component retains the residual projection covariance $\Sigma$. The remaining odd components start at degree three. For these degrees, small off-diagonal entries and bounded squared row sums make the corresponding Hadamard powers close to the identity. Their combined contribution gives the term $K_{ab}I_n$. We quantify these statements below. Define
\[
    \eta
    =
    \max_i|\Sigma_{ii}-1|
    +\max_{i\ne u}|\Sigma_{iu}|.
\]
We first replace the variance-matched Hermite coefficients by their values at variance one. Since $v\mapsto c_{a,\ell}^{\sqrt v}$ has a bounded derivative on $[0,2/(1-c)]$ and both $v_i=\Sigma_{ii}$ and $1$ belong to this interval, the mean value theorem gives
\[
\begin{aligned}
    \|\mathsf C_{a,\ell}-c_{a,\ell}^{1}I_n\|_2
    =
    \max_i
        |c_{a,\ell}^{\sqrt{v_i}}-c_{a,\ell}^{1}| =
    O\!\left(\max_i|\Sigma_{ii}-1|\right)
    =O(\eta).
\end{aligned}
\]
At variance one, write
\[
    f_a(g)
    =
    \sum_{\substack{1\leq\ell\leq D\\
                    \ell\ \mathrm{odd}}}
        c_{a,\ell}^{1}\He_\ell^{1}(g),
    \qquad g\sim\mathcal N(0,1).
\]
Since $\He_1^1(g)=g$, Hermite orthogonality gives
\[
\begin{aligned}
    \alpha_a
    &=\E[g f_a(g)]=c_{a,1}^{1},\\
    \E[f_a(g)f_b(g)]
    &=
    \sum_{\substack{1\leq\ell\leq D\\
                    \ell\ \mathrm{odd}}}
        \ell!\,c_{a,\ell}^{1}c_{b,\ell}^{1}.
\end{aligned}
\]
Subtracting the degree-one contribution yields
\[
    K_{ab}
    =
    \sum_{\substack{3\leq\ell\leq D\\
                    \ell\ \mathrm{odd}}}
        \ell!\,c_{a,\ell}^{1}c_{b,\ell}^{1}.
\]
If $D=1$, this sum and all subsequent sums over $\ell\geq3$ are empty.

The degree-one term in \eqref{app:haar:he:gaussian-derivative-expansion} is
\[
    1!\,\mathsf C_{a,1}\Sigma^{\circ1}\mathsf C_{b,1}
    =
    \mathsf C_{a,1}\Sigma\mathsf C_{b,1}.
\]
Since $c_{a,1}^{1}=\alpha_a$ and $c_{b,1}^{1}=\alpha_b$, we compare this term with $\alpha_a\alpha_b\Sigma$.
\[
\begin{aligned}
    \mathsf C_{a,1}\Sigma\mathsf C_{b,1}
        -\alpha_a\alpha_b\Sigma
    =
    (\mathsf C_{a,1}-\alpha_aI_n)
        \Sigma\mathsf C_{b,1} +
    \alpha_a\Sigma(\mathsf C_{b,1}-\alpha_bI_n).
\end{aligned}
\]
The coefficient bounds above and $\|\Sigma\|_2=O(1)$ imply
\[
\begin{aligned}
    \|\mathsf C_{a,1}\Sigma\mathsf C_{b,1}
        -\alpha_a\alpha_b\Sigma\|_2
    &\leq
    \|\mathsf C_{a,1}-\alpha_aI_n\|_2
        \|\Sigma\|_2\|\mathsf C_{b,1}\|_2+
    |\alpha_a|\|\Sigma\|_2
        \|\mathsf C_{b,1}-\alpha_bI_n\|_2\\
    &=O(\eta).
\end{aligned}
\]

We next treat each odd degree $3\leq\ell\leq D$. For a diagonal entry, factor the difference of powers:
\[
\begin{aligned}
    |\Sigma_{ii}^{\ell}-1|
    =
    |\Sigma_{ii}-1|
        \sum_{t=0}^{\ell-1}\Sigma_{ii}^{t} =O(|\Sigma_{ii}-1|)
    =O(\eta).
\end{aligned}
\]
Here we used $0\leq\Sigma_{ii}\leq2/(1-c)$ and $\ell\leq D$. For the off-diagonal entries, symmetry of $\Sigma$ gives
\[
    \sum_u|\Sigma_{iu}|^2
    =e_i^\top\Sigma^2e_i
    \leq\|\Sigma\|_2^2.
\]
Also, $\max_{v\ne w}|\Sigma_{vw}|\leq\|\Sigma\|_2\leq2/(1-c)$. Consequently,
\[
\begin{aligned}
    \sum_{u\ne i}|\Sigma_{iu}|^\ell
    &\leq
    \left(\max_{v\ne w}|\Sigma_{vw}|\right)^{\ell-2}
        \sum_u|\Sigma_{iu}|^2\\
    &\leq
    \left(\frac{2}{1-c}\right)^{\ell-3}
        \eta\|\Sigma\|_2^2\\
    &=O(\eta).
\end{aligned}
\]
In the second inequality, one factor of $\max_{v\ne w}|\Sigma_{vw}|$ is bounded by $\eta$, and the remaining $\ell-3$ factors are uniformly bounded. Since $\Sigma^{\circ\ell}-I_n$ is symmetric, its operator norm is at most its maximum absolute row sum. Thus
\[
    \|\Sigma^{\circ\ell}-I_n\|_2
    \leq
    \max_i\left(
        |\Sigma_{ii}^{\ell}-1|
        +\sum_{u\ne i}|\Sigma_{iu}|^\ell
    \right)
    =O(\eta).
\]

To compare the full degree-$\ell$ contribution with its scalar limit, use the decomposition
\[
\begin{aligned}
    \mathsf C_{a,\ell}\Sigma^{\circ\ell}\mathsf C_{b,\ell}
        -c_{a,\ell}^{1}c_{b,\ell}^{1}I_n
    &=
    \mathsf C_{a,\ell}
        (\Sigma^{\circ\ell}-I_n)\mathsf C_{b,\ell} +
    (\mathsf C_{a,\ell}-c_{a,\ell}^{1}I_n)
        \mathsf C_{b,\ell} +
    c_{a,\ell}^{1}
        (\mathsf C_{b,\ell}-c_{b,\ell}^{1}I_n).
\end{aligned}
\]
The uniform coefficient bounds therefore give
\[
\begin{aligned}
    \left\|
        \mathsf C_{a,\ell}\Sigma^{\circ\ell}\mathsf C_{b,\ell}
        -c_{a,\ell}^{1}c_{b,\ell}^{1}I_n
    \right\|_2
    &\leq
    \|\mathsf C_{a,\ell}\|_2
        \|\Sigma^{\circ\ell}-I_n\|_2
        \|\mathsf C_{b,\ell}\|_2\\
    &\qquad\qquad+
    \|\mathsf C_{a,\ell}-c_{a,\ell}^{1}I_n\|_2
        \|\mathsf C_{b,\ell}\|_2\\
    &\qquad\qquad+
    |c_{a,\ell}^{1}|
        \|\mathsf C_{b,\ell}-c_{b,\ell}^{1}I_n\|_2\\
    &=O(\eta).
\end{aligned}
\]

Summing the degree-one and higher-degree errors in \eqref{app:haar:he:gaussian-derivative-expansion}, and using the identities for $\alpha_a$ and $K_{ab}$, gives
\[
\begin{aligned}
    \|\E[f_a(Z)f_b(Z)^\top]
        -\alpha_a\alpha_b\Sigma-K_{ab}I_n\|_2
    &\leq
    \|\mathsf C_{a,1}\Sigma\mathsf C_{b,1}
        -\alpha_a\alpha_b\Sigma\|_2\\
    &\qquad\qquad+
    \sum_{\substack{3\leq\ell\leq D\\
                    \ell\ \mathrm{odd}}}
        \ell!\,
        \left\|
            \mathsf C_{a,\ell}\Sigma^{\circ\ell}\mathsf C_{b,\ell}
            -c_{a,\ell}^{1}c_{b,\ell}^{1}I_n
        \right\|_2\\
    &=O(\eta).
\end{aligned}
\]
The number of terms and the factors $\ell!$ are bounded because $D$ is fixed. Combining this estimate with \eqref{app:haar:he:sphere-gaussian-covariance} yields
\begin{equation*}
\begin{aligned}
    \|\Gamma_{ab}-\alpha_a\alpha_b\Sigma-K_{ab}I_n\|_2
    &\leq
    \|\Gamma_{ab}-\E[f_a(Z)f_b(Z)^\top]\|_2 +
    \|\E[f_a(Z)f_b(Z)^\top]\\
    &\qquad\qquad\qquad-\alpha_a\alpha_b\Sigma-K_{ab}I_n\|_2\\
    &=O(q^{-1}+\eta).
\end{aligned}
\end{equation*}
\end{proof}

\begin{lemma}[Conditional second-moment matching]
\label{app:haar:he:covariance}
All implicit constants in this lemma and its proof are deterministic, depend only on the fixed polynomials and $c$, and are uniform over the admissible projections and indices. For all sufficiently large $n$,
\begin{equation}\label{app:haar:he:uniform-cross-covariance}
    \max_{j\in[m]}\max_{0\leq a,b\leq k}
    \left\|
        \E\!\left[
            f_a(V_{:,j})f_b(V_{:,j})^\top
            \,\middle|\,\mathcal F_j
        \right]
    \right\|_2
    =O(1)
    \qquad\text{almost surely},
\end{equation}
and
\begin{equation}\label{app:haar:he:conditional-covariance-error}
    \left(
        \E\!\left[
            \max_{j\in[m]}\max_{0\leq a,b\leq k}
            \left\|
                \E\!\left[
                    f_a(V_{:,j})f_b(V_{:,j})^\top
                    \,\middle|\,\mathcal F_j
                \right]
                -\alpha_a\alpha_b\Sigma_j-K_{ab}I_n
            \right\|_2^2
        \right]
    \right)^{1/2}
    =O\!\left(\sqrt{\frac{\log n}{n}}\right).
\end{equation}
Here $\alpha_a\alpha_b\Sigma_j+K_{ab}I_n$ is the conditional cross moment, given $\mathcal F_j$, of the reference vectors $\alpha_aV_{:,j}+(G_a)_{:,j}$ and $\alpha_bV_{:,j}+(G_b)_{:,j}$.
\end{lemma}
\begin{proof}
Take $n$ sufficiently large that
\[
    q=n-m+1\geq\max\left\{2,\frac{1-c}{2}\,n\right\}.
\]
For each $j\in[m]$ and $0\leq a,b\leq k$, write
\[
    \Gamma_{ab,j}
    =
    \E\!\left[
        f_a(V_{:,j})f_b(V_{:,j})^\top
        \,\middle|\,\mathcal F_j
    \right].
\]
Fix $j\in[m]$ and condition on $\mathcal F_j$. Recall that $O_{:,-j}$ denotes $O$ with column $j$ removed, and
\[
    \Pi_j=I_n-O_{:,-j}O_{:,-j}^\top.
\]
Each column $O_{:,\ell}$ with $\ell\ne j$ is $\mathcal F_j$-measurable, so conditioning fixes $O_{:,-j}$ and hence $\Pi_j$. Consequently, $\Sigma_j=(n/q)\Pi_j$ is also fixed under this conditioning.

By Lemma~\ref{app:haar:he:conditional-law}, the conditional distribution of $V_{:,j}$ is uniform on the sphere of radius $\sqrt n$ in $\operatorname{ran}(\Pi_j)$. Thus, for each realization of the conditioning field, $\Gamma_{ab,j}$ is the sphere moment matrix in Lemma~\ref{app:haar:he:deterministic-covariance}, with $\Pi$ equal to the realized projection $\Pi_j$. The rank condition in that lemma holds because $q/n\geq(1-c)/2$.

Lemma~\ref{app:haar:he:deterministic-covariance}, specifically \eqref{app:haar:he:deterministic-covariance-bound}, therefore gives
\[
    \max_{0\leq a,b\leq k}\|\Gamma_{ab,j}\|_2
    =O(1)
    \qquad\text{almost surely}.
\]
The implicit constant is uniform over all admissible projections, so it is independent of both $j$ and the realization of $\mathcal F_j$. Since there are finitely many column indices at each $n$, these bounds hold simultaneously outside a null set. Taking their maximum therefore gives
\[
    \max_{j\in[m]}\max_{0\leq a,b\leq k}
        \|\Gamma_{ab,j}\|_2
    =O(1)
    \qquad\text{almost surely},
\]
which proves \eqref{app:haar:he:uniform-cross-covariance}.

For the matching estimate, observe that the deviation quantity in the deterministic lemma, evaluated at $\Sigma=\Sigma_j$, satisfies
\[
    \max_i|(\Sigma_j)_{ii}-1|
    +\max_{i\ne u}|(\Sigma_j)_{iu}|
    \leq\eta_n.
\]
The coefficients $\alpha_a$ and $K_{ab}$ depend only on the fixed polynomials and are unchanged by conditioning. Applying Lemma~\ref{app:haar:he:deterministic-covariance}, specifically \eqref{app:haar:he:deterministic-covariance-error}, and using its uniformity over projections gives
\[
    \max_{j\in[m]}\max_{0\leq a,b\leq k}
    \|\Gamma_{ab,j}-\alpha_a\alpha_b\Sigma_j-K_{ab}I_n\|_2
    =O(q^{-1}+\eta_n)
\]
almost surely, with a deterministic implicit constant. Taking the $L^2$ norm and applying the triangle inequality to $q^{-1}+\eta_n$ yields
\[
\begin{aligned}
    \left(
        \E\!\left[
            \max_{j\in[m]}\max_{0\leq a,b\leq k}
            \|\Gamma_{ab,j}
              -\alpha_a\alpha_b\Sigma_j-K_{ab}I_n\|_2^2
        \right]
    \right)^{1/2}
    &=
    O\!\left(
        q^{-1}+\bigl(\E[\eta_n^2]\bigr)^{1/2}
    \right)\\
    &=
    O\!\left(
        n^{-1}+\sqrt{\frac{\log n}{n}}
    \right)\\
    &=O\!\left(\sqrt{\frac{\log n}{n}}\right).
\end{aligned}
\]
Here $q^{-1}=O(n^{-1})$ follows from the rank condition, and the bound on $\E[\eta_n^2]$ follows from Lemma~\ref{app:haar:he:projection-event}, specifically \eqref{app:haar:he:projection-mean}. This proves \eqref{app:haar:he:conditional-covariance-error}.
\end{proof}

\subsubsection{Fixed Moments and Conditional Quadratic Forms}

\begin{lemma}[Conditional polynomial moment bounds]
\label{app:haar:he:hypercontractivity}
For every fixed real $t\geq2$, all sufficiently large $n$, every $j\in[m]$, and all $\mathcal F_j$-measurable vectors $u_0,\ldots,u_k\in\mathbb R^n$, the following bounds hold almost surely:
\begin{equation}\label{app:haar:he:directional-moments}
    \left(
        \E\left[
            \left|\sum_{a=0}^k
                u_a^\top f_a(V_{:,j})\right|^t
            \,\middle|\,\mathcal F_j
        \right]
    \right)^{1/t}
    =
    O\!\left(
        \left(\sum_{a=0}^k\|u_a\|_2^2\right)^{1/2}
    \right)
\end{equation}
and
\[
    \left(
        \E\left[
            \left|\sum_{a=0}^k
                u_a^\top(\alpha_aV_{:,j}+(G_a)_{:,j})\right|^t
            \,\middle|\,\mathcal F_j
        \right]
    \right)^{1/t}
    =
    O\!\left(
        \left(\sum_{a=0}^k\|u_a\|_2^2\right)^{1/2}
    \right).
\]
Moreover, for every $0\leq a\leq k$,
\[
\begin{aligned}
    \left(
        \E\left[
            \|f_a(V_{:,j})\|_2^t
            \,\middle|\,\mathcal F_j
        \right]
    \right)^{1/t}
    &=O(\sqrt n),\\
    \left(
        \E\left[
            \|\alpha_aV_{:,j}+(G_a)_{:,j}\|_2^t
            \,\middle|\,\mathcal F_j
        \right]
    \right)^{1/t}
    &=O(\sqrt n).
\end{aligned}
\]
The constants in these bounds are deterministic, depend only on $t$, the fixed polynomials, and $c$, and are uniform over $j$, $a$, and the choices of the vectors $u_a$.
\end{lemma}

\begin{proof}
Fix $j$ and condition on $\mathcal F_j$. Write $X=V_{:,j}$. All expectations and $L^t$ norms below refer to this conditional law. The vectors $u_a$ and the projection $\Pi_j$ are now fixed, and $X$ is uniform on the sphere of radius $\sqrt n$ in $\operatorname{ran}(\Pi_j)$.

Spherical hypercontractivity \citep[Lemma~36]{mei2021learning} gives
\begin{equation}\label{app:haar:he:sphere-hypercontractivity}
    \|p(X)\|_{L^t}
    \leq (t-1)^{D/2}\|p(X)\|_{L^2}
\end{equation}
for every polynomial $p$ of degree at most $D$.

Define
\[
    p(x)
    =
    \sum_{a=0}^k u_a^\top f_a(x)
    =
    \sum_{a=0}^k\sum_{i=1}^n (u_a)_i f_a(x_i).
\]
The coefficients $(u_a)_i$ are fixed under conditioning, and each $f_a$ has degree at most $D$. Thus $p$ is a polynomial of degree at most $D$. Applying \eqref{app:haar:he:sphere-hypercontractivity} gives
\[
    \|p(X)\|_{L^t}
    \leq
    (t-1)^{D/2}\bigl(\E[|p(X)|^2]\bigr)^{1/2}.
\]

We now bound the second moment on the right. By Lemma~\ref{app:haar:he:covariance}, specifically \eqref{app:haar:he:uniform-cross-covariance},
\[
\begin{aligned}
    \E[|p(X)|^2]
    &=
    \sum_{a,b=0}^k
        u_a^\top\E[f_a(X)f_b(X)^\top]u_b\\
    &=
    O\!\left(
        \left(\sum_{a=0}^k\|u_a\|_2\right)^2
    \right)\\
    &=
    O\!\left(
        (k+1)\sum_{a=0}^k\|u_a\|_2^2
    \right).
\end{aligned}
\]
The last bound follows from Cauchy--Schwarz. Since $t$, $D$, and $k$ are fixed, substituting this estimate into the hypercontractivity bound yields
\[
    \|p(X)\|_{L^t}
    =
    O\!\left(
        \left(\sum_{a=0}^k\|u_a\|_2^2\right)^{1/2}
    \right),
\]
which proves \eqref{app:haar:he:directional-moments}.

We next prove the two bounds for $\alpha_aX+(G_a)_{:,j}$. All expectations and norms below are still conditional on $\mathcal F_j$. Write
\[
    \sum_{a=0}^k u_a^\top(\alpha_aX+(G_a)_{:,j})
    =
    \left(\sum_{a=0}^k\alpha_a u_a\right)^\top X
    +\sum_{a=0}^k u_a^\top (G_a)_{:,j}.
\]
We bound these two sums separately.

Since $f_0(x)=x$, we can apply \eqref{app:haar:he:directional-moments} with $\sum_a\alpha_a u_a$ as the vector multiplying $f_0(X)$ and zero vectors multiplying the other polynomials. This gives
\[
    \left\|
        \left(\sum_{a=0}^k\alpha_a u_a\right)^\top X
    \right\|_{L^t}
    =
    O\!\left(\left\|\sum_{a=0}^k\alpha_a u_a\right\|_2\right).
\]
The triangle inequality and Cauchy--Schwarz give
\[
\begin{aligned}
    \left\|\sum_{a=0}^k\alpha_a u_a\right\|_2
    \leq\sum_{a=0}^k|\alpha_a|\|u_a\|_2 \leq
    \left(\sum_{a=0}^k\alpha_a^2\right)^{1/2}
    \left(\sum_{a=0}^k\|u_a\|_2^2\right)^{1/2}.
\end{aligned}
\]
The numbers $\alpha_a$ depend only on the fixed polynomials. Consequently,
\[
    \left\|
        \left(\sum_{a=0}^k\alpha_a u_a\right)^\top X
    \right\|_{L^t}
    =
    O\!\left(
        \left(\sum_{a=0}^k\|u_a\|_2^2\right)^{1/2}
    \right).
\]
For the second sum, write
\[
    Y=\sum_{a=0}^k u_a^\top (G_a)_{:,j}.
\]
For each $a$, the vector $(G_a)_{:,j}$ is independent of $\mathcal F_j$ and has distribution $\mathcal N(0,K_{aa}I_n)$. Since $u_a$ is fixed under conditioning, $u_a^\top (G_a)_{:,j}$ is Gaussian with mean zero and variance $K_{aa}\|u_a\|_2^2$. Thus, for $g\sim\mathcal N(0,1)$,
\[
    \|u_a^\top (G_a)_{:,j}\|_{L^t}
    =
    \bigl(\E|g|^t\bigr)^{1/t}\sqrt{K_{aa}}\,\|u_a\|_2
    =O(\|u_a\|_2).
\]
The constant is uniform over $a$, since $t$ and the polynomials are fixed. The triangle inequality now gives
\[
\begin{aligned}
    \|Y\|_{L^t}
    &\leq
    \sum_{a=0}^k\|u_a^\top (G_a)_{:,j}\|_{L^t}\\
    &=
    O\!\left(\sum_{a=0}^k\|u_a\|_2\right)\\
    &=
    O\!\left(
        \left(\sum_{a=0}^k\|u_a\|_2^2\right)^{1/2}
    \right).
\end{aligned}
\]
The last bound uses $\sum_a\|u_a\|_2\leq\sqrt{k+1} (\sum_a\|u_a\|_2^2)^{1/2}$ and the fact that $k$ is fixed.

Combining the two estimates by the triangle inequality, we obtain
\[
\begin{aligned}
    \left\|
        \sum_{a=0}^k
            u_a^\top(\alpha_aX+(G_a)_{:,j})
    \right\|_{L^t}
    &\leq
    \left\|
        \left(\sum_{a=0}^k\alpha_a u_a\right)^\top X
    \right\|_{L^t}
    +\|Y\|_{L^t}\\
    &=
    O\!\left(
        \left(\sum_{a=0}^k\|u_a\|_2^2\right)^{1/2}
    \right).
\end{aligned}
\]

Taking one coefficient vector to be a coordinate vector and the others to be zero gives $\|f_a(X_i)\|_{L^t}=O(1)$. The triangle inequality therefore yields
\[
    \bigl\|\|f_a(X)\|_2\bigr\|_{L^t}^2
    =
    \left\|\sum_{i=1}^n|f_a(X_i)|^2\right\|_{L^{t/2}}
    \leq
    \sum_{i=1}^n\|f_a(X_i)\|_{L^t}^2
    =O(n).
\]
The same argument applies to $\alpha_aX+(G_a)_{:,j}$.
\end{proof}

\begin{lemma}[Quadratic and cross-form concentration]
\label{app:haar:he:quadratic-forms}\label{app:haar:he:quadratic}
Let $\Pi\in\mathbb R^{n\times n}$ be an orthogonal projection of rank $q$, where
\[
    q\geq2,
    \qquad
    \frac qn\geq\frac{1-c}{2}.
\]
Let $X$ be uniform on the sphere of radius $\sqrt n$ in $\operatorname{ran}(\Pi)$. Let $L_0,\ldots,L_k\in\mathbb R^{N\times n}$ be deterministic matrices satisfying
\[
    N=O(n),
    \qquad
    \max_{0\leq a\leq k}\|L_a\|_2=O(1).
\]
Let $g_0,\ldots,g_k\in\mathbb R^n$ be jointly Gaussian, independent of $X$, with mean zero and $\E[g_ag_b^\top]=K_{ab}I_n$. Define either
\[
    h=\sum_{a=0}^kL_af_a(X)
    \qquad\text{or}\qquad
    h=\sum_{a=0}^kL_a(\alpha_aX+g_a).
\]
For either choice and every deterministic $A\in\mathbb R^{N\times N}$,
\begin{equation}\label{app:haar:he:qf-variance}
    \operatorname{Var}(h^\top Ah)
    =O(\|A\|_{\mathrm F}^2)
    =O(n\|A\|_2^2).
\end{equation}

Let $h^{(1)}$ and $h^{(2)}$ be defined by the same choice above, using the same $X$ and Gaussian vectors but possibly different families of matrices satisfying the stated bounds. For every deterministic matrix $A$ of compatible dimensions,
\begin{equation}\label{app:haar:he:cross-qf}
    \left\|
        \frac{
            (h^{(1)})^\top Ah^{(2)}
            -\E[(h^{(1)})^\top Ah^{(2)}]
        }{n}
    \right\|_{L^2}
    =
    O\!\left(\frac{\|A\|_2}{\sqrt n}\right).
\end{equation}
All implicit constants are deterministic and depend only on the fixed polynomials, $c$, and the stated dimension and operator norm bounds for the matrices $L_a$. The implicit constants are uniform over all such projections $\Pi$ and all testing matrices $A$.
\end{lemma}
\begin{proof}
Replacing $A$ by $(A+A^\top)/2$ preserves the quadratic form and bounds both matrix norms by the corresponding norms of $A$. We therefore assume that $A$ is symmetric when proving \eqref{app:haar:he:qf-variance}. Set $\Sigma=(n/q)\Pi$, so that
\[
    \|\Sigma\|_2=\frac nq\leq\frac{2}{1-c}.
\]

First consider $h=\sum_{a=0}^kL_af_a(X)$. Let $\nabla_{\!S}p(x)$ denote the gradient of $p$ along the sphere. At each point $x$ on the sphere,
\[
    \nabla_{\!S}p(x)
    =
    \left(\Pi-\frac{xx^\top}{n}\right)\nabla p(x),
\]
because $\Pi-xx^\top/n$ is the orthogonal projection onto the directions in $\operatorname{ran}(\Pi)$ that are perpendicular to $x$. The sphere Poincar\'e inequality therefore gives
\[
\begin{aligned}
    \operatorname{Var}(p(X))
    &\leq
    \frac{n}{q-1}
    \E\!\left[\|\nabla_{\!S}p(X)\|_2^2\right]\\
    &=
    \frac{n}{q-1}
    \E\!\left[
        \left\|
            \left(\Pi-\frac{XX^\top}{n}\right)
            \nabla p(X)
        \right\|_2^2
    \right]\\
    &\leq
    \frac{n}{q-1}
    \E\!\left[\|\nabla p(X)\|_2^2\right].
\end{aligned}
\]
The last inequality uses the contraction property of an orthogonal projection in Euclidean norm. Since $q\geq2$,
\[
    \frac{n}{q-1}
    \leq\frac{2n}{q}
    \leq\frac{4}{1-c}.
\]
Thus it suffices to bound the expected squared gradient of $h^\top Ah$. Differentiating gives
\[
    \nabla_X(h^\top Ah)
    =
    2\sum_{a=0}^k
        \operatorname{diag}(f_a'(X))L_a^\top Ah.
\]

We first establish the fourth-moment bounds needed to estimate this gradient. For any deterministic $v\in\mathbb R^N$, the scalar
\[
    v^\top h
    =\sum_{a=0}^k(L_a^\top v)^\top f_a(X)
\]
is a polynomial of degree at most $D$. Spherical hypercontractivity \citep[Lemma~36]{mei2021learning} therefore gives
\[
    \|v^\top h\|_{L^4}
    \leq
    3^{D/2}\left(\E\left[|v^\top h|^2\right]\right)^{1/2}.
\]
By Lemma~\ref{app:haar:he:deterministic-covariance}, specifically \eqref{app:haar:he:deterministic-covariance-bound},
\[
\begin{aligned}
    \E\left[|v^\top h|^2\right]
    &=
    \sum_{a,b=0}^k
        (L_a^\top v)^\top
        \E[f_a(X)f_b(X)^\top]
        (L_b^\top v)\\
    &=
    O\!\left(
        \left(\sum_{a=0}^k\|L_a^\top v\|_2\right)^2
    \right)\\
    &=O(\|v\|_2^2).
\end{aligned}
\]
The last bound uses the bounded operator norms of the matrices $L_a$ and the fact that $k$ is fixed. Consequently,
\[
    \E\left[|v^\top h|^4\right]=O(\|v\|_2^4).
\]
Also, Lemma~\ref{app:haar:he:sphere-moments}, specifically \eqref{app:haar:he:radial-factor}, gives, for every fixed positive integer $s$,
\[
    \E[X_i^{2s}]
    =
    \rho_{s,q}(2s-1)!!\,\Sigma_{ii}^{s}
    =O(1),
\]
uniformly over $i$, since $0<\rho_{s,q}\leq1$ and $\Sigma_{ii}\leq2/(1-c)$. Each $f_a'$ is a fixed polynomial, so
\[
    \E\left[|f_a'(X_i)|^4\right]=O(1).
\]
For each $a$ and $i$, define $u_{a,i}\in\mathbb R^N$ by
\[
    u_{a,i}^\top=e_i^\top L_a^\top A.
\]
Cauchy--Schwarz and the preceding fourth-moment bounds give
\[
\begin{aligned}
    \E\!\left[
        f_a'(X_i)^2(u_{a,i}^\top h)^2
    \right]
    &\leq
    \bigl(\E|f_a'(X_i)|^4\bigr)^{1/2}
    \bigl(\E|u_{a,i}^\top h|^4\bigr)^{1/2}\\
    &=O(\|u_{a,i}\|_2^2).
\end{aligned}
\]
The squared norm of a sum of $k+1$ vectors is at most $k+1$ times the sum of their squared norms. Hence
\[
\begin{aligned}
    \E\|\nabla_X(h^\top Ah)\|_2^2
    &\leq
    4(k+1)\sum_{a=0}^k\sum_{i=1}^n
        \E\!\left[
            f_a'(X_i)^2(u_{a,i}^\top h)^2
        \right]\\
    &=
    O\!\left(
        \sum_{a=0}^k\sum_{i=1}^n\|u_{a,i}\|_2^2
    \right)\\
    &=
    O\!\left(
        \sum_{a=0}^k\|L_a^\top A\|_{\mathrm F}^2
    \right)\\
    &=O(\|A\|_{\mathrm F}^2),
\end{aligned}
\]
where the last step uses $\|L_a^\top A\|_{\mathrm F} \leq\|L_a\|_2\|A\|_{\mathrm F}$. The sphere Poincar\'e inequality now yields
\[
    \operatorname{Var}(h^\top Ah)
    =O(\|A\|_{\mathrm F}^2).
\]

Next consider $h=\sum_{a=0}^kL_a(\alpha_aX+g_a)$. We may represent the jointly Gaussian vectors as
\[
    g_a=\sum_{b=0}^k(K^{1/2})_{ab}w_b,
\]
where $w_0,\ldots,w_k$ are independent standard Gaussian vectors in $\mathbb R^n$, independent of $X$. Define
\[
    B=\sum_{a=0}^k\alpha_aL_a,
    \qquad
    B_b=\sum_{a=0}^k(K^{1/2})_{ab}L_a,
\]
so that
\[
    h=BX+\sum_{b=0}^kB_bw_b.
\]
All these matrices have operator norm $O(1)$ because $\max_{0\leq a\leq k}\|L_a\|_2=O(1)$, while $k$, the coefficients $\alpha_a$, and $K$ are fixed.

Write $F=h^\top Ah$ and $W=(w_0,\ldots,w_k)$. The conditional-variance identity gives
\[
    \operatorname{Var}(F)
    =
    \E[\operatorname{Var}(F\mid W)]
    +
    \operatorname{Var}(\E[F\mid W]).
\]

First, we bound $\E[\operatorname{Var}(F\mid W)]$. Conditional on $W$, the vectors $w_b$ are fixed, and $X$ retains its uniform sphere law because it is independent of $W$. The sphere Poincar\'e inequality gives
\[
    \operatorname{Var}(F\mid W)
    \leq
    \frac{n}{q-1}
    \E\!\left[\|\nabla_XF\|_2^2\mid W\right].
\]
Taking expectations yields
\[
    \E[\operatorname{Var}(F\mid W)]
    \leq
    \frac{n}{q-1}\E[\|\nabla_XF\|_2^2].
\]

Next, we bound $\operatorname{Var}(\E[F\mid W])$. Here the expectation averages over $X$, leaving a function of the independent standard Gaussian vectors $w_0,\ldots,w_k$. The Gaussian Poincar\'e inequality gives
\[
    \operatorname{Var}(\E[F\mid W])
    \leq
    \sum_{b=0}^k
        \E\!\left[
            \|\nabla_{w_b}\E[F\mid W]\|_2^2
        \right].
\]
Since $X$ is independent of $W$ and $F$ is a polynomial, we may differentiate inside the expectation:
\[
    \nabla_{w_b}\E[F\mid W]
    =
    \E[\nabla_{w_b}F\mid W].
\]
Consequently, conditional Jensen's inequality gives
\[
\begin{aligned}
    \operatorname{Var}(\E[F\mid W])
    &\leq
    \sum_{b=0}^k
        \E\!\left[
            \|\E[\nabla_{w_b}F\mid W]\|_2^2
        \right]\\
    &\leq
    \sum_{b=0}^k
        \E\!\left[
            \E[\|\nabla_{w_b}F\|_2^2\mid W]
        \right]\\
    &=
    \sum_{b=0}^k
        \E[\|\nabla_{w_b}F\|_2^2].
\end{aligned}
\]
Combining the bounds for the two terms yields
\[
    \operatorname{Var}(F)
    \leq
    \frac{n}{q-1}\E[\|\nabla_XF\|_2^2]
    +
    \sum_{b=0}^k\E[\|\nabla_{w_b}F\|_2^2].
\]
Since $h=BX+\sum_{b=0}^kB_bw_b$ and $A$ is symmetric,
\[
    \nabla_XF=2B^\top Ah,
    \qquad
    \nabla_{w_b}F=2B_b^\top Ah.
\]
Therefore,
\[
\begin{aligned}
    \operatorname{Var}(h^\top Ah)
    &\leq
    4\frac{n}{q-1}\E[\|B^\top Ah\|_2^2]
    +
    4\sum_{b=0}^k\E[\|B_b^\top Ah\|_2^2]\\
    &\leq
    4\left(
        \frac{n}{q-1}\|B\|_2^2
        +\sum_{b=0}^k\|B_b\|_2^2
    \right)\E[\|Ah\|_2^2]\\
    &=O\!\left(\E[\|Ah\|_2^2]\right).
\end{aligned}
\]
The last bound uses $n/(q-1)=O(1)$, the bounded operator norms of $B$ and the $B_b$, and the fact that $k$ is fixed. The vectors $X,w_0,\ldots,w_k$ are independent and centered, and $\E[XX^\top]=\Sigma$. Thus
\[
    \E[hh^\top]
    =
    B\Sigma B^\top+\sum_{b=0}^kB_bB_b^\top,
\]
whose operator norm is $O(1)$. It follows that
\[
\begin{aligned}
    \E\|Ah\|_2^2
    &=
    \operatorname{Tr}\!\left(
        A\E[hh^\top]A^\top
    \right)\\
    &\leq
    \|\E[hh^\top]\|_2\|A\|_{\mathrm F}^2\\
    &=O(\|A\|_{\mathrm F}^2).
\end{aligned}
\]
This proves the Frobenius-norm bound for the second choice of $h$. For either choice,
\[
    \|A\|_{\mathrm F}^2
    \leq N\|A\|_2^2
    =O(n\|A\|_2^2),
\]
which completes the proof of \eqref{app:haar:he:qf-variance}.

Finally, let $h^{(1)}\in\mathbb R^{N_1}$ and $h^{(2)}\in\mathbb R^{N_2}$ be the two vectors in \eqref{app:haar:he:cross-qf}, and let $A\in\mathbb R^{N_1\times N_2}$. Set
\[
    H=
    \begin{pmatrix}h^{(1)}\\h^{(2)}\end{pmatrix},
    \qquad
    \mathcal A=
    \begin{pmatrix}
        0&A/2\\
        A^\top/2&0
    \end{pmatrix}.
\]
Then
\[
    H^\top\mathcal A H=(h^{(1)})^\top Ah^{(2)}.
\]
For either choice in the statement, $H$ has that same form with each $L_a$ replaced by
\[
    \begin{pmatrix}L_a^{(1)}\\L_a^{(2)}\end{pmatrix}.
\]
These matrices have bounded operator norms, since
\[
    \left\|
        \begin{pmatrix}L_a^{(1)}\\L_a^{(2)}\end{pmatrix}
    \right\|_2^2
    \leq
    \|L_a^{(1)}\|_2^2+\|L_a^{(2)}\|_2^2
    =O(1).
\]
Also, $N_1+N_2=O(n)$ and $\|\mathcal A\|_{\mathrm F}^2=\|A\|_{\mathrm F}^2/2$. Applying \eqref{app:haar:he:qf-variance} to $H$ gives
\[
\begin{aligned}
    \left\|
        \frac{
            (h^{(1)})^\top Ah^{(2)}
            -\E[(h^{(1)})^\top Ah^{(2)}]
        }{n}
    \right\|_{L^2}
    &=
    \frac1n
    \bigl(\operatorname{Var}(H^\top\mathcal A H)\bigr)^{1/2}\\
    &=
    O\!\left(\frac{\|A\|_{\mathrm F}}{n}\right)\\
    &=
    O\!\left(\frac{\|A\|_2}{\sqrt n}\right).
\end{aligned}
\]
The last step uses $\|A\|_{\mathrm F}^2 \leq\min(N_1,N_2)\|A\|_2^2$. This proves \eqref{app:haar:he:cross-qf}.
\end{proof}

\begin{lemma}[Conditional quadratic and cross-form bounds]
\label{app:haar:he:conditional-quadratic-forms}
For all sufficiently large $n$, fix $j\in[m]$. Let $L_0,\ldots,L_k\in\mathbb R^{N\times n}$ be $\mathcal F_j$-measurable matrices, where $N=O(n)$ and $\max_a\|L_a\|_2=O(1)$ almost surely, with deterministic implicit constants. Define either
\[
    h=\sum_{a=0}^kL_af_a(V_{:,j})
    \qquad\text{or}\qquad
    h=\sum_{a=0}^kL_a(\alpha_aV_{:,j}+(G_a)_{:,j}).
\]
For either choice and every $\mathcal F_j$-measurable $A\in\mathbb R^{N\times N}$, almost surely,
\begin{equation}\label{app:haar:he:conditional-qf-variance}
    \operatorname{Var}(h^\top Ah\mid\mathcal F_j)
    =
    O(\|A\|_{\mathrm F}^2)
    =
    O(n\|A\|_2^2).
\end{equation}

Let $h^{(1)}$ and $h^{(2)}$ be formed by the same choice above, using possibly different families of matrices and dimensions satisfying these bounds. For every $\mathcal F_j$-measurable matrix $A$ of compatible dimensions, almost surely,
\begin{equation}\label{app:haar:he:conditional-cross-qf}
    \frac1n
    \left(
        \E\!\left[
            \left|
                (h^{(1)})^\top Ah^{(2)}
                -
                \E[(h^{(1)})^\top Ah^{(2)}
                    \mid\mathcal F_j]
            \right|^2
            \,\middle|\,\mathcal F_j
        \right]
    \right)^{1/2}
    =
    O\!\left(\frac{\|A\|_2}{\sqrt n}\right).
\end{equation}
All implicit constants are deterministic, depend only on the fixed polynomials, $c$, and the stated dimension and operator norm bounds for the matrices $L_a$, and are uniform over $j$ and the realization of $\mathcal F_j$.
\end{lemma}

\begin{proof}
Conditioning on $\mathcal F_j$ fixes the matrices in the statement and the projection
\[
    \Pi_j=I_n-O_{:,-j}O_{:,-j}^\top.
\]
For all sufficiently large $n$, its rank satisfies
\[
    q=n-m+1
    \geq\max\left\{2,\frac{1-c}{2}n\right\}.
\]
By Lemma~\ref{app:haar:he:conditional-law}, conditionally on $\mathcal F_j$, the vector $V_{:,j}$ is uniform on the sphere of radius $\sqrt n$ in $\operatorname{ran}(\Pi_j)$. The vectors $(G_0)_{:,j},\ldots,(G_k)_{:,j}$ are independent of $(V_{:,j},\mathcal F_j)$ and retain their joint Gaussian law, with mean zero and cross moments $K_{ab}I_n$.

Thus Lemma~\ref{app:haar:he:quadratic-forms} applies to this conditional distribution with $X=V_{:,j}$ and $g_a=(G_a)_{:,j}$. Its bounds \eqref{app:haar:he:qf-variance} and \eqref{app:haar:he:cross-qf} give the two assertions. The constants are uniform because that lemma is uniform over all admissible projections and matrices satisfying the stated bounds.
\end{proof}

The preceding conditional bounds apply directly to the deleted resolvents used in Section~\ref{app:haar:jl:resolvents}. Conditioning on $\mathcal F_j$ fixes the retained columns and hence the deleted resolvent. At a ridge parameter $\lambda\geq1$, its operator norm is at most one, so \eqref{app:haar:he:conditional-cross-qf} gives the required conditional $L^2$ fluctuation of order $n^{-1/2}$.

\subsubsection{Global Operator Bounds and Endpoint Concentration}

We next establish two estimates for the full feature matrices. Odd Lipschitz transforms give operator-norm bounds that apply to clipped polynomial transforms. The resulting polynomial moment bounds control the remainder in the resolvent expansion of Section~\ref{app:haar:jl:moments}. Endpoint concentration controls the centered trace fluctuations and combines with the conditional-mean comparison to give an $L^1$ comparison of the random resolvent traces.

Fix positive integers $d,e$ and deterministic matrices $L_{uv,a}\in\mathbb R^{n\times n}$ satisfying
\[
    \sup_n\max_{\substack{1\leq u\leq d,\ 1\leq v\leq e\\
                         0\leq a\leq k}}
    \|L_{uv,a}\|_2<\infty.
\]
We define the $dn\times em$ matrices $\mathcal A$ and $\widetilde{\mathcal A}$ by specifying their $n\times m$ blocks. For $u\in[d]$ and $v\in[e]$, set
\begin{equation}
\label{app:haar:he:amplification}
    \mathcal A_{uv}
    =\sum_{a=0}^kL_{uv,a}A_a,
    \qquad
    \widetilde{\mathcal A}_{uv}
    =\sum_{a=0}^kL_{uv,a}\widetilde A_a.
\end{equation}
The sizes $d,e$ are fixed. Constants below may also depend on these sizes and the common bound on the coefficient matrices.

\begin{lemma}[Concentration for odd Lipschitz functions]
\label{app:haar:he:lipschitz-concentration}
Let $\phi:\mathbb R\to\mathbb R$ be odd and have Lipschitz constant at most $L>0$, and apply $\phi$ entrywise to $V$. There is a constant $b>0$, depending only on $c$, such that, for all sufficiently large $n$, every deterministic pair of unit vectors $u\in\mathbb R^n$, $v\in\mathbb R^m$, and every $x>0$,
\begin{equation}\label{app:haar:he:lipschitz-bilinear}
    \mathbb P\!\left(
        \left|u^\top\frac{\phi(V)}{\sqrt n}v\right|>x
    \right)
    \leq
    2\exp\!\left(-\frac{bnx^2}{L^2}\right).
\end{equation}
Moreover, for every fixed real $t\geq2$,
\begin{equation}\label{app:haar:he:lipschitz-operator}
    \left(
        \E\!\left[
            \left\|\frac{\phi(V)}{\sqrt n}\right\|_2^t
        \right]
    \right)^{1/t}
    =O(L).
\end{equation}
The implicit constant is deterministic, depends only on $t$ and $c$, and is uniform over $n$, $\phi$, and $L$.
\end{lemma}
\begin{proof}
Work with $n$ sufficiently large that
\[
    q=n-m+1
    \geq\max\left\{2,\frac{1-c}{2}n\right\}.
\]
Fix deterministic unit vectors $u\in\mathbb R^n$ and $v\in\mathbb R^m$, and write
\[
    Y_j=\frac{v_j}{\sqrt n}\,u^\top\phi(V_{:,j}),
    \qquad
    u^\top\frac{\phi(V)}{\sqrt n}v
    =\sum_{j=1}^mY_j.
\]
By Lemma~\ref{app:haar:he:conditional-law}, conditionally on $\mathcal F_j$, the vector $V_{:,j}$ is uniform on the sphere of radius $\sqrt n$ in $\operatorname{ran}(\Pi_j)$, which has dimension $q$. The function defining $Y_j$ satisfies
\[
\begin{aligned}
    \left|
        \frac{v_j}{\sqrt n}
        u^\top\bigl(\phi(x)-\phi(y)\bigr)
    \right|
    &\leq
    \frac{|v_j|}{\sqrt n}
    \|\phi(x)-\phi(y)\|_2\\
    &\leq
    \frac{|v_j|L}{\sqrt n}\|x-y\|_2.
\end{aligned}
\]
It is also odd, so symmetry of the conditional sphere law gives
\[
    \E[Y_j\mid\mathcal F_j]=0.
\]
After rescaling this sphere to radius $\sqrt q$, we obtain a Lipschitz constant of at most $|v_j|L/\sqrt q$. Concentration of Lipschitz functions on the sphere \citep[Theorem~5.1.4]{vershynin2018high} gives, for $v_j\ne0$ and every $x>0$,
\[
    \mathbb P\!\left(
        |Y_j|>x\mid\mathcal F_j
    \right)
    \leq
    2\exp\left(
        -\frac{b_0qx^2}{v_j^2L^2}
    \right),
\]
where $b_0>0$ is an absolute constant.

Thus, conditionally on $\mathcal F_j$, the variable $Y_j$ is sub-Gaussian. Since $\E[Y_j\mid\mathcal F_j]=0$, the exponential moment bound for mean-zero sub-Gaussian variables \citep[Proposition~2.5.2]{vershynin2018high} gives
\[
    \E[e^{\lambda Y_j}\mid\mathcal F_j]
    \leq
    \exp\left(
        \frac{B\lambda^2v_j^2L^2}{q}
    \right),
    \qquad \lambda\in\mathbb R,
\]
for an absolute constant $B>0$. If $v_j=0$, then $Y_j=0$, so the same exponential moment bound holds directly.

Conditional symmetry centers each column contribution, and the exponential-moment bound has a deterministic right-hand side. We can therefore apply it successively while conditioning on the other columns. For each $r\in[m]$, the variables $Y_1,\ldots,Y_{r-1}$ are $\mathcal F_r$-measurable because this field fixes all columns except column $r$. Hence
\[
\begin{aligned}
    \E\!\left[
        \exp\left(\lambda\sum_{j=1}^rY_j\right)
    \right]
    &=
    \E\!\left[
        \exp\left(\lambda\sum_{j=1}^{r-1}Y_j\right)
        \E[e^{\lambda Y_r}\mid\mathcal F_r]
    \right]\\
    &\leq
    \exp\left(\frac{B\lambda^2v_r^2L^2}{q}\right)
    \E\!\left[
        \exp\left(\lambda\sum_{j=1}^{r-1}Y_j\right)
    \right].
\end{aligned}
\]
Applying this inequality successively for $r=m,m-1,\ldots,1$, and using $\sum_jv_j^2=1$, gives
\[
    \E\!\left[
        \exp\left(\lambda\sum_{j=1}^mY_j\right)
    \right]
    \leq
    \exp\left(
        \frac{B\lambda^2L^2}{q}
        \sum_{j=1}^mv_j^2
    \right)
    =
    \exp\left(\frac{B\lambda^2L^2}{q}\right).
\]
For $\lambda>0$, Markov's inequality therefore gives
\[
\begin{aligned}
    \mathbb P\left(\sum_{j=1}^mY_j>x\right)
    &\leq
    e^{-\lambda x}
    \E\!\left[
        \exp\left(\lambda\sum_{j=1}^mY_j\right)
    \right]\\
    &\leq
    \exp\left(-\lambda x+\frac{B\lambda^2L^2}{q}\right).
\end{aligned}
\]
Choosing $\lambda=qx/(2BL^2)$ and applying the same argument to $-\sum_jY_j$ yields
\[
\begin{aligned}
    \mathbb P\left(
        \left|u^\top\frac{\phi(V)}{\sqrt n}v\right|>x
    \right)
    &\leq
    2\exp\left(-\frac{qx^2}{4BL^2}\right)\\
    &\leq
    2\exp\left(-\frac{bnx^2}{L^2}\right),
\end{aligned}
\]
where $b=(1-c)/(8B)>0$. This proves \eqref{app:haar:he:lipschitz-bilinear}.

To bound the operator norm, choose finite subsets $\mathcal N_n$ and $\mathcal N_m$ of the two unit spheres such that every unit vector is within Euclidean distance $1/4$ of a point in the corresponding set. These sets can be chosen with
\[
    |\mathcal N_n|\leq9^n,
    \qquad
    |\mathcal N_m|\leq9^m.
\]
For every $M\in\mathbb R^{n\times m}$, approximating the two unit vectors in $u^\top Mv$ introduces an error of at most $\|M\|_2/2$. Thus
\[
    \|M\|_2
    \leq
    2\max_{\substack{
        u\in\mathcal N_n\\v\in\mathcal N_m
    }}
    |u^\top Mv|.
\]
First, the preceding operator norm bound gives
\[
    \mathbb P\left(
        \left\|\frac{\phi(V)}{\sqrt n}\right\|_2>2x
    \right)
    \leq
    \mathbb P\left(
        \max_{\substack{
            u\in\mathcal N_n\\v\in\mathcal N_m
        }}
        \left|u^\top\frac{\phi(V)}{\sqrt n}v\right|>x
    \right).
\]
Next, a union bound and \eqref{app:haar:he:lipschitz-bilinear} give
\[
\begin{aligned}
    \mathbb P\left(
        \max_{\substack{
            u\in\mathcal N_n\\v\in\mathcal N_m
        }}
        \left|u^\top\frac{\phi(V)}{\sqrt n}v\right|>x
    \right)
    &\leq
    \sum_{u\in\mathcal N_n}\sum_{v\in\mathcal N_m}
        \mathbb P\left(
            \left|u^\top\frac{\phi(V)}{\sqrt n}v\right|>x
        \right)\\
    &\leq
    2|\mathcal N_n|\,|\mathcal N_m|
    \exp\left(-\frac{bnx^2}{L^2}\right)\\
    &\leq
    2\exp\left(
        (n+m)\log9-\frac{bnx^2}{L^2}
    \right).
\end{aligned}
\]
Choose a fixed $s_0>0$ such that $bs_0^2\geq4\log9$. Since $m\leq n$, for every $s\geq s_0$,
\[
    \mathbb P\left(
        \left\|\frac{\phi(V)}{\sqrt n}\right\|_2
        >2Ls
    \right)
    \leq2e^{-bns^2/2}.
\]
Integrating this tail gives
\[
\begin{aligned}
    \E\!\left[
        \left\|\frac{\phi(V)}{\sqrt n}\right\|_2^t
    \right]
    &\leq
    (2Ls_0)^t
    +
    2t(2L)^t
    \int_{s_0}^\infty
        s^{t-1}e^{-bns^2/2}\,\mathrm ds\\
    &=O(L^t).
\end{aligned}
\]
The integral is bounded by $\int_0^\infty s^{t-1}e^{-bs^2/2}\,\mathrm ds$, which is finite for fixed $t$ and independent of $n$. Taking the $t$th root proves \eqref{app:haar:he:lipschitz-operator}. The implicit constant depends only on $t$ and $c$.
\end{proof}

\begin{lemma}[Operator-norm moments]
\label{app:haar:he:operator-norm}
\label{app:haar:he:norm}
For every fixed real $t\geq2$ and all sufficiently large $n$,
\begin{equation}\label{app:haar:he:operator-moments}
\begin{aligned}
    \bigl\|\|A_a\|_2\bigr\|_{L^t}
    &=O\!\left((\log n)^{(D-1)/2}\right),
    &
    \bigl\|\|\widetilde A_a\|_2\bigr\|_{L^t}
    &=O(1),\\
    \bigl\|\|\mathcal A\|_2\bigr\|_{L^t}
    &=O\!\left((\log n)^{(D-1)/2}\right),
    &
    \bigl\|\|\widetilde{\mathcal A}\|_2\bigr\|_{L^t}
    &=O(1).
\end{aligned}
\end{equation}
The implicit constants are deterministic, depend only on $t$, the fixed polynomials, $c$, and the bounds specified above, and are uniform over $0\leq a\leq k$.
\end{lemma}

\begin{proof}
Let $t$ be fixed. Recall from \eqref{eq:haar-images} and \eqref{eq:haar-reference} that
\[
    A_a=\frac1{\sqrt n}f_a(V),
    \qquad
    \widetilde A_a
    =\frac1{\sqrt n}(\alpha_aV+G_a),
    \qquad 0\leq a\leq k,
\]
where $V=\sqrt n\,O$ and each $f_a$ is applied entrywise. Both $A_a$ and $\widetilde A_a$ are $n\times m$ matrices.

Work with $n$ sufficiently large that Lemma~\ref{app:haar:he:lipschitz-concentration} applies. Taking $\phi(s)=s$, $L=1$, $u=e_i$, and $v=e_j$ in \eqref{app:haar:he:lipschitz-bilinear}, with threshold $x/\sqrt n$, gives
\[
    \mathbb P(|V_{ij}|>x)
    \leq2e^{-bx^2},
    \qquad x>0,
\]
where $b>0$ depends only on $c$. For every fixed real $r\geq1$, integrating this tail bound gives
\[
\begin{aligned}
    \E[|V_{ij}|^r]
    &=
    \int_0^\infty
        r x^{r-1}\mathbb P(|V_{ij}|>x)\,\mathrm dx\\
    &\leq
    2r\int_0^\infty x^{r-1}e^{-bx^2}\,\mathrm dx\\
    &=O(1).
\end{aligned}
\]
The integral is a finite constant determined by $r$ and $b>0$, uniformly in $n,i,j$. Consequently,
\begin{equation}\label{app:haar:he:entry-moments}
    \max_{i\in[n],\,j\in[m]}\|V_{ij}\|_{L^r}
    =
    \max_{i\in[n],\,j\in[m]}
        \left(\E[|V_{ij}|^r]\right)^{1/r}
    =O(1).
\end{equation}
Set $M_n=\max_{i,j}|V_{ij}|$. A union bound over the $nm\leq n^2$ entries gives
\begin{equation}\label{app:haar:he:max-entry}
    \mathbb P(M_n>x)\leq2n^2e^{-bx^2},
    \qquad
    \|M_n\|_{L^t}=O(\sqrt{\log n}).
\end{equation}
To verify the moment bound, set $x_0=\sqrt{3\log n/b}$. For $x\geq x_0$, we have $n^2e^{-bx^2}\leq e^{-bx^2/3}$. Therefore,
\[
\begin{aligned}
    \E[M_n^t]
    &=
    \int_0^\infty
        t x^{t-1}\mathbb P(M_n>x)\,\mathrm dx\\
    &\leq
    x_0^t
    +2tn^2\int_{x_0}^\infty
        x^{t-1}e^{-bx^2}\,\mathrm dx\\
    &\leq
    x_0^t
    +2t\int_0^\infty
        x^{t-1}e^{-bx^2/3}\,\mathrm dx\\
    &=O\!\left((\log n)^{t/2}\right).
\end{aligned}
\]
The last integral is finite and independent of $n$. Taking the $t$th root proves the stated bound on $\|M_n\|_{L^t}$.

Fix $f=f_a$. For $T>0$, define
\[
    f_T(x)
    =
    f\bigl(\max(-T,\min(x,T))\bigr).
\]
This function agrees with $f$ on $[-T,T]$, is odd, and has Lipschitz constant at most
\[
    L_T
    =
    1+\sup_{|x|\leq T}|f'(x)|
    =
    O\!\left((1+T)^{D-1}\right).
\]
Applying Lemma~\ref{app:haar:he:lipschitz-concentration}, specifically \eqref{app:haar:he:lipschitz-operator}, with $\phi=f_T$ and $L=L_T$ gives
\begin{equation}\label{app:haar:he:clipped-operator}
    \left\|
        \left\|\frac{f_T(V)}{\sqrt n}\right\|_2
    \right\|_{L^t}
    =O(L_T),
\end{equation}
with an implicit constant independent of $T$.

We next bound the difference between the original and truncated matrices. Set
\[
    R_T=\frac{f(V)-f_T(V)}{\sqrt n}.
\]
By definition, $f_T(x)=f(x)$ whenever $|x|\leq T$, so the difference vanishes on this interval. When $|x|>T$, the value $f_T(x)$ is either $f(T)$ or $f(-T)$. Since $f$ has degree at most $D$ and $T<|x|$, polynomial growth gives
\[
    |f(x)|+|f_T(x)|=O(1+|x|^D).
\]
Consequently,
\[
    |f(x)-f_T(x)|
    =
    \begin{cases}
        0, & |x|\leq T,\\
        O(1+|x|^D), & |x|>T,
    \end{cases}
\]
with an implicit constant independent of $x$ and $T$. On the event $\{M_n\leq T\}$, every entry of $V$ lies in $[-T,T]$, where $f_T=f$. Thus $R_T=0$ on this event.

To bound the moments of the entrywise differences, use the polynomial bound above:
\[
\begin{aligned}
    \|f(V_{ij})-f_T(V_{ij})\|_{L^{2t}}
    &=
    O\!\left(
        1+\bigl\||V_{ij}|^D\bigr\|_{L^{2t}}
    \right)\\
    &=
    O\!\left(
        1+\|V_{ij}\|_{L^{2tD}}^D
    \right)\\
    &=O(1).
\end{aligned}
\]
The last bound uses \eqref{app:haar:he:entry-moments} with $r=2tD$, which is fixed. The implicit constant is uniform over $i,j,T$. The triangle inequality yields
\[
\begin{aligned}
    \bigl\|\|R_T\|_{\mathrm F}\bigr\|_{L^{2t}}^2
    &=
    \left\|
        \frac1n\sum_{i=1}^n\sum_{j=1}^m
        |f(V_{ij})-f_T(V_{ij})|^2
    \right\|_{L^t}\\
    &\leq
    \frac1n\sum_{i=1}^n\sum_{j=1}^m
        \|f(V_{ij})-f_T(V_{ij})\|_{L^{2t}}^2\\
    &=O(n).
\end{aligned}
\]

Take $T=\kappa_t\sqrt{\log n}$, where $b\kappa_t^2\geq t+2$. On the event $\{M_n\leq T\}$, the matrices $f(V)$ and $f_T(V)$ agree, so $R_T=0$. Using $\|R_T\|_2\leq\|R_T\|_{\mathrm F}$ and H\"older's inequality with exponents $2,2$, we obtain
\[
\begin{aligned}
    \E[\|R_T\|_2^t]
    &=
    \E\!\left[
        \|R_T\|_2^t\boldsymbol1_{\{M_n>T\}}
    \right]\\
    &\leq
    \E\!\left[
        \|R_T\|_{\mathrm F}^t
        \boldsymbol1_{\{M_n>T\}}
    \right]\\
    &\leq
    \left(\E[\|R_T\|_{\mathrm F}^{2t}]\right)^{1/2}
    \left(\E[\boldsymbol1_{\{M_n>T\}}^2]\right)^{1/2}\\
    &=
    \left(\E[\|R_T\|_{\mathrm F}^{2t}]\right)^{1/2}
    \mathbb P(M_n>T)^{1/2}.
\end{aligned}
\]
Moreover, \eqref{app:haar:he:max-entry} and the choice of $T$ give
\[
    \mathbb P(M_n>T)
    \leq
    2n^2e^{-bT^2}
    =
    2n^2e^{-b\kappa_t^2\log n}
    =
    2n^{2-b\kappa_t^2}.
\]
Taking the $t$th root of the preceding moment estimate, and using $\bigl\|\|R_T\|_{\mathrm F}\bigr\|_{L^{2t}} =O(\sqrt n)$, yields
\[
\begin{aligned}
    \bigl\|\|R_T\|_2\bigr\|_{L^t}
    &\leq
    \bigl\|\|R_T\|_{\mathrm F}\bigr\|_{L^{2t}}
    \mathbb P(M_n>T)^{1/(2t)}\\
    &=
    O\!\left(
        \sqrt n\,
        \left(2n^{2-b\kappa_t^2}\right)^{1/(2t)}
    \right)\\
    &=
    O\!\left(
        n^{1/2+(2-b\kappa_t^2)/(2t)}
    \right)\\
    &=O(1).
\end{aligned}
\]
The last bound follows because $b\kappa_t^2\geq t+2$, so the exponent of $n$ is nonpositive. Combining this with \eqref{app:haar:he:clipped-operator} gives
\[
\begin{aligned}
    \bigl\|\|A_a\|_2\bigr\|_{L^t}
    &\leq
    \left\|
        \left\|\frac{f_T(V)}{\sqrt n}\right\|_2
    \right\|_{L^t}
    +
    \bigl\|\|R_T\|_2\bigr\|_{L^t}\\
    &=O\!\left((1+T)^{D-1}+1\right)\\
    &=O\!\left((\log n)^{(D-1)/2}\right).
\end{aligned}
\]

For the reference matrix, $\|O\|_2=1$, so
\[
    \|\widetilde A_a\|_2
    \leq
    |\alpha_a|+\frac{\|G_a\|_2}{\sqrt n}.
\]
Since $G_a$ has independent $\mathcal N(0,K_{aa})$ entries, we can rescale the Gaussian operator norm bound \citep[Corollary~7.3.3]{vershynin2018high} and integrate the resulting tail bound to obtain
\[
    \bigl\|\|G_a\|_2\bigr\|_{L^t}
    =
    O\!\left(
        \sqrt{K_{aa}}(\sqrt n+\sqrt m)
    \right).
\]
Since $m\leq n$ and $K_{aa}$ is fixed,
\[
    \left\|
        \frac{\|G_a\|_2}{\sqrt n}
    \right\|_{L^t}
    =
    O\!\left(
        \sqrt{K_{aa}}\left(1+\sqrt{\frac mn}\right)
    \right)
    =O(1).
\]
Thus
\[
    \bigl\|\|\widetilde A_a\|_2\bigr\|_{L^t}
    \leq
    |\alpha_a|
    +
    \left\|
        \frac{\|G_a\|_2}{\sqrt n}
    \right\|_{L^t}
    =O(1).
\]

Finally, the operator norm of a block matrix is at most the sum of the operator norms of its blocks. The triangle inequality in $L^t$ therefore gives
\[
\begin{aligned}
    \bigl\|\|\mathcal A\|_2\bigr\|_{L^t}
    &\leq
    \sum_{u=1}^d\sum_{v=1}^e\sum_{a=0}^k
        \|L_{uv,a}\|_2
        \bigl\|\|A_a\|_2\bigr\|_{L^t}\\
    &=O\!\left((\log n)^{(D-1)/2}\right),
\end{aligned}
\]
and
\[
\begin{aligned}
    \bigl\|\|\widetilde{\mathcal A}\|_2\bigr\|_{L^t}
    &\leq
    \sum_{u=1}^d\sum_{v=1}^e\sum_{a=0}^k
        \|L_{uv,a}\|_2
        \bigl\|\|\widetilde A_a\|_2\bigr\|_{L^t}\\
    &=O(1).
\end{aligned}
\]
These sums contain a fixed number of terms, and all the matrices $L_{uv,a}$ have uniformly bounded operator norms.
\end{proof}

\begin{lemma}[Endpoint resolvent fluctuations]
\label{app:haar:he:endpoint}
For every deterministic $\lambda\geq1$, define
\[
    \Phi_\lambda(\mathcal A)
    =
    \frac1{dn}\operatorname{Tr}
    \bigl(\mathcal A\mathcal A^\top+\lambda I_{dn}\bigr)^{-1}.
\]
For all sufficiently large $n$,
\begin{equation}\label{app:haar:he:endpoint-variance}
    \operatorname{Var}\bigl(\Phi_\lambda(\mathcal A)\bigr)
    \leq\frac{C(\log n)^{D-1}}{n^2},
    \qquad
    \operatorname{Var}\bigl(
        \Phi_\lambda(\widetilde{\mathcal A})
    \bigr)
    \leq\frac C{n^2}.
\end{equation}
The constant $C$ depends only on the fixed polynomials, $c$, the block sizes $d,e$, and the common operator-norm bound on the matrices $L_{uv,a}$, and is independent of $n$ and $\lambda\geq1$.
\end{lemma}

\begin{proof}
Write $N=dn$ and $R=(\mathcal A\mathcal A^\top+\lambda I_N)^{-1}$. Differentiation gives
\[
    \nabla_{\mathcal A}\Phi_\lambda
    =-\frac2N R^2\mathcal A.
\]
Since $\lambda\geq1$, \( \|R\|_2 \leq 1 \). Let $\mu_1,\ldots,\mu_N\geq0$ be the eigenvalues of $\mathcal A\mathcal A^\top$. Since $R$ is symmetric, the definition of the Frobenius norm and cyclicity of the trace give
\[
\begin{aligned}
    \|R\mathcal A\|_{\mathrm F}^2
    &=
    \operatorname{Tr}(\mathcal A^\top R^2\mathcal A)\\
    &=
    \operatorname{Tr}\left[
        \mathcal A\mathcal A^\top
        (\mathcal A\mathcal A^\top+\lambda I_N)^{-2}
    \right]\\
    &=
    \sum_{i=1}^N\frac{\mu_i}{(\mu_i+\lambda)^2}.
\end{aligned}
\]
For every $\mu\geq0$ and $\lambda>0$,
\[
    (\mu+\lambda)^2-4\lambda\mu
    =(\mu-\lambda)^2\geq0,
\]
so
\[
    \frac{\mu}{(\mu+\lambda)^2}
    \leq\frac1{4\lambda}.
\]
Applying this bound to each of the $N$ summands yields
\[
    \|R\mathcal A\|_{\mathrm F}^2
    \leq\frac N{4\lambda}.
\]
Consequently, $\|\nabla_{\mathcal A}\Phi_\lambda\|_{\mathrm F}^2 \leq C/N$.

Recall that each block of $\mathcal A$ is
\[
    \mathcal A_{uv}
    =
    \frac1{\sqrt n}\sum_{a=0}^k L_{uv,a}f_a(V),
    \qquad 1\leq u\leq d,\quad 1\leq v\leq e.
\]
The gradient $\nabla_{\mathcal A}\Phi_\lambda$ has the same dimensions as $\mathcal A$. Write $Z_{uv}$ for its $n\times m$ block in position $(u,v)$, so
\[
    (Z_{uv})_{ij}
    =
    \frac{\partial\Phi_\lambda}
         {\partial(\mathcal A_{uv})_{ij}},
    \qquad
    \sum_{u=1}^d\sum_{v=1}^e\|Z_{uv}\|_{\mathrm F}^2
    =
    \|\nabla_{\mathcal A}\Phi_\lambda\|_{\mathrm F}^2.
\]

To differentiate with respect to $V_{ij}$, observe that changing this entry affects only column $j$ of each block. For $r\in[n]$,
\[
    \frac{\partial(\mathcal A_{uv})_{rj}}
         {\partial V_{ij}}
    =
    \frac1{\sqrt n}\sum_{a=0}^k
        (L_{uv,a})_{ri}f_a'(V_{ij}).
\]
The scalar chain rule therefore gives
\[
\begin{aligned}
    \frac{\partial\Phi_\lambda}{\partial V_{ij}}
    &=
    \sum_{u=1}^d\sum_{v=1}^e\sum_{r=1}^n
        (Z_{uv})_{rj}
        \frac{\partial(\mathcal A_{uv})_{rj}}
             {\partial V_{ij}}\\
    &=
    \frac1{\sqrt n}
    \sum_{u=1}^d\sum_{v=1}^e\sum_{a=0}^k
        f_a'(V_{ij})
        (L_{uv,a}^\top Z_{uv})_{ij}.
\end{aligned}
\]
Collecting these derivatives into a matrix yields
\[
    \nabla_V\Phi_\lambda
    =
    \frac1{\sqrt n}
    \sum_{u=1}^d\sum_{v=1}^e\sum_{a=0}^k
        f_a'(V)\circ(L_{uv,a}^\top Z_{uv}),
\]
where $\circ$ denotes entrywise multiplication.

Set
\[
    L_n=\max_{0\leq a\leq k}
        \max_{i\in[n],\,j\in[m]}|f_a'(V_{ij})|.
\]
The sum defining the gradient contains $de(k+1)$ terms. By Cauchy--Schwarz and the definition of $L_n$,
\[
\begin{aligned}
    \|\nabla_V\Phi_\lambda\|_{\mathrm F}^2
    &\leq
    \frac{de(k+1)}{n}
    \sum_{u,v,a}
        \|f_a'(V)\circ(L_{uv,a}^\top Z_{uv})\|_{\mathrm F}^2\\
    &\leq
    \frac{de(k+1)L_n^2}{n}
    \sum_{u,v,a}\|L_{uv,a}^\top Z_{uv}\|_{\mathrm F}^2\\
    &\leq
    \frac{de(k+1)L_n^2}{n}
    \sum_{u,v,a}
        \|L_{uv,a}\|_2^2\|Z_{uv}\|_{\mathrm F}^2\\
    &\leq
    \frac{CL_n^2}{n}
    \sum_{u,v}\|Z_{uv}\|_{\mathrm F}^2\\
    &=
    \frac{CL_n^2}{n}
    \|\nabla_{\mathcal A}\Phi_\lambda\|_{\mathrm F}^2\\
    &\leq
    \frac{CL_n^2}{nN}
    \leq \frac{CL_n^2}{n^2}.
\end{aligned}
\]
Here we used the uniform bounds on $\|L_{uv,a}\|_2$, the preceding gradient estimate, and $N=dn$.

Finally, each $f_a'$ has degree at most $D-1$. Thus, with $M_n=\max_{i,j}|V_{ij}|$,
\[
    L_n\leq C(1+M_n)^{D-1}.
\]
If $D=1$, this gives $\E[L_n^2]=O(1)$ directly. Otherwise, applying \eqref{app:haar:he:max-entry} from the proof of Lemma~\ref{app:haar:he:operator-norm} with exponent $2(D-1)$ gives
\[
\begin{aligned}
    \E[L_n^2]
    &\leq C\,\E[(1+M_n)^{2(D-1)}]\\
    &\leq C\bigl(1+\E[M_n^{2(D-1)}]\bigr)\\
    &=O\bigl((\log n)^{D-1}\bigr).
\end{aligned}
\]

Since $m<n$ for all sufficiently large $n$, we may realize $O=\mathcal O_{:,[m]}$, where $\mathcal O$ is Haar distributed on $SO(n)$ and independent of the Gaussian matrices $G_0,\ldots,G_k$. The action of $SO(n)$ on the real Stiefel manifold is transitive when $m<n$, so these first $m$ columns have the required Haar--Stiefel law. Thus $V=\sqrt n\,\mathcal O_{:,[m]}$ in this realization.

Haar measure on $SO(n)$, equipped with the Hilbert--Schmidt metric, satisfies a logarithmic Sobolev inequality with constant $4/(n-2)$ \citep[Theorem~5.16]{meckes2019random}. The corresponding Poincar\'e inequality holds with the same constant \citep[Proposition~5.1.3]{bakry2014analysis}, which is $O(n^{-1})$. Because $V=\sqrt n\,\mathcal O_{:,[m]}$, differentiation with respect to $\mathcal O$ multiplies the squared ambient gradient by $n$, and projection onto the tangent space can only decrease it. Thus
\[
    \operatorname{Var}\bigl(\Phi_\lambda(\mathcal A)\bigr)
    \leq C\E[\|\nabla_V\Phi_\lambda\|_{\mathrm F}^2]
    \leq\frac{C(\log n)^{D-1}}{n^2}.
\]

We next bound the variance of $\Phi_\lambda(\widetilde{\mathcal A})$. Write
\[
    G_a=\sum_{b=0}^k(K^{1/2})_{ab}W_b,
\]
where $W_0,\ldots,W_k$ are $n\times m$ matrices whose entries are all independent standard Gaussian variables. We draw these matrices independently of $\mathcal O$. This gives the prescribed joint Gaussian law because $K^{1/2}(K^{1/2})^\top=K$.

Set $F=\Phi_\lambda(\widetilde{\mathcal A})$, and let $Z_{uv}$ denote the blocks of $\nabla_{\widetilde{\mathcal A}}\Phi_\lambda$. Since
\[
    \widetilde{\mathcal A}_{uv}
    =
    \frac1{\sqrt n}\sum_{a=0}^k
        L_{uv,a}
        \left(\alpha_aV+
            \sum_{b=0}^k(K^{1/2})_{ab}W_b\right),
\]
the chain rule gives
\[
    \nabla_VF
    =
    \frac1{\sqrt n}\sum_{u,v,a}
        \alpha_aL_{uv,a}^\top Z_{uv},
    \qquad
    \nabla_{W_b}F
    =
    \frac1{\sqrt n}\sum_{u,v,a}
        (K^{1/2})_{ab}L_{uv,a}^\top Z_{uv}.
\]
The numbers of terms are fixed, the coefficients $\alpha_a$ and $(K^{1/2})_{ab}$ are fixed, and the operator norms of the $L_{uv,a}$ are uniformly bounded. Thus, using the gradient bound already proved,
\[
\begin{aligned}
    \|\nabla_VF\|_{\mathrm F}^2
    +\sum_{b=0}^k\|\nabla_{W_b}F\|_{\mathrm F}^2
    &\leq
    \frac Cn\sum_{u,v}\|Z_{uv}\|_{\mathrm F}^2\\
    &\leq\frac C{nN}
    \leq\frac C{n^2}.
\end{aligned}
\]

Finally, write $W=(W_0,\ldots,W_k)$. The conditional-variance identity gives
\[
    \operatorname{Var}(F)
    =
    \E[\operatorname{Var}(F\mid W)]
    +\operatorname{Var}(\E[F\mid W]).
\]
Conditional on $W$, the matrices $W_0,\ldots,W_k$ are fixed, so $F$ is a function of $V$ alone. Since $W$ is independent of $\mathcal O$, the conditional law of $\mathcal O$ is still Haar on $SO(n)$. The Poincar\'e bound established above therefore gives
\[
    \operatorname{Var}(F\mid W)
    \leq
    \frac{4n}{n-2}
    \E\!\left[
        \|\nabla_VF\|_{\mathrm F}^2
        \,\middle|\,W
    \right].
\]
Taking expectations and using the tower property bounds the first term in the conditional-variance identity:
\[
\begin{aligned}
    \E[\operatorname{Var}(F\mid W)]
    &\leq
    \frac{4n}{n-2}
    \E\!\left[
        \E\!\left[
            \|\nabla_VF\|_{\mathrm F}^2
            \,\middle|\,W
        \right]
    \right]\\
    &=
    \frac{4n}{n-2}
    \E[\|\nabla_VF\|_{\mathrm F}^2].
\end{aligned}
\] 
For the second term, $\E[F\mid W]$ is a function of the independent standard Gaussian entries of $W_0,\ldots,W_k$. The Gaussian Poincar\'e inequality therefore gives
\[
    \operatorname{Var}(\E[F\mid W])
    \leq
    \sum_{b=0}^k
        \E\!\left[
            \|\nabla_{W_b}\E[F\mid W]\|_{\mathrm F}^2
        \right].
\]
Independence of $V$ and $W$ makes the conditional law of $V$ equal to its marginal law. Differentiating under this expectation gives
\[
    \nabla_{W_b}\E[F\mid W]
    =
    \E[\nabla_{W_b}F\mid W].
\]
The squared Frobenius norm is convex, so conditional Jensen's inequality and the tower property yield
\[
\begin{aligned}
    \operatorname{Var}(\E[F\mid W])
    &\leq
    \sum_{b=0}^k
        \E\!\left[
            \|\E[\nabla_{W_b}F\mid W]\|_{\mathrm F}^2
        \right]\\
    &\leq
    \sum_{b=0}^k
        \E\!\left[
            \E\!\left[
                \|\nabla_{W_b}F\|_{\mathrm F}^2
                \,\middle|\,W
            \right]
        \right]\\
    &=
    \sum_{b=0}^k
        \E[\|\nabla_{W_b}F\|_{\mathrm F}^2].
\end{aligned}
\]
Combining this with the bound on $\E[\operatorname{Var}(F\mid W)]$ gives
\[
\begin{aligned}
    \operatorname{Var}(F)
    &\leq
    \frac{4n}{n-2}\E[\|\nabla_VF\|_{\mathrm F}^2]
    +\sum_{b=0}^k\E[\|\nabla_{W_b}F\|_{\mathrm F}^2]\\
    &\leq\frac C{n^2},
\end{aligned}
\]
where the last inequality uses the gradient bounds above and $4n/(n-2)=O(1)$.

All bounds are uniform over $\lambda\geq1$.
\end{proof}

\subsection[Proof of Theorem~\ref*{thm:haar-joint}]{Proof of Theorem~\ref{thm:haar-joint}}
\label{app:haar:jl:section}

To compare the ordered products in Theorem~\ref{thm:haar-joint}, we first allow each block of $\mathcal A$ to be a deterministic linear combination of the feature matrices. Lemma~\ref{lem:haar-block-resolvents} applies the trace comparison underlying Theorem~\ref{thm:abstract-marked-ge} to their Gram resolvents, uniformly for $\lambda\geq1$. Lemma~\ref{lem:haar-gram-moments} uses this uniformity to recover each fixed moment of $\mathcal A\mathcal A^\top$. Lemma~\ref{lem:haar-ordered-traces} then shows how to choose the blocks so that one coefficient of this moment gives the desired trace in the prescribed order.

\subsubsection{Comparison of Block Resolvents}
\label{app:haar:jl:amplification}
\label{app:haar:jl:resolvents}

Throughout the first two lemmas, assume \eqref{eq:haar-aspect}--\eqref{eq:haar-reference}. Let $\mathcal A,\widetilde{\mathcal A}$ be the $dn\times em$ matrices in \eqref{app:haar:he:amplification}, with $d,e$ fixed and the deterministic coefficient matrices $L_{uv,a}$ uniformly bounded in operator norm. Set
\[
    N=dn,\qquad
    M=\mathcal A\mathcal A^\top,\qquad
    \widetilde M=\widetilde{\mathcal A}\widetilde{\mathcal A}^\top.
\]
Recall that $\tau_N=N^{-1}\operatorname{Tr}$ and that $D$ is the largest degree among the nonzero polynomials $f_0,\ldots,f_k$.

\begin{lemma}[Uniform comparison of normalized resolvent traces]
\label{lem:haar-block-resolvents}
For $\lambda\geq1$, write
\[
    \Psi_n(\lambda)=\tau_N\bigl((M+\lambda I_N)^{-1}\bigr),
    \qquad
    \widetilde\Psi_n(\lambda)
    =\tau_N\bigl((\widetilde M+\lambda I_N)^{-1}\bigr).
\]
Then, for all sufficiently large $n$,
\[
    \sup_{\lambda\geq1}
    \E\bigl|\Psi_n(\lambda)-\widetilde\Psi_n(\lambda)\bigr|
    \leq C\sqrt{\frac{\log n}{n}}.
\]
\end{lemma}

\begin{proof}
Fix a deterministic $\lambda\geq1$ and suppress it in the notation for the traces. To obtain the $L^1$ rate, we use the quantitative bound on the difference of the means from the proof of Theorem~\ref{thm:abstract-marked-ge}, together with the endpoint variance estimates from Lemma~\ref{app:haar:he:endpoint}.

\paragraph*{Grouping the columns}
The scaled Haar column $V_{:,j}$ enters the $j$th column of each of the $e$ block columns of $\mathcal A$. We replace all $e$ of these columns together. For $v\in[e]$ and $0\leq a\leq k$, stack the coefficient matrices in block column $v$ as
\[
    B_{v,a}=
    \begin{bmatrix}
        L_{1v,a}\\ \vdots\\ L_{dv,a}
    \end{bmatrix}\in\mathbb R^{N\times n}.
\]
Since $d$ is fixed, $\|B_{v,a}\|_2^2\leq\sum_{u=1}^d\|L_{uv,a}\|_2^2=O(1)$. Define $X_j,\widetilde X_j\in\mathbb R^{N\times e}$ by
\begin{align*}
    (X_j)_{:,v}&=\sum_{a=0}^k B_{v,a}f_a(V_{:,j}),\\
    (\widetilde X_j)_{:,v}
    &=\sum_{a=0}^k B_{v,a}(\alpha_a V_{:,j}+(G_a)_{:,j}).
\end{align*}
These matrices collect the indicated columns of $\sqrt n\,\mathcal A$ and $\sqrt n\,\widetilde{\mathcal A}$. Thus
\begin{equation}\label{app:haar:jl:source-factorization}
    M=\frac1n\sum_{j=1}^m X_jX_j^\top,\qquad
    \widetilde M=\frac1n\sum_{j=1}^m\widetilde X_j\widetilde X_j^\top .
\end{equation}
The abstract comparison normalizes by the row dimension $N$. We therefore take $h_j=\sqrt d\,X_j$ and $\widetilde h_j=\sqrt d\,\widetilde X_j$, so that
\[
    M=\frac1N\sum_{j=1}^m h_jh_j^\top,\qquad
    \widetilde M=\frac1N\sum_{j=1}^m\widetilde h_j\widetilde h_j^\top .
\]
The block width is $e$ and $m/N\to c/d$. We take the shared sigma-field to be trivial and use a single trace statistic with weight $I_N$. There are no bilinear statistics or marks.

\paragraph*{Verification of the comparison assumptions}
For $0\leq\ell\leq m$, let
\[
    H^{[\ell]}=[\widetilde h_1,\ldots,\widetilde h_\ell,
                  h_{\ell+1},\ldots,h_m].
\]
Deleting block $j$ from either $H^{[j-1]}$ or $H^{[j]}$ leaves the same matrix $H_{\langle j\rangle}$. The field $\mathcal F_j$ of Section~\ref{app:haar:he:section} fixes all original and Gaussian columns with indices other than $j$. It therefore fixes $H_{\langle j\rangle}$ and its resolvent
\[
    S_j=\left(N^{-1}H_{\langle j\rangle}H_{\langle j\rangle}^\top
                +\lambda I_N\right)^{-1}.
\]
All the Gram matrices are positive semidefinite. Hence $\|S_j\|_2\leq\lambda^{-1}\leq1$, and the normalized trace at each interpolation step satisfies
\[
    0<\Psi_n^{[\ell]}
    =\tau_N\!\left(\bigl(N^{-1}H^{[\ell]}(H^{[\ell]})^\top
                    +\lambda I_N\bigr)^{-1}\right)
    \leq\lambda^{-1}.
\]
This gives the integrability of all interpolated traces and square-integrability at both endpoints, as required in \ref{item:abstract-ge-cc1}.

For \ref{item:abstract-ge-cc2}, fix an $\mathcal F_j$-measurable vector $u\in\mathbb R^N$. In column $v$ of $u^\top h_j$, the directions multiplying the polynomial transforms are $\sqrt d\,B_{v,a}^\top u$. Their squared norms sum to at most $C\|u\|_2^2$. Lemma~\ref{app:haar:he:hypercontractivity} with $t=8$ gives the directional bound below. Its vector moment bound applied to each summand of $X_j$ and $\widetilde X_j$ gives the other bound, since $e$ and $k$ are fixed. Almost surely,
\begin{align*}
    \|u^\top h_j\|_{L^8(\,\cdot\mid\mathcal F_j)}
    +\|u^\top\widetilde h_j\|_{L^8(\,\cdot\mid\mathcal F_j)}
    &\leq C\|u\|_2,\\
    \|h_j\|_{L^8(\,\cdot\mid\mathcal F_j)}
    +\|\widetilde h_j\|_{L^8(\,\cdot\mid\mathcal F_j)}
    &\leq C\sqrt N .
\end{align*}

For \ref{item:abstract-ge-cc3}, the only trace weight is $A=I_N$. Thus \eqref{eq:abstract-ge-local-size-envelope} and \eqref{eq:abstract-ge-local-resolvent-envelope} give $L_{j,n}=2$ and $\rho_{j,n}=1$. In particular,
\[
    \mathfrak R_{p,n}
    =\left(\frac1m\sum_{j=1}^m
        \E[L_{j,n}^4\rho_{j,n}^{2p}]\right)^{1/2}
    =4,\qquad p\in\{2,3\},
\]
so we may take $t_n=1$.

\paragraph*{Conditional second moments and quadratic forms}
To pass from the column estimates of Section~\ref{app:haar:he:section} to the grouped blocks, write
\[
    E_{j,ab}=
    \E\!\left[f_a(V_{:,j})f_b(V_{:,j})^\top
                    \,\middle|\,\mathcal F_j\right]
      -\alpha_a\alpha_b\Sigma_j-K_{ab}I_n .
\]
Here $\alpha_a\alpha_b\Sigma_j+K_{ab}I_n$ is the conditional cross moment of the reference columns. Expanding the two conditional moments in \eqref{eq:abstract-ge-column-second-moments} gives
\[
    \Gamma_{j;vw}-\widetilde\Gamma_{j;vw}
      =d\sum_{a,b=0}^k B_{v,a}E_{j,ab}B_{w,b}^\top .
\]
Each conditional moment matrix has $e^2$ blocks, and the coefficient matrices have uniformly bounded operator norms. Hence $\varepsilon_{j,n}\leq C\max_{a,b}\|E_{j,ab}\|_2$, and Lemma~\ref{app:haar:he:covariance} yields
\[
    \varepsilon_n^2
    =\frac1m\sum_{j=1}^m\E[\varepsilon_{j,n}^2]
    \leq C\,\E\!\left[\max_{j,a,b}\|E_{j,ab}\|_2^2\right]
    =O\!\left(\frac{\log n}{n}\right).
\]
Both mark errors vanish, so this verifies \ref{item:abstract-ge-cc4}.

For $h=h_j$ or $\widetilde h_j$, the $(v,w)$ entry of $q_j(h)$ is
\[
    \frac1N h_{:,v}^\top S_j h_{:,w}.
\]
The columns have the form required by Lemma~\ref{app:haar:he:conditional-quadratic-forms}. Since $1/N=1/(dn)$ and $\|S_j\|_2\leq1$, \eqref{app:haar:he:conditional-cross-qf} bounds the conditional $L^2$ norm of each centered entry by $C/\sqrt n$. Summing the squared bounds over the $e^2$ entries gives $\chi_{j,n}\leq Ce/\sqrt n$ almost surely. Consequently $\chi_n=O(n^{-1/2})$, proving \ref{item:abstract-ge-cc5}.

\paragraph*{From the means to the random traces}
Since the shared sigma-field is trivial, the conditional means in Lemma~\ref{lem:abstract-ge-telescoping} are ordinary expectations. Applying \eqref{eq:abstract-ge-trace-conditional-mean-bound} with row dimension $N$ gives
\begin{equation}\label{app:haar:jl:mean-resolvent}
\begin{aligned}
    |\E\Psi_n-\E\widetilde\Psi_n|
    &\leq C\frac mN
       \left(\mathfrak R_{3,n}\varepsilon_n
                    +\mathfrak R_{2,n}\chi_n\right)\\
    &=4C\frac mN(\varepsilon_n+\chi_n)
     =O\!\left(\sqrt{\frac{\log n}{n}}\right).
\end{aligned}
\end{equation}
Our two traces are precisely $\Phi_\lambda(\mathcal A)$ and $\Phi_\lambda(\widetilde{\mathcal A})$ in Lemma~\ref{app:haar:he:endpoint}. Thus \eqref{app:haar:he:endpoint-variance} gives
\[
    \omega_n
    =\bigl(\Var(\Psi_n)+\Var(\widetilde\Psi_n)\bigr)^{1/2}
    =O\!\left(\frac{(\log n)^{(D-1)/2}}{n}\right),
\]
which verifies \ref{item:abstract-ge-cc6}. Centering each trace at its mean and applying Cauchy--Schwarz now gives
\begin{equation}\label{app:haar:jl:l1-resolvent}
\begin{aligned}
    \E|\Psi_n-\widetilde\Psi_n|
    &\leq |\E\Psi_n-\E\widetilde\Psi_n|
       +\sqrt{\Var(\Psi_n)}+\sqrt{\Var(\widetilde\Psi_n)}\\
    &\leq C(\varepsilon_n+\chi_n)+\sqrt2\,\omega_n\\
    &=O\!\left(\sqrt{\frac{\log n}{n}}\right).
\end{aligned}
\end{equation}
Here $\omega_n=o(\sqrt{\log n/n})$ because $D$ is fixed. All constants are uniform in $\lambda\geq1$, so we may take the supremum of the expectations over this range.
\end{proof}

\subsubsection{Recovering Gram Moments}
\label{app:haar:jl:moments}

The ridge parameter in Lemma~\ref{lem:haar-block-resolvents} may grow with $n$. We use this freedom to isolate the coefficient of $t^{-r-1}$ in the expansion of $\tau_N((M+tI_N)^{-1})$ at large $t$.

\begin{lemma}[Comparison of fixed Gram moments]
\label{lem:haar-gram-moments}
Under the assumptions of Lemma~\ref{lem:haar-block-resolvents}, for every fixed positive integer $r$ and all sufficiently large $n$,
\[
    \E\bigl|\tau_N(M^r)-\tau_N(\widetilde M^r)\bigr|
    \leq C_r n^{-1/(2(r+2))}(\log n)^{C_r}.
\]
\end{lemma}

\begin{proof}
We combine $r+1$ resolvent traces to cancel all powers below $M^r$. To bound the remainder, we first control the moment of order $r+1$ of each Gram matrix in operator norm. Since $\|M\|_2=\|\mathcal A\|_2^2$ and similarly for $\widetilde M$, Lemma~\ref{app:haar:he:operator-norm} at order $2(r+1)$ gives
\begin{equation}
\label{app:haar:jl:norm-moments}
    \E\|M\|_2^{r+1}+\E\|\widetilde M\|_2^{r+1}
    \leq C_r(\log n)^{(D-1)(r+1)} .
\end{equation}

\paragraph*{Isolating the desired power}
For $t>0$, the finite geometric identity gives
\[
    (M+tI_N)^{-1}
    =\sum_{j=0}^{r}\frac{(-1)^j M^j}{t^{j+1}}
     +\frac{(-1)^{r+1}}{t^{r+1}}M^{r+1}(M+tI_N)^{-1}.
\]
Indeed, multiplying by $M+tI_N$ cancels consecutive powers in the sum, and the last term cancels the remaining power $M^{r+1}$. The identity therefore holds for every realization, with no restriction on $\|M\|_2/t$.

Choose distinct numbers $s_0,\ldots,s_r\geq1$ depending only on $r$. We seek weights $b_0,\ldots,b_r$ satisfying
\begin{equation}
\label{app:haar:jl:vandermonde}
    \sum_{i=0}^r b_i s_i^{-j-1}
    =\begin{cases}
        0,&0\leq j<r,\\
        1,&j=r.
      \end{cases}
\end{equation}
Factoring $s_i^{-1}$ out of column $i$ leaves the Vandermonde matrix on the distinct nodes $s_i^{-1}$. Thus the weights exist uniquely and depend only on $r$.

Let $\Lambda\geq1$ be deterministic. Evaluate the expansion at $t=s_i\Lambda$, take normalized traces, and multiply by $b_i\Lambda^{r+1}$. After summing over $i$, the polynomial part is
\begin{align*}
    \Lambda^{r+1}\sum_{i=0}^r b_i
        \sum_{j=0}^r\frac{(-1)^j\tau_N(M^j)}{(s_i\Lambda)^{j+1}}
    &=\sum_{j=0}^r(-1)^j\Lambda^{r-j}\tau_N(M^j)
        \sum_{i=0}^r b_i s_i^{-j-1}\\
    &=(-1)^r\tau_N(M^r)
\end{align*}
by \eqref{app:haar:jl:vandermonde}. Including the remainder yields
\begin{equation}
\label{app:haar:jl:moment-extractor}
    \Lambda^{r+1}\sum_{i=0}^r b_i\Psi_n(s_i\Lambda)
    =(-1)^r\tau_N(M^r)+\mathcal R(M,\Lambda),
\end{equation}
where
\[
    \mathcal R(M,\Lambda)
    =(-1)^{r+1}\sum_{i=0}^r\frac{b_i}{s_i^{r+1}}
       \tau_N\!\left(M^{r+1}(M+s_i\Lambda I_N)^{-1}\right).
\]
Since $M$ is positive semidefinite, $(M+s_i\Lambda I_N)^{-1}$ has operator norm at most $1/(s_i\Lambda)$. Using $|\tau_N(B)|\leq\|B\|_2$ gives
\[
    |\mathcal R(M,\Lambda)|
    \leq\frac{\|M\|_2^{r+1}}{\Lambda}
         \sum_{i=0}^r\frac{|b_i|}{s_i^{r+2}}
    \leq\frac{C_r}{\Lambda}\|M\|_2^{r+1}.
\]

\paragraph*{Balancing the two errors}
Use the same nodes and weights for $\widetilde M$, and put
$\delta_i=\Psi_n(s_i\Lambda)-\widetilde\Psi_n(s_i\Lambda)$.
Subtracting the two instances of \eqref{app:haar:jl:moment-extractor} gives
\begin{align*}
    (-1)^r\bigl(\tau_N(M^r)-\tau_N(\widetilde M^r)\bigr)
    &=\Lambda^{r+1}\sum_{i=0}^r b_i\delta_i\\
    &\quad-\mathcal R(M,\Lambda)+\mathcal R(\widetilde M,\Lambda).
\end{align*}
Each $s_i\Lambda$ is deterministic and at least one, so Lemma~\ref{lem:haar-block-resolvents} gives $\E|\delta_i|\leq C\sqrt{(\log n)/n}$ with the same constant for every $i$ and $\Lambda$. For the two remainders, the preceding estimate and \eqref{app:haar:jl:norm-moments} give
\[
    \E|\mathcal R(M,\Lambda)|+\E|\mathcal R(\widetilde M,\Lambda)|
    \leq \frac{C_r}{\Lambda}(\log n)^{(D-1)(r+1)} .
\]
Combining these bounds, we obtain
\[
    \E\bigl|\tau_N(M^r)-\tau_N(\widetilde M^r)\bigr|
    \leq C_r\left(
        \Lambda^{r+1}\sqrt{\frac{\log n}{n}}
        +\frac{(\log n)^{(D-1)(r+1)}}{\Lambda}
    \right).
\]
Increasing $\Lambda$ reduces the remainder but amplifies the resolvent comparison error. We balance the powers of $n$ by taking
\[
    \Lambda=n^{1/(2(r+2))},\qquad
    \Lambda^{r+1}n^{-1/2}=\Lambda^{-1}=n^{-1/(2(r+2))}.
\]
Choosing $C_r$ large enough to bound the prefactor and both logarithmic exponents gives
\begin{equation}
\label{app:haar:jl:gram-moment-rate}
    \E\bigl|\tau_N(M^r)-\tau_N(\widetilde M^r)\bigr|
    \leq C_r n^{-1/(2(r+2))}(\log n)^{C_r}
    \longrightarrow0.
\end{equation}
\end{proof}

\subsubsection{Recovering Ordered Traces}
\label{app:haar:jl:ordered-words}

A Gram moment sums many products of blocks. To isolate one prescribed product, we assign a separate pair of variables to each factor, as in Figure~\ref{fig:haar-cycle}. The identity we need is deterministic.

Fix $r\geq1$ and take arbitrary real $n\times m$ matrices $P_i,Q_i$, $1\leq i\leq r$. Write $B_i=P_iQ_i^\top$ and
\begin{equation}
\label{app:haar:jl:target-word}
    T_n=\tau_n(B_1B_2\cdots B_r).
\end{equation}
For the trace in Theorem~\ref{thm:haar-joint}, we will take $P_i=D_{i,n}A_{a_i}$ and $Q_i=A_{b_i}$.

Introduce variables $x_1,y_1,\ldots,x_r,y_r$. Form an $rn\times rm$ matrix $\mathcal A(x,y)$ with $r$ block rows and $r$ block columns by placing
\[
    x_iP_i\quad\text{in block }(i,i),\qquad
    y_iQ_i\quad\text{in block }(i+1,i),
\]
where row $r+1$ means row $1$. All other blocks are zero. Contributions to the same block are added, so for $r=1$ we have $\mathcal A(x,y)=x_1P_1+y_1Q_1$. Set
\[
    M(x,y)=\mathcal A(x,y)\mathcal A(x,y)^\top,\qquad
    \mathcal P_n(x,y)=\frac1n\operatorname{Tr}\bigl(M(x,y)^r\bigr).
\]
We use the normalization $1/n$ here to match \eqref{app:haar:jl:target-word}. For $J\subseteq[2r]$, let $\mathbf 1_J$ be the indicator vector of $J$ in the variable order $(x_1,y_1,\ldots,x_r,y_r)$.

\begin{lemma}[Extraction of an ordered trace]
\label{lem:haar-ordered-traces}
For the block matrix above,
\[
    T_n=\frac1{2r}\sum_{J\subseteq[2r]}
           (-1)^{2r-|J|}\mathcal P_n(\mathbf 1_J).
\]
\end{lemma}

\begin{proof}
Let $p=x_1y_1\cdots x_ry_r$ and let $[p]\mathcal P_n$ denote its coefficient in $\mathcal P_n$. We first show that
\begin{equation}
\label{app:haar:jl:cycle-identity}
    [p]\mathcal P_n=2rT_n.
\end{equation}

\paragraph*{Which block products contribute}
For $r=1$, the coefficient of $x_1y_1$ in $M(x,y)$ is $B_1+B_1^\top$. Taking its normalized trace gives $2T_n$.

Suppose $r\geq2$. Each block column $i$ contributes two diagonal terms to $M(x,y)$, with factors $x_i^2$ and $y_i^2$. Neither can occur in a product contributing to $[p]\mathcal P_n$, since every variable in $p$ has exponent one. Writing $t_i=x_iy_i$, the two cross terms from this block column are
\[
    t_i B_i\quad\text{in block }(i,i+1),\qquad
    t_i B_i^\top\quad\text{in block }(i+1,i).
\]
Thus a contributing product must use exactly one of these two terms for each $i$.

When $r=2$, the two edges join the same pair of vertices. The two off-diagonal blocks are
\[
    M_{12}=t_1B_1+t_2B_2^\top,\qquad
    M_{21}=t_1B_1^\top+t_2B_2 .
\]
The coefficient of $t_1t_2$ in $M_{12}M_{21}$ is $B_1B_2+(B_1B_2)^\top$. The product $M_{21}M_{12}$ has the same trace by cyclicity. Together these give $4T_n$ after division by $n$.

For $r\geq3$, block multiplication and the trace require the chosen terms to form a closed walk of length $r$ on the cycle in Figure~\ref{fig:haar-cycle}. Each edge must occur once. After the starting vertex and the first edge are chosen, the walk is forced at every subsequent vertex, since returning along the incoming edge would repeat its variables. Starting at vertex $1$ and proceeding to vertex $2$ gives the product $B_1\cdots B_r$. Taking the opposite direction gives
\[
    B_r^\top B_{r-1}^\top\cdots B_1^\top
    =(B_1\cdots B_r)^\top .
\]
Changing the starting vertex cyclically permutes the factors. Both transposition and cyclic permutation preserve the trace, so the $r$ starting vertices and two directions give $2r$ copies of $T_n$. This proves \eqref{app:haar:jl:cycle-identity} for all $r$.

\paragraph*{Recovering the coefficient from binary evaluations}
Each entry of $M(x,y)$ is homogeneous of degree two, so every monomial in $\mathcal P_n$ has total degree $2r$. We claim that
\begin{equation}
\label{app:haar:jl:coefficient-extraction}
    [p]\mathcal P_n=\sum_{J\subseteq[2r]}
       (-1)^{2r-|J|}\mathcal P_n(\mathbf 1_J).
\end{equation}
If a monomial omits the variable in position $\ell$, it takes the same value at $\mathbf 1_J$ and $\mathbf 1_{J\cup\{\ell\}}$ for every $J$ with $\ell\notin J$. The opposite signs in the sum cancel these contributions. The only monomial of degree $2r$ containing all $2r$ variables is $p$. It equals one at $\mathbf 1_{[2r]}$ and zero at every other evaluation point. Its coefficient therefore survives with sign $+1$. Combining \eqref{app:haar:jl:coefficient-extraction} with \eqref{app:haar:jl:cycle-identity} proves the lemma.
\end{proof}

\begin{proof}[Proof of Theorem~\ref{thm:haar-joint}]
Fix the labels and deterministic matrices in the theorem. Apply Lemma~\ref{lem:haar-ordered-traces} first with $P_i=D_{i,n}A_{a_i}$ and $Q_i=A_{b_i}$, then with $\widetilde P_i=D_{i,n}\widetilde A_{a_i}$ and $\widetilde Q_i=\widetilde A_{b_i}$. Denote the resulting traces by $T_n,\widetilde T_n$ and the polynomials by $\mathcal P_n,\widetilde{\mathcal P}_n$.

For each $J\subseteq[2r]$, the matrices $\mathcal A(\mathbf 1_J)$ and $\widetilde{\mathcal A}(\mathbf 1_J)$ have the form \eqref{app:haar:he:amplification} with $d=e=r$. Their deterministic coefficients have operator norm at most $1+\max_i\|D_{i,n}\|_2$, including when two contributions occupy the same block. Writing $M_J=M(\mathbf 1_J)$ and $\widetilde M_J=\widetilde M(\mathbf 1_J)$, we have
\[
    \mathcal P_n(\mathbf 1_J)-\widetilde{\mathcal P}_n(\mathbf 1_J)
    =r\bigl(\tau_{rn}(M_J^r)-\tau_{rn}(\widetilde M_J^r)\bigr).
\]
The factor $r$ converts the normalization $1/(rn)$ of Lemma~\ref{lem:haar-gram-moments} to $1/n$. Taking the difference of the two extraction formulas and using \eqref{app:haar:jl:gram-moment-rate} now gives
\begin{equation}
\label{app:haar:jl:ordered-rate}
\begin{aligned}
    \E|T_n-\widetilde T_n|
    &\leq\frac1{2r}\sum_{J\subseteq[2r]}
       \E\bigl|\mathcal P_n(\mathbf 1_J)
                -\widetilde{\mathcal P}_n(\mathbf 1_J)\bigr|\\
    &\leq C_r n^{-1/(2(r+2))}(\log n)^{C_r}
      \longrightarrow0 .
\end{aligned}
\end{equation}
The constant absorbs the fixed number $2^{2r}$ of evaluations. This is \eqref{eq:haar-joint-comparison}.
\end{proof}

\subsection{Free Limits of Gram Matrices and Principal Angles}
\label{app:haar:geo:section}

We prove Corollary~\ref{cor:haar-free} using the centered traces in \eqref{eq:haar-asymp-free}. Theorem~\ref{thm:haar-joint} lets us compare traces of products of the Gram matrices with their Gaussian counterparts. For column-space projections we first approximate each projection by a polynomial in its Gram matrix, so the same comparison applies. We then use the projection moments to determine the principal angles in Corollary~\ref{cor:haar-angles}.

Throughout this section we assume \eqref{eq:haar-aspect} and \eqref{eq:haar-hermite}. Write
\[
    \tau_n(B)=\frac1n\operatorname{Tr}(B),\qquad
    c_n=\frac mn\to c\in(0,1),\qquad c_\pm=(1\pm\sqrt c)^2 .
\]
Let $\mathcal D_n=\{D_{1,n},\ldots,D_{s,n}\}$ satisfy the deterministic matrix assumptions of Corollary~\ref{cor:haar-free}. We treat $\mathcal D_n$ as one family throughout, allowing arbitrary products of its members and their transposes. It may be empty.

\subsubsection{The Gaussian Reference}
\label{app:haar:geo:reference}

\begin{lemma}[Joint limit of the Gaussian reference]
\label{app:haar:geo:reference-lemma}
Let $G_1,\ldots,G_k\in\R^{n\times m}$ be independent matrices with i.i.d.\ standard Gaussian entries, independent of the Haar frame $O$. Set
\[
    \widetilde S_a=\frac1nG_aG_a^\top,
    \qquad P=OO^\top.
\]
Let $\widetilde Q_a$ be the orthogonal projection onto $\operatorname{ran}(G_a)$. Each of the following two lists consists of asymptotically free families in probability, in the sense of \eqref{eq:haar-asymp-free}.
\begin{equation}
\label{app:haar:geo:reference-free-limit}
\begin{gathered}
    \{P\},\quad\{\widetilde S_1\},\ldots,\{\widetilde S_k\},
        \quad\mathcal D_n,\\
    \{P\},\quad\{\widetilde Q_1\},\ldots,\{\widetilde Q_k\},
        \quad\mathcal D_n .
\end{gathered}
\end{equation}
The limiting moments of each $\widetilde S_a$ are those of $\pi_c$, and all positive moments of each projection converge to $c$. For either list, the normalized trace of every fixed word also converges in $L^1$ to its deterministic limit.
\end{lemma}

\begin{proof}
We establish the individual limits first. We then condition on the spectra to check the centered mixed traces.

\paragraph*{Individual moments}
For each $a$, the Gaussian singular value bound \citep[Corollary~5.35]{vershynin2012introduction} gives
\[
    \mathbb P\!\left(\|G_a\|_2>\sqrt n+\sqrt m+t\right)
    \leq 2e^{-t^2/2},\qquad t\geq0 .
\]
Since $\|\widetilde S_a\|_2=\|G_a\|_2^2/n$, substituting $t=u\sqrt n$ bounds the probability that $\|\widetilde S_a\|_2^{1/2}>1+\sqrt{c_n}+u$ by $2e^{-nu^2/2}$. Integrating this tail gives
\[
    \sup_n\E\|\widetilde S_a\|_2^r<\infty
    \qquad\text{for every fixed }r\geq1.
\]
Taking $u=1$ and using Borel--Cantelli also gives an almost sure eventual bound on all $k$ operator norms.

The Marchenko--Pastur theorem \citep{marchenko1967distribution,yaskov2016short}, with the normalization in Section~\ref{app:haar-preliminaries}, gives almost sure weak convergence of the empirical spectral measure of $\widetilde S_a$ to $\pi_c$. The eventual norm bound puts the spectra in a common compact interval, so all fixed moments converge on the same event. The bound at order $2r$ gives uniform integrability of the $r$th moments.

For the projections, $G_a$ has rank $m$ almost surely because its first $m$ rows have a joint density and their determinant is a nonzero polynomial in the entries. Thus $P$ and each $\widetilde Q_a$ have exactly $m$ eigenvalues equal to one. We have proved, for $r\geq1$,
\begin{equation}
\label{app:haar:geo:reference-marginals}
\begin{aligned}
    \tau_n(\widetilde S_a^r)
    &\longrightarrow \int x^r\,\pi_c(\mathrm dx)
       \quad\text{almost surely and in }L^1,\\
    \tau_n(P^r)&=\tau_n(\widetilde Q_a^r)=c_n\longrightarrow c
       \quad\text{almost surely}.
\end{aligned}
\end{equation}

\paragraph*{Conditioning on the eigenvalues}
Arrange the eigenvalues of $\widetilde S_a$ in decreasing order on the diagonal of $\Lambda_a$ and set $\Lambda_0=\operatorname{diag}(I_m,0)$. Orthogonal invariance and independence give the joint representation in distribution
\[
    P=\mathcal O_0\Lambda_0\mathcal O_0^\top,\qquad
    \widetilde S_a=\mathcal O_a\Lambda_a\mathcal O_a^\top,\qquad
    \widetilde Q_a=\mathcal O_a\Lambda_0\mathcal O_a^\top .
\]
Here $\mathcal O_0,\ldots,\mathcal O_k$ are independent Haar orthogonal matrices, independent of the eigenvalues. Indeed, conditional on its spectrum, each Gram matrix has the invariant law on the orthogonal orbit of its diagonal form. Its range projection uses the same conjugating matrix because the first $m$ eigenvalues are positive. We can make this construction independently across $n$, since convergence in probability to a constant and convergence in $L^1$ to that constant depend only on the law at each $n$.

The real Haar asymptotic freeness theorem of \citet[Theorem~5.2]{collins2006integration} requires joint moment convergence of the matrices held fixed and their transposes. The marginal limits in \eqref{app:haar:geo:reference-marginals} alone do not specify mixed traces of diagonal and deterministic matrices. We obtain the required joint convergence along subsequences.

Fix a realization of the eigenvalue arrays on which the marginal limits and uniform norm bounds hold. Put
\[
    \mathcal W_n=\{\Lambda_0,\ldots,\Lambda_k\}\cup\mathcal D_n .
\]
For any word $W$ of length $\ell$ in this family and its transposes,
\[
    |\tau_n(W)|\leq
    \left(\max_{B\in\mathcal W_n}\|B\|_2\right)^\ell .
\]
The right side is bounded along the chosen realization. Starting from any subsequence, first extract a further subsequence on which the trace of the first word converges, then one for the second word, and so on. A diagonal subsequence gives convergence for all words, since there are only countably many. Along it, the cited theorem gives almost sure asymptotic freeness, with respect to the Haar matrices, of the families
\[
    \mathcal W_n,\quad
    \{\mathcal O_0,\mathcal O_0^\top\},\quad\ldots,\quad
    \{\mathcal O_k,\mathcal O_k^\top\}.
\]

\paragraph*{Centered products after conjugation}
Consider one of the lists in \eqref{app:haar:geo:reference-free-limit}. Write $B^\circ=B-\tau_n(B)I_n$. For a polynomial $p$ and $\Lambda$ equal to $\Lambda_a$ or $\Lambda_0$, invariance of the trace under conjugation gives
\[
    p(\mathcal O_a\Lambda\mathcal O_a^\top)^\circ
      =\mathcal O_a\,p(\Lambda)^\circ\,\mathcal O_a^\top .
\]
In a product as in \eqref{eq:haar-asymp-free}, expand each conjugated factor this way. The middle factor $p(\Lambda)^\circ$ and each centered deterministic polynomial belong to the algebra generated by $\mathcal W_n$. Two adjacent conjugated factors put $\mathcal O_a^\top$ next to $\mathcal O_b$ with $a\ne b$. A centered deterministic polynomial can only have Haar factors as neighbors in the expanded product. Thus consecutive factors always come from different families.

It remains to center the Haar factors themselves. Row sign symmetry makes the cross terms between distinct diagonal entries vanish, and each entry has second moment $1/n$. Hence
\[
    \E|\tau_n(\mathcal O_a)|^2
      =\frac1{n^2}\sum_{i=1}^n\E[(\mathcal O_a)_{ii}^2]
      =\frac1{n^2}.
\]
By Borel--Cantelli, $\tau_n(\mathcal O_a)=\tau_n(\mathcal O_a^\top)\to0$ almost surely. Subtracting these traces times $I_n$ changes the normalized trace of the expanded product by $o(1)$, since the number of factors is fixed and their norms are bounded. The resulting centered alternating trace tends to zero by the preceding application of Haar asymptotic freeness.

\paragraph*{Returning to the full sequence}
Fix one centered alternating trace $Z_n$ and $\eta>0$. On the eigenvalue realization fixed above, let
\[
    p_n=\mathbb P_{\mathcal O}(|Z_n|>\eta),
\]
where the probability averages only over the Haar matrices. Starting with any subsequence, we found a further subsequence on which $p_n\to0$. If the full sequence failed to tend to zero, some subsequence would be bounded away from zero, contradicting this conclusion. In particular, the extracted subsequence may depend on the eigenvalues. Since $0\leq p_n\leq1$ and $p_n\to0$ for almost every eigenvalue realization, dominated convergence gives
\[
    \mathbb P(|Z_n|>\eta)=\E p_n\longrightarrow0 .
\]
This is \eqref{eq:haar-asymp-free} for both lists. Expanding centered products as described after \eqref{eq:haar-asymp-free} determines the limit of every word from the separate moment limits.

Finally, for a product of $\ell$ factors from either list, including transposes, H\"older's inequality gives
\[
    \E|\tau_n(B_1\cdots B_\ell)|^2
    \leq \E\prod_{i=1}^{\ell}\|B_i\|_2^2
    \leq \prod_{i=1}^{\ell}
        \bigl(\E\|B_i\|_2^{2\ell}\bigr)^{1/\ell}
    \leq C_\ell .
\]
The word traces are therefore uniformly integrable, so their convergence in probability also holds in $L^1$.
\end{proof}

\subsubsection{Approximating Column-Space Projections}
\label{app:haar:geo:support}

Theorem~\ref{thm:haar-joint} compares polynomial expressions in the Gram matrices. The projection onto the range of a positive semidefinite matrix $S$ is $\1_{(0,\infty)}(S)$, and the limiting law $\pi_c$ has an atom at the discontinuity of this function. We therefore require the approximating polynomial to take the value zero at $x=0$. For an integer $t\geq1$, put
\begin{equation}
\label{app:haar:geo:regularization}
    h_t(x)=1-\left(1-\frac{x}{c_+}\right)^{2t},
    \qquad
    \rho=1-\frac{c_-}{c_+}\in(0,1).
\end{equation}
On $[c_-,c_+]$ the error $1-h_t(x)$ lies between zero and $\rho^{2t}$. The next lemma explains why this approximation on the limiting spectrum suffices even if some sample eigenvalues lie outside that interval.

\begin{lemma}[Polynomial approximation of the range projection]
\label{app:haar:geo:projection-approximation}
Let $S$ be a random positive semidefinite $n\times n$ matrix of rank at most $m$, and put $Q=\1_{(0,\infty)}(S)$. Suppose that, for every integer $j\geq1$,
\[
    \tau_n(S^j)\longrightarrow\int x^j\,\pi_c(\mathrm dx)
    \qquad\text{in }L^1.
\]
Then $\tau_n(Q)\to c$ in $L^1$. For each fixed $t\geq1$ and positive even integer $q$,
\begin{equation}
\label{app:haar:geo:schatten-approximation}
\begin{aligned}
    \limsup_{n\to\infty}\E\,\tau_n(|Q-h_t(S)|^q)&\leq c\rho^{2tq},\\
    \limsup_{n\to\infty}\E\,\tau_n(|h_t(S)|^q)&\leq c.
\end{aligned}
\end{equation}
Here $|B|=(B^\top B)^{1/2}$.
\end{lemma}

\begin{proof}
On the kernel of $S$, both $Q$ and $h_t(S)$ vanish. On an eigenvector with eigenvalue $x>0$, their difference acts by multiplication by $(1-x/c_+)^{2t}$. This is nonnegative for every $x$, even when $x>c_+$. Consequently,
\begin{equation}
\label{app:haar:geo:projection-error}
    h_t(S)\preceq Q,\qquad
    |Q-h_t(S)|^q=Q-h_{tq}(S).
\end{equation}
The second identity allows us to estimate the error using only the rank and the trace of a fixed polynomial.

\paragraph*{The fraction of positive eigenvalues}
Write $a_t=\int h_t(x)\,\pi_c(\mathrm dx)$. Since $\pi_c$ puts mass $1-c$ at zero and mass $c$ on $[c_-,c_+]$, we have
\begin{equation}
\label{app:haar:geo:polynomial-tail}
    0\leq c-a_t
    =\int_{[c_-,c_+]}\left(1-\frac{x}{c_+}\right)^{2t}\pi_c(\mathrm dx)
    \leq c\rho^{2t}.
\end{equation}
For the sample matrices, \eqref{app:haar:geo:projection-error} and the rank bound give
\begin{equation}
\label{app:haar:geo:rank-squeeze}
    \tau_n(h_t(S))\leq\tau_n(Q)=\frac{\rank(S)}n\leq c_n.
\end{equation}
For fixed $t$, the lower bound converges to $a_t$ in $L^1$ by the moment assumption. It follows that
\[
    \limsup_{n\to\infty}\E|\tau_n(Q)-c|
    \leq \limsup_{n\to\infty}
        \bigl(|c_n-c|+\E[c_n-\tau_n(h_t(S))]\bigr)
    = c-a_t .
\]
Letting $t\to\infty$ proves the rank assertion.

\paragraph*{The error in normalized trace}
Keep $t$ and $q$ fixed. Taking normalized traces and expectations in \eqref{app:haar:geo:projection-error} gives
\[
    \E\,\tau_n(|Q-h_t(S)|^q)
    =\E\tau_n(Q)-\E\tau_n(h_{tq}(S))
    \longrightarrow c-a_{tq}\leq c\rho^{2tq}.
\]
Since $q$ is even, $|h_t(S)|^q=h_t(S)^q$ is also a polynomial in $S$. Hence
\[
    \E\,\tau_n(|h_t(S)|^q)
    \longrightarrow\int h_t(x)^q\,\pi_c(\mathrm dx)\leq c,
\]
where the inequality uses $h_t(0)=0$ and $0\leq h_t\leq1$ on $[c_-,c_+]$. All uses of moment convergence have fixed degree. In particular, no bound on the largest or smallest positive sample eigenvalue is needed.
\end{proof}

\subsubsection{Proof of Corollary~\ref{cor:haar-free}}
\label{supp:proof-gram-freeness}

\begin{proof}
We compare ordinary word traces first. This allows us to use Theorem~\ref{thm:haar-joint} with deterministic matrices between the Gram factors. We center the factors only after transferring the ordinary moments.

\paragraph*{Gram matrices}
For the distinct odd Hermite degrees $\ell_1,\ldots,\ell_k\geq3$, orthogonality gives
\[
    \E[g f_a(g)]=0,
    \qquad
    \E[f_a(g)f_b(g)]=\1_{\{a=b\}},\qquad 1\leq a,b\leq k.
\]
Hence the reference matrices are
\begin{equation}
\label{app:haar:geo:independent-reference}
    \widetilde A_0=O,
    \qquad
    \widetilde A_a=\frac1{\sqrt n}G_a,
    \qquad 1\leq a\leq k,
\end{equation}
with the independence properties in Lemma~\ref{app:haar:geo:reference-lemma}.

Take a fixed word $W_n$ in $P,S_1,\ldots,S_k$, the matrices in $\mathcal D_n$, and their transposes. Let $\widetilde W_n$ be the same word with each $S_a$ replaced by $\widetilde S_a$. The matrices $P$ and $S_a$ are symmetric, and $P=A_0A_0^\top$ is shared by the two models. If the word contains any Gram factors, including $P$, cyclicity of the trace lets us write
\[
    \tau_n(W_n)
     =\tau_n\!\left(\prod_{i=1}^r C_{i,n}A_{a_i}A_{a_i}^\top\right),
    \qquad a_i\in\{0,\ldots,k\}.
\]
Here $C_{i,n}$ is the product, in its original order, of the deterministic factors since the preceding Gram factor. An empty product gives $I_n$. These matrices have uniformly bounded norms because the word length is fixed. Theorem~\ref{thm:haar-joint}, applied with $b_i=a_i$, now yields
\[
    \E|\tau_n(W_n)-\tau_n(\widetilde W_n)|\longrightarrow0 .
\]
This also holds for a word of deterministic factors alone, since the two words then coincide. By Lemma~\ref{app:haar:geo:reference-lemma}, every original word trace therefore converges in $L^1$ to the deterministic limit of its reference trace. In particular,
\[
    \tau_n(P^j)=c_n,\qquad
    \tau_n(S_a^j)\longrightarrow \int x^j\,\pi_c(\mathrm dx)
          \quad\text{in }L^1,\qquad j\geq1.
\]
The zeroth moments equal one.

\paragraph*{Passing to centered traces}
Let $B_1,\ldots,B_\ell$ be the polynomial factors in \eqref{eq:haar-asymp-free}, with each pair of consecutive factors drawn from different families. Expanding the product gives
\begin{align*}
    &\tau_n\!\left(\prod_{i=1}^\ell
       (B_i-\tau_n(B_i)I_n)\right)\\
    &\qquad=\sum_{J\subseteq[\ell]}(-1)^{\ell-|J|}
       \left(\prod_{i\notin J}\tau_n(B_i)\right)
       \tau_n\!\left(\prod_{i\in J}B_i\right),
\end{align*}
where the matrix products retain the original order. Each trace on the right is a finite linear combination of word traces. They converge jointly in probability to their reference limits because there are finitely many of them. The whole sum therefore has the same limit as the centered reference trace, which tends to zero by Lemma~\ref{app:haar:geo:reference-lemma}. This proves part~\textnormal{(i)}, including the assertion with $\mathcal D_n$.

\paragraph*{Products of column-space projections}
For each $a$, the range of $A_aA_a^\top$ equals that of $A_a$. Hence $Q_a=\1_{(0,\infty)}(S_a)$ and similarly $\widetilde Q_a=\1_{(0,\infty)}(\widetilde S_a)$. Both Gram matrices have rank at most $m$ and satisfy the moment assumption of Lemma~\ref{app:haar:geo:projection-approximation}. It follows that $\tau_n(Q_a^j)=\tau_n(Q_a)\to c$ in $L^1$ for every $j\geq1$.

Fix a word $W_n$ of length $\ell$ in $P,Q_1,\ldots,Q_k$ and the deterministic matrices and their transposes. Write $W_{n,t}$ for the word obtained by replacing each $Q_a$ by $h_t(S_a)$, leaving $P$ and the deterministic factors unchanged. Define $\widetilde W_n$ and $\widetilde W_{n,t}$ analogously. For fixed $t$, expanding the polynomials reduces the comparison to the Gram words already treated, so
\[
    \E|\tau_n(W_{n,t})-\tau_n(\widetilde W_{n,t})|\longrightarrow0 .
\]

We next control the cost of replacing several projections in the same word. Choose an even integer $q\geq\max\{2,\ell\}$. H\"older's inequality for the normalized trace, followed by H\"older's inequality in expectation, gives
\begin{equation}
\label{app:haar:geo:expected-holder}
\begin{aligned}
    \E|\tau_n(B_1\cdots B_\ell)|
    &\leq\prod_{i=1}^\ell
         \bigl(\E\,\tau_n(|B_i|^\ell)\bigr)^{1/\ell}\\
    &\leq\prod_{i=1}^\ell
         \bigl(\E\,\tau_n(|B_i|^q)\bigr)^{1/q}.
\end{aligned}
\end{equation}
For the last step, take a singular value of $B_i$ at a uniformly chosen index, independent of the matrices. Its $\ell$th and $q$th moments are $\E\,\tau_n(|B_i|^\ell)$ and $\E\,\tau_n(|B_i|^q)$, so the inequality follows from monotonicity of scalar $L^p$ norms.

Write $W_n=B_1\cdots B_\ell$ and $W_{n,t}=C_1\cdots C_\ell$. Replacing the factors from left to right gives
\[
    W_n-W_{n,t}=
    \sum_{j=1}^{\ell} C_1\cdots C_{j-1}
            (B_j-C_j)B_{j+1}\cdots B_\ell .
\]
In each nonzero summand the difference is $Q_a-h_t(S_a)$ for one $a$. By \eqref{app:haar:geo:schatten-approximation}, its factor in the last line of \eqref{app:haar:geo:expected-holder} has limit superior at most $c^{1/q}\rho^{2t}$. Each earlier polynomial factor contributes at most $c^{1/q}$ in the limit superior. The projections have norm at most one, and the deterministic factors have a common norm bound. Thus
\[
    \limsup_{n\to\infty}\E|\tau_n(W_n)-\tau_n(W_{n,t})|
       \leq C_W\rho^{2t},
\]
with $C_W$ independent of $t$. The same estimate holds for the reference word. Inserting the two polynomial words between the original and reference traces gives, for each fixed $t$,
\[
    \limsup_{n\to\infty}\E|\tau_n(W_n)-\tau_n(\widetilde W_n)|
       \leq 2C_W\rho^{2t}.
\]
Letting $t\to\infty$ proves the comparison in $L^1$. Lemma~\ref{app:haar:geo:reference-lemma} identifies the limits of the reference words, and the same centered expansion as in part~\textnormal{(i)} proves \eqref{eq:haar-asymp-free} for the projection families. This proves part~\textnormal{(ii)} with or without $\mathcal D_n$.
\end{proof}

\paragraph*{Notation for the limiting traces}
For the remaining calculations, we use the notation of Section~\ref{app:haar-preliminaries}. Write $p,s_1,\ldots,s_k,d_1,\ldots,d_s$ for the limits in joint $*$-moments of $P,S_1,\ldots,S_k,D_{1,n},\ldots,D_{s,n}$, respectively. These moments admit a bounded operator realization. Indeed, the reference matrices have almost surely eventually bounded norms, and we can choose a subsequence on which the countably many word traces converge simultaneously almost surely. On such a realization the limiting trace $\tau$ is positive and tracial. For a generator $b$ with eventual norm bound $C$ and any polynomial $w$, the matrix inequality passes to the limit as
\[
    \tau(w^*b^*bw)\leq C^2\tau(w^*w).
\]
Thus left multiplication by $b$ is bounded on the completion of the polynomials modulo zero norm for $\|w\|=\tau(w^*w)^{1/2}$. In the von Neumann algebra generated by these multiplication operators, the vector $1$ induces the normal trace $\tau$. This trace is faithful because right multiplication commutes with the left action and the vectors obtained by right multiplication of $1$ are dense.

In this notation $p$ is a projection of trace $c$ and each $s_a$ has law $\pi_c$. Put $q_0=p$ and $q_a=\1_{(0,\infty)}(s_a)$ for $a\geq1$. The centered identities \eqref{eq:haar-asymp-free} give freeness of $p,s_1,\ldots,s_k$ and the deterministic family in this representation. For $a\geq1$, $q_a$ belongs to the von Neumann algebra generated by $s_a$ and has trace $\pi_c((0,\infty))=c$. Thus $q_0,\ldots,q_k$ are free from one another and from the deterministic family. The mixed moments of these projections and the deterministic family are exactly the projection limits just proved, since the marginal moments and the centered identities \eqref{eq:haar-asymp-free} determine every mixed moment.

\subsubsection{Full Rank and the Law of Two Free Projections}
\label{app:haar:geo:angles}

Corollary~\ref{cor:haar-free} gives $m-\rank(A_a)=o_P(n)$. To count exactly $m$ principal angles, we establish full column rank at each sufficiently large dimension.

\begin{lemma}[Full column rank of an odd polynomial image]
\label{app:haar:geo:full-rank}
Let $f$ be a fixed nonzero odd polynomial. Then
\[
    \frac1{\sqrt n}f(\sqrt n O)
\]
has column rank $m$ almost surely for all sufficiently large $n$.
\end{lemma}

\begin{proof}
Write $A_f(O)=n^{-1/2}f(\sqrt n\,O)$ and consider the minor
\[
    F_n(O)=\det\bigl((A_f(O))_{[m],:}\bigr).
\]
It is a polynomial in the entries of $O$, hence real analytic on the Stiefel manifold. To show that its restriction to the manifold is nonzero, take the coordinate frame $O_0=(e_1,\ldots,e_m)$. Since $f(0)=0$, the selected submatrix is diagonal, with
\begin{equation}
\label{app:haar:geo:rank-witness}
    F_n(O_0)=\left(\frac{f(\sqrt n)}{\sqrt n}\right)^m .
\end{equation}
The polynomial $f$ is nonzero and has only finitely many real roots, so this value is nonzero for every sufficiently large $n$.

For such $n$ we may also assume $m<n$ since $m/n\to c<1$. Complete any frame to an orthogonal matrix. If its determinant is $-1$, reverse the sign of one of the added columns. This leaves the original frame unchanged and gives a completion in $SO(n)$. The map taking the first $m$ columns is thus a continuous surjection from the connected group $SO(n)$ onto the Stiefel manifold, which is therefore connected.

A real-analytic function on a connected real-analytic manifold that is nonzero at one point has a zero set of volume measure zero. Haar probability on the Stiefel manifold is its normalized invariant volume. By \eqref{app:haar:geo:rank-witness}, $\mathbb P(F_n(O)=0)=0$ for each sufficiently large $n$. Rank deficiency would force this minor to vanish. Taking a countable union of the exceptional events proves the assertion simultaneously for all such $n$.
\end{proof}

\begin{lemma}[Law of $q_aq_bq_a$ for two free projections]
\label{app:haar:geo:two-projections}
Let $q_a,q_b$ be freely independent projections with
\[
    \tau(q_a)=\tau(q_b)=c\in(0,1).
\]
The law $\rho_c$ of $q_aq_bq_a$ is
\[
\begin{aligned}
    \rho_c(\mathrm dx)
    ={}&(1-c)\delta_0(\mathrm dx)\\
    &\qquad+
    \frac{\sqrt{x[4c(1-c)-x]}}{2\pi x(1-x)}
    \1_{(0,\,4c(1-c))}(x)\,\mathrm dx\\
    &\qquad+
    (2c-1)_+\delta_1(\mathrm dx).
\end{aligned}
\]
In particular, with $\nu_c$ as in \eqref{eq:haar-angle-law},
\[
    \rho_c=(1-c)\delta_0+c\nu_c.
\]
\end{lemma}

\begin{proof}
Put $X=q_aq_bq_a$. Since $0\leq q_b\leq1$, we have $0\leq X\leq q_a\leq1$, so its law is supported on $[0,1]$. Cyclicity of the trace and $q_a^2=q_a$ give
\[
    \tau(X^j)=\tau\bigl((q_aq_b)^j\bigr),\qquad j\geq1.
\]
In particular, freeness gives $\tau(X)=\tau(q_a)\tau(q_b)=c^2>0$.

\paragraph*{The moment transform}
We compute the law using the standard multiplication formula for the $S$-transform \citep[Definition~18.15, Remark~18.16, and Corollary~18.17]{nica2006lectures}.

For a compactly supported probability measure $\mu$ on $[0,\infty)$ with positive mean, define
\[
    \psi_\mu(z)
    =
    \int\frac{zx}{1-zx}\,\mu(\mathrm dx),
    \qquad
    S_\mu(w)
    =
    \frac{1+w}{w}\psi_\mu^{-1}(w).
\]
Here $\psi_\mu^{-1}$ is the local inverse near zero. It exists because
\[
    \psi_\mu'(0)=\int x\,\mu(\mathrm dx)>0.
\]

Both projections have law $(1-c)\delta_0+c\delta_1$. For this law,
\[
    \psi(z)=\frac{cz}{1-z},
    \qquad
    \psi^{-1}(w)=\frac{w}{c+w},
    \qquad
    S(w)=\frac{1+w}{c+w}.
\]
The projections are free and $q_a^{1/2}q_bq_a^{1/2}=X$. Hence the multiplication formula gives
\begin{equation}
\label{app:haar:geo:projection-s-transform}
    S_{\rho_c}(w)
    =
    \frac{(1+w)^2}{(c+w)^2}.
\end{equation}

\paragraph*{The Cauchy transform}
Let
\[
    G(z)=\int\frac1{z-x}\,\rho_c(\mathrm dx),
    \qquad
    w=zG(z)-1.
\]
The identity
\[
    zG(z)-1
    =
    \int\frac{x}{z-x}\,\rho_c(\mathrm dx)
    =
    \psi_{\rho_c}(1/z)
\]
shows that $\psi_{\rho_c}^{-1}(w)=1/z$ for $z$ near infinity. Substituting this into the definition of the $S$-transform gives
\[
    \frac{1+w}{zw}
    =
    \frac{(1+w)^2}{(c+w)^2}.
\]
Rearranging yields
\[
    z=\frac{(c+w)^2}{w(1+w)},
\]
and hence
\[
    (z-1)w^2+(z-2c)w-c^2=0.
\]

The discriminant is
\[
    (z-2c)^2+4c^2(z-1)
    =
    z[z-4c(1-c)].
\]
Put $\beta=4c(1-c)$ and take the branch of $\sqrt{z(z-\beta)}$ analytic off $[0,\beta]$ with $\sqrt{z(z-\beta)}/z\to1$ at infinity. Since $zG(z)\to1$, the required solution has $w\to0$. Using $\sqrt{z(z-\beta)}=z-\beta/2+O(z^{-1})$ shows that this selects the plus sign in the quadratic formula. Thus
\[
    w=
    \frac{-z+2c+\sqrt{z[z-4c(1-c)]}}
         {2(z-1)}.
\]
Since $G(z)=(1+w)/z$, this gives
\begin{equation}
\label{app:haar:geo:jacobi-cauchy}
    G(z)
    =
    \frac{
        z+2c-2+\sqrt{z[z-4c(1-c)]}
    }{2z(z-1)}.
\end{equation}
We derived \eqref{app:haar:geo:jacobi-cauchy} for $z$ near infinity. Both sides are analytic on $\mathbb C\setminus[0,1]$, so the identity theorem extends the formula to this entire domain.

\paragraph*{The density and the atoms}
For $0<x<\beta$, the boundary value of the chosen square root from the upper half-plane is $i\sqrt{x(\beta-x)}$. Since $x-1<0$, the Stieltjes inversion formula gives
\[
    -\frac1\pi\operatorname{Im}G(x+i0)
    =\frac{\sqrt{x(\beta-x)}}{2\pi x(1-x)} .
\]
The boundary values converge uniformly on compact subintervals of $(0,\beta)$, so inversion on each such interval gives precisely this density. On $(\beta,1)$, when nonempty, the transform extends analytically across the real axis and is real there. Thus any remaining mass must lie in $\{0,\beta,1\}$.

For $z<0$, the function $x\mapsto z/(z-x)$ lies in $[0,1]$ on the support of $\rho_c$ and converges to $\1_{\{0\}}(x)$ as $z\uparrow0$. Similarly, $(z-1)/(z-x)$ converges boundedly to $\1_{\{1\}}(x)$ as $z\downarrow1$ from above. Dominated convergence and \eqref{app:haar:geo:jacobi-cauchy} therefore give
\[
\begin{aligned}
    \rho_c(\{0\})
    &=
    \lim_{z\to0^-}zG(z)
    =1-c,\\
    \rho_c(\{1\})
    &=
    \lim_{z\to1^+}(z-1)G(z)\\
    &=
    \frac{2c-1+|2c-1|}{2}
    =(2c-1)_+.
\end{aligned}
\]
Here $\sqrt{1-\beta}=|2c-1|$. When $\beta<1$, the denominator in \eqref{app:haar:geo:jacobi-cauchy} is nonzero at $\beta$ and the square root tends to zero. Hence $G(\beta+i\eta)$ stays bounded as $\eta\downarrow0$, and
\[
    \rho_c(\{\beta\})=\lim_{\eta\downarrow0}i\eta G(\beta+i\eta)=0.
\]
When $\beta=1$, the calculation at one already gives zero mass there. This accounts for the entire measure. Removing $(1-c)\delta_0$ and dividing by $c$ gives the probability measure $\nu_c$ in \eqref{eq:haar-angle-law}.
\end{proof}

\subsubsection{Proof of Corollary~\ref{cor:haar-angles}}
\label{supp:proof-angles}

\begin{proof}
Each normalized Hermite polynomial in \eqref{eq:haar-hermite} is odd and nonzero. Lemma~\ref{app:haar:geo:full-rank} therefore shows that every $A_a$ has column rank $m$ almost surely for all sufficiently large $n$. Since there are finitely many transforms, this holds simultaneously for all $a$. The frame $O$ has column rank $m$ by definition.

\paragraph*{From a pair of subspaces to a matrix product}
Write $Q_0=P$ and fix distinct $a,b\in\{0,\ldots,k\}$. Choose $n\times m$ matrices $U_a,U_b$ with orthonormal columns spanning the two subspaces, so $Q_i=U_iU_i^\top$ for $i=a,b$. By the singular value characterization of principal angles, the singular values of $U_a^\top U_b$ are the numbers $\cos\theta_{i,n}$. In the basis $U_a$, the compression of $Q_aQ_bQ_a$ to $\operatorname{ran}(Q_a)$ is
\[
    U_a^\top Q_aQ_bQ_a U_a
     =U_a^\top U_bU_b^\top U_a
     =(U_a^\top U_b)(U_a^\top U_b)^\top .
\]
Its eigenvalues are therefore $\cos^2\theta_{1,n},\ldots,\cos^2\theta_{m,n}$. On $\operatorname{ran}(Q_a)^\perp$ the product vanishes. Thus, if $\mu_{a,b,n}$ denotes the empirical spectral measure of the ambient $n\times n$ product and
\[
    \nu_{a,b,n}=\frac1m\sum_{i=1}^m\delta_{\cos^2\theta_{i,n}},
\]
then
\[
    \mu_{a,b,n}=(1-c_n)\delta_0+c_n\nu_{a,b,n}.
\]
The first term accounts for the $n-m$ dimensions outside $\operatorname{ran}(Q_a)$. Any zero eigenvalues of the compression itself are included in $\nu_{a,b,n}$.

\paragraph*{Moments of the squared cosines}
By part~\textnormal{(ii)} of Corollary~\ref{cor:haar-free}, the two projections have limiting trace $c$ and are asymptotically free. Their mixed traces therefore converge to the corresponding moments of two free projections $q_a,q_b$ of trace $c$, including when one of the subspaces is $\operatorname{ran}(O)$. For every integer $\ell\geq1$, the ambient measure identity gives
\begin{equation}
\label{app:haar:geo:angle-moments}
\begin{aligned}
    \frac1m\sum_{i=1}^m
        \cos^{2\ell}\theta_{i,n}
    &=
    \frac nm\,
    \tau_n\bigl[(Q_aQ_bQ_a)^\ell\bigr]\\
    &\xrightarrow{P}
    \frac1c\,
    \tau\bigl[(q_aq_bq_a)^\ell\bigr].
\end{aligned}
\end{equation}
By Lemma~\ref{app:haar:geo:two-projections}, $\rho_c=(1-c)\delta_0+c\nu_c$ is the law of $q_aq_bq_a$. Consequently,
\[
    \frac1c\tau\bigl[(q_aq_bq_a)^\ell\bigr]
     =\frac1c\int x^\ell\,\rho_c(\mathrm dx)
     =\int x^\ell\,\nu_c(\mathrm dx).
\]
The zeroth moments of $\nu_{a,b,n}$ and $\nu_c$ are both one.

\paragraph*{Weak convergence and the atom at one}
For a continuous function $g$ on $[0,1]$ and $\delta>0$, choose a polynomial $h$ with $\|g-h\|_\infty\leq\delta$ on that interval. Then
\[
    \left|\int g\,\mathrm d\nu_{a,b,n}-\int g\,\mathrm d\nu_c\right|
    \leq 2\delta+
    \left|\int h\,\mathrm d\nu_{a,b,n}-\int h\,\mathrm d\nu_c\right|.
\]
The last term tends to zero in probability by \eqref{app:haar:geo:angle-moments}. Letting $\delta\downarrow0$ proves weak convergence in probability.

We can also identify the limiting fraction of angles that are exactly zero. Their number is the dimension of the intersection of the two subspaces, so
\[
    \nu_{a,b,n}(\{1\})\geq\frac{(2m-n)_+}{m}
    \longrightarrow\frac{(2c-1)_+}{c}=\nu_c(\{1\}).
\]
For the upper bound, take $g_\delta(x)=(1-(1-x)/\delta)_+$ on $[0,1]$. This continuous function dominates $\1_{\{1\}}$ and decreases pointwise to it as $\delta\downarrow0$. Thus
\[
    \nu_{a,b,n}(\{1\})\leq\int g_\delta\,\mathrm d\nu_{a,b,n}
        \xrightarrow{P}\int g_\delta\,\mathrm d\nu_c .
\]
Letting $\delta\downarrow0$ gives the matching upper bound in probability.

\paragraph*{The case $c=1/2$}
Here $\nu_c$ has no atoms and has density
\[
    \frac1{\pi\sqrt{x(1-x)}},
    \qquad 0<x<1.
\]
The map $x\mapsto\arccos\sqrt x$ is continuous on $[0,1]$. It therefore transfers the weak convergence of the squared cosines to weak convergence of the angles themselves. Under the substitution $x=\cos^2\theta$, the limiting density becomes
\[
    \frac{
        2\sin\theta\cos\theta
    }{
        \pi\sqrt{\cos^2\theta(1-\cos^2\theta)}
    }
    =
    \frac2\pi,
    \qquad 0<\theta<\frac\pi2.
\]
This is the uniform distribution on $[0,\pi/2]$, completing the proof.
\end{proof}

\subsection{Overlap and Polynomial Spectral Consequences}
\label{app:haar:consequences}

Assume \eqref{eq:haar-aspect} and \eqref{eq:haar-hermite}, and write $c_n=m/n\to c\in(0,1)$. We first interpret the mixed trace of two projections in terms of the geometry of their ranges. We then show how the moment comparison in Section~\ref{app:haar:geo:section} determines the limiting eigenvalue distribution of a polynomial in the Gram matrices.

\begin{proposition}[Average overlap and distance between projections]
\label{prop:haar-projection-overlap}
Set $Q_0=P$ and fix distinct $a,b\in\{0,\ldots,k\}$. Then
\[
    \frac1m\operatorname{Tr}(Q_aQ_b)\longrightarrow c,
    \qquad
    \frac1n\|Q_a-Q_b\|_{\mathrm F}^2\longrightarrow 2c(1-c)
\]
in $L^1$ and in probability. For all sufficiently large $n$, let $v$ be uniform on the unit sphere of $\operatorname{ran}(Q_a)$ conditional on $(Q_a,Q_b)$. The overlap has the two equivalent expressions
\[
    \frac1m\operatorname{Tr}(Q_aQ_b)
    =\frac1m\sum_{i=1}^m\cos^2\theta_{i,n}
    =\E[\|Q_bv\|_2^2\mid Q_a,Q_b],
\]
where $\theta_{i,n}$ are the principal angles between the two ranges.
\end{proposition}

\begin{proof}
The frame $O$ has orthonormal columns, and Lemma~\ref{app:haar:geo:full-rank} gives full column rank for each polynomial image. Hence both projections have rank $m$ almost surely for all sufficiently large $n$. Thus $\tau_n(Q_a)=\tau_n(Q_b)=c_n$. Applying \eqref{eq:haar-asymp-free} to the two projections in part~\textnormal{(ii)} of Corollary~\ref{cor:haar-free} gives
\[
    \tau_n(Q_aQ_b)-c_n^2
    =\tau_n\bigl((Q_a-c_nI_n)(Q_b-c_nI_n)\bigr)
    \xrightarrow{P}0 .
\]
It follows that $\tau_n(Q_aQ_b)\to c^2$ in probability. To average over the $m$ dimensions of $\operatorname{ran}(Q_a)$, we divide by $c_n$ and obtain
\[
    \frac1m\operatorname{Tr}(Q_aQ_b)
       =\frac{\tau_n(Q_aQ_b)}{c_n}\xrightarrow{P}\frac{c^2}{c}=c.
\]
Since
\[
    \operatorname{Tr}(Q_aQ_b)=\operatorname{Tr}(Q_aQ_bQ_a),
    \qquad 0\preceq Q_aQ_bQ_a\preceq Q_a,
\]
this average lies in $[0,1]$, so its convergence to $c$ also holds in $L^1$. Symmetry and idempotence of the projections give
\begin{align*}
    \frac1n\|Q_a-Q_b\|_{\mathrm F}^2
    &=\tau_n(Q_a)+\tau_n(Q_b)-2\tau_n(Q_aQ_b)\\
    &=2c_n\left(1-\frac1m\operatorname{Tr}(Q_aQ_b)\right).
\end{align*}
This proves the second limit in both modes of convergence.

The restriction of $Q_aQ_bQ_a$ to $\operatorname{ran}(Q_a)$ has eigenvalues $\cos^2\theta_{i,n}$, as shown in the proof of Corollary~\ref{cor:haar-angles}. Averaging them gives the first expression for the overlap. For the second, condition on $(Q_a,Q_b)$ and choose an orthonormal basis $U_a$ of $\operatorname{ran}(Q_a)$. Then $v=U_a u$ with $u$ uniform on the unit sphere in $\mathbb R^m$. Rotational invariance makes its second moment a scalar multiple of $I_m$, and $\|u\|_2=1$ fixes the scalar at $1/m$. Hence
\[
    \E[vv^\top\mid Q_a,Q_b]=\frac1m U_aU_a^\top=\frac1m Q_a .
\]
Taking the trace against $Q_b$ yields the claim since $\|Q_bv\|_2^2=v^\top Q_bv$.
\end{proof}

\begin{proposition}[Spectra of matrix polynomials]
\label{prop:haar-polynomial-spectra}
Let $D_{1,n},\ldots,D_{s,n}$ satisfy the assumptions on the deterministic family in Corollary~\ref{cor:haar-free}, allowing $s=0$. Fix a self-adjoint noncommutative polynomial $\mathcal P$ in the matrices below and their transposes. Set
\begin{align*}
    T_n&=\mathcal P(P,S_1,\ldots,S_k,D_{1,n},\ldots,D_{s,n}),\\
    \widetilde T_n&=\mathcal P(P,\widetilde S_1,\ldots,\widetilde S_k,
                              D_{1,n},\ldots,D_{s,n}),
\end{align*}
where $\widetilde S_a=G_aG_a^\top/n$ is the Gaussian reference Gram matrix for each $a=1,\ldots,k$. The empirical eigenvalue distributions of $T_n$ and $\widetilde T_n$ converge weakly in probability to the same deterministic, compactly supported law $\mu_{\mathcal P}$. For each integer $r\geq0$, both $\tau_n(T_n^r)$ and $\tau_n(\widetilde T_n^r)$ converge in $L^1$ to the $r$th moment of $\mu_{\mathcal P}$.
In particular, if $k\geq2$, the empirical eigenvalue distribution of $S_1+S_2$ converges weakly in probability to $\pi_{2c}$.
\end{proposition}

\begin{proof}
In the notation of Section~\ref{app:haar:geo:section}, let $\mu_{\mathcal P}$ be the spectral law of
\[
    t=\mathcal P(p,s_1,\ldots,s_k,d_1,\ldots,d_s).
\]
The operator $t$ is bounded and self-adjoint, so $\mu_{\mathcal P}$ is supported on $[-K,K]$ for some $K>0$. For each fixed $r$, expanding $\mathcal P^r$ expresses both normalized traces as finite linear combinations of word traces. The proof of Corollary~\ref{cor:haar-free} gives $L^1$ convergence of each word trace to the same limit in the two models. Summing with the coefficients of $\mathcal P^r$ gives, for $B_n=T_n$ or $\widetilde T_n$,
\[
    \tau_n(B_n^r)\xrightarrow{L^1}\tau(t^r)
      =\int x^r\,\mu_{\mathcal P}(\mathrm dx).
\]

\paragraph*{Controlling eigenvalues outside a fixed interval}
Let $\mu_n$ denote the empirical eigenvalue distribution of $B_n$. To pass from moments to continuous test functions, we need to control the error of a polynomial approximation outside the interval where it is constructed. Fix $R>K$. For any even integer $d\geq0$ and integer $j\geq1$,
\[
    \int_{|x|>R}|x|^d\,\mu_n(\mathrm dx)
    \leq R^{-2j}\int x^{d+2j}\,\mu_n(\mathrm dx).
\]
Taking expectations and using moment convergence at the fixed even order $d+2j$ gives
\begin{align*}
    \limsup_{n\to\infty}\E\int_{|x|>R}|x|^d\,\mu_n(\mathrm dx)
    &\leq R^{-2j}\int x^{d+2j}\,\mu_{\mathcal P}(\mathrm dx)\\
    &\leq K^d(K/R)^{2j}.
\end{align*}
The left side is independent of $j$. Letting $j\to\infty$ shows that it vanishes. The case $d=0$ controls the fraction of eigenvalues outside $[-R,R]$, and the higher even powers control the contribution of any fixed polynomial there.

\paragraph*{Weak convergence}
Let $g$ be a bounded continuous function on $\mathbb R$. For $\delta>0$, choose a polynomial $h$ with $\sup_{|x|\leq R}|g(x)-h(x)|\leq\delta$. Since $\mu_{\mathcal P}$ is supported on $[-K,K]$, we have
\begin{align*}
    \left|\int g\,\mathrm d\mu_n-\int g\,\mathrm d\mu_{\mathcal P}\right|
    &\leq 2\delta+
       \left|\int h\,\mathrm d\mu_n-\int h\,\mathrm d\mu_{\mathcal P}\right|\\
    &\quad+\int_{|x|>R}|g(x)-h(x)|\,\mu_n(\mathrm dx).
\end{align*}
The polynomial term tends to zero in $L^1$ by the moment comparison. Choosing an even integer $d$ at least as large as the degree of $h$ gives $|g(x)-h(x)|\leq C(1+|x|^d)$ for a constant depending on $g$ and $h$. The tail bounds at orders $0$ and $d$ therefore show that the last term also tends to zero in $L^1$. Taking expectations, letting $n\to\infty$, and then letting $\delta\downarrow0$ gives convergence of the integrals in $L^1$, hence in probability. This proves the asserted weak convergence.

\paragraph*{The sum of two Gram matrices}
For $S_1+S_2$, the reference model identifies the common limiting law directly. Concatenate the independent Gaussian matrices to form $G=[G_1,G_2]$. Then $G$ has $n$ rows and $2m$ columns with independent standard Gaussian entries, and
\[
    \widetilde S_1+\widetilde S_2
    =\frac1n GG^\top
    =\frac{2m}{n}\,\frac{GG^\top}{2m}.
\]
Since $2m/n\to2c$, the Marchenko--Pastur theorem with the normalization in Section~\ref{app:haar-preliminaries} gives the limiting law $\pi_{2c}$. The comparison just proved transfers this law to $S_1+S_2$.
\end{proof}

\clearpage
\section[Proofs for Section~\ref*{sec:network-application}]{Proofs for Section~\ref{sec:network-application}}\label{app:network-proofs}
We first establish the conditional moment estimates for the centered features and their probes. We then apply Theorem~\ref{thm:abstract-marked-ge} to fresh-observation columns. A finite-rank resolvent identity restores the common featurewise mean, and uniform integrability removes clipping from the response probes, completing the proof of Theorem~\ref{thm:gaussian-equivalence}. Section~\ref{app:network-risk-proof} then relates the ridge fits to prediction on a fresh observation and proves Theorem~\ref{thm:network-risk-transfer}. Section~\ref{app:mean-example} gives the details of Example~\ref{ex:network-mean-gcv}.

Section~\ref{app:supp-moment-bounds} collects the probability and moment bounds. In Section~\ref{app:quadratic-kernel-proof}, we prove a rank-one approximation for the matrix of squared pairwise covariances of the initial bulk preactivations, with its diagonal set to zero. In Section~\ref{supp:feature-row-moments}, we establish the moment estimates for fresh feature rows. Finally, in Section~\ref{supp:fresh-comparison-inputs}, we prove Lemma~\ref{lem:ge-fresh-comparison-inputs}, which verifies the six conditions of Assumption~\ref{def:abstract-ge-assumptions} and thereby allows us to apply Theorem~\ref{thm:abstract-marked-ge} to the centered feature matrices and their associated probes.

\subsection{Reference Bulk Features and Model-Specific Inputs}

Unless otherwise stated, we impose the model, initialization, scaling, and activation assumptions of Theorem~\ref{thm:gaussian-equivalence}, including the overlap condition except when verifying it for the one-step model. We specify additional conditions for the probes and responses where needed. The one-step verification also uses the loss assumption. The Hermite and Wick identities used below are found in Appendix~A of \citet{young2026features}.

\subsubsection{Compatibility of the Feature Expansion and Gaussian Surrogate}
\label{app:network-coefficients}

The variance-matching identity in Lemma~18 of \citet{young2026features} gives the coefficients in \eqref{eq:main-variance-matched-reference}. For $s,t\ge0$, we have
\begin{equation}
\label{eq:H-effective-coefficients}
\begin{aligned}
    \widetilde c_k(s,t)
    &=\sum_{p=0}^{\lfloor(L-k)/2\rfloor}
        \frac{(k+2p)!}{2^p p!k!}
        c_{k+2p}^{\sqrt s}(t-s)^p,
    &&0\le k\le L,\\
    \widetilde c_{k,j}&=\widetilde c_k(\tau_j^2,\bar\tau_j^2).
\end{aligned}
\end{equation}
In particular, the coefficient $\widetilde c_{0,j}$ includes the constant contributions from higher even degrees. These are the bulk coefficients $\boldsymbol\psi_{0,k}^{[v_C]}$ of the polynomial hierarchy in equation~(5) of \citet{young2026features}.

We next record the coefficient regularity that we need for the comparison. For $\tau>0$, each map $\tau\mapsto c_k^\tau$ is continuous. To see this, we write the Gaussian expectation in terms of a standard normal variable and use the scaling rule for generalized Hermite polynomials. Since $\sigma$ has a bounded derivative, continuity follows by dominated convergence. At zero variance, $c_0^0=\sigma(0)$, $c_1^0=\sigma'(0)$, and Assumption~\ref{assumption:activation} gives finite limits for the remaining coefficients. Thus, by \eqref{eq:H-effective-coefficients}, for every fixed $T<\infty$ we have
\begin{equation}
\label{eq:fresh-ge-coefficient-regularity}
\begin{aligned}
    \max_{0\le k\le L}
    \sup_{s,t\in[0,T]}
    \left(
        |c_k^{\sqrt s}|+|\widetilde c_k(s,t)|
    \right)
    &\le C_{L,T},\\
    c_k^{\sqrt{\cdot}}\in C([0,T]),
    \qquad
    \widetilde c_k\in C([0,T]^2),
    &\qquad 0\le k\le L,
\end{aligned}
\end{equation}
for a deterministic $C_{L,T}<\infty$. The coefficient maps are consequently uniformly continuous on these compact domains.

For later use, recall the matched Hermite covariance identity \citep[Proposition~17]{young2026features}:
\[
    \mathbb E\!\left[
        \operatorname{He}_j^\tau(Z)
        \operatorname{He}_k^{\tau'}(Z')
    \right]
    =j!c^j\mathbf1_{\{j=k\}},
\]
whenever $(Z,Z')$ is jointly centered Gaussian with variances $\tau^2,(\tau')^2$ and covariance $c$.

For a generic spherical weight, the corresponding variances and coefficients are
\[
\begin{aligned}
    \tau(w)^2&=w^\top\Sigma w,\qquad
    \bar\tau(w)^2=\rho^2w^\top\Sigma_Bw,\\
    \widetilde c_k(w)&=\widetilde c_k(\tau(w)^2,\bar\tau(w)^2).
\end{aligned}
\]
For the centered notation used in the proofs, define
\[
    F_B^\circ\coloneqq F_B-\mathbf1_nc_0^\top,
    \qquad
    \widetilde F_B^\circ\coloneqq
    \widetilde F_B-\mathbf1_nc_0^\top,
\]
and set
\[
\begin{aligned}
    h_w(x_B)
    &=\sum_{k=1}^L\widetilde c_k(w)
      \operatorname{He}_k^{\bar\tau(w)}(\rho x_B^\top w),\\
    \widetilde g_j^\circ
    &=\rho\widetilde c_{1,j}\widetilde X_Bw_j^{(0)}
      +\widetilde c_{>1,j}z_j+\boldsymbol\mu_n.
\end{aligned}
\]
Then $\mu(x_B)=\mathbb E_w[h_w(x_B)]$ and $\widetilde F_B=[\widetilde g_1^\circ,\ldots,\widetilde g_m^\circ] +\mathbf1_nc_0^\top$, in agreement with the entrywise definition.

\subsubsection{Probe Geometry and Coefficient Bounds}
\label{supp:probe-geometry}

\begin{lemma}[Operator norm of the spherical initialization]
\label{lem:ge-initialization-operator-norm}
Under the spherical initialization of Section~\ref{subsec:network-model}, the proportional scaling \eqref{eq:proportional}, the bulk covariance bound \eqref{eq:bulk-covariance-bound}, and $|\rho|=O(1)$,
\begin{equation}
\label{eq:ge-initialization-operator-norm}
    \|\rho W_0\Sigma_B^{1/2}\|_{\mathrm{op}}=O_P(1).
\end{equation}
\end{lemma}
\begin{proof}
Represent the spherical rows as $w_j^{(0)}=g_j/\|g_j\|_2$, with $g_j$ independent standard Gaussian vectors in $\mathbb R^d$. The matrix $G$ with rows $g_j^\top$ satisfies $\|G\|_{\mathrm{op}}=O_P(\sqrt m+\sqrt d)$, and Gaussian norm concentration gives $\min_{j\le m}\|g_j\|_2\ge\sqrt d/2$ with probability tending to one. Since $m\asymp d$, we obtain $\|W_0\|_{\mathrm{op}}=O_P(1)$ and hence \eqref{eq:ge-initialization-operator-norm}.
\end{proof}

\begin{lemma}[Overlap with the probe coordinates]
\label{lem:ge-fresh-direction-overlap}
Under the one-step model of Section~\ref{subsec:network-one-step} and Assumption~\ref{assumption:loss}, the overlap condition \eqref{eq:ge-fresh-probe-overlap} holds.
\end{lemma}

\begin{proof}
Since \(q\) is deterministic and \(\|\Sigma_B\|_{\operatorname{op}}=O(1)\), we have \(\|\Sigma_Bq\|_2=O(1)\). Spherical concentration and a union bound over \(j\le m\) therefore give
    \[
        \max_{j\le m}
        \left|(w_j^{(0)})^\top\Sigma_Bq\right|
        =
        O_P\!\left(\sqrt{\frac{\log m}{d}}\right).
    \]
By proportional scaling, this gives an upper bound of \(n^{-1/2+o(1)}\) with probability \(1-o(1)\). Multiplication by \(\rho=O(1)\) preserves this bound.

It remains to control the term involving \(b_n\), which depends on the initialization. Let \(f^{(-j)}\) denote the initialized network with hidden unit \(j\) removed, and define
    \[
        r_i^{(-j)}
        =
        -\partial_2\ell\!\left(y_i,f^{(-j)}(x_i)\right),
        \qquad
        b_n^{(-j)}
        =
        \frac1nX_B^\top r^{(-j)}.
    \]
Conditional on \((X,X_B,y)\), \(a_{\mathrm{out}}\), and the initialized weights other than \(w_j^{(0)}\), the vector \(b_n^{(-j)}\) is fixed, while \(w_j^{(0)}\) remains uniform on \(\mathbb S^{d-1}\). Moreover,
    \[
        \begin{aligned}
            \left\|
                \frac{
                    \Sigma_Bb_n^{(-j)}
                }{
                    1+\|\Sigma_B^{1/2}b_n^{(-j)}\|_2
                }
            \right\|_2
            &\le
            \|\Sigma_B^{1/2}\|_{\operatorname{op}}
            \frac{
                \|\Sigma_B^{1/2}b_n^{(-j)}\|_2
            }{
                1+\|\Sigma_B^{1/2}b_n^{(-j)}\|_2
            }\\
            &\le
            \|\Sigma_B^{1/2}\|_{\operatorname{op}}.
        \end{aligned}
    \]
Applying spherical concentration conditionally and then taking a union bound over \(j\le m\) yields
    \[
        \max_{j\le m}
        \frac{
            \left|
                \rho(w_j^{(0)})^\top\Sigma_Bb_n^{(-j)}
            \right|
        }{
            1+\|\Sigma_B^{1/2}b_n^{(-j)}\|_2
        }
        \le
        n^{-1/2+o(1)}
    \]
with probability \(1-o(1)\).

We next replace \(b_n^{(-j)}\) by \(b_n\). For each observation \(i\),
    \[
        f_{W_0}(x_i)-f^{(-j)}(x_i)
        =
        \gamma_m(a_{\mathrm{out}})_j
        \sigma\!\left(x_i^\top w_j^{(0)}\right).
    \]
The Lipschitz condition on \(\partial_2\ell\) gives
    \[
        \left|r_i-r_i^{(-j)}\right|
        \le
        C_\ell\gamma_m
        \left|\sigma\!\left(x_i^\top w_j^{(0)}\right)\right|,
    \]
since \(|(a_{\mathrm{out}})_j|=1\). Taking the Euclidean norm over \(i\) yields
    \[
        \|r_{\mathrm{tr}}-r^{(-j)}\|_2
        \le
        C_\ell\gamma_m
        \left\|\sigma(Xw_j^{(0)})\right\|_2.
    \]
Let \(C_\sigma\) denote a Lipschitz constant for \(\sigma\). Using \(X=X_B+n^\nu zq^\top\), we obtain
    \[
        \begin{aligned}
            \left\|\sigma(Xw_j^{(0)})\right\|_2
            &\le
            |\sigma(0)|\sqrt n
            +C_\sigma\left\|Xw_j^{(0)}\right\|_2\\
            &\le
            |\sigma(0)|\sqrt n
            +C_\sigma\|X_B\|_{\operatorname{op}}
            +C_\sigma n^\nu\|z\|_2
                \left|q^\top w_j^{(0)}\right|.
        \end{aligned}
    \]
The bounded bulk covariance and proportional scaling give \(\|X_B\|_{\operatorname{op}}=O_P(\sqrt n)\). Gaussian and spherical concentration also give
    \[
        \|z\|_2=O_P(\sqrt n),
        \qquad
        \max_{j\le m}|q^\top w_j^{(0)}|
        =
        O_P\!\left(\sqrt{\frac{\log m}{d}}\right).
    \]
Since \(m\asymp d\asymp n\) and \(\nu<1/2\),
    \[
        n^\nu\|z\|_2
        \max_{j\le m}|q^\top w_j^{(0)}|
        =
        O_P\!\left(n^\nu\sqrt{\log n}\right)
        \le n^{1/2+o(1)}.
    \]
Consequently,
    \[
        \max_{j\le m}
        \left\|\sigma(Xw_j^{(0)})\right\|_2
        \le n^{1/2+o(1)}.
    \]

Under the network scaling in Section~\ref{subsec:network-one-step}, \(\gamma_m\asymp m^{-1/2}\) or \(\gamma_m\asymp m^{-1}\). In either case, \(\gamma_m\le n^{-1/2+o(1)}\), so
    \[
        \max_{j\le m}
        \|r_{\mathrm{tr}}-r^{(-j)}\|_2
        \le
        C_\ell\gamma_m
        \max_{j\le m}
        \left\|\sigma(Xw_j^{(0)})\right\|_2
        \le n^{o(1)}.
    \]
Since \(\|X_B\|_{\operatorname{op}}=O_P(\sqrt n)\),
    \[
        \max_{j\le m}\|b_n-b_n^{(-j)}\|_2
        \le
        \frac{\|X_B\|_{\operatorname{op}}}{n}
        \max_{j\le m}\|r_{\mathrm{tr}}-r^{(-j)}\|_2
        \le n^{-1/2+o(1)}.
    \]

The map \(u\mapsto u/(1+\|u\|_2)\) is \(1\)-Lipschitz. Applying this property with \(u=\Sigma_B^{1/2}b_n\) and \(u=\Sigma_B^{1/2}b_n^{(-j)}\), and using \(\rho=O(1)\), \(\|\Sigma_B\|_{\operatorname{op}}=O(1)\), and \(\|w_j^{(0)}\|_2=1\), gives
    \[
        \max_{j\le m}
        \left|
            \frac{
                \rho(w_j^{(0)})^\top\Sigma_Bb_n
            }{
                1+\|\Sigma_B^{1/2}b_n\|_2
            }
            -
            \frac{
                \rho(w_j^{(0)})^\top\Sigma_Bb_n^{(-j)}
            }{
                1+\|\Sigma_B^{1/2}b_n^{(-j)}\|_2
            }
        \right|
        \le n^{-1/2+o(1)}.
    \]
Combining this estimate with the bound for \(b_n^{(-j)}\) proves the asserted overlap bound.
\end{proof}

\begin{lemma}[Centering and symmetry of reference features]
\label{lem:ge-fresh-centering}
Suppose the model and sampling conditions of Section~\ref{subsec:network-model} and Assumption~\ref{assumption:activation} hold. Each of \(F_B^\circ\) and \(\widetilde F_B^\circ\) has independent, centered rows conditional on \(\mathscr G_n\). Moreover, \(\mu(-x_B)=\mu(x_B)\), and for every \(a\in[n]\),
\[
    \mathbb E\!\left[
        (\boldsymbol\mu_n)_a
        \,\middle|\,\mathscr G_n
    \right]=0,
    \qquad
    \mathbb E\!\left[
        \widetilde x_{B,a}(\boldsymbol\mu_n)_a
        \,\middle|\,\mathscr G_n
    \right]=0.
\]
\end{lemma}
\begin{proof}
By \eqref{eq:main-variance-matched-reference}, removing the degree-zero term gives $(F_B^\circ)_{a,j}=h_{w_j^{(0)}}(\widetilde x_{B,a})$. Thus the conditional mean is zero by the matched Hermite covariance identity, since each term has positive degree.

For each fixed $n$, continuity and \eqref{eq:fresh-ge-coefficient-regularity} bound the coefficients on the compact ranges of the variances $\tau(w)^2$ and $\bar\tau(w)^2$. Moreover, conditional on $\mathscr G_n,w$,
\[
    \mathbb E\!\left[\left|
      \operatorname{He}_k^{\bar\tau(w)}(\rho\widetilde x_{B,a}^\top w)
    \right|^2\,\middle|\,\mathscr G_n,w\right]
    =k!\bar\tau(w)^{2k}.
\]
Cauchy--Schwarz and conditional Fubini's theorem therefore give $\mathbb E[(\boldsymbol\mu_n)_a\mid\mathscr G_n]=0$ from the same matched identity, applied inside the spherical expectation defining $\mu$.

Both variances and the coefficients are unchanged when $w$ is replaced by $-w$. By parity of the Hermite polynomials \citep[Proposition~16]{young2026features}, averaging $h_w(x_B)$ over the sphere cancels the odd-degree terms. We obtain
\[
    \mu(x_B)=
    \sum_{\substack{2\le k\le L\\k\ \mathrm{even}}}
        \mathbb E_w\!\left[
            \widetilde c_k(w)
            \operatorname{He}_k^{\bar\tau(w)}(\rho x_B^\top w)
        \right].
\]
Each remaining term is even in $x_B$, so $\mu(-x_B)=\mu(x_B)$. Since $\mu$ is a polynomial of bounded degree and the bulk input is Gaussian, $x_B\mu(x_B)$ is integrable. This map is odd, so its expectation under the centered Gaussian law vanishes. In particular, the population correction is orthogonal to every linear surrogate feature.

The three terms of each entry of $\widetilde F_B^\circ$ (the linear feature, Gaussian noise, and population correction) now have conditional mean zero. Given $\mathscr G_n$, the input and surrogate noises are independent across observations, and each row depends only on variables for that observation. Both matrices therefore have independent, centered rows.
\end{proof}

\begin{lemma}[Bounds and concentration of reference coefficients]
\label{lem:ge-fresh-coefficients}
Suppose the model and sampling conditions of Section~\ref{subsec:network-model} and Assumption~\ref{assumption:activation} hold. Fix \(L\ge1\), and let \(w\sim\operatorname{Unif}(\mathbb S^{d-1})\) be independent of the initialization. There is a deterministic constant \(C_L<\infty\), independent of \(n\), such that
\begin{equation}
\label{eq:short-global-coeff}
    \sup_{\|w\|_2=1}
    \max_{1\le k\le L}
    |\widetilde c_k(w)|
    \le C_L.
\end{equation}
If \(L\ge2\), then
\begin{equation}
\label{eq:short-coeff-freezing}
    \max_{j\le m}
    \left|
        \widetilde c_{2,j}
        -\mathbb E_w[\widetilde c_2(w)]
    \right|
    =o_P(1),
\end{equation}
and
\begin{equation}
\label{eq:short-generic-freezing}
    \mathbb E_w\!\left[
        \left|
            \widetilde c_2(w)
            -\mathbb E_w[\widetilde c_2(w)]
        \right|^2
    \right]
    =o(1).
\end{equation}
\end{lemma}
\begin{proof}
We first establish a uniform bound on the positive-degree coefficients. The bounded derivative of $\sigma$ implies that \(c_\ell^\tau\) is continuous for \(\tau>0\). For \(\ell=1\), Gaussian integration by parts gives
    \[
        c_1^\tau
        =
        \mathbb E[\sigma'(\tau Z)]
        \longrightarrow \sigma'(0),
        \qquad Z\sim\mathcal N(0,1).
    \]
Assumption~\ref{assumption:activation} gives the finite limits at zero for \(2\le\ell\le L\). Thus the positive-degree coefficient maps extend continuously to zero and are bounded and uniformly continuous on every fixed compact variance interval.

In the change-of-variance formula \eqref{eq:H-effective-coefficients}, take $s=w^\top\Sigma w$ and $t=\rho^2w^\top\Sigma_Bw$. The bound \(|\rho|=O(1)\) in Section~\ref{subsec:network-model}, together with $\|\Sigma_B\|_2 = O(1)$, gives
    \[
        \sup_{\|w\|_2=1}
        \rho^2w^\top\Sigma_Bw
        \le
        \rho^2\|\Sigma_B\|_{\mathrm{op}}
        =O(1).
    \]
We bound the coefficient summands separately for \(w^\top\Sigma w\le1\) and \(w^\top\Sigma w>1\).

Suppose first that \(w^\top\Sigma w\le1\). As established above, the positive-degree coefficient maps extend continuously to \([0,1]\). Since \(1\le k+2p\le L\), this gives
    \[
        \left|
            c_{k+2p}^{\sqrt{w^\top\Sigma w}}
        \right|
        \le C_L.
    \]
Moreover, nonnegativity of the two variances gives
    \[
        \left|
            \rho^2w^\top\Sigma_Bw-w^\top\Sigma w
        \right|
        \le
        \rho^2w^\top\Sigma_Bw+w^\top\Sigma w
        \le
        \rho^2\|\Sigma_B\|_{\mathrm{op}}+1.
    \]
Combining these inequalities yields
    \[
        \left|
            c_{k+2p}^{\sqrt{w^\top\Sigma w}}
            \bigl(
                \rho^2w^\top\Sigma_Bw-w^\top\Sigma w
            \bigr)^p
        \right|
        \le
        C_L\bigl(\rho^2\|\Sigma_B\|_{\mathrm{op}}+1\bigr)^p
        \le C_L,
    \]
where the last inequality uses \(p\le L/2\) with \(L\) fixed, after enlarging \(C_L\).

For fixed \(w\) with \(w^\top\Sigma w>1\), let \(Z\sim\mathcal N(0,w^\top\Sigma w)\). The Rodrigues identity, equation~(18) of \citet{young2026features}, gives
    \[
        \operatorname{He}_\ell^{\sqrt{w^\top\Sigma w}}(z)
        e^{-z^2/(2w^\top\Sigma w)}
        =
        -(w^\top\Sigma w)\frac{d}{dz}
        \left[
            \operatorname{He}_{\ell-1}^{\sqrt{w^\top\Sigma w}}(z)
            e^{-z^2/(2w^\top\Sigma w)}
        \right].
    \]
Consequently, for \(Z\sim\mathcal N(0,w^\top\Sigma w)\),
    \[
        \begin{aligned}
            \mathbb E\!\left[
                \sigma(Z)
                \operatorname{He}_\ell^{\sqrt{w^\top\Sigma w}}(Z)
            \right]
            &=
            -\frac{w^\top\Sigma w}{\sqrt{2\pi w^\top\Sigma w}}
            \int_{\mathbb R}
                \sigma(z)\frac{d}{dz}
                \left[
                    \operatorname{He}_{\ell-1}^{\sqrt{w^\top\Sigma w}}(z)
                    e^{-z^2/(2w^\top\Sigma w)}
                \right]\,dz\\
            &=
            \frac{w^\top\Sigma w}{\sqrt{2\pi w^\top\Sigma w}}
            \int_{\mathbb R}
                \sigma'(z)
                \operatorname{He}_{\ell-1}^{\sqrt{w^\top\Sigma w}}(z)
                e^{-z^2/(2w^\top\Sigma w)}\,dz\\
            &=
            (w^\top\Sigma w)\,
            \mathbb E\!\left[
                \sigma'(Z)
                \operatorname{He}_{\ell-1}^{\sqrt{w^\top\Sigma w}}(Z)
            \right].
        \end{aligned}
    \]
The boundary term in the second equality vanishes: the bounded derivative gives
    \[
        |\sigma(z)|
        \le |\sigma(0)|+\|\sigma'\|_\infty|z|,
    \]
so the product of \(\sigma(z)\), the Hermite polynomial, and the Gaussian density tends to zero as \(z\to\pm\infty\). Dividing by \(\ell!(w^\top\Sigma w)^\ell\) yields
    \[
        c_\ell^{\sqrt{w^\top\Sigma w}}
        =
        \frac{1}{\ell!(w^\top\Sigma w)^{\ell-1}}
        \mathbb E\!\left[
            \sigma'(Z)
            \operatorname{He}_{\ell-1}^{\sqrt{w^\top\Sigma w}}(Z)
        \right].
    \]
The integration-by-parts step contributes the variance factor \(w^\top\Sigma w\). By matched Hermite orthogonality,
    \[
        \mathbb E\!\left[
            \left|
                \operatorname{He}_{\ell-1}^{\sqrt{w^\top\Sigma w}}(Z)
            \right|^2
        \right]
        =
        (\ell-1)!(w^\top\Sigma w)^{\ell-1}.
    \]
Thus Cauchy--Schwarz gives
    \[
        \begin{aligned}
            \left|c_\ell^{\sqrt{w^\top\Sigma w}}\right|
            &\le
            \frac{\|\sigma'\|_\infty}
                 {\ell!(w^\top\Sigma w)^{\ell-1}}
            \sqrt{(\ell-1)!(w^\top\Sigma w)^{\ell-1}}\\
            &=
            \frac{\|\sigma'\|_\infty\sqrt{(\ell-1)!}}{\ell!}
            (w^\top\Sigma w)^{(1-\ell)/2}
            \\
            & \le C_L(w^\top\Sigma w)^{(1-\ell)/2}.
        \end{aligned}
    \]
Since \(w^\top\Sigma w>1\),
    \[
        \begin{aligned}
            \left|
                \rho^2w^\top\Sigma_Bw-w^\top\Sigma w
            \right|
            &\le
            \rho^2\|\Sigma_B\|_{\mathrm{op}}+w^\top\Sigma w\\
            &\le
            \rho^2\|\Sigma_B\|_{\mathrm{op}}\,w^\top\Sigma w
            +w^\top\Sigma w\\
            &=
            \bigl(\rho^2\|\Sigma_B\|_{\mathrm{op}}+1\bigr)
            w^\top\Sigma w.
        \end{aligned}
    \]
The factor in parentheses is uniformly bounded since $|\rho|=O(1)$ and $\|\Sigma_B\|_{\mathrm{op}}=O(1)$. Consequently, for \(k\ge1\) and \(0\le p\le\lfloor(L-k)/2\rfloor\),
    \[
        \begin{aligned}
            \left|
                c_{k+2p}^{\sqrt{w^\top\Sigma w}}
                \bigl(
                    \rho^2w^\top\Sigma_Bw-w^\top\Sigma w
                \bigr)^p
            \right|
            &\le
            C_L(w^\top\Sigma w)^{(1-k-2p)/2}
            (w^\top\Sigma w)^p\\
            &=
            C_L(w^\top\Sigma w)^{(1-k)/2}
            \le C_L,
        \end{aligned}
    \]
where the last inequality uses \(k\ge1\) and \(w^\top\Sigma w>1\). Since \(L\) is fixed, the number of summands and their combinatorial factors are bounded in terms of \(L\). Combining this estimate with the case \(w^\top\Sigma w\le1\) proves \eqref{eq:short-global-coeff}, after enlarging \(C_L\).

We next compare the degree-two coefficients with their population average. Spherical concentration and a union bound over \(m\asymp d\) weights give
    \begin{equation}
        \label{eq:short-full-variance-concentration}
        \max_{j\le m}
        \left|
            (w_j^{(0)})^\top\Sigma w_j^{(0)}
            -\frac{\operatorname{Tr}\Sigma}{d}
        \right|
        =
        O_P\!\left(
            \sqrt{\frac{\log d}{d}}
            +\frac{n^{2\nu}\log d}{d}
        \right)
        =o_P(1),
    \end{equation}
and
    \begin{equation}
    \label{eq:short-bulk-variance-concentration}
        \max_{j\le m}
        \left|
            \rho^2(w_j^{(0)})^\top\Sigma_Bw_j^{(0)}
            -\frac{\rho^2\operatorname{Tr}\Sigma_B}{d}
        \right|
        =o_P(1).
    \end{equation}
By the triangle inequality,
    \begin{equation}
    \label{eq:short-variance-pair-comparison}
        \max_{j\le m}
        \left\{
            \left|
                (w_j^{(0)})^\top\Sigma w_j^{(0)}
                -w^\top\Sigma w
            \right|
            +
            \left|
                \rho^2(w_j^{(0)})^\top\Sigma_Bw_j^{(0)}
                -\rho^2w^\top\Sigma_Bw
            \right|
        \right\}
        =o_P(1).
    \end{equation}
Thus all these variance pairs lie in one fixed compact rectangle with probability tending to one.

By \eqref{eq:H-effective-coefficients}, both $\widetilde c_{2,j}$ and $\widetilde c_2(w)$ are given by the same map $\widetilde c_2$ evaluated at their respective variance pairs. Equation~\eqref{eq:short-variance-pair-comparison} shows that the differences between these arguments tend to zero in probability, uniformly over \(j\le m\).

As established above, each positive-degree coefficient map extends continuously to zero. The displayed finite sum is therefore uniformly continuous in its two variance arguments on the fixed compact rectangle. Applying this uniform continuity gives
    \begin{equation}
    \label{eq:short-joint-coefficient-comparison}
        \max_{j\le m}
        |\widetilde c_{2,j}-\widetilde c_2(w)|
        \xrightarrow{P}0
    \end{equation}
under the joint law of \(W_0\) and \(w\).

We first bound the difference from the population average. Since \(w\) is independent of \(W_0\), averaging over \(w\) leaves each \(\widetilde c_{2,j}\) fixed. Hence
    \begin{equation}
    \label{eq:short-coefficient-averaging}
        \begin{aligned}
            \mathbb E_{W_0}
            \max_{j\le m}
            \left|
                \widetilde c_{2,j}
                -\mathbb E_w\widetilde c_2(w)
            \right|
            &=
            \mathbb E_{W_0}
            \max_{j\le m}
            \left|
                \mathbb E_w\!\left[
                    \widetilde c_{2,j}-\widetilde c_2(w)
                \right]
            \right|\\
            &\le
            \mathbb E_{W_0,w}
            \max_{j\le m}
            |\widetilde c_{2,j}-\widetilde c_2(w)|.
        \end{aligned}
    \end{equation}

The bound \eqref{eq:short-global-coeff} places the maximum on the right between \(0\) and \(2C_L\). Splitting its expectation according to whether it exceeds \(\varepsilon>0\) gives
    \[
        \begin{aligned}
            \mathbb E_{W_0,w}
            \max_{j\le m}
            |\widetilde c_{2,j}-\widetilde c_2(w)|
            &\le
            \varepsilon
            +2C_L\,\mathbb P\!\left(
                \max_{j\le m}
                |\widetilde c_{2,j}-\widetilde c_2(w)|
                >\varepsilon
            \right)\\
            &=\varepsilon+o(1),
        \end{aligned}
    \]
by \eqref{eq:short-joint-coefficient-comparison}. Letting \(n\to\infty\) and then \(\varepsilon\downarrow0\), and substituting into \eqref{eq:short-coefficient-averaging}, yields
    \begin{equation}
    \label{eq:short-mean-coefficient-comparison}
        \mathbb E_{W_0}
        \max_{j\le m}
        \left|
            \widetilde c_{2,j}
            -\mathbb E_w\widetilde c_2(w)
        \right|
        =o(1).
    \end{equation}
Markov's inequality now proves \eqref{eq:short-coeff-freezing}.

To obtain \eqref{eq:short-generic-freezing}, we use \eqref{eq:short-mean-coefficient-comparison} once more. Both \(w_1^{(0)}\) and \(w\) are uniform on \(\mathbb S^{d-1}\). Moreover, \eqref{eq:short-global-coeff} gives
    \[
        \left|
            \widetilde c_{2,1}
            -\mathbb E_w\widetilde c_2(w)
        \right|
        \le
        |\widetilde c_{2,1}|
        +\mathbb E_w|\widetilde c_2(w)|
        \le 2C_L.
    \]
Therefore,
    \[
        \begin{aligned}
            \mathbb E_w\!\left[
                \left|
                    \widetilde c_2(w)
                    -\mathbb E_w\widetilde c_2(w)
                \right|^2
            \right]
            &=
            \mathbb E_{W_0}\!\left[
                \left|
                    \widetilde c_{2,1}
                    -\mathbb E_w\widetilde c_2(w)
                \right|^2
            \right]\\
            &\le
            2C_L\,\mathbb E_{W_0}
            \max_{j\le m}
            \left|
                \widetilde c_{2,j}
                -\mathbb E_w\widetilde c_2(w)
            \right|
            =o(1),
        \end{aligned}
    \]
where the last equality is \eqref{eq:short-mean-coefficient-comparison}.
\end{proof}

\subsubsection{Spherical Kernels and Conditional Covariance}
\label{supp:spherical-covariance}

The covariance calculation uses the following kernel estimate to identify the leading rank-one contribution of the quadratic Hermite component. The correction \(\mu\) retains this contribution in the surrogate.

\begin{lemma}[Quadratic spherical kernel]
    \label{lem:ge-quadratic-kernel}
Let $w_1^{(0)},\ldots,w_m^{(0)}$ be independent and uniform on $\mathbb S^{d-1}$, and let $\Sigma_B\in\mathbb R^{d\times d}$ be deterministic and positive semidefinite. Suppose
    \[
        m=O(d),
        \qquad
        \|\Sigma_B\|_{\operatorname{op}}=O(1),
        \qquad
        |\rho|=O(1).
    \]
Then, as $d\to\infty$,
    \begin{equation}
        \label{eq:short-quadratic-kernel}
        \left\|
            \left[
                \mathbf1_{\{i\ne j\}}
                \bigl(
                    \rho^2(w_i^{(0)})^\top
                    \Sigma_Bw_j^{(0)}
                \bigr)^2
            \right]_{i,j\le m}
            -
            \frac{\rho^4\operatorname{Tr}(\Sigma_B^2)}{d^2}
            \mathbf1_m\mathbf1_m^\top
        \right\|_{\operatorname{op}}
        =o_P(1).
    \end{equation}
\end{lemma}
The proof is given in Section~\ref{app:quadratic-kernel-proof}. It expands the kernel in centered outer products and controls the off-diagonal part of the resulting Gram matrix through the expected trace of its fourth power.

\begin{lemma}[Conditional covariance of a reference row]
\label{lem:ge-fresh-covariance}
Under the model and sampling conditions of Section~\ref{subsec:network-model} and the coefficient regularity condition~\eqref{eq:fresh-ge-coefficient-regularity}, each of $F_B^\circ$ and $\widetilde F_B^\circ$ has independent, centered rows conditional on $\mathscr G_n$. For every $a\in[n]$,
\[
    \left\|
        \operatorname{Cov}\!\left(
            (F_B^\circ)_{a,:}^{\top}
            \,\middle|\,\mathscr G_n
        \right)
        -
        \operatorname{Cov}\!\left(
            (\widetilde F_B^\circ)_{a,:}^{\top}
            \,\middle|\,\mathscr G_n
        \right)
    \right\|_{\operatorname{op}}
    \xrightarrow{P}0,
\]
and
\[
    \left\|
        \operatorname{Cov}\!\left(
            (F_B^\circ)_{a,:}^{\top}
            \,\middle|\,\mathscr G_n
        \right)
    \right\|_{\operatorname{op}}
    +
    \left\|
        \operatorname{Cov}\!\left(
            (\widetilde F_B^\circ)_{a,:}^{\top}
            \,\middle|\,\mathscr G_n
        \right)
    \right\|_{\operatorname{op}}
    =O_P(1).
\]
Finally, for every fixed $p\ge2$,
\[
    \left(
        \mathbb E\!\left[
            |(\boldsymbol\mu_n)_a|^p
            \,\middle|\,\mathscr G_n
        \right]
    \right)^{1/p}
    =O_P(d^{-1/2}).
\]
\end{lemma}
The degree-two Hermite term can produce a rank-one contribution to the covariance across hidden units. The shared correction $(\boldsymbol\mu_n)_a$ reproduces this contribution to leading order. Section~\ref{supp:row-covariance} gives the proof.

\subsection{Marked Moments and Concentration}

We first compare the marked feature means for polynomial and clipped-response probes. We then combine quadratic-form variance bounds with covariance matching to control the second marked moments.

\begin{lemma}[First marked moments]
    \label{lem:ge-fresh-first-marked-moments}
Suppose the assumptions of Theorem~\ref{thm:gaussian-equivalence} and the coefficient regularity condition \eqref{eq:fresh-ge-coefficient-regularity} hold. Let \(U\in\mathbb R^{n\times r}\) belong to the polynomial probe class of Section~\ref{subsec:network-comparison}. Then
    \[
        \max_{a\in[n]}
        \left\|
            \mathbb E\!\left[
                \left\{
                    (F_B^\circ)_{a,:}^{\top}
                    -
                    (\widetilde F_B^\circ)_{a,:}^{\top}
                \right\}U_{a,:}
                \,\middle|\,\mathscr G_n
            \right]
        \right\|_{\mathrm F}
        \xrightarrow{P}0.
    \]
If the response-probe assumptions of Theorem~\ref{thm:gaussian-equivalence} also hold, define, for fixed \(0<M<\infty\),
    \[
        \widetilde y_a^{(M)}
        =
        \max\{-M,\min\{\widetilde y_a,M\}\},
        \qquad a\in[n].
    \]
Then
    \[
        \max_{a\in[n]}
        \left\|
            \mathbb E\!\left[
                \left\{
                    (F_B^\circ)_{a,:}^{\top}
                    -
                    (\widetilde F_B^\circ)_{a,:}^{\top}
                \right\}\widetilde y_a^{(M)}
                \,\middle|\,\mathscr G_n
            \right]
        \right\|_2
        \xrightarrow{P}0.
    \]
These conclusions hold jointly for any fixed finite collection of probes.
\end{lemma}
The mark and its feature row use the same fresh observation. Wick pairings express their joint moment through overlaps with the probe directions for a polynomial mark, and averaging over spherical weights controls the corresponding moment for a clipped response. Section~\ref{supp:first-marked-moments} gives both calculations.

To compare second marked moments, we also need a variance bound for quadratic forms in a fresh feature row.

\begin{lemma}[Conditional quadratic-form variance]
    \label{lem:ge-fresh-quadratic-concentration}
Suppose the model and sampling conditions of Section~\ref{subsec:network-model} and the coefficient regularity condition \eqref{eq:fresh-ge-coefficient-regularity} hold. For every \(a\in[n]\) and every symmetric, \(\mathscr G_n\)-measurable matrix \(S\in\mathbb R^{m\times m}\),
    \[
        \operatorname{Var}\!\left(
            (F_B^\circ)_{a,:}
            S(F_B^\circ)_{a,:}^{\top}
            \,\middle|\,\mathscr G_n
        \right)
        +
        \operatorname{Var}\!\left(
            (\widetilde F_B^\circ)_{a,:}
            S(\widetilde F_B^\circ)_{a,:}^{\top}
            \,\middle|\,\mathscr G_n
        \right)
        \le
        O_P(1)\|S\|_{\mathrm F}^2.
    \]
The \(O_P(1)\) factor is \(\mathscr G_n\)-measurable and uniform in \(a\) and \(S\).
\end{lemma}
For the original features, the Gaussian Poincar\'e inequality controls the variance through the gradient in the fresh input. For the surrogate, the Gaussian quadratic-form variance formula and the fourth moment of the shared correction yield the same Frobenius-norm bound. Section~\ref{supp:quadratic-form-variance} gives the proof.

\begin{lemma}[Second moments with square-integrable marks]
    \label{lem:ge-fresh-square-integrable-marks}
Suppose the model and sampling conditions of Section~\ref{subsec:network-model} and the coefficient regularity condition \eqref{eq:fresh-ge-coefficient-regularity} hold. Let \((Q_a)_{a\in[n]}\) be conditionally square-integrable scalar marks satisfying
    \[
        \max_{a\in[n]}
        \|Q_a\|_{L^2(\,\cdot\mid\mathscr G_n)}
        =
        O_P(1).
    \]
Then
    \begin{equation}
        \label{eq:ge-fresh-general-second-mark-bound}
        \max_{a\in[n]}
        \frac1{\sqrt m}
        \left\|
            \mathbb E\!\left[
                \left\{
                    (F_B^\circ)_{a,:}^{\top}
                    (F_B^\circ)_{a,:}
                    -
                    (\widetilde F_B^\circ)_{a,:}^{\top}
                    (\widetilde F_B^\circ)_{a,:}
                \right\}Q_a
                \,\middle|\,\mathscr G_n
            \right]
        \right\|_{\mathrm F}
        \xrightarrow{P}0.
    \end{equation}
\end{lemma}
\begin{proof}[Proof of Lemma~\ref{lem:ge-fresh-square-integrable-marks}]
Fix \(a\in[n]\), and abbreviate
    \[
        h=(F_B^\circ)_{a,:}^{\top},
        \qquad
        \widetilde h
        =(\widetilde F_B^\circ)_{a,:}^{\top}.
    \]

Let \(Q\) be any conditionally square-integrable scalar mark. For every symmetric, \(\mathscr G_n\)-measurable matrix \(S\), conditional Cauchy--Schwarz gives
    \[
        \begin{aligned}
            &\left|
                \mathbb E\!\left[
                    \left(
                        h^\top Sh
                        -
                        \mathbb E[h^\top Sh\mid\mathscr G_n]
                    \right)Q
                    \,\middle|\,\mathscr G_n
                \right]
            \right| \le
            \operatorname{Var}\!\left(
                h^\top Sh
                \,\middle|\,\mathscr G_n
            \right)^{1/2}
            \|Q\|_{L^2(\,\cdot\mid\mathscr G_n)}.
        \end{aligned}
    \]
By Lemma~\ref{lem:ge-fresh-quadratic-concentration}, the right-hand side is bounded by
    \[
        O_P(1)\|S\|_{\mathrm F}
        \|Q\|_{L^2(\,\cdot\mid\mathscr G_n)},
    \]
with the \(O_P(1)\) factor uniform in \(S\).

We now convert this scalar bound into a matrix bound. The Frobenius norm of a symmetric matrix equals the supremum of its trace pairings with symmetric matrices of unit Frobenius norm. Since \(h\) is conditionally centered by Lemma~\ref{lem:ge-fresh-centering}, and \(\operatorname{Tr}(Shh^\top)=h^\top Sh\), this identity gives
    \[
        \begin{aligned}
            \left\|
                \mathbb E\!\left[
                    \left(
                        hh^\top
                        -
                        \operatorname{Cov}(h\mid\mathscr G_n)
                    \right)Q
                    \,\middle|\,\mathscr G_n
                \right]
            \right\|_{\mathrm F} &=
            \sup_{\substack{
                S=S^\top\\
                \|S\|_{\mathrm F}=1
            }}
            \left|
                \mathbb E\!\left[
                    \left(
                        h^\top Sh
                        -
                        \mathbb E[h^\top Sh\mid\mathscr G_n]
                    \right)Q
                    \,\middle|\,\mathscr G_n
                \right]
            \right|\\
            &\le
            O_P(1)\|Q\|_{L^2(\,\cdot\mid\mathscr G_n)}.
        \end{aligned}
    \]
The supremum is taken under each conditional law, and its maximizing matrix can be chosen \(\mathscr G_n\)-measurably by normalizing the symmetric matrix on the left. The same argument gives the corresponding bound with \(h\) replaced by \(\widetilde h\).

Separate each outer product into its centered part and conditional covariance:
    \[
        \begin{aligned}
            \mathbb E\!\left[
                (hh^\top-\widetilde h\widetilde h^\top)Q
                \,\middle|\,\mathscr G_n
            \right]
            &=
            \mathbb E\!\left[
                \left(
                    hh^\top
                    -
                    \operatorname{Cov}(h\mid\mathscr G_n)
                \right)Q
                \,\middle|\,\mathscr G_n
            \right]\\
            &\qquad\qquad-
            \mathbb E\!\left[
                \left(
                    \widetilde h\widetilde h^\top
                    -
                    \operatorname{Cov}(\widetilde h\mid\mathscr G_n)
                \right)Q
                \,\middle|\,\mathscr G_n
            \right]\\
            &\qquad\qquad+
            \left(
                \operatorname{Cov}(h\mid\mathscr G_n)
                -
                \operatorname{Cov}(\widetilde h\mid\mathscr G_n)
            \right)
            \mathbb E[Q\mid\mathscr G_n].
        \end{aligned}
    \]
The first two terms have the Frobenius bounds just established. For the last term, conditional Cauchy--Schwarz gives
    \[
        |\mathbb E[Q\mid\mathscr G_n]|
        \le
        \|Q\|_{L^2(\,\cdot\mid\mathscr G_n)}.
    \]
For the covariance difference, the bound \(\|A\|_{\mathrm F} \le\sqrt m\,\|A\|_{\operatorname{op}}\) for \(m\times m\) matrices and Lemma~\ref{lem:ge-fresh-covariance} give
    \[
        \begin{aligned}
            \frac1{\sqrt m}
            \left\|
                \operatorname{Cov}(h\mid\mathscr G_n)
                -
                \operatorname{Cov}(\widetilde h\mid\mathscr G_n)
            \right\|_{\mathrm F}\le
            \left\|
                \operatorname{Cov}(h\mid\mathscr G_n)
                -
                \operatorname{Cov}(\widetilde h\mid\mathscr G_n)
            \right\|_{\operatorname{op}}
            \xrightarrow{P}0.
        \end{aligned}
    \]
Applying the triangle inequality, dividing by \(\sqrt m\), and using the covariance convergence above, we obtain
    \[
        \frac1{\sqrt m}
        \left\|
            \mathbb E\!\left[
                (hh^\top-\widetilde h\widetilde h^\top)Q
                \,\middle|\,\mathscr G_n
            \right]
        \right\|_{\mathrm F}
        \le
        o_P(1)\|Q\|_{L^2(\,\cdot\mid\mathscr G_n)}.
    \]
The \(o_P(1)\) factor is uniform in \(a\) and the choice of \(Q\).

Taking \(Q=Q_a\), using the assumed uniform conditional \(L^2\) bound, and taking the maximum over \(a\in[n]\) proves the assertion.
\end{proof}

\begin{lemma}[Marked moment matching]
\label{lem:ge-fresh-marked-moments}
Suppose the assumptions of Theorem~\ref{thm:gaussian-equivalence} and the coefficient regularity condition \eqref{eq:fresh-ge-coefficient-regularity} hold. Let \(U\in\mathbb R^{n\times r}\) and \(U'\in\mathbb R^{n\times r'}\) belong to the polynomial probe class of Section~\ref{subsec:network-comparison}. Then
    \[
        \max_{a\in[n]}
        \left\|
            \mathbb E\!\left[
                \left\{
                    (F_B^\circ)_{a,:}^{\top}
                    -(\widetilde F_B^\circ)_{a,:}^{\top}
                \right\}U_{a,:}
                \,\middle|\,\mathscr G_n
            \right]
        \right\|_{\mathrm F}
        \xrightarrow{P}0.
    \]
For every \(s\in[r]\) and \(t\in[r']\),
    \[
        \max_{a\in[n]}
        \frac1{\sqrt m}
        \left\|
            \mathbb E\!\left[
                \left\{
                    (F_B^\circ)_{a,:}^{\top}(F_B^\circ)_{a,:}
                    -
                    (\widetilde F_B^\circ)_{a,:}^{\top}
                    (\widetilde F_B^\circ)_{a,:}
                \right\}
                U_{a,s}U'_{a,t}
                \,\middle|\,\mathscr G_n
            \right]
        \right\|_{\mathrm F}
        \xrightarrow{P}0.
    \]
If the response-probe assumptions of Theorem~\ref{thm:gaussian-equivalence} also hold, define, for fixed \(0<M<\infty\),
    \[
        \widetilde y_a^{(M)}
        =
        \max\{-M,\min\{\widetilde y_a,M\}\},
        \qquad a\in[n].
    \]
The same conclusions hold when \(U\), \(U'\), or both are replaced by the one-column matrix \(\widetilde y^{(M)}\). All conclusions hold jointly for any fixed finite collection of probes.
\end{lemma}
\begin{proof}
The first marked-moment assertion follows from Lemma~\ref{lem:ge-fresh-first-marked-moments}, including the clipped-response case under the response-probe assumptions.

For the second assertion, we verify the moment condition in Lemma~\ref{lem:ge-fresh-square-integrable-marks}. By the polynomial probe assumptions in Section~\ref{subsec:network-comparison}, the probe degrees are fixed, the conditional source variances are uniformly bounded, and the coefficients are uniformly bounded in probability. Expanding the square of each polynomial therefore shows that the conditional second moments are uniformly bounded in probability. Applying equation~\eqref{eq:ge-gaussian-polynomial-fourth-moment} in Lemma~\ref{lem:ge-gaussian-polynomial-moments} under the conditional law given \(\mathscr G_n\) yields
    \[
        \max_{a,s}
        \|U_{a,s}\|_{L^4(\,\cdot\mid\mathscr G_n)}
        +
        \max_{a,t}
        \|U'_{a,t}\|_{L^4(\,\cdot\mid\mathscr G_n)}
        =
        O_P(1).
    \]
Conditional H\"older gives
    \[
        \begin{aligned}
            \max_{a,s,t}
            \|U_{a,s}U'_{a,t}\|_{L^2(\,\cdot\mid\mathscr G_n)}
            &\le
            \left(
                \max_{a,s}
                \|U_{a,s}\|_{L^4(\,\cdot\mid\mathscr G_n)}
            \right)
            \left(
                \max_{a,t}
                \|U'_{a,t}\|_{L^4(\,\cdot\mid\mathscr G_n)}
            \right)\\
            &=O_P(1).
        \end{aligned}
    \]
For each \(s\in[r]\) and \(t\in[r']\), applying Lemma~\ref{lem:ge-fresh-square-integrable-marks} with \(Q_a=U_{a,s}U'_{a,t}\) proves the second marked-moment assertion for polynomial probes.

For the clipped-response cases, fix \(0<M<\infty\). Since \(|\widetilde y_a^{(M)}|\le M\),
    \[
        \max_{a,s}
        \|U_{a,s}\widetilde y_a^{(M)}\|_{L^2(\,\cdot\mid\mathscr G_n)}
        \le
        M\max_{a,s}
        \|U_{a,s}\|_{L^2(\,\cdot\mid\mathscr G_n)}
        =
        O_P(1).
    \]
The same estimate holds with \(U'\) in place of \(U\). When both probes are clipped responses,
    \[
        \max_a
        \|(\widetilde y_a^{(M)})^2\|_{L^2(\,\cdot\mid\mathscr G_n)}
        \le M^2.
    \]
Thus Lemma~\ref{lem:ge-fresh-square-integrable-marks} also proves the second marked-moment assertion when either or both probes are replaced by \(\widetilde y^{(M)}\).

Since the probe dimensions and the collection of probes are fixed and finite, all conclusions hold jointly.
\end{proof}

\subsection[Proof of Theorem~\ref*{thm:gaussian-equivalence}]{Proof of Theorem~\ref{thm:gaussian-equivalence}}\label{app:network-equivalence-proof}

\subsubsection{Columns and Marks for the Conditional Comparison}

The next lemma identifies the columns and marks for Theorem~\ref{thm:abstract-marked-ge}. A fresh feature row becomes a column after transposition. Its contribution to a probe can depend on the same input and response.

\begin{lemma}[Fresh-observation comparison inputs]
    \label{lem:ge-fresh-comparison-inputs}
Suppose the model, overlap, and coefficient regularity conditions of Theorem~\ref{thm:gaussian-equivalence} hold. Fix $\lambda>0$ and a finite family of probe pairs from Section~\ref{subsec:network-comparison}. If the family includes the response probe, suppose the response assumptions of Theorem~\ref{thm:gaussian-equivalence} hold and replace the regression training responses by
    \[
        \widetilde y_a^{(M)}
        =\max\{-M,\min\{\widetilde y_a,M\}\},
        \qquad a\in[n],
    \]
for a fixed $0<M<\infty$.

Set
    \[
        H=\sqrt{\frac mn}(F_B^\circ)^\top,
        \qquad
        \widetilde H
        =\sqrt{\frac mn}(\widetilde F_B^\circ)^\top.
    \]
Let
    \[
        B_j\in\mathbb R^{m\times s_j},
        \qquad j\in[J],
        \qquad
        U_k\in\mathbb R^{n\times r_k},
        \qquad k\in[K],
    \]
be, respectively, the coefficient matrices of the chosen feature-generated probes and the chosen polynomial or clipped-response probe matrices. The integers $J,K,s_1,\ldots,s_J,r_1,\ldots,r_K$ are fixed independently of $n$.

Define
    \[
        Z_k=\frac1mHU_k,
        \qquad
        \widetilde Z_k=\frac1m\widetilde H U_k,
        \qquad k\in[K].
    \]
The coefficient vector associated with column $a$ and probe $k$ in the abstract comparison assumptions is $(U_k)_{a,:}^{\top}$ in both models. We use the first-stage information $\mathscr G_n$ as the shared sigma-field. For each observation $a$, define the leave-one-out sigma-field by
    \[
        \mathcal F_{a,n}
        =
        \mathscr G_n
        \vee
        \bigvee_{\substack{b\in[n]\\b\ne a}}
        \left(
            \sigma(H_{:,b})
            \vee
            \sigma(\widetilde H_{:,b})
            \vee
            \bigvee_{k\in[K]}\sigma((U_k)_{b,:})
        \right),
        \qquad a\in[n].
    \]
Define the family of testing-matrix pairs by
    \[
        \mathcal P_n^{(m)}
        =
        \left\{
            \left(
                \frac{B_j}{\sqrt m},
                \frac{B_j}{\sqrt m}
            \right)
            :j\in[J]
        \right\}
        \cup
        \left\{
            (Z_k,\widetilde Z_k):k\in[K]
        \right\}.
    \]
With
    \[
        \mathcal Q_0^\circ
        =
        \left(
            \frac1mHH^\top+\lambda I_m
        \right)^{-1},
        \qquad
        \widetilde{\mathcal Q}_0^\circ
        =
        \left(
            \frac1m\widetilde H\widetilde H^\top+\lambda I_m
        \right)^{-1},
    \]
define the bilinear and trace families by
    \[
        \begin{aligned}
            \mathcal E_n^{\mathrm{bil}}
            &=
            \left\{
                \left(
                    P^\top\mathcal Q_0^\circ Q,\,
                    \widetilde P^\top
                    \widetilde{\mathcal Q}_0^\circ\widetilde Q
                \right)
                :
                (P,\widetilde P),(Q,\widetilde Q)\in\mathcal P_n^{(m)}
            \right\},\\
            \mathcal E_n^{\mathrm{tr}}
            &=
            \left\{
                \left(
                    \frac1m\operatorname{Tr}\mathcal Q_0^\circ,\,
                    \frac1m\operatorname{Tr}
                        \widetilde{\mathcal Q}_0^\circ
                \right)
            \right\}.
        \end{aligned}
    \]
Set $\mathcal E_n =\mathcal E_n^{\mathrm{bil}}\cup\mathcal E_n^{\mathrm{tr}}$.

Then, for every $\varepsilon>0$, there exist $\mathscr G_n$-measurable events $E_{n,\varepsilon}$ such that
    \[
        \limsup_{n\to\infty}
        \mathbb P(E_{n,\varepsilon}^{c})\le\varepsilon,
        \qquad
        \mathbb P(E_{n,\varepsilon})\ge\frac12
        \quad\text{for all sufficiently large }n,
    \]
and, under $\mathbb P(\,\cdot\mid E_{n,\varepsilon})$, conditions \ref{item:abstract-ge-cc1}--\ref{item:abstract-ge-cc6} of Assumption~\ref{def:abstract-ge-assumptions} hold for the specified columns, coefficient vectors, sigma-fields, and resolvent pairs, with block width $d=1$ and stability scale $t_n=1$ (in the notation of Section~\ref{sec:setup}), row dimension $m$, number of columns $n$, and ridge parameter $\lambda_n=\lambda$.
\end{lemma}
Conditional on $\mathscr G_n$, each fresh observation contributes a column to each transposed feature matrix and a shared mark to each polynomial or clipped-response probe. These tuples are independent across observations. Deleting observation $a$ leaves the remaining columns and probe contributions $\mathcal F_{a,n}$-measurable. On $E_{n,\varepsilon}$, the ridge bound $\lambda^{-1}$ and the fourth moments of the testing matrices give the integrability in \ref{item:abstract-ge-cc1}. Fixed-degree Gaussian polynomial moment bounds and response clipping give the eighth moments in \ref{item:abstract-ge-cc2}. The same ridge bound and fourth-moment estimates for the testing matrices with one observation deleted give \ref{item:abstract-ge-cc3} with $t_n=1$.

Lemmas~\ref{lem:ge-fresh-covariance} and~\ref{lem:ge-fresh-marked-moments} give the covariance and marked moment comparisons in \ref{item:abstract-ge-cc4}. For \ref{item:abstract-ge-cc5}, Lemma~\ref{lem:ge-fresh-quadratic-concentration} bounds the conditional variance of the normalized quadratic form for the deleted resolvent by $C_\varepsilon/m$. For \ref{item:abstract-ge-cc6}, deleting one observation changes each endpoint statistic by at most $C_\varepsilon/m$ in conditional $L^2$. Summing the squared martingale increments then bounds its conditional variance by $C_\varepsilon n/m^2$. We give the full proof of Lemma~\ref{lem:ge-fresh-comparison-inputs} in Section~\ref{supp:fresh-comparison-inputs}.

\subsubsection{Centered Comparison and Degree-Zero Transfer}

The preceding inputs allow us to apply the abstract comparison in the transposed space. The resolvent identities below then return the comparison to the observation space.

\begin{lemma}[Centered Gaussian comparison]
\label{lem:ge-centered-comparison}
Suppose the assumptions of Theorem~\ref{thm:gaussian-equivalence} and the coefficient regularity condition \eqref{eq:fresh-ge-coefficient-regularity} hold. Fix $\lambda>0$ and a finite family of the probe pairs in that theorem, with any response probe clipped at a fixed level $0<M<\infty$. Let $(P^\circ,\widetilde P^\circ)$ and $(Q^\circ,\widetilde Q^\circ)$ denote any two corresponding centered probe pairs, obtained by replacing $F_B,\widetilde F_B$ with $F_B^\circ,\widetilde F_B^\circ$. Define
\[
    R_0^\circ
    =
    \left(
    \frac{F_B^\circ(F_B^\circ)^\top}{n}+\lambda I_n
    \right)^{-1},
\]
and define $\widetilde R_0^\circ$ analogously. Then, jointly over all choices of the two probe pairs,
\[
    \left\|
    (P^\circ)^\top R_0^\circ Q^\circ
    -(\widetilde P^\circ)^\top
     \widetilde R_0^\circ\widetilde Q^\circ
    \right\|_{\mathrm F}
    \xrightarrow{P}0,
    \qquad
    \frac1n\operatorname{Tr}
    \bigl(R_0^\circ-\widetilde R_0^\circ\bigr)
    \xrightarrow{P}0.
\]
\end{lemma}
\begin{proof}
Use the matrices and testing families defined in Lemma~\ref{lem:ge-fresh-comparison-inputs}, and set
    \[
        D_n
        =
        \max_{(\Psi,\widetilde\Psi)\in\mathcal E_n}
        \|\Psi-\widetilde\Psi\|_{\mathrm F},
        \qquad
        \mathcal E_n
        =
        \mathcal E_n^{\mathrm{bil}}
        \cup
        \mathcal E_n^{\mathrm{tr}}.
    \]
For every $\varepsilon>0$, Lemma~\ref{lem:ge-fresh-comparison-inputs} verifies the assumptions of Theorem~\ref{thm:abstract-marked-ge} under $\mathbb P(\,\cdot\mid E_{n,\varepsilon})$. Its conclusion \eqref{eq:abstract-ge-uniform-conclusion} therefore gives
    \[
        \mathbb P\!\left(
            D_n>\eta\,\middle|\,E_{n,\varepsilon}
        \right)
        \longrightarrow0,
        \qquad \eta>0.
    \]
Consequently,
    \[
        \begin{aligned}
            \limsup_{n\to\infty}\mathbb P(D_n>\eta)
            &\le
            \limsup_{n\to\infty}
            \mathbb P(E_{n,\varepsilon}^c)
            +
            \limsup_{n\to\infty}
            \mathbb P\!\left(
                D_n>\eta\,\middle|\,E_{n,\varepsilon}
            \right)\\
            &\le\varepsilon.
        \end{aligned}
    \]
Letting $\varepsilon\downarrow0$ proves $D_n\xrightarrow{P}0$ under the original probability law.

It remains to express the pairings in the statement through those controlled by $D_n$. Recall that
    \[
        \mathcal Q_0^\circ
        =
        \left(
            \frac{(F_B^\circ)^\top F_B^\circ}{n}
            +\lambda I_m
        \right)^{-1},
        \qquad
        Z_U
        =
        \frac1mHU
        =
        \frac{(F_B^\circ)^\top U}{\sqrt{mn}}.
    \]
Let $U,U'$ be chosen polynomial or clipped-response matrices, and let $B,B'$ be chosen coefficient matrices of feature-generated probes. The resolvent identities give
    \begin{align}
        \left(\frac U{\sqrt n}\right)^\top
        R_0^\circ\frac{U'}{\sqrt n}
        &=
        \frac{U^\top U'}{\lambda n}
        -
        \frac{m}{\lambda n}
        Z_U^\top\mathcal Q_0^\circ Z_{U'},
        \label{eq:ge-centered-common-common}\\
        \left(\frac U{\sqrt n}\right)^\top
        R_0^\circ\frac{F_B^\circ B}{n}
        &=
        \frac mn
        Z_U^\top\mathcal Q_0^\circ\frac B{\sqrt m},
        \label{eq:ge-centered-common-feature}\\
        \left(\frac{F_B^\circ B}{n}\right)^\top
        R_0^\circ\frac{F_B^\circ B'}{n}
        &=
        \frac{B^\top B'}n
        -
        \frac{\lambda m}{n}
        \left(\frac B{\sqrt m}\right)^\top
        \mathcal Q_0^\circ\frac{B'}{\sqrt m}.
        \label{eq:ge-centered-feature-feature}
    \end{align}
The same identities hold for the surrogate. Since $U,U',B,B'$ are shared by the two models, the terms $U^\top U'/(\lambda n)$ and $B^\top B'/n$ cancel upon subtraction. The three resulting differences have Frobenius norms bounded, respectively, by
    \[
        \frac{m}{\lambda n}D_n,
        \qquad
        \frac mnD_n,
        \qquad
        \frac{\lambda m}{n}D_n.
    \]
Each bound tends to zero in probability because $m/n=O(1)$ and $\lambda>0$ is fixed. Reversing a mixed pairing transposes the matrix and preserves its Frobenius norm, so these cases cover every pair of probes.

Finally, the trace identity
    \[
        \operatorname{Tr}R_0^\circ
        =
        \frac{n-m}{\lambda}
        +\operatorname{Tr}\mathcal Q_0^\circ
    \]
and its surrogate counterpart imply
    \[
        \begin{aligned}
            \left|
                \frac1n\operatorname{Tr}\!\left(
                    R_0^\circ-\widetilde R_0^\circ
                \right)
            \right|
            &=
            \frac mn
            \left|
                \frac1m\operatorname{Tr}\!\left(
                    \mathcal Q_0^\circ
                    -\widetilde{\mathcal Q}_0^\circ
                \right)
            \right|\\
            &\le \frac mnD_n
            \xrightarrow{P}0.
        \end{aligned}
    \]
The same $D_n$ controls all quantities in the finite family, so the conclusions hold jointly.
\end{proof}

We next restore the common featurewise mean \(\mathbf1_nc_0^\top\) through a finite-rank resolvent update. The following bound controls the \(2\times2\) inverse appearing in this update, with a normalization that accommodates growing \(\|c_0\|_2\).

\begin{lemma}[Degree-zero inverse bound]
\label{lem:ge-degree-zero-inverse}
Suppose the assumptions of Lemma~\ref{lem:ge-centered-comparison} hold. Set
\[
    r_{0,n}=\sqrt{1+\|c_0\|_2^2},
    \qquad
    \mathcal L_{0,n}
    =
    \begin{bmatrix}
    \dfrac{\mathbf1_n}{\sqrt n}
    &
    \dfrac{F_B^\circ c_0}{\sqrt n\,r_{0,n}}
    \end{bmatrix},
\]
and
\[
    \mathcal M_{0,n}
    =
    \begin{bmatrix}
    0&r_{0,n}^{-1}\\
    r_{0,n}^{-1}&-\|c_0\|_2^2/r_{0,n}^2
    \end{bmatrix}
    +\mathcal L_{0,n}^\top R_0^\circ\mathcal L_{0,n}.
\]
Define $\widetilde{\mathcal L}_{0,n}$ and $\widetilde{\mathcal M}_{0,n}$ analogously, using the same $c_0$. Then $\mathcal M_{0,n}$ and $\widetilde{\mathcal M}_{0,n}$ are invertible and
\[
    \|\mathcal M_{0,n}^{-1}\|_{\mathrm{op}}
    +
    \|\widetilde{\mathcal M}_{0,n}^{-1}\|_{\mathrm{op}}
    =O_P(1).
\]
\end{lemma}
\begin{proof}
We first bound $|\det\mathcal M_{0,n}|$ from below. Expanding the entries gives
\begin{equation}
\label{eq:ge-degree-zero-inverse-entries}
    \begin{aligned}
        (\mathcal M_{0,n})_{11}
        &=
        \frac1n\mathbf1_n^\top R_0^\circ\mathbf1_n,\\
        (\mathcal M_{0,n})_{12}
        &=
        \frac{
            1+n^{-1}\mathbf1_n^\top R_0^\circ F_B^\circ c_0
        }{r_{0,n}},\\
        -(\mathcal M_{0,n})_{22}
        &=
        \frac{\lambda}{r_{0,n}^2}
        c_0^\top
        \left(
            \frac{(F_B^\circ)^\top F_B^\circ}{n}
            +\lambda I_m
        \right)^{-1}
        c_0.
    \end{aligned}
\end{equation}
The last equality uses
\[
    I_m-\frac{(F_B^\circ)^\top R_0^\circ F_B^\circ}{n}
    =
    \lambda
    \left(
        \frac{(F_B^\circ)^\top F_B^\circ}{n}
        +\lambda I_m
    \right)^{-1},
\]
which follows by multiplying both sides by $(F_B^\circ)^\top F_B^\circ/n+\lambda I_m$. Since $(\mathcal M_{0,n})_{11}>0$ and $(\mathcal M_{0,n})_{22}\le0$,
\begin{equation}
\label{eq:ge-degree-zero-determinant}
    |\det\mathcal M_{0,n}|
    =
    (\mathcal M_{0,n})_{12}^2
    +(\mathcal M_{0,n})_{11}
     \bigl(-(\mathcal M_{0,n})_{22}\bigr).
\end{equation}
We bound the first term when $\|c_0\|_2^2\le\lambda$ and the second term when $\|c_0\|_2^2>\lambda$.

To bound the off-diagonal entry, recall that
\[
    (R_0^\circ)^{-1}
    =
    \frac{F_B^\circ(F_B^\circ)^\top}{n}+\lambda I_n.
\]
For any matrix $A$, $\|A\|_{\mathrm{op}}^2 =\|AA^\top\|_{\mathrm{op}}$. Therefore,
\[
\begin{aligned}
    \left\|
        R_0^\circ\frac{F_B^\circ}{\sqrt n}
    \right\|_{\mathrm{op}}^2
    &=
    \left\|
        R_0^\circ
        \frac{F_B^\circ(F_B^\circ)^\top}{n}
        R_0^\circ
    \right\|_{\mathrm{op}}\\
    &=
    \left\|
        R_0^\circ
        \bigl((R_0^\circ)^{-1}-\lambda I_n\bigr)
        R_0^\circ
    \right\|_{\mathrm{op}}\\
    &=
    \|R_0^\circ-\lambda(R_0^\circ)^2\|_{\mathrm{op}}
    \\&\le\frac1{4\lambda}.
\end{aligned}
\]
The last inequality follows because the eigenvalues $t$ of $R_0^\circ$ lie in $(0,\lambda^{-1}]$ and $t-\lambda t^2\le 1/(4\lambda)$ on this interval. In the case $\|c_0\|_2^2\le\lambda$, this bound gives $|n^{-1}\mathbf1_n^\top R_0^\circ F_B^\circ c_0|\le\|c_0\|_2/(2\sqrt\lambda)\le1/2$. Equations \eqref{eq:ge-degree-zero-inverse-entries} and \eqref{eq:ge-degree-zero-determinant} therefore give
\[
    |\det\mathcal M_{0,n}|
    \ge
    (\mathcal M_{0,n})_{12}^2
    \ge
    \frac1{4r_{0,n}^2}
    \ge
    \frac1{4(1+\lambda)}.
\]

Now suppose that $\|c_0\|_2^2>\lambda$. To bound the diagonal product in \eqref{eq:ge-degree-zero-determinant}, we use the following form of Cauchy--Schwarz: for every symmetric positive-definite matrix $A$ and every nonzero vector $v$,
\[
    v^\top A^{-1}v
    \ge
    \frac{\|v\|_2^4}{v^\top Av}.
\]
For the first diagonal entry, take
\[
    v=\frac{\mathbf1_n}{\sqrt n},
    \qquad
    A=(R_0^\circ)^{-1}
      =\frac{F_B^\circ(F_B^\circ)^\top}{n}
       +\lambda I_n.
\]
Since $\|v\|_2=1$ and
\[
\begin{aligned}
    v^\top Av
    &=
    \frac1n\mathbf1_n^\top
    \left(
        \frac{F_B^\circ(F_B^\circ)^\top}{n}
        +\lambda I_n
    \right)\mathbf1_n =
    \left\|
        \frac{(F_B^\circ)^\top\mathbf1_n}{n}
    \right\|_2^2+\lambda,
\end{aligned}
\]
we obtain
\[
\begin{aligned}
    (\mathcal M_{0,n})_{11}
    =v^\top A^{-1}v \ge
    \frac1{
        \lambda+
        \|(F_B^\circ)^\top\mathbf1_n/n\|_2^2
    }.
\end{aligned}
\]
For the second diagonal entry, take
\[
    v=c_0,
    \qquad
    A=\frac{(F_B^\circ)^\top F_B^\circ}{n}
      +\lambda I_m.
\]
Then
\[
    v^\top Av
    =
    \frac{\|F_B^\circ c_0\|_2^2}{n}
    +\lambda\|c_0\|_2^2.
\]
Using the expression for $-(\mathcal M_{0,n})_{22}$ in \eqref{eq:ge-degree-zero-inverse-entries}, we therefore obtain
\[
\begin{aligned}
    -(\mathcal M_{0,n})_{22}
    &=
    \frac{\lambda}{r_{0,n}^2}
    c_0^\top A^{-1}c_0\\
    &\ge
    \frac{\lambda}{r_{0,n}^2}
    \frac{\|c_0\|_2^4}{c_0^\top Ac_0}\\
    &=
    \frac{
        \lambda\|c_0\|_2^4
    }{
        r_{0,n}^2
        \bigl(
            \lambda\|c_0\|_2^2
            +\|F_B^\circ c_0\|_2^2/n
        \bigr)
    }.
\end{aligned}
\]
Both lower bounds are strictly positive.

\bigskip

It remains to control the random quantities in the denominators of these two lower bounds. To apply a probability bound on the whole sample space, define
\[
    X_n
    =
    \left\|
        \frac{(F_B^\circ)^\top\mathbf1_n}{n}
    \right\|_2^2,
    \qquad
    Y_n
    =
    \frac{\|F_B^\circ c_0\|_2^2}
         {n\|c_0\|_2^2}.
\]
When $c_0=0$, set $Y_n=0$ and interpret the quotient in the formula for $\mathbb E[Y_n\mid\mathscr G_n]$ below as zero. Let
\[
    \Gamma_{0,n}
    =
    \operatorname{Cov}
    \bigl((F_B^\circ)_{1,:}^{\top}\mid\mathscr G_n\bigr).
\]
Conditional on $\mathscr G_n$, the rows of $F_B^\circ$ are independent and centered, and $c_0$ is fixed. Consequently,
\[
\begin{aligned}
    \mathbb E[X_n\mid\mathscr G_n]
    &=
    \frac{\operatorname{Tr}\Gamma_{0,n}}{n}
    \le
    \frac mn\|\Gamma_{0,n}\|_{\mathrm{op}},\\
    \mathbb E[Y_n\mid\mathscr G_n]
    &=
    \frac{c_0^\top\Gamma_{0,n}c_0}
         {\|c_0\|_2^2}
    \le
    \|\Gamma_{0,n}\|_{\mathrm{op}}.
\end{aligned}
\]
Lemma~\ref{lem:ge-fresh-covariance} gives $\|\Gamma_{0,n}\|_{\mathrm{op}}=O_P(1)$, and $m/n$ is bounded. In particular, if $m/n\le C$, conditional Markov's inequality gives, for any $G,K>0$,
\[
    \mathbb P(X_n>K\ \text{or}\ Y_n>K)
    \le
    \mathbb P\bigl(
        \|\Gamma_{0,n}\|_{\mathrm{op}}>G
    \bigr)
    +\frac{(C+1)G}{K}.
\]
Thus, for every $\varepsilon>0$, we can choose deterministic constants $G,K<\infty$ such that $\mathbb P(X_n\le K,\ Y_n\le K)\ge1-\varepsilon$ for all sufficiently large $n$.

On this event, when $\|c_0\|_2^2>\lambda$, the two lower bounds above become
\[
    (\mathcal M_{0,n})_{11}
    \ge\frac1{\lambda+K},
    \qquad
    -(\mathcal M_{0,n})_{22}
    \ge
    \frac{\lambda\|c_0\|_2^2}
         {(1+\|c_0\|_2^2)(\lambda+K)}.
\]
Using \eqref{eq:ge-degree-zero-determinant} and $\|c_0\|_2^2>\lambda$, we obtain
\[
\begin{aligned}
    |\det\mathcal M_{0,n}|
    &\ge
    (\mathcal M_{0,n})_{11}
    \bigl(-(\mathcal M_{0,n})_{22}\bigr)\\
    &\ge
    \frac{\lambda\|c_0\|_2^2}
         {(\lambda+K)^2(1+\|c_0\|_2^2)}\\
    &\ge
    \frac{\lambda^2}
         {(\lambda+K)^2(1+\lambda)}.
\end{aligned}
\]
Together with the bound for $\|c_0\|_2^2\le\lambda$, this shows that $|\det\mathcal M_{0,n}|^{-1}=O_P(1)$. This also shows invertibility.

It remains to bound $\|\mathcal M_{0,n}\|_{\mathrm F}$.

The first matrix in the definition of $\mathcal M_{0,n}$ has squared Frobenius norm
\[
    \frac{2}{r_{0,n}^2}
    +\frac{\|c_0\|_2^4}{r_{0,n}^4}
    \le 3,
\]
because $r_{0,n}^2=1+\|c_0\|_2^2$. Moreover, $\mathcal L_{0,n}^{\top}R_0^\circ\mathcal L_{0,n}$ is positive semidefinite, so its Frobenius norm is at most its trace. The triangle inequality therefore gives
\[
\begin{aligned}
    \|\mathcal M_{0,n}\|_{\mathrm F}
    &\le
    \sqrt3+
    \operatorname{Tr}\!
    \left(
        \mathcal L_{0,n}^{\top}
        R_0^\circ\mathcal L_{0,n}
    \right)\\
    &=
    \sqrt3+
    \frac{\mathbf1_n^\top R_0^\circ\mathbf1_n}{n}
    +
    \left\|
        (R_0^\circ)^{1/2}
        \frac{F_B^\circ c_0}{\sqrt n\,r_{0,n}}
    \right\|_2^2.
\end{aligned}
\]
Since $(R_0^\circ)^{-1}\succeq\lambda I_n$, we have $R_0^\circ\preceq\lambda^{-1}I_n$. Thus the middle term is at most $\lambda^{-1}$. For the last term, we have that
\[
\begin{aligned}
    \left\|
        (R_0^\circ)^{1/2}
        \frac{F_B^\circ c_0}{\sqrt n\,r_{0,n}}
    \right\|_2^2
    &\le
    \left\|
        (R_0^\circ)^{1/2}
        \frac{F_B^\circ}{\sqrt n}
    \right\|_{\mathrm{op}}^2
    \frac{\|c_0\|_2^2}{r_{0,n}^2}.
\end{aligned}
\]
By the definition of $R_0^\circ$,
\[
\begin{aligned}
    \left\|
        (R_0^\circ)^{1/2}
        \frac{F_B^\circ}{\sqrt n}
    \right\|_{\mathrm{op}}^2
    &=
    \left\|
        (R_0^\circ)^{1/2}
        \frac{F_B^\circ(F_B^\circ)^\top}{n}
        (R_0^\circ)^{1/2}
    \right\|_{\mathrm{op}}\\
    &=
    \|I_n-\lambda R_0^\circ\|                                               _{\mathrm{op}}
    \\&\le1.
\end{aligned}
\]
The final inequality holds because $0\preceq I_n-\lambda R_0^\circ\preceq I_n$. Also $\|c_0\|_2^2/r_{0,n}^2\le1$. Hence
\[
    \|\mathcal M_{0,n}\|_{\mathrm F}
    \le\sqrt3+\lambda^{-1}+1.
\]

For a $2\times2$ matrix, the adjugate has the same Frobenius norm as the original matrix. The inverse formula and the determinant bound now give
\[
\begin{aligned}
    \|\mathcal M_{0,n}^{-1}\|_{\mathrm{op}}
    &\le\|\mathcal M_{0,n}^{-1}\|_{\mathrm F}\\
    &=
    \frac{\|\mathcal M_{0,n}\|_{\mathrm F}}
         {|\det\mathcal M_{0,n}|}
    \\&=O_P(1).
\end{aligned}
\]

The same norm bounds hold with $F_B^\circ$ replaced by $\widetilde F_B^\circ$. The surrogate rows are also conditionally independent and centered, with conditional covariance operator norm $O_P(1)$ by Lemma~\ref{lem:ge-fresh-covariance}. Thus the determinant argument applies to $\widetilde{\mathcal M}_{0,n}$ as well, and
\[
    \|\widetilde{\mathcal M}_{0,n}^{-1}\|_{\mathrm{op}}
    =O_P(1).
\]
Adding the two bounds proves the claim.
\end{proof}

\begin{lemma}[Degree-zero transfer]
\label{lem:ge-degree-zero-transfer}
Suppose the assumptions of Lemma~\ref{lem:ge-centered-comparison} hold. Restore the common degree-zero term:
\[
    F_B=F_B^\circ+\mathbf1_nc_0^\top,
    \qquad
    \widetilde F_B=\widetilde F_B^\circ+\mathbf1_nc_0^\top.
\]
For the corresponding full probe pairs, jointly over the finite family,
\[
    \left\|
    P^\top R_0Q
    -\widetilde P^\top\widetilde R_0\widetilde Q
    \right\|_{\mathrm F}\xrightarrow{P}0,
    \qquad
    \frac1n\operatorname{Tr}(R_0-\widetilde R_0)
    \xrightarrow{P}0.
\]
\end{lemma}

\begin{proof}
Restoring the common mean changes both the Gram matrix and the feature-generated probes, and $\|c_0\|_2$ may grow with $n$. We normalize the mean direction and use Woodbury's identity to express each full pairing in terms of centered pairings and a $2\times 2$ inverse. We then enlarge the centered probe family to compare the correction factors one at a time and use the rank bound on the resolvent update to control the normalized traces.

\paragraph*{Finite-rank resolvent identities}
Set
\[
    r_{0,n}=\sqrt{1+\|c_0\|_2^2},
    \qquad
    \mathcal L_{0,n}
    =
    \begin{bmatrix}
    \dfrac{\mathbf1_n}{\sqrt n}
    &
    \dfrac{F_B^\circ c_0}{\sqrt n\,r_{0,n}}
    \end{bmatrix},
\]
and define
\[
    \mathcal M_{0,n}
    =
    \begin{bmatrix}
    0&r_{0,n}^{-1}\\
    r_{0,n}^{-1}&-\|c_0\|_2^2/r_{0,n}^2
    \end{bmatrix}
    +\mathcal L_{0,n}^\top R_0^\circ\mathcal L_{0,n}.
\]
Tildes denote the corresponding surrogate quantities.

Using $F_B=F_B^\circ+\mathbf1_nc_0^\top$, we obtain
\[
    \begin{aligned}
        \frac{F_BF_B^\top-F_B^\circ(F_B^\circ)^\top}{n}
        &=
        \frac{
        F_B^\circ c_0\mathbf1_n^\top
        +\mathbf1_nc_0^\top(F_B^\circ)^\top
        +\|c_0\|_2^2\mathbf1_n\mathbf1_n^\top
        }{n}\\
        &=
        \|c_0\|_2^2
        \frac{\mathbf1_n}{\sqrt n}
        \left(\frac{\mathbf1_n}{\sqrt n}\right)^\top
        +r_{0,n}
        \frac{F_B^\circ c_0}{\sqrt n\,r_{0,n}}
        \left(\frac{\mathbf1_n}{\sqrt n}\right)^\top\\
        &\qquad\qquad\qquad + r_{0,n}
        \frac{\mathbf1_n}{\sqrt n}
        \left(\frac{F_B^\circ c_0}{\sqrt n\,r_{0,n}}\right)^\top\\
        &=
        \mathcal L_{0,n}
        \begin{bmatrix}
        \|c_0\|_2^2&r_{0,n}\\
        r_{0,n}&0
        \end{bmatrix}
        \mathcal L_{0,n}^\top.
    \end{aligned}
\]
By the definitions of the resolvents and the preceding Gram expansion,
\[
    \begin{aligned}
        R_0^{-1}
        &=\frac{F_BF_B^\top}{n}+\lambda I_n\\
        &=\left(
        \frac{F_B^\circ(F_B^\circ)^\top}{n}+\lambda I_n
        \right)
        +\frac{F_BF_B^\top-F_B^\circ(F_B^\circ)^\top}{n}\\
        &=(R_0^\circ)^{-1}
        +\mathcal L_{0,n}
        \begin{bmatrix}
        \|c_0\|_2^2&r_{0,n}\\
        r_{0,n}&0
        \end{bmatrix}
    \mathcal L_{0,n}^\top.
    \end{aligned}
\]
We now invert this identity using the Woodbury formula.
\begin{equation}
    \label{eq:ge-degree-zero-resolvent}
    \begin{aligned}
        R_0
        &=
        \left[
        (R_0^\circ)^{-1}
        +\mathcal L_{0,n}
        \begin{bmatrix}
        \|c_0\|_2^2&r_{0,n}\\
        r_{0,n}&0
        \end{bmatrix}
        \mathcal L_{0,n}^\top
        \right]^{-1}\\
        &=R_0^\circ
        -R_0^\circ\mathcal L_{0,n}
        \left[
        \begin{bmatrix}
        \|c_0\|_2^2&r_{0,n}\\
        r_{0,n}&0
        \end{bmatrix}^{-1}
        +\mathcal L_{0,n}^\top R_0^\circ\mathcal L_{0,n}
        \right]^{-1}
        \mathcal L_{0,n}^\top R_0^\circ\\
        &=R_0^\circ
        -R_0^\circ\mathcal L_{0,n}\mathcal M_{0,n}^{-1}
         \mathcal L_{0,n}^\top R_0^\circ.
    \end{aligned}
\end{equation}
Multiplying \eqref{eq:ge-degree-zero-resolvent} on the right by $\mathcal L_{0,n}$ gives
\[
    \begin{aligned}
        R_0\mathcal L_{0,n}
        &=R_0^\circ\mathcal L_{0,n}
        -R_0^\circ\mathcal L_{0,n}\mathcal M_{0,n}^{-1}
         \mathcal L_{0,n}^\top R_0^\circ\mathcal L_{0,n}\\
        &=R_0^\circ\mathcal L_{0,n}\mathcal M_{0,n}^{-1}
        \left(
        \mathcal M_{0,n}
        -\mathcal L_{0,n}^\top R_0^\circ\mathcal L_{0,n}
        \right)\\
        &=R_0^\circ\mathcal L_{0,n}\mathcal M_{0,n}^{-1}
        \begin{bmatrix}
        0&r_{0,n}^{-1}\\
        r_{0,n}^{-1}&-\|c_0\|_2^2/r_{0,n}^2
        \end{bmatrix}.
    \end{aligned}
\]
The first column of $\mathcal L_{0,n}$ is $\mathbf1_n/\sqrt n$, and the first column of the final matrix is $e_2/r_{0,n}$, where $e_2=\begin{bmatrix}0&1\end{bmatrix}^\top$. Taking first columns and multiplying by $r_{0,n}$ therefore yields
\begin{equation}
    \label{eq:ge-degree-zero-vector}
    r_{0,n}R_0\frac{\mathbf1_n}{\sqrt n}
    =R_0^\circ\mathcal L_{0,n}\mathcal M_{0,n}^{-1}e_2.
\end{equation}
By the definition of $\mathcal M_{0,n}$,
\[
    \mathcal M_{0,n}\mathcal M_{0,n}^{-1}e_2
    =
    \begin{bmatrix}
    0&r_{0,n}^{-1}\\
    r_{0,n}^{-1}&-\|c_0\|_2^2/r_{0,n}^2
    \end{bmatrix}
    \mathcal M_{0,n}^{-1}e_2
    +
    \mathcal L_{0,n}^\top
    \bigl(R_0^\circ\mathcal L_{0,n}
          \mathcal M_{0,n}^{-1}e_2\bigr).
\]
The expression in parentheses is $r_{0,n}R_0\mathbf1_n/\sqrt n$, by \eqref{eq:ge-degree-zero-vector}. Thus the second term is
\[
    \begin{aligned}
        \mathcal L_{0,n}^\top
        \bigl(R_0^\circ\mathcal L_{0,n}
              \mathcal M_{0,n}^{-1}e_2\bigr)
        &=
        \begin{bmatrix}
        \mathbf1_n^\top/\sqrt n\\
        c_0^\top(F_B^\circ)^\top/(\sqrt n\,r_{0,n})
        \end{bmatrix}
        r_{0,n}R_0\frac{\mathbf1_n}{\sqrt n}\\
        &=
        \begin{bmatrix}
        \displaystyle \frac{r_{0,n}}n
        \mathbf1_n^\top R_0\mathbf1_n\\[4pt]
        \displaystyle \frac1n
        c_0^\top(F_B^\circ)^\top R_0\mathbf1_n
        \end{bmatrix}.
    \end{aligned}
\]
Substituting this back and multiplying out gives
\[
    \begin{bmatrix}0\\1\end{bmatrix}
    =
    \begin{bmatrix}
    \displaystyle
    \frac{(\mathcal M_{0,n}^{-1})_{22}}{r_{0,n}}
    +\frac{r_{0,n}}n\mathbf1_n^\top R_0\mathbf1_n
    \\[6pt]
    \displaystyle
    \frac{(\mathcal M_{0,n}^{-1})_{12}}{r_{0,n}}
    -\frac{\|c_0\|_2^2}{r_{0,n}^2}
    (\mathcal M_{0,n}^{-1})_{22}
    +\frac1n c_0^\top(F_B^\circ)^\top R_0\mathbf1_n
    \end{bmatrix}.
\]
Consequently,
\begin{equation}
    \label{eq:ge-degree-zero-scalar}
    \frac{r_{0,n}^2}{n}\mathbf1_n^\top R_0\mathbf1_n
    =-(\mathcal M_{0,n}^{-1})_{22}
    =-e_2^\top\mathcal M_{0,n}^{-1}e_2.
\end{equation}

\paragraph*{Restoring the probe contributions}
Restoring the degree-zero term also changes the feature-generated probes: if $P=F_BB/n$, then
\[
    P=\frac{F_B^\circ B}{n}
      +\frac{\mathbf1_n c_0^\top B}{n}
     =P^\circ+r_{0,n}\frac{\mathbf1_n}{\sqrt n}\,d_P,
    \qquad
    d_P=\frac{c_0^\top B}{\sqrt n\,r_{0,n}}.
\]
The other probes remain unchanged, so the same decomposition holds with $d_P=0$. Substituting the decompositions
\[
P=P^\circ+r_{0,n}\frac{\mathbf1_n}{\sqrt n}\,d_P,
\qquad
Q=Q^\circ+r_{0,n}\frac{\mathbf1_n}{\sqrt n}\,d_Q
\]
into $P^\top R_0Q$ gives
\[
    \begin{aligned}
        P^\top R_0Q
        ={}&(P^\circ)^\top R_0Q^\circ
        +\frac{r_{0,n}}{\sqrt n}
          (P^\circ)^\top R_0\mathbf1_n d_Q\\
        &\qquad\qquad+\frac{r_{0,n}}{\sqrt n}
          d_P^\top\mathbf1_n^\top R_0Q^\circ
        +\frac{r_{0,n}^2}{n}
          d_P^\top\mathbf1_n^\top R_0\mathbf1_n d_Q.
    \end{aligned}
\]
Applying \eqref{eq:ge-degree-zero-resolvent} to the first term, \eqref{eq:ge-degree-zero-vector} and its transpose to the middle two terms, and \eqref{eq:ge-degree-zero-scalar} to the last term gives
\[
    \begin{aligned}
        P^\top R_0Q
        ={}&(P^\circ)^\top R_0^\circ Q^\circ\\
        &\quad\quad-(P^\circ)^\top R_0^\circ\mathcal L_{0,n}
          \mathcal M_{0,n}^{-1}
          \mathcal L_{0,n}^\top R_0^\circ Q^\circ\\
        &\quad\quad+(P^\circ)^\top R_0^\circ\mathcal L_{0,n}
          \mathcal M_{0,n}^{-1}e_2d_Q\\
        &\quad\quad+d_P^\top e_2^\top\mathcal M_{0,n}^{-1}
          \mathcal L_{0,n}^\top R_0^\circ Q^\circ\\
        &\quad\quad-d_P^\top e_2^\top\mathcal M_{0,n}^{-1}e_2d_Q.
    \end{aligned}
\]
Factoring the last four terms, we obtain
\begin{equation}
    \label{eq:ge-degree-zero-probe}
    \begin{aligned}
        P^\top R_0Q
        ={}&(P^\circ)^\top R_0^\circ Q^\circ-\left(
          (P^\circ)^\top R_0^\circ\mathcal L_{0,n}
          -d_P^\top e_2^\top
         \right)
         \mathcal M_{0,n}^{-1}
         \left(
          \mathcal L_{0,n}^\top R_0^\circ Q^\circ-e_2d_Q
         \right).
    \end{aligned}
\end{equation}

\paragraph*{Enlarging the centered probe family}
We first verify that the two columns of $\mathcal L_{0,n}$ can be added to the centered probe family. The first column, $\mathbf1_n/\sqrt n$, is the normalized constant polynomial probe. For the second column, take
\[
B=\frac{\sqrt n\,c_0}{r_{0,n}}.
\]
This coefficient is $\mathscr G_n$-measurable and satisfies
\[
\frac{\|B\|_{\mathrm F}}{\sqrt m}
=
\sqrt{\frac nm}\,
\frac{\|c_0\|_2}{\sqrt{1+\|c_0\|_2^2}}
\le \sqrt{\frac nm}
=O(1).
\]
Moreover,
\[
\frac{F_B^\circ B}{n}
=
\frac{F_B^\circ c_0}{\sqrt n\,r_{0,n}},
\qquad
\frac{\widetilde F_B^\circ B}{n}
=
\frac{\widetilde F_B^\circ c_0}{\sqrt n\,r_{0,n}},
\]
so the second columns form an admissible centered feature-generated probe pair.

Applying Lemma~\ref{lem:ge-centered-comparison} to the enlarged finite family and assembling the two added columns gives
\begin{equation}
\label{eq:ge-degree-zero-centered-pairings}
\begin{aligned}
\left\|
(P^\circ)^\top R_0^\circ Q^\circ
-(\widetilde P^\circ)^\top
 \widetilde R_0^\circ\widetilde Q^\circ
\right\|_{\mathrm F}
&=o_P(1),\\
\left\|
(P^\circ)^\top R_0^\circ\mathcal L_{0,n}
-(\widetilde P^\circ)^\top
 \widetilde R_0^\circ\widetilde{\mathcal L}_{0,n}
\right\|_{\mathrm F}
&=o_P(1),\\
\left\|
\mathcal L_{0,n}^\top R_0^\circ Q^\circ
-\widetilde{\mathcal L}_{0,n}^\top
 \widetilde R_0^\circ\widetilde Q^\circ
\right\|_{\mathrm F}
&=o_P(1),\\
\left\|
\mathcal L_{0,n}^\top R_0^\circ\mathcal L_{0,n}
-\widetilde{\mathcal L}_{0,n}^\top
 \widetilde R_0^\circ\widetilde{\mathcal L}_{0,n}
\right\|_{\mathrm F}
&=o_P(1).
\end{aligned}
\end{equation}

\paragraph*{Comparing the correction products}
To bound
\[
    \|P^\top R_0Q
    -\widetilde P^\top\widetilde R_0\widetilde Q\|_{\mathrm F},
\]
we subtract the surrogate version of \eqref{eq:ge-degree-zero-probe} from the original identity. We first compare the centered pairings and then compare the correction products by changing their three factors one at a time.

The first contribution is the difference of the centered pairings. By \eqref{eq:ge-degree-zero-centered-pairings},
\[
    \left\|
    (P^\circ)^\top R_0^\circ Q^\circ
    -(\widetilde P^\circ)^\top
     \widetilde R_0^\circ\widetilde Q^\circ
    \right\|_{\mathrm F}
    =o_P(1).
\]

For the second contribution, we subtract the following two products:
\begin{multline*}
    \left(
    (P^\circ)^\top R_0^\circ\mathcal L_{0,n}
    -d_P^\top e_2^\top
    \right)
    \mathcal M_{0,n}^{-1}
    \left(
    \mathcal L_{0,n}^\top R_0^\circ Q^\circ-e_2d_Q
    \right)
    \\
    -
    \left(
    (\widetilde P^\circ)^\top
    \widetilde R_0^\circ\widetilde{\mathcal L}_{0,n}
    -d_P^\top e_2^\top
    \right)
    \mathcal M_{0,n}^{-1}
    \left(
    \mathcal L_{0,n}^\top R_0^\circ Q^\circ-e_2d_Q
    \right).
\end{multline*}
Both products have the same middle and right factors. Factoring these out and canceling the two occurrences of $d_P^\top e_2^\top$ gives
\[
    \left(
    (P^\circ)^\top R_0^\circ\mathcal L_{0,n}
    -(\widetilde P^\circ)^\top
     \widetilde R_0^\circ\widetilde{\mathcal L}_{0,n}
    \right)
    \mathcal M_{0,n}^{-1}
    \left(
    \mathcal L_{0,n}^\top R_0^\circ Q^\circ-e_2d_Q
    \right).
\]
The first factor has Frobenius norm $o_P(1)$ by \eqref{eq:ge-degree-zero-centered-pairings}. Therefore the Frobenius norm of this contribution is at most
\[
    o_P(1)\,
    \|\mathcal M_{0,n}^{-1}\|_{\mathrm{op}}
    \left\|
    \mathcal L_{0,n}^\top R_0^\circ Q^\circ-e_2d_Q
    \right\|_{\mathrm F}.
\]
By Lemma~\ref{lem:ge-degree-zero-inverse},
\[
    \|\mathcal M_{0,n}^{-1}\|_{\mathrm{op}}=O_P(1).
\]
Since $o_P(1)O_P(1)=o_P(1)$, the Frobenius norm of this contribution is at most
\[
    o_P(1)
    \left\|
    \mathcal L_{0,n}^\top R_0^\circ Q^\circ-e_2d_Q
    \right\|_{\mathrm F}.
\]
It therefore remains to show that the last factor is $O_P(1)$.

For the third contribution, we subtract the following two products:
\begin{multline*}
    \left(
        (\widetilde P^\circ)^\top
        \widetilde R_0^\circ\widetilde{\mathcal L}_{0,n}
        -d_P^\top e_2^\top
    \right)
    \mathcal M_{0,n}^{-1}
    \left(
        \mathcal L_{0,n}^\top R_0^\circ Q^\circ-e_2d_Q
    \right)\\
    -
    \left(
        (\widetilde P^\circ)^\top
        \widetilde R_0^\circ\widetilde{\mathcal L}_{0,n}
        -d_P^\top e_2^\top
    \right)
    \widetilde{\mathcal M}_{0,n}^{-1}
    \left(
        \mathcal L_{0,n}^\top R_0^\circ Q^\circ-e_2d_Q
    \right).
\end{multline*}
Both products have the same left and right factors. Factoring these out gives
\[
    \left(
        (\widetilde P^\circ)^\top
        \widetilde R_0^\circ\widetilde{\mathcal L}_{0,n}
        -d_P^\top e_2^\top
    \right)
    \left(
        \mathcal M_{0,n}^{-1}
        -\widetilde{\mathcal M}_{0,n}^{-1}
    \right)
    \left(
        \mathcal L_{0,n}^\top R_0^\circ Q^\circ-e_2d_Q
    \right).
\]

To bound the middle factor, first compare the matrices themselves. The explicit $2\times2$ term in their definitions is common, so
\[
    \mathcal M_{0,n}-\widetilde{\mathcal M}_{0,n}
    =
    \mathcal L_{0,n}^\top R_0^\circ\mathcal L_{0,n}
    -\widetilde{\mathcal L}_{0,n}^\top
     \widetilde R_0^\circ\widetilde{\mathcal L}_{0,n}
    =o_P(1),
\]
where the last equality follows from \eqref{eq:ge-degree-zero-centered-pairings}. The exact identity
\[
    \mathcal M_{0,n}^{-1}
    -\widetilde{\mathcal M}_{0,n}^{-1}
    =
    \mathcal M_{0,n}^{-1}
    \left(
        \widetilde{\mathcal M}_{0,n}-\mathcal M_{0,n}
    \right)
    \widetilde{\mathcal M}_{0,n}^{-1}
\]
then gives, by Lemma~\ref{lem:ge-degree-zero-inverse},
\begin{equation}
\label{eq:ge-degree-zero-inverse-comparison}
    \begin{aligned}
        \left\|
            \mathcal M_{0,n}^{-1}
            -\widetilde{\mathcal M}_{0,n}^{-1}
        \right\|_{\mathrm{op}}
        &\le
        \|\mathcal M_{0,n}^{-1}\|_{\mathrm{op}}
        \|\widetilde{\mathcal M}_{0,n}-\mathcal M_{0,n}\|_{\mathrm{op}}
        \|\widetilde{\mathcal M}_{0,n}^{-1}\|_{\mathrm{op}}\\
        &=O_P(1)\,o_P(1)\,O_P(1)
        \\&=o_P(1).
    \end{aligned}
\end{equation}
Therefore the Frobenius norm of the third contribution is at most
\[
    o_P(1)
    \left\|
        (\widetilde P^\circ)^\top
        \widetilde R_0^\circ\widetilde{\mathcal L}_{0,n}
        -d_P^\top e_2^\top
    \right\|_{\mathrm F}
    \left\|
        \mathcal L_{0,n}^\top R_0^\circ Q^\circ-e_2d_Q
    \right\|_{\mathrm F}.
\]
It remains to show that these two outer factors are $O_P(1)$.

For the fourth contribution, we subtract the following two products:
\begin{multline*}
    \left(
        (\widetilde P^\circ)^\top
        \widetilde R_0^\circ\widetilde{\mathcal L}_{0,n}
        -d_P^\top e_2^\top
    \right)
    \widetilde{\mathcal M}_{0,n}^{-1}
    \left(
        \mathcal L_{0,n}^\top R_0^\circ Q^\circ-e_2d_Q
    \right)\\
    -
    \left(
        (\widetilde P^\circ)^\top
        \widetilde R_0^\circ\widetilde{\mathcal L}_{0,n}
        -d_P^\top e_2^\top
    \right)
    \widetilde{\mathcal M}_{0,n}^{-1}
    \left(
        \widetilde{\mathcal L}_{0,n}^\top
        \widetilde R_0^\circ\widetilde Q^\circ-e_2d_Q
    \right).
\end{multline*}
Both products have the same left and middle factors. Factoring these out and canceling the two occurrences of $e_2d_Q$ gives
\[
    \left(
        (\widetilde P^\circ)^\top
        \widetilde R_0^\circ\widetilde{\mathcal L}_{0,n}
        -d_P^\top e_2^\top
    \right)
    \widetilde{\mathcal M}_{0,n}^{-1}
    \left(
        \mathcal L_{0,n}^\top R_0^\circ Q^\circ
        -\widetilde{\mathcal L}_{0,n}^\top
         \widetilde R_0^\circ\widetilde Q^\circ
    \right).
\]
The rightmost factor has Frobenius norm $o_P(1)$ by \eqref{eq:ge-degree-zero-centered-pairings}, while Lemma~\ref{lem:ge-degree-zero-inverse} gives
\[
    \|\widetilde{\mathcal M}_{0,n}^{-1}\|_{\mathrm{op}}=O_P(1).
\]
Therefore the Frobenius norm of the fourth contribution is at most
\[
    o_P(1)
    \left\|
        (\widetilde P^\circ)^\top
        \widetilde R_0^\circ\widetilde{\mathcal L}_{0,n}
        -d_P^\top e_2^\top
    \right\|_{\mathrm F}.
\]
It remains to show that this factor is $O_P(1)$.

\paragraph*{Bounding the remaining factors}
To finish the second contribution, we need to bound its remaining right factor. The triangle inequality and $\|e_2\|_2=1$ give
\begin{equation}
\label{eq:ge-degree-zero-right-factor-bound}
    \begin{aligned}
        \left\|
            \mathcal L_{0,n}^\top R_0^\circ Q^\circ-e_2d_Q
        \right\|_{\mathrm F}
        &\le
        \|(R_0^\circ)^{1/2}\mathcal L_{0,n}\|_{\mathrm F}
        \|(R_0^\circ)^{1/2}Q^\circ\|_{\mathrm F}
        +\|d_Q\|_{\mathrm F}.
    \end{aligned}
\end{equation}
This factor also appears in the third contribution. The other factor in the third contribution, which also appears in the fourth, satisfies
\begin{equation}
\label{eq:ge-degree-zero-left-factor-bound}
    \begin{aligned}
        \left\|
            (\widetilde P^\circ)^\top
            \widetilde R_0^\circ\widetilde{\mathcal L}_{0,n}
            -d_P^\top e_2^\top
        \right\|_{\mathrm F}
        &\le
        \|(\widetilde R_0^\circ)^{1/2}
          \widetilde P^\circ\|_{\mathrm F}
        \|(\widetilde R_0^\circ)^{1/2}
          \widetilde{\mathcal L}_{0,n}\|_{\mathrm F}
        +\|d_P\|_{\mathrm F}.
    \end{aligned}
\end{equation}
We now bound the quantities on these two right-hand sides.

First, expanding the two columns of $\mathcal L_{0,n}$ gives
\[
    \begin{aligned}
        \|(R_0^\circ)^{1/2}\mathcal L_{0,n}\|_{\mathrm F}^2
        &=
        \frac1n\mathbf1_n^\top R_0^\circ\mathbf1_n
        +
        \left\|
            (R_0^\circ)^{1/2}
            \frac{F_B^\circ c_0}{\sqrt n\,r_{0,n}}
        \right\|_2^2\\
        &\le
        \frac1\lambda
        +
        \left\|
            (R_0^\circ)^{1/2}\frac{F_B^\circ}{\sqrt n}
        \right\|_{\mathrm{op}}^2
        \frac{\|c_0\|_2^2}{r_{0,n}^2}.
    \end{aligned}
\]
To bound the remaining operator norm, use $F_B^\circ(F_B^\circ)^\top/n=(R_0^\circ)^{-1}-\lambda I_n$:
\begin{equation}
\label{eq:ge-degree-zero-energy}
    \begin{aligned}
        \left\|
            (R_0^\circ)^{1/2}\frac{F_B^\circ}{\sqrt n}
        \right\|_{\mathrm{op}}^2
        &=
        \left\|
            (R_0^\circ)^{1/2}
            \frac{F_B^\circ(F_B^\circ)^\top}{n}
            (R_0^\circ)^{1/2}
        \right\|_{\mathrm{op}}\\
        &=
        \|I_n-\lambda R_0^\circ\|_{\mathrm{op}}
        \\&\le1.
    \end{aligned}
\end{equation}
The last inequality follows from $0\prec R_0^\circ\preceq\lambda^{-1}I_n$. Since $r_{0,n}^2=1+\|c_0\|_2^2$, we conclude that
\[
    \|(R_0^\circ)^{1/2}\mathcal L_{0,n}\|_{\mathrm F}^2
    \le
    \frac1\lambda+\frac{\|c_0\|_2^2}{r_{0,n}^2}
    \le
    \frac1\lambda+1.
\]
The same calculation gives
\[
    \|(\widetilde R_0^\circ)^{1/2}
      \widetilde{\mathcal L}_{0,n}\|_{\mathrm F}^2
    \le
    \frac1\lambda+1.
\]

Next, we bound $\|(R_0^\circ)^{1/2}Q^\circ\|_{\mathrm F}$. For a common polynomial probe $Q^\circ=U/\sqrt n$, \eqref{eq:ge-polynomial-probe-size} gives
\[
    \|(R_0^\circ)^{1/2}Q^\circ\|_{\mathrm F}
    \le
    \lambda^{-1/2}\frac{\|U\|_{\mathrm F}}{\sqrt n}
    =O_P(1).
\]
For the clipped response probe $Q^\circ=\widetilde y^{(M)}/\sqrt n$, clipping at level $M$ as in Lemma~\ref{lem:ge-centered-comparison} gives $|\widetilde y_a^{(M)}|\le M$. Therefore
\[
    \|(R_0^\circ)^{1/2}Q^\circ\|_{\mathrm F}
    \le
    \lambda^{-1/2}
    \left(
        \frac1n\sum_{a=1}^n|\widetilde y_a^{(M)}|^2
    \right)^{1/2}
    \le
    \frac{M}{\sqrt\lambda} = O_P(1).
\]
For a feature-generated probe $Q^\circ=F_B^\circ B/n$, \eqref{eq:ge-degree-zero-energy} gives
\[
    \begin{aligned}
        \|(R_0^\circ)^{1/2}Q^\circ\|_{\mathrm F}
        &\le
        \left\|
            (R_0^\circ)^{1/2}\frac{F_B^\circ}{\sqrt n}
        \right\|_{\mathrm{op}}
        \frac{\|B\|_{\mathrm F}}{\sqrt n}\\
        &\le
        \sqrt{\frac mn}\,
        \frac{\|B\|_{\mathrm F}}{\sqrt m}
        \\&=O_P(1).
    \end{aligned}
\]
Here $\|B\|_{\mathrm F}/\sqrt m=O_P(1)$ is the coefficient-size requirement in the probe definition in Section~\ref{subsec:network-comparison}, and $m\asymp n$. The corresponding surrogate bounds give
\[
    \|(\widetilde R_0^\circ)^{1/2}
      \widetilde P^\circ\|_{\mathrm F}
    =O_P(1).
\]
Finally, for a feature-generated probe $Q=F_BB/n$,
\[
    \begin{aligned}
        \|d_Q\|_{\mathrm F}
        &=
        \left\|
            \frac{c_0^\top B}{\sqrt n\,r_{0,n}}
        \right\|_{\mathrm F} \le
        \frac{\|c_0\|_2}{r_{0,n}}
        \frac{\|B\|_{\mathrm F}}{\sqrt n} \le
        \frac{\|B\|_{\mathrm F}}{\sqrt n}
        =O_P(1).
    \end{aligned}
\]
For the other probes, $d_Q=0$. The same argument gives $\|d_P\|_{\mathrm F}=O_P(1)$.

All quantities on the right-hand side of \eqref{eq:ge-degree-zero-right-factor-bound} are now bounded in probability. Hence
\[
    \left\|
        \mathcal L_{0,n}^\top R_0^\circ Q^\circ-e_2d_Q
    \right\|_{\mathrm F}
    =O_P(1).
\]
The second contribution is therefore $o_P(1)O_P(1)=o_P(1)$.

Similarly, \eqref{eq:ge-degree-zero-left-factor-bound} gives
\[
    \left\|
        (\widetilde P^\circ)^\top
        \widetilde R_0^\circ\widetilde{\mathcal L}_{0,n}
        -d_P^\top e_2^\top
    \right\|_{\mathrm F}
    =O_P(1).
\]
Both remaining factors in the third contribution are thus $O_P(1)$, so that contribution is $o_P(1)O_P(1)O_P(1)=o_P(1)$. The fourth contribution is also $o_P(1)O_P(1)=o_P(1)$.

Together with the bound on the first contribution, this proves
\[
    \left\|
        P^\top R_0Q
        -\widetilde P^\top\widetilde R_0\widetilde Q
    \right\|_{\mathrm F}
    =o_P(1).
\]
The convergence holds jointly over the finite probe family.

\paragraph*{Normalized-trace comparison}
It remains to compare the normalized traces. By the triangle inequality,
\begin{equation}
\label{eq:ge-degree-zero-trace-decomposition}
    \begin{aligned}
        \left|
            \frac1n\operatorname{Tr}(R_0-\widetilde R_0)
        \right|
        &\le
        \left|
            \frac1n\operatorname{Tr}
            (R_0^\circ-\widetilde R_0^\circ)
        \right| +
        \left|
            \frac1n\operatorname{Tr}(R_0-R_0^\circ)
        \right|
        +
        \left|
            \frac1n\operatorname{Tr}
            (\widetilde R_0-\widetilde R_0^\circ)
        \right|.
    \end{aligned}
\end{equation}
The first term is $o_P(1)$ by Lemma~\ref{lem:ge-centered-comparison}.

For the second term, symmetry gives
\[
    \left|
        \frac1n\operatorname{Tr}(R_0-R_0^\circ)
    \right|
    \le
    \frac{\operatorname{rank}(R_0-R_0^\circ)}n
    \|R_0-R_0^\circ\|_{\mathrm{op}}.
\]
By \eqref{eq:ge-degree-zero-resolvent},
\[
    \operatorname{rank}(R_0-R_0^\circ)
    \le
    \operatorname{rank}(\mathcal L_{0,n})
    \le2.
\]
Moreover, both resolvents have operator norm at most $\lambda^{-1}$, so
\[
    \|R_0-R_0^\circ\|_{\mathrm{op}}
    \le
    \|R_0\|_{\mathrm{op}}+\|R_0^\circ\|_{\mathrm{op}}
    \le\frac2\lambda.
\]
Combining these bounds yields
\[
    \left|
        \frac1n\operatorname{Tr}(R_0-R_0^\circ)
    \right|
    \le\frac4{\lambda n}.
\]

For the third term, the surrogate version of \eqref{eq:ge-degree-zero-resolvent} shows that $\widetilde R_0-\widetilde R_0^\circ$ also has rank at most two, and both surrogate resolvents have operator norm at most $\lambda^{-1}$. Thus
\[
    \left|
        \frac1n\operatorname{Tr}
        (\widetilde R_0-\widetilde R_0^\circ)
    \right|
    \le\frac4{\lambda n}.
\]
Substituting these bounds into \eqref{eq:ge-degree-zero-trace-decomposition} gives
\[
    \left|
        \frac1n\operatorname{Tr}(R_0-\widetilde R_0)
    \right|
    \le
    \left|
        \frac1n\operatorname{Tr}
        (R_0^\circ-\widetilde R_0^\circ)
    \right|
    +\frac8{\lambda n}
    =o_P(1).
\]
\end{proof}

\subsubsection{Removing Response Clipping}

\begin{proof}[Proof of Theorem~\ref{thm:gaussian-equivalence}]
Fix the finite family of probe pairs in the statement. If the response probe is absent, Lemma~\ref{lem:ge-degree-zero-transfer} gives both conclusions.

Suppose that the response probe is included. For fixed $0<M<\infty$, define
    \[
        \widetilde y_a^{(M)}
        =
        \max\{-M,\min\{\widetilde y_a,M\}\},
        \qquad a\in[n].
    \]
For each selected pair $(P,\widetilde P)$, let $(P^{(M)},\widetilde P^{(M)})$ denote the pair obtained by replacing the response probe with
    \[
        \left(
            \frac{\widetilde y^{(M)}}{\sqrt n},
            \frac{\widetilde y^{(M)}}{\sqrt n}
        \right)
    \]
and leaving all other probes unchanged. Lemma~\ref{lem:ge-degree-zero-transfer} gives, jointly over all choices of two selected pairs,
    \[
        \left\|
            (P_1^{(M)})^\top R_0P_2^{(M)}
            -
            (\widetilde P_1^{(M)})^\top
            \widetilde R_0\widetilde P_2^{(M)}
        \right\|_{\mathrm F}
        \xrightarrow{P}0.
    \]
The same lemma gives the normalized-trace comparison uniformly in $M$.

To remove the clipping, set
    \[
        e_{n,M}
        =
        \frac{\widetilde y-\widetilde y^{(M)}}{\sqrt n}.
    \]
Since the regression training responses are identically distributed,
    \[
        \mathbb E\!\left[
            \|e_{n,M}\|_2^2
        \right]
        \le
        \mathbb E\!\left[
            \widetilde y_1^{\,2}
            \mathbf1_{\{|\widetilde y_1|>M\}}
        \right].
    \]
The response assumption and Markov's inequality imply that, for every $\eta>0$,
    \[
        \lim_{M\to\infty}\limsup_{n\to\infty}
        \mathbb P\!\left(
            \|e_{n,M}\|_2>\eta
        \right)=0.
    \]
The same assumption implies $\limsup_{n\to\infty}\mathbb E[\widetilde y_1^{\,2}]<\infty$, and hence
    \[
        \frac{\|\widetilde y\|_2}{\sqrt n}=O_P(1).
    \]

We next bound the effect of this response error on the bilinear quantities. Since $\|R_0\|_{\mathrm{op}}\le\lambda^{-1}$, a polynomial probe satisfies
    \[
        \left\|
            R_0^{1/2}\frac{U}{\sqrt n}
        \right\|_{\mathrm F}
        \le
        \frac{\|U\|_{\mathrm F}}{\sqrt{\lambda n}}
        =O_P(1)
    \]
by \eqref{eq:ge-polynomial-probe-size}. For a feature-generated probe, the inequality
    \[
        \frac1nF_B^\top R_0F_B\preceq I_m
    \]
gives
    \[
        \begin{aligned}
            \left\|
                R_0^{1/2}\frac{F_BB}{n}
            \right\|_{\mathrm F}^2
            =
            \frac1{n^2}
            \operatorname{Tr}\!\left(
                B^\top F_B^\top R_0F_BB
            \right)\le
            \frac{\|B\|_{\mathrm F}^2}{n}
            =O_P(1),
        \end{aligned}
    \]
using the coefficient-size assumption and $m/n\asymp1$. Finally,
    \[
        \left\|
            R_0^{1/2}
            \frac{\widetilde y^{(M)}}{\sqrt n}
        \right\|_2
        \le
        \frac{\|\widetilde y\|_2}{\sqrt{\lambda n}}
        =O_P(1),
    \]
uniformly over $M>0$, and the same bound holds for the original response probe.

These estimates also hold with $(F_B,R_0)$ replaced by $(\widetilde F_B,\widetilde R_0)$. Since the probe family is finite, there is a random variable $A_n=O_P(1)$, independent of $M$, such that
    \[
        \max\left\{
            \|R_0^{1/2}P\|_{\mathrm F},
            \|R_0^{1/2}P^{(M)}\|_{\mathrm F},
            \|\widetilde R_0^{1/2}\widetilde P\|_{\mathrm F},
            \|\widetilde R_0^{1/2}
                \widetilde P^{(M)}\|_{\mathrm F}
        \right\}
        \le A_n
    \]
for every selected pair and every $M>0$.

Each difference $P_\ell-P_\ell^{(M)}$ is either zero or $e_{n,M}$. Expanding the difference of the bilinear quantities and applying Cauchy--Schwarz therefore gives
    \[
        \begin{aligned}
            &\left\|
                P_1^\top R_0P_2
                -
                (P_1^{(M)})^\top R_0P_2^{(M)}
            \right\|_{\mathrm F}\\
            &\qquad\qquad\qquad\qquad\qquad\le
            \left\|
                R_0^{1/2}(P_1-P_1^{(M)})
            \right\|_{\mathrm F}
            \|R_0^{1/2}P_2\|_{\mathrm F}\\
            &\qquad\qquad\qquad\qquad\qquad\qquad\qquad+
            \|R_0^{1/2}P_1^{(M)}\|_{\mathrm F}
            \left\|
                R_0^{1/2}(P_2-P_2^{(M)})
            \right\|_{\mathrm F}\\
            &\qquad\qquad\qquad\qquad\qquad\le
            2\lambda^{-1/2}A_n\|e_{n,M}\|_2.
        \end{aligned}
    \]
The same bound holds for the surrogate quantities. Tightness of $A_n$ and the response-error bound imply that, for every $\eta>0$,
    \[
        \lim_{M\to\infty}\limsup_{n\to\infty}
        \mathbb P\!\left(
            A_n\|e_{n,M}\|_2>\eta
        \right)=0.
    \]

The triangle inequality now bounds each original comparison error by its clipped comparison error plus $4\lambda^{-1/2}A_n\|e_{n,M}\|_2$. Letting $n\to\infty$ for fixed $M$, and then $M\to\infty$, proves
    \[
        \left\|
            P_1^\top R_0P_2
            -
            \widetilde P_1^\top
            \widetilde R_0\widetilde P_2
        \right\|_{\mathrm F}
        \xrightarrow{P}0.
    \]
Since the family is finite, these comparisons hold jointly. Together with the normalized-trace comparison established above, this proves the theorem.
\end{proof}

\subsection{Growing-Strength Polynomial Corrections}
\label{app:network-risk-strength}

We retain the polynomial probe requirements on $U_j$ in Theorem~\ref{thm:network-risk-transfer} and replace the bound $\|V_j\|_{\operatorname{op}}=O_P(1)$ by the energy and stability conditions below. For each map with $r_j>0$, suppress $j$, write $U=U_j$, $V=V_j$, and set
\[
 \begin{aligned}
 D&=(I+V^\top V)^{-1/2},\qquad W=VD,\qquad
 P=n^{-1/2}[U,F_B W],\\
 H(a)&=
 \begin{bmatrix}0&D\\ D&-W^\top W\end{bmatrix}
       +P^\top R_0(a)P .
 \end{aligned}
\]
Here $R_0(a)=R_{F_B}(a)$, and $\widetilde H(a)$ uses $\widetilde F_B$ throughout. Both $D$ and $W$ have operator norm at most one. The conditions are
\begin{equation}\label{eq:network-risk-strength}
 \begin{gathered}
 \E[\|V_j u_j\|_2^2\mid\mathscr G_n]=O_P(n),\\
 \|H_j(\lambda)^{-1}\|_{\operatorname{op}}=O_P(1)
 \quad\text{or}\quad
 \|\widetilde H_j(\lambda)^{-1}\|_{\operatorname{op}}=O_P(1).
 \end{gathered}
\end{equation}
The first line bounds the conditional second moment of the feature correction on a fresh observation. The second requires at least one of the two $2r_j\times 2r_j$ inverse matrices to have operator norm $O_P(1)$. Bounded hidden factors satisfy both conditions, as shown in Section~\ref{app:network-risk-proof}.

\subsection{Test Error and Generalized Cross-Validation}
\label{app:network-risk-proof}

We first show that the ridge penalty and the mean squared predictions on the training sample control prediction on a fresh feature vector. This estimate bounds the effect of deleting a training observation. We then identify the conditional test error of each feature map with its generalized cross-validation statistic and use the joint probe comparison to transfer that statistic to the surrogate.

\begin{lemma}[Population and empirical ridge energies]
\label{lem:risk-cov-dom}
Condition on a sigma-field $\mathcal A_n$ and let $f_1,\ldots,f_n$ be independent copies of a vector $f$ whose coordinates are polynomials of degree at most $L_*$ in a standard Gaussian vector. The polynomial coefficients are fixed by $\mathcal A_n$. Put $\Gamma=\E[ff^\top\mid\mathcal A_n]$, and, for $a>0$, set
\[
 Q_{-D}(a)=aI+\frac1n\sum_{i\notin D}f_i f_i^\top .
\]
For every $K\ge 0$, there are constants $C=C(K,a,L_*)$ and $c=c(L_*)>0$ such that, on $\{\operatorname{Tr}\Gamma/n\le K\}$ and for all sufficiently large $n$,
\[
 \mathbb P\!\left(\Gamma\preceq C Q_{-D}(a)
   \text{ for every }D\subseteq\{1,\ldots,n\},\ |D|\le2
   \,\middle|\,\mathcal A_n\right)\ge 1-e^{-cn}.
\]
\end{lemma}

\begin{proof}
Work conditionally on $\mathcal A_n$ and suppose that $\operatorname{Tr}\Gamma/n\le K$. By homogeneity, it suffices to bound
\[
    v^\top Q_{-D}(a)v
    = a\|v\|_2^2 + \frac1n\sum_{i\notin D}(f_i^\top v)^2
\]
from below uniformly over $v$ with $v^\top\Gamma v=1$ and $|D|\le2$. Directions in the kernel of $\Gamma$ already satisfy the desired inequality. The ridge term controls directions with large Euclidean norm. For the remaining directions, we show that a fixed fraction of the observations have $|f_i^\top v|\ge 1/4$.

\paragraph*{A lower bound for a fixed direction}
For $v^\top\Gamma v=1$, we have $\E[(f^\top v)^2]=1$. Lemma~\ref{lem:ge-gaussian-polynomial-moments} gives $\E|f^\top v|^4\le 3^{2L_*}$. Applying the Paley--Zygmund inequality to $(f^\top v)^2$ at level $1/4$ yields
\[
    \mathbb P\bigl(|f^\top v|\ge 1/2\bigr)
    \ge \frac{(1-1/4)^2}{\E|f^\top v|^4}
    \ge \frac{9}{16\cdot 3^{2L_*}}
    \eqqcolon q .
\]
To pass to a uniform bound, set $\phi(t)=\min\{1,(4|t|-1)_+\}$. Since
\[
    \mathbf 1_{\{|t|\ge 1/2\}}\le \phi(t)
    \le \mathbf 1_{\{|t|\ge 1/4\}},
\]
we have $\E\phi(f^\top v)\ge q$ for every such $v$.

\paragraph*{Uniform control on a Euclidean ball}
Set $\delta=q/(64\sqrt{1+K})$ and define
\[
    Z_\delta=\sup_{\|v\|_2\le\delta}
    \left|\frac1n\sum_{i=1}^n\phi(f_i^\top v)
          -\E\phi(f^\top v)\right|.
\]
Let $\varepsilon_1,\ldots,\varepsilon_n$ be i.i.d.\ Rademacher signs, independent of the sample. Symmetrization and contraction give
\begin{align*}
    \E Z_\delta
    &\le 2\,\E\sup_{\|v\|_2\le\delta}
       \left|\frac1n\sum_{i=1}^n\varepsilon_i\phi(f_i^\top v)\right|\\
    &\le 16\,\E\sup_{\|v\|_2\le\delta}
       \left|\frac1n\sum_{i=1}^n\varepsilon_i f_i^\top v\right|\\
    &= 16\delta\,\E\left\|\frac1n\sum_{i=1}^n\varepsilon_i f_i\right\|_2 .
\end{align*}
In the second inequality we used $\phi(0)=0$ and the absolute-value form of the Rademacher contraction inequality, with factor $2\operatorname{Lip}(\phi)=8$. Averaging first over the signs gives
\[
    \E\left\|\frac1n\sum_{i=1}^n\varepsilon_i f_i\right\|_2^2
    =\frac1{n^2}\sum_{i=1}^n\E\|f_i\|_2^2
    =\frac{\operatorname{Tr}\Gamma}{n}\le K .
\]
By Jensen's inequality, $\E Z_\delta\le16\delta\sqrt K\le q/4$. Changing one observation changes $Z_\delta$ by at most $1/n$ since $0\le\phi\le1$. The bounded-differences inequality now gives
\[
    \mathbb P(Z_\delta>q/2)
    \le \mathbb P(Z_\delta-\E Z_\delta>q/4)
    \le \exp(-nq^2/8).
\]

\paragraph*{Simultaneous control after deletion}
On $\{Z_\delta\le q/2\}$, every $v$ with $v^\top\Gamma v=1$ and $\|v\|_2\le\delta$ satisfies
\[
    \frac1n\#\{i:|f_i^\top v|\ge 1/4\}
    \ge \frac1n\sum_{i=1}^n\phi(f_i^\top v)\ge q/2 .
\]
Deleting any two observations removes at most two indices from this set. Hence, on the same event, for $n\ge 8/q$ and every $D$ with $|D|\le2$,
\[
    \frac1n\sum_{i\notin D}(f_i^\top v)^2
    \ge \frac1{16}\left(\frac q2-\frac2n\right)
    \ge \frac q{64}.
\]
For $\|v\|_2>\delta$, the ridge term alone gives $v^\top Q_{-D}(a)v\ge a\delta^2$. Combining the two bounds and rescaling $v$ gives
\[
    v^\top Q_{-D}(a)v
    \ge \min\{q/64,a\delta^2\}\,v^\top\Gamma v
\]
simultaneously for all $v$ and all $D$ with $|D|\le2$. This proves the claim with $C=\max\{64/q,(a\delta^2)^{-1}\}$ and $c=q^2/8$.
\end{proof}

\begin{lemma}[Generalized cross-validation for a polynomial feature map]
\label{lem:network-risk-gcv}
Conditional on a first-stage sigma-field $\mathcal A_n$, let $(g_i,Y_i)_{i=1}^n$ and a fresh pair $(g,Y)$ be i.i.d., with $g$ standard Gaussian under this conditional law. Let $f(g)\in\mathbb R^m$ be a polynomial of fixed maximum degree whose coefficients are $\mathcal A_n$-measurable. Write $F_{i,:}=f(g_i)^\top$, $y=(Y_i)_{i=1}^n$, and $\Gamma=\E[f(g)f(g)^\top\mid\mathcal A_n]$. Suppose that $\operatorname{Tr}\Gamma=O_P(n)$ and that $Y^2$ satisfies the uniform integrability condition \eqref{eq:response-uniform-integrability}.

Let $H_{i,:}=h(g_i)^\top$, where $h(g)$ is centered conditional on $\mathcal A_n$, and suppose $\operatorname{rank}(F-H)$ is bounded by a fixed integer. Writing $\Sigma_h=\E[h(g)h(g)^\top\mid\mathcal A_n]$, assume
\[
 \|\Sigma_h\|_{\operatorname{op}}=O_P(1),\qquad
 \epsilon_n=
 \sup_{S=S^\top,\,\|S\|_{\operatorname{op}}\le1}
 \operatorname{Var}\!\left(n^{-1}h(g)^\top S h(g)\mid\mathcal A_n\right)
 \xrightarrow{P}0 .
\]
Here $h$ is fixed as a map given $\mathcal A_n$ and the supremum is over matrices fixed under this conditioning. For fixed $\lambda>0$, put $R=(FF^\top/n+\lambda I_n)^{-1}$, $r=\operatorname{Tr}R/n$, and let $b$ be the ridge fit on $(F,y)$ with penalty $\lambda$ and squared loss scaled by $1/n$. Then, with $\mathcal D_n=\sigma(\mathcal A_n,(g_i,Y_i)_{i=1}^n)$,
\begin{equation}\label{eq:network-risk-gcv-lemma}
 \E[(Y-f(g)^\top b)^2\mid\mathcal D_n]
 =\frac{\|Ry\|_2^2}{n r^2}+o_P(1).
\end{equation}
\end{lemma}

\begin{proof}
We compare both sides of \eqref{eq:network-risk-gcv-lemma} with the average leave-one-out loss. The diagonal entries of $R$ determine the weights that GCV assigns to these losses. To control the dependence between two leave-one-out losses, we compare their fits with the fit that omits both observations.

\paragraph*{The ridge deletion identity}
Write $f_i=f(g_i)$. For each set $D$ of at most two deleted indices, define
\[
    A_D=\lambda I_m+\frac1n\sum_{k\notin D}f_kf_k^\top,
    \qquad
    b_D=A_D^{-1}\frac1n\sum_{k\notin D}f_kY_k .
\]
We keep the normalization $1/n$ for every fit, so $b_\varnothing=b$. For $|D|\le1$ and $i\notin D$, put $D'=D\cup\{i\}$ and set
\[
    e_i(D)=Y_i-f_i^\top b_{D'},\qquad
    v_i(D)=\frac1n f_i^\top A_{D'}^{-1}f_i .
\]
Subtracting the normal equations gives $A_D(b_D-b_{D'})=f_i e_i(D)/n$. Since $A_D=A_{D'}+f_if_i^\top/n$, the Sherman--Morrison identity yields
\[
    b_D-b_{D'}=\frac{A_{D'}^{-1}f_i\,e_i(D)}{n(1+v_i(D))}.
\]
For $D=\varnothing$, write $e_i=e_i(\varnothing)$ and $v_i=v_i(\varnothing)$. Taking the inner product of the update with $f_i$ gives
\[
    Y_i-f_i^\top b=e_i-\frac{v_i e_i}{1+v_i}=\frac{e_i}{1+v_i}.
\]
Using $\lambda R=I_n-FA_\varnothing^{-1}F^\top/n$ and the same rank-one update, we obtain
\[
    \lambda(Ry)_i=Y_i-f_i^\top b,\qquad
    \lambda R_{ii}=1-\frac1n f_i^\top A_\varnothing^{-1}f_i
    =\frac1{1+v_i}.
\]
Thus $(Ry)_i=R_{ii}e_i$, and the GCV statistic is
\[
    G(y)\coloneqq\frac{\|Ry\|_2^2}{nr^2}
    =\frac1n\sum_{i=1}^n\left(\frac{R_{ii}}r\right)^2 e_i^2 .
\]

\paragraph*{Concentration of the diagonal}
We first apply the diagonal identity to the centered reference matrix $H$. Write $h_i=h(g_i)$ and set
\[
    R_h=(HH^\top/n+\lambda I_n)^{-1},\qquad
    Q=H^\top H/n+\lambda I_m,\qquad Q_i=Q-h_i h_i^\top/n .
\]
Then $(R_h)_{ii}=1/[\lambda(1+u_i)]$, where
\[
    u_i=\frac1n h_i^\top Q_i^{-1}h_i,\qquad
    d_i=\frac1n\operatorname{Tr}(\Sigma_h Q_i^{-1}),\qquad
    d=\frac1n\operatorname{Tr}(\Sigma_h Q^{-1}).
\]
Conditional on $\mathcal A_n$ and the rows other than $i$, the matrix $Q_i$ is fixed and $h_i$ retains its conditional law given $\mathcal A_n$. Thus $u_i$ has conditional mean $d_i$, and taking $S=\lambda Q_i^{-1}$ in the definition of $\epsilon_n$ bounds its conditional variance by $\epsilon_n/\lambda^2$.

The matrix $Q_i^{-1}-Q^{-1}$ is positive semidefinite, has rank at most one, and is bounded above by $\lambda^{-1}I_m$. Hence
\[
    0\le d_i-d\le \frac{\|\Sigma_h\|_{\operatorname{op}}}{n\lambda}.
\]
Writing $\E_{\mathcal A}$ for expectation conditional on $\mathcal A_n$, we obtain
\[
    \E_{\mathcal A}\!\left[\frac1n\sum_{i=1}^n(u_i-d)^2\right]
    \le \frac{2\epsilon_n}{\lambda^2}
       +\frac{2\|\Sigma_h\|_{\operatorname{op}}^2}{n^2\lambda^2}
    =o_P(1).
\]
The average itself is $o_P(1)$ by conditional Markov's inequality. Indeed, for $X\ge0$ and $\eta>0$,
$\mathbb P(X>\eta)\le \E[\min\{1,\E_{\mathcal A}X/\eta\}]$.
Since $u\mapsto 1/[\lambda(1+u)]$ is Lipschitz on $[0,\infty)$, it follows that
\[
    \frac1n\sum_{i=1}^n
    \left((R_h)_{ii}-\frac1{\lambda(1+d)}\right)^2=o_P(1).
\]

To transfer this estimate to $R$, observe that
$FF^\top-HH^\top=(F-H)F^\top+H(F-H)^\top$ has bounded rank. The resolvent identity therefore gives
\[
    \frac1n\sum_{i=1}^n\bigl(R_{ii}-(R_h)_{ii}\bigr)^2
    \le \frac{\|R-R_h\|_{\mathrm F}^2}{n}
    \le \frac{4\operatorname{rank}(R-R_h)}{n\lambda^2}
    =O(n^{-1}).
\]
Since $r$ minimizes the sum of squared deviations of the $R_{ii}$ from a common scalar, we can replace $1/[\lambda(1+d)]$ by $r$ in the diagonal estimate for $R$. Jensen's inequality applied to the eigenvalues of $FF^\top/n$ also bounds $r^{-1}$, and $\E_{\mathcal A}[\|F\|_{\mathrm F}^2/n^2]=\operatorname{Tr}\Gamma/n=O_P(1)$. We conclude that
\begin{equation}\label{eq:network-risk-diagonal}
    \frac1n\sum_{i=1}^n(R_{ii}-r)^2=o_P(1),
    \qquad r^{-1}\le\lambda+\frac{\|F\|_{\mathrm F}^2}{n^2}=O_P(1).
\end{equation}

\paragraph*{Stability under one further deletion}
Suppose first that $|Y|\le M$. Fix $K$ and work conditionally on $\mathcal A_n$ with $\operatorname{Tr}\Gamma\le Kn$. In this step and the next, $L^p$ norms are conditional on $\mathcal A_n$, and constants are uniform in the deleted indices and may depend on $K,M,\lambda$ and the polynomial degree.

For a $\mathcal D_n$-measurable vector $w$, write
\[
    \ell(w)=(Y-f(g)^\top w)^2,\qquad
    L(w)=\E_{\mathrm{fresh}}\ell(w),
\]
where $\E_{\mathrm{fresh}}$ averages over the test pair conditional on $\mathcal D_n$. In particular, $L(b)$ is the conditional risk in \eqref{eq:network-risk-gcv-lemma}. By Lemma~\ref{lem:ge-gaussian-polynomial-moments},
\[
    \E_{\mathrm{fresh}}|f(g)^\top w|^4
    \le C\bigl(\E_{\mathrm{fresh}}|f(g)^\top w|^2\bigr)^2
    =C(w^\top\Gamma w)^2 .
\]

The normal equations and Cauchy--Schwarz give
\[
    b_D^\top A_D b_D
    =\frac1n\sum_{k\notin D}Y_k f_k^\top b_D
    \le \left(\frac1n\sum_{k\notin D}Y_k^2\right)^{1/2}
       (b_D^\top A_D b_D)^{1/2}.
\]
Thus $b_D^\top A_D b_D\le M^2$ and $\|b_D\|_2\le M/\sqrt\lambda$. By Lemma~\ref{lem:risk-cov-dom}, the event
\[
    \mathcal E=\{\Gamma\preceq C A_D\text{ for every }D
                       \text{ with }|D|\le2\}
\]
has conditional probability at least $1-e^{-cn}$. On $\mathcal E$ we have $b_D^\top\Gamma b_D\le CM^2$, while the trace bound gives $b_D^\top\Gamma b_D\le KnM^2/\lambda$ everywhere. Applying the fourth-moment estimate and averaging over the training sample yields
\[
    \E_{\mathcal A}|Y-f(g)^\top b_D|^4
    \le C(1+n^2e^{-cn})=O(1).
\]
The same bound holds for $e_i(D)$ because observation $i$ is independent of the fit $b_{D'}$ given $\mathcal A_n$.

Let $\Delta=b_D-b_{D'}$. The deletion formula gives, on $\mathcal E$,
\[
    \Delta^\top\Gamma\Delta
    \le C\Delta^\top A_{D'}\Delta
    =\frac{C e_i(D)^2}{n}\frac{v_i(D)}{(1+v_i(D))^2}
    \le \frac{C e_i(D)^2}{4n}.
\]
On $\mathcal E^c$ we use $\|\Delta\|_2\le2M/\sqrt\lambda$, so $\Delta^\top\Gamma\Delta\le4KnM^2/\lambda$. Applying the same fourth-moment estimate to $\Delta$ now gives
\[
    \E_{\mathcal A}|f(g)^\top\Delta|^4
    \le \frac{C}{n^2}\E_{\mathcal A}|e_i(D)|^4
        + Cn^2 e^{-cn}
    =O(n^{-2}).
\]
In the factorization
\[
    \ell(b_D)-\ell(b_{D'})
    =-f(g)^\top\Delta\,\bigl(2Y-f(g)^\top(b_D+b_{D'})\bigr),
\]
the two factors have $L^4$ norms $O(n^{-1/2})$ and $O(1)$, respectively. H\"older's inequality for the product and Jensen's inequality over the fresh pair give
\[
    \|L(b_D)-L(b_{D'})\|_{L^2}
    \le \|\ell(b_D)-\ell(b_{D'})\|_{L^2}=O(n^{-1/2}).
\]

\paragraph*{From leave-one-out loss to conditional risk}
Write $b_{-i}=b_{\{i\}}$ and $b_{-ik}=b_{\{i,k\}}$. Center each leave-one-out loss at the risk of its own fit by setting $Z_i=e_i^2-L(b_{-i})$. Then
\[
    \frac1n\sum_{i=1}^n e_i^2-L(b)
    =\frac1n\sum_{i=1}^n Z_i
     +\frac1n\sum_{i=1}^n\bigl(L(b_{-i})-L(b)\bigr).
\]
The second average has $L^2$ norm $O(n^{-1/2})$ by stability. Each $Z_i$ is centered, but the fits in $Z_i$ and $Z_k$ share observations. For $i\ne k$, define
\[
    Z_i^{(-k)}=(Y_i-f_i^\top b_{-ik})^2-L(b_{-ik})
\]
and define $Z_k^{(-i)}$ by interchanging $i$ and $k$. Given $\mathcal A_n$ and all observations except $i,k$, the common fit $b_{-ik}$ is fixed. The two variables are then independent and centered, so $\E_{\mathcal A}[Z_i^{(-k)}Z_k^{(-i)}]=0$.

Both fits $b_{-i}$ and $b_{-ik}$ omit observation $i$ and differ only by the deletion of $k$. Conditional on $\mathcal A_n$, observation $i$ is independent of the pair of fits and can serve as the fresh observation in the loss comparison above. Together with the risk comparison and the fourth-moment bound, this gives
\[
    \|Z_i-Z_i^{(-k)}\|_{L^2}=O(n^{-1/2}),\qquad
    \|Z_i\|_{L^2}+\|Z_i^{(-k)}\|_{L^2}=O(1).
\]
Subtracting the product with zero expectation and applying Cauchy--Schwarz yields
\begin{align*}
    |\E_{\mathcal A}[Z_iZ_k]|
    &\le \|Z_i-Z_i^{(-k)}\|_{L^2}\|Z_k\|_{L^2}
       +\|Z_i^{(-k)}\|_{L^2}\|Z_k-Z_k^{(-i)}\|_{L^2}\\
    &=O(n^{-1/2}).
\end{align*}
Summing the diagonal and off-diagonal contributions gives
\[
    \E_{\mathcal A}\left[\left(\frac1n\sum_{i=1}^n Z_i\right)^2\right]
    \le \frac Cn+\frac C{\sqrt n}.
\]
Also, $\E_{\mathcal A}[n^{-1}\sum_i e_i^4]\le C$. These bounds hold uniformly on $\{\operatorname{Tr}\Gamma\le Kn\}$ for each fixed $K$. Since $\operatorname{Tr}\Gamma/n=O_P(1)$, letting $K$ increase gives
\[
    \frac1n\sum_{i=1}^n e_i^2=L(b)+o_P(1),
    \qquad \frac1n\sum_{i=1}^n e_i^4=O_P(1).
\]

It remains to remove the weights in $G(y)$. Since $R_{ii}+r\le2/\lambda$, Cauchy--Schwarz and \eqref{eq:network-risk-diagonal} give
\begin{align*}
    \left|G(y)-\frac1n\sum_{i=1}^n e_i^2\right|
    &\le \frac{1}{nr^2}\sum_{i=1}^n |R_{ii}-r|(R_{ii}+r)e_i^2\\
    &\le \frac{2}{\lambda r^2}
       \left(\frac1n\sum_{i=1}^n(R_{ii}-r)^2\right)^{1/2}
       \left(\frac1n\sum_{i=1}^n e_i^4\right)^{1/2}
     =o_P(1).
\end{align*}
This proves \eqref{eq:network-risk-gcv-lemma} for bounded responses.

\paragraph*{Removing the response bound}
For $0<M<\infty$, clip the training and fresh responses to $[-M,M]$, obtaining $y^{(M)}$ and $Y^{(M)}$. Let $b^{(M)}$ be the fit to $y^{(M)}$ and set $L_M(b^{(M)})=\E_{\mathrm{fresh}}[(Y^{(M)}-f(g)^\top b^{(M)})^2]$. For each fixed $M$, the bounded-response result and the inequality $|\sqrt a-\sqrt b|\le\sqrt{|a-b|}$ for $a,b\ge0$ give
\[
    \sqrt{L_M(b^{(M)})}-\sqrt{G(y^{(M)})}=o_P(1).
\]
We compare the square roots so that we can work directly with residual norms.

By linearity, $b-b^{(M)}$ is the ridge fit to $y-y^{(M)}$. Applying the normal-equation bound above to this response vector gives
\[
    (b-b^{(M)})^\top A_\varnothing(b-b^{(M)})\le\frac1n\|y-y^{(M)}\|_2^2 .
\]
On $\{\operatorname{Tr}\Gamma\le Kn\}$, Lemma~\ref{lem:risk-cov-dom} gives $\Gamma\preceq C A_\varnothing$ with conditional probability at least $1-e^{-cn}$, where $C$ is independent of $M$. On this event, the triangle inequality in $L^2$ over the fresh pair gives
\begin{align*}
    \left|\sqrt{L(b)}-\sqrt{L_M(b^{(M)})}\right|
    &\le \bigl(\E_{\mathcal A}|Y-Y^{(M)}|^2\bigr)^{1/2}
        +\bigl((b-b^{(M)})^\top\Gamma(b-b^{(M)})\bigr)^{1/2}\\
    &\le \bigl(\E_{\mathcal A}|Y-Y^{(M)}|^2\bigr)^{1/2}
        +\sqrt C\,\frac{\|y-y^{(M)}\|_2}{\sqrt n}.
\end{align*}
The feature matrix is unchanged by clipping, so
\[
    \left|\sqrt{G(y)}-\sqrt{G(y^{(M)})}\right|
    \le \frac{\|R(y-y^{(M)})\|_2}{\sqrt n\,r}
    \le \frac{\|y-y^{(M)}\|_2}{\sqrt n\,\lambda r}.
\]
Both bounds involve the same response tail. Indeed,
\[
    \E\left[\frac1n\|y-y^{(M)}\|_2^2\right]
    =\E\bigl[\E_{\mathcal A}|Y-Y^{(M)}|^2\bigr]
    \le \E\bigl[Y^2\mathbf 1_{\{|Y|>M\}}\bigr].
\]
By \eqref{eq:response-uniform-integrability}, Markov's inequality and $r^{-1}=O_P(1)$, both clipping bounds vanish in probability as $n\to\infty$ and then $M\to\infty$ for each fixed $K$. Combining them with the fixed-$M$ comparison and accounting for the exceptional event in Lemma~\ref{lem:risk-cov-dom} gives, for every $\eta>0$,
\[
    \limsup_{n\to\infty}
    \mathbb P\!\left(\left|\sqrt{L(b)}-\sqrt{G(y)}\right|>\eta\right)
    \le \limsup_{n\to\infty}\mathbb P(\operatorname{Tr}\Gamma>Kn).
\]
The right-hand side tends to zero as $K\to\infty$. Finally,
\[
    \sqrt{G(y)}\le \frac{\|y\|_2}{\sqrt n\,\lambda r}=O_P(1)
\]
by uniform integrability of $Y^2$ and \eqref{eq:network-risk-diagonal}. Squaring the comparison proves \eqref{eq:network-risk-gcv-lemma}.
\end{proof}

\begin{proof}[Proof of Theorem~\ref{thm:network-risk-transfer}]
We prove the theorem together with the extension in Section~\ref{app:network-risk-strength}. We first express the GCV numerator for each corrected feature map in terms of the bulk resolvent. We then compare these numerators, apply Lemma~\ref{lem:network-risk-gcv} to both models, and show that all the GCV denominators can be replaced by the same quantity.

Fix a map $j$, write $r=r_j$, $U=U_j$, $V=V_j$, and set
\[
    X_0=\frac{F_B}{\sqrt n},\qquad A=\frac{U}{\sqrt n},\qquad
    X_j=\frac{F_j}{\sqrt n}=X_0+AV^\top,\qquad
    Y=\frac{\widetilde y}{\sqrt n}.
\]
For $k\in\{0,j\}$, write $R_k(a)=(X_kX_k^\top+aI_n)^{-1}$ and $T_k(a)=Y^\top R_k(a)Y$. We suppress the argument at $a=\lambda$. Tildes denote the corresponding surrogate quantities, with $U,V,Y$ shared by the two models. The training residual is $\lambda\sqrt n\,R_jY$. Since $R_j'(a)=-R_j(a)^2$, the GCV numerator after canceling the factor $\lambda^2$ is
\[
    -T_j'(\lambda)=\|R_jY\|_2^2 .
\]

\paragraph*{A finite-dimensional formula for the scaled residual}
Suppose first that $r>0$. With $D=(I_r+V^\top V)^{-1/2}$ and $W=VD$, we have
\[
    W^\top W=DV^\top VD=I_r-D^2.
\]
Thus $\|W\|_{\operatorname{op}}\le1$ even when $\|V\|_{\operatorname{op}}$ grows. To use $X_0W$ in place of $X_0V$ in the Gram expansion, put
\[
    P=[A,X_0W],\qquad
    K=\begin{bmatrix}0&D\\ D&-W^\top W\end{bmatrix},
    \qquad
    K^{-1}=\begin{bmatrix}V^\top V&D^{-1}\\ D^{-1}&0\end{bmatrix}.
\]
The formula for $K^{-1}$ follows from $W^\top W=DV^\top VD$. Since $WD^{-1}=V$,
\begin{align*}
    X_jX_j^\top-X_0X_0^\top
    &=AV^\top VA^\top+AV^\top X_0^\top+X_0VA^\top\\
    &=PK^{-1}P^\top .
\end{align*}
Define $H=K+P^\top R_0P$ and $v=P^\top R_0Y$, so that $H$ is the matrix $H_j(\lambda)$ in \eqref{eq:network-risk-strength}. The matrix determinant lemma gives
\[
    \det H=\det K\,\det R_0\,\det(R_0^{-1}+PK^{-1}P^\top)
          =\det K\,\det R_0\,\det R_j^{-1}\ne0 .
\]
Woodbury's identity therefore yields
\[
    R_j=R_0-R_0PH^{-1}P^\top R_0,\qquad
    R_jY=R_0(Y-PH^{-1}v).
\]
In particular, the coefficients of the correction to $R_0Y$ are determined by a system of size $2r$.

\paragraph*{Energy and stability for bounded loadings}
We check both conditions in \eqref{eq:network-risk-strength} under the assumption $\|V\|_{\operatorname{op}}=O_P(1)$ of the theorem. Given $\mathscr G_n$, the three Gaussian coordinates in \eqref{eq:network-polynomial-coordinates} have bounded variances. Each coordinate of $u_j$ is a sum of a bounded number of monomials of bounded degree with coefficients that are $O_P(1)$. Gaussian moment bounds therefore give $\E[\|u_j\|_2^2\mid\mathscr G_n]=O_P(1)$, whence
\[
    \E[\|Vu_j\|_2^2\mid\mathscr G_n]
    \le \|V\|_{\operatorname{op}}^2\,\E[\|u_j\|_2^2\mid\mathscr G_n]
    =O_P(1).
\]

For the inverse bound, the displayed formula for $K^{-1}$ gives $\|K^{-1}\|_{\operatorname{op}}=O_P(1)$ since $\|D^{-1}\|_{\operatorname{op}}^2=1+\|V\|_{\operatorname{op}}^2$. Applying Woodbury's identity to $K+P^\top R_0P$ gives
\[
    H^{-1}=K^{-1}-K^{-1}P^\top R_jP K^{-1}.
\]
For either $k=0$ or $k=j$, we have
\[
    (R_k^{1/2}X_k)(R_k^{1/2}X_k)^\top=I_n-\lambda R_k\preceq I_n .
\]
Also, $\|A\|_{\operatorname{op}}=O_P(1)$ by \eqref{eq:ge-polynomial-probe-size}. Using $X_0W=X_jW-AV^\top W$ in the second block of $P$, we obtain
\[
    \|R_j^{1/2}P\|_{\operatorname{op}}
    \le 1+\lambda^{-1/2}\|A\|_{\operatorname{op}}
          (1+\|V\|_{\operatorname{op}})=O_P(1).
\]
Hence $\|P^\top R_jP\|_{\operatorname{op}}=O_P(1)$, which proves the inverse bound. The same argument applies to the surrogate. From now on we use only \eqref{eq:network-risk-strength} in place of the bound on $V$.

\paragraph*{Comparison of the residual coefficients}
Collect the probes in $S=[P,Y]$ and put
\[
    \alpha=\begin{bmatrix}-H^{-1}v\\1\end{bmatrix},\qquad
    M(a)=S^\top R_0(a)S,\qquad
    M(\lambda)=
    \begin{bmatrix}H-K&v\\v^\top&T_0(\lambda)\end{bmatrix}.
\]
Then $R_jY=R_0S\alpha$. When $r=0$, take $S=Y$ and $\alpha=1$ and omit all blocks involving $P$.

We check that the blocks of $S$ and $\widetilde S$ form admissible probe pairs in Section~\ref{subsec:network-comparison}. The polynomial probe $A$ and the response probe $Y$ are shared. For the remaining block, take $B=\sqrt n\,W$, which is $\mathscr G_n$-measurable. We have
\[
    X_0W=\frac{F_B B}{n},\qquad
    \widetilde X_0W=\frac{\widetilde F_B B}{n},\qquad
    \frac{\|B\|_{\mathrm F}}{\sqrt m}
    \le\sqrt{\frac{nr}{m}}=O(1)
\]
by $\|W\|_{\mathrm F}\le\sqrt r\,\|W\|_{\operatorname{op}}\le\sqrt r$ and \eqref{eq:proportional}. Applying Theorem~\ref{thm:gaussian-equivalence} to all pairs of blocks gives, for each fixed $a>0$,
\[
    \|M(a)-\widetilde M(a)\|_{\operatorname{op}}=o_P(1).
\]
At $a=\lambda$, both matrices are bounded in probability in operator norm. Indeed, $\|Y\|_2=O_P(1)$ by \eqref{eq:response-uniform-integrability}, and the bound on $R_0^{1/2}X_0$ gives
\[
    \|M(\lambda)\|_{\operatorname{op}}^{1/2}
    =\|R_0^{1/2}S\|_{\operatorname{op}}
    \le 1+\lambda^{-1/2}(\|A\|_{\operatorname{op}}+\|Y\|_2).
\]

For $r>0$, the two models share $K$, so the block comparison gives
$\|H-\widetilde H\|_{\operatorname{op}}+\|v-\widetilde v\|_2=o_P(1)$.
To see why one inverse bound suffices, suppose first that $\|H^{-1}\|_{\operatorname{op}}=O_P(1)$ and write
\[
    \widetilde H=H(I_{2r}+E),\qquad
    E=H^{-1}(\widetilde H-H),\qquad
    \|E\|_{\operatorname{op}}=o_P(1).
\]
On the event $\|E\|_{\operatorname{op}}\le1/2$, the Neumann series gives $\|(I_{2r}+E)^{-1}\|_{\operatorname{op}}\le2$. This event has probability tending to one, so $\|\widetilde H^{-1}\|_{\operatorname{op}}=O_P(1)$. If the assumed bound is on $\widetilde H^{-1}$, interchange the models. In either case,
\[
    \|\widetilde H^{-1}-H^{-1}\|_{\operatorname{op}}
    \le \|\widetilde H^{-1}\|_{\operatorname{op}}
       \|H-\widetilde H\|_{\operatorname{op}}\|H^{-1}\|_{\operatorname{op}}
    =o_P(1).
\]
Since $v$ and $\widetilde v$ are bounded in probability, it follows that
\[
    \|\alpha\|_2+\|\widetilde\alpha\|_2=O_P(1),\qquad
    \|\alpha-\widetilde\alpha\|_2=o_P(1).
\]
These bounds hold trivially for $r=0$.

\paragraph*{Comparison of the GCV numerators}
It remains to compare the squared norms of $R_0S\alpha$ and $\widetilde R_0\widetilde S\widetilde\alpha$. Writing $N$ for the matrix of inner products of the columns of $R_0S$, we have
\[
    N=S^\top R_0^2S=-M'(\lambda),\qquad
    -T_j'(\lambda)=\alpha^\top N\alpha .
\]
Theorem~\ref{thm:gaussian-equivalence} compares $M(a)$ at fixed $a$. To recover its derivative, keep the probes fixed and, for $t>0$, use the resolvent identity to write
\[
    Q_t=\frac{M(\lambda)-M(\lambda+t)}{t}
       =S^\top R_0 R_0(\lambda+t)S .
\]
The two resolvents are functions of the same Gram matrix and have operator norm at most $1/\lambda$. Applying the resolvent identity once more gives
\[
    0\preceq N-Q_t
    =tS^\top R_0^2 R_0(\lambda+t)S
    \preceq \frac{t}{\lambda^2}M(\lambda).
\]
The same estimate holds for the surrogate. Thus
\begin{align*}
    \|N-\widetilde N\|_{\operatorname{op}}
    &\le \|Q_t-\widetilde Q_t\|_{\operatorname{op}}\\
    &\quad+\frac{t}{\lambda^2}
        \bigl(\|M(\lambda)\|_{\operatorname{op}}
             +\|\widetilde M(\lambda)\|_{\operatorname{op}}\bigr).
\end{align*}
For each fixed $t>0$, the first term is $o_P(1)$ by the comparisons at $\lambda$ and $\lambda+t$. The coefficient of $t$ in the second term is tight and does not depend on $t$. Taking $n\to\infty$ and then $t\downarrow0$ proves $\|N-\widetilde N\|_{\operatorname{op}}=o_P(1)$.

Since $0\preceq N\preceq\lambda^{-1}M(\lambda)$ and likewise for $\widetilde N$, the coefficient bounds now give
\[
    -T_j'(\lambda)
    =\alpha^\top N\alpha
    =\widetilde\alpha^\top\widetilde N\widetilde\alpha+o_P(1)
    =-\widetilde T_j'(\lambda)+o_P(1).
\]
In particular, both numerators are $O_P(1)$.

\paragraph*{From GCV to conditional test error}
We check Lemma~\ref{lem:network-risk-gcv} for both models with $\mathcal A_n=\mathscr G_n$. Choose a deterministic factorization $\Sigma_B=B_0B_0^\top$ with $B_0$ of full column rank. We may then write $\widetilde x_{B,i}=B_0\xi_i$, where $\xi_i$ is standard Gaussian and recoverable from $\widetilde x_{B,i}$ even when $\Sigma_B$ is singular. Set
\[
    g_i=(\xi_i,\widetilde z_i,(z_1)_i,\ldots,(z_m)_i).
\]
By the sampling assumptions, the pairs $(g_i,\widetilde y_i)$ and their fresh counterpart are conditionally i.i.d., with $g_i$ standard Gaussian. The original features ignore the surrogate noise coordinates. Since $\widetilde\varepsilon_i=\widetilde y_i-f_{\star,n}(\widetilde x_{B,i}+\zeta\widetilde z_i q)$, the training sigma-field $\mathcal D_n$ in Lemma~\ref{lem:network-risk-gcv} coincides up to null sets with $\mathscr D_n$ defined in Section~\ref{subsec:network-ridge-prediction}. The response condition is precisely \eqref{eq:response-uniform-integrability}.

For either model, let $h$ be its centered bulk feature vector on a fresh observation. The full feature vector is
\[
    f=h+c_0+Vu_j .
\]
All three terms are polynomials of bounded degree in the fresh Gaussian coordinates given $\mathscr G_n$. In particular, $\mu(x_B)$ has degree at most $L$ because the spherical average in its definition integrates only the coefficients of the polynomial in $x_B$. The full design differs from the centered bulk design by $\mathbf 1_n c_0^\top+UV^\top$, of rank at most $r+1$.

By Lemma~\ref{lem:ge-fresh-covariance}, $\Sigma_h=\E[hh^\top\mid\mathscr G_n]$ satisfies $\|\Sigma_h\|_{\operatorname{op}}=O_P(1)$. The bound in Lemma~\ref{lem:ge-fresh-quadratic-concentration} is uniform over symmetric test matrices $J$. Since $\|J\|_{\mathrm F}^2\le m$ when $\|J\|_{\operatorname{op}}\le1$, we obtain
\[
    \sup_{\substack{J=J^\top\\\|J\|_{\operatorname{op}}\le1}}
    \Var\!\left(n^{-1}h^\top Jh\mid\mathscr G_n\right)
    =O_P(m/n^2)=o_P(1).
\]
By \eqref{eq:short-full-variance-concentration} and \eqref{eq:short-bulk-variance-concentration}, all pairs $(\tau_k^2,\bar\tau_k^2)$ lie in a fixed compact set with probability tending to one. Hence \eqref{eq:fresh-ge-coefficient-regularity} gives $\max_{k\le m}|(c_0)_k|=O_P(1)$. Using $\E[h\mid\mathscr G_n]=0$ and the first bound in \eqref{eq:network-risk-strength}, we conclude that
\begin{align*}
    \E[\|f\|_2^2\mid\mathscr G_n]
    &\le 2\bigl(\operatorname{Tr}\Sigma_h+\|c_0\|_2^2\bigr)
          +2\E[\|Vu_j\|_2^2\mid\mathscr G_n]\\
    &=O_P(m)+O_P(n)=O_P(n).
\end{align*}
This also verifies the trace assumption when the correction is absent. Write $s_k=\operatorname{Tr}R_k/n$ and $\widetilde s_k=\operatorname{Tr}\widetilde R_k/n$ for $k\in\{0,j\}$. Lemma~\ref{lem:network-risk-gcv} now gives
\[
\begin{aligned}
    \mathcal R_\lambda(F_j)
    &=\frac{-T_j'(\lambda)}{s_j^2}+o_P(1)
     =\operatorname{GCV}_\lambda(F_j)+o_P(1),\\
    \mathcal R_\lambda(\widetilde F_j)
    &=\frac{-\widetilde T_j'(\lambda)}{\widetilde s_j^2}+o_P(1)
     =\operatorname{GCV}_\lambda(\widetilde F_j)+o_P(1).
\end{aligned}
\]
The first line proves GCV consistency for the original features, as claimed in \eqref{eq:network-risk-gcv-transfer}. It remains to compare the two GCV statistics.

\paragraph*{A common denominator for all feature maps}
The Gram expansion and the resolvent identity give $\rank(R_j-R_0)\le2r$. Since both resolvents have operator norm at most $1/\lambda$,
\[
    |s_j-s_0|\le\frac{2r}{n}\|R_j-R_0\|_{\operatorname{op}}
    \le\frac{4r}{n\lambda},\qquad
    |\widetilde s_j-\widetilde s_0|\le\frac{4r}{n\lambda}.
\]
Theorem~\ref{thm:gaussian-equivalence} gives $s_0-\widetilde s_0=o_P(1)$. To control the reciprocal traces, we apply Jensen's inequality to the eigenvalues of $F_jF_j^\top/n$. We obtain
\[
    s_j^{-1}\le\lambda+\frac{\|F_j\|_{\mathrm F}^2}{n^2},
    \qquad
    \E\!\left[\frac{\|F_j\|_{\mathrm F}^2}{n^2}\,\middle|\,\mathscr G_n\right]
    =\frac1n\E[\|f\|_2^2\mid\mathscr G_n]=O_P(1).
\]
Conditional Markov's inequality therefore gives $s_j^{-1}=O_P(1)$, and the same holds for the bulk and surrogate traces. Consequently,
\[
    s_j^{-2}=\widetilde s_0^{-2}+o_P(1),\qquad
    \widetilde s_j^{-2}=\widetilde s_0^{-2}+o_P(1).
\]
Combining these estimates with the comparison of the numerators yields
\begin{align*}
    \mathcal R_\lambda(F_j)
    &=\frac{-\widetilde T_j'(\lambda)}{\widetilde s_0^2}+o_P(1)\\
    &=\operatorname{GCV}_\lambda(\widetilde F_j)+o_P(1)
     =\mathcal R_\lambda(\widetilde F_j)+o_P(1).
\end{align*}
This proves the remaining two assertions in \eqref{eq:network-risk-gcv-transfer}. Subtracting the first line of the preceding display for two maps gives
\[
    \mathcal R_\lambda(F_1)-\mathcal R_\lambda(F_2)
    =\frac{\widetilde T_2'(\lambda)-\widetilde T_1'(\lambda)}
           {\widetilde s_0^2}+o_P(1),
\]
which is \eqref{eq:network-risk-gain} since $\widetilde s_0=r_{\widetilde F_B}(\lambda)$. All the comparisons hold jointly by a union bound over the fixed finite family.
\end{proof}

\subsection{Effect of the Mean Correction on GCV}\label{app:mean-example}
In Example~\ref{ex:network-mean-gcv}, the input-dependent mean is of order $d^{-1/2}$ in each hidden unit. Projecting the features onto $v=\mathbf1_d/\sqrt d$ multiplies this common term by $\sqrt d$. We first show that $\sqrt d\,\mu(x_B)$ approximates the response in $L^2$. The corrected surrogate thus places a noisy copy of the response in one direction. We then compute how this changes the ridge residual.

\paragraph*{Identifying the informative direction}
Write $w_j=w_j^{(0)}$, $t_j=(w_j^\top q)^2$ and $s_j=e^{-t_j/2}$. For $G\sim\mathcal N(0,1)$ we have $\mathbb E\cos(\tau G)=e^{-\tau^2/2}$. Differentiating twice gives $\mathbb E[(G^2-1)\cos(\tau G)]=-\tau^2e^{-\tau^2/2}$, so $c_2^\tau=e^{(1-\tau^2)/2}/\sqrt2$. The full and bulk variances are $\tau_j^2=1+t_j$ and $\bar\tau_j^2=1$, respectively. By evenness,
\[
   \sigma_2^{\tau_j}(u)=\sqrt2(1-s_j)+\frac{s_j}{\sqrt2}(u^2-1-t_j).
\]
Re-expanding at the bulk variance gives $\widetilde c_{0,j}=\sqrt2[1-s_j(1+t_j/2)]$ and $\widetilde c_{>1,j}=s_j$. Both $|\widetilde c_{0,j}|$ and $1-s_j$ are bounded by $C t_j$. With $Z=[z_1,\ldots,z_d]$ as in Section~\ref{subsec:network-comparison}, the spherical moment $\mathbb E t_j^2=3/[d(d+2)]$ yields
\[
  \frac{1}{n}\mathbb E\|F^--Z\|_{\mathrm F}^2
   =\sum_{j=1}^d\mathbb E[\widetilde c_{0,j}^2+(1-s_j)^2]=O(d^{-1}).
\]

We next compare the correction and the response on the same input. For an independent uniform unit vector $w$,
\[
  \mu(x_B)=\frac{1}{\sqrt2}\mathbb E_w
    \left[e^{-(w^\top q)^2/2}\bigl((w^\top x_B)^2-1\bigr)\right].
\]
Replacing the exponential by one changes the average by at most $\mathbb E_w[(w^\top q)^2]/2=1/(2d)$ in $L^2(x_B)$ by the triangle inequality, since $((w^\top x_B)^2-1)/\sqrt2$ has unit second moment for each $w$. Since $\mathbb E_w[ww^\top]=I_d/d$, the resulting spherical average is $(\|x_B\|_2^2-d)/(\sqrt2\,d)$. Subtracting this average from $y/\sqrt d$ leaves $(2zq^\top x_B+z^2-1)/(\sqrt2\,d)$, also $O(d^{-1})$ in $L^2$. Consequently,
\[
   \frac1n\mathbb E\|\boldsymbol\mu_n\mathbf1_d^\top-\widetilde yv^\top\|_{\mathrm F}^2
   =d\,\mathbb E|\mu(x_B)-y/\sqrt d|^2=O(d^{-1}).
\]
The covariance of $x$ has eigenvalues $2,1,\ldots,1$. Hence $y$ is a normalized sum of independent centered $\chi_1^2$ variables with weights $2,1,\ldots,1$, so it has variance $1+3/d$ and uniformly bounded fourth moment. In particular $\|\widetilde y\|_2/\sqrt n=O_P(1)$. Together with the Gaussian norm bound $\|Z\|_2/\sqrt n=O_P(1)$, this lets us replace $F^-$ by $Z$ and $\widetilde F_B$ by $Z+\widetilde yv^\top$. Indeed, for either pair $F,F'$ the preceding estimates give
\[
 \frac{\|FF^\top-F'F'^\top\|_2}{n}
 \le \frac{\|F\|_2+\|F'\|_2}{\sqrt n}\,
      \frac{\|F-F'\|_{\mathrm F}}{\sqrt n}
 =O_P(1)\,o_P(1)=o_P(1).
\]
The resolvent identity bounds $\|R_F(\lambda)-R_{F'}(\lambda)\|_2$ by $\lambda^{-2}$ times the left-hand side. Thus both the GCV numerators and the normalized resolvent traces change by $o_P(1)$. We show below that the traces converge to one.

\paragraph*{Computing the residual}
Let $O$ be a deterministic orthogonal matrix with first column $v$. Right multiplication by $O$ preserves both Gram matrices and gives
\[
    ZO=[g,Z_-],\qquad
    (Z+\widetilde yv^\top)O=[g+\widetilde y,Z_-].
\]
The matrix $[g,Z_-]$ has i.i.d.\ standard Gaussian entries and is independent of $\widetilde y$. Thus we need only compare the effect of adding $u=g$ or $u=g+\widetilde y$ to the common design $Z_-$. Put $R_-=(Z_-Z_-^\top/n+\lambda I_n)^{-1}$. By the Marchenko--Pastur theorem \citep{marchenko1967distribution}, the limiting normalized resolvent trace is $s(\lambda)=(\sqrt{1+4/\lambda}-1)/2$ at aspect ratio one. Integrating $(x+\lambda)^{-1}$ and $(x+\lambda)^{-2}$ against the limiting law at $\lambda=1/2$ gives
\[
    \tau_n(R_-)\xrightarrow{P}s(1/2)=1,\qquad
    \tau_n(R_-^2)\xrightarrow{P}-s'(1/2)=4/3 .
\]
Restoring a single column gives a rank-one update. Both normalized Gram matrices therefore have the same limiting spectral distribution. To compare the two residuals, observe that for $k=1,2$,
\[
   \frac1n[g,\widetilde y]^\top R_-^k[g,\widetilde y]
        =\tau_n(R_-^k)I_2+o_P(1).
\]
Indeed, conditional on $Z_-$, the diagonal means are $\tau_n(R_-^k)$ and $(1+3/d)\tau_n(R_-^k)$, and the off-diagonal mean is zero. Independence across rows and the fourth-moment bound give conditional variances at most $C\operatorname{Tr}(R_-^{2k})/n^2=O(n^{-1})$.

The rank-one update changes the normalized resolvent trace by at most $1/(n\lambda)$. For the resulting resolvent $R$, the Sherman--Morrison formula gives
\[
 R\widetilde y=R_-(\widetilde y-a_nu),\qquad
 a_n=\frac{u^\top R_-\widetilde y/n}{1+u^\top R_-u/n}.
\]
For $u=g$, the numerator of $a_n$ converges in probability to zero. For $u=g+\widetilde y$, the estimate with $k=1$ gives $a_n\xrightarrow{P}1/(1+2)=1/3$. In this case the vector multiplying $R_-$ is $(1-a_n)\widetilde y-a_ng$. Since $\tau_n(R)\xrightarrow{P}1$, the estimate with $k=2$ now yields
\[
    \operatorname{GCV}_\lambda(F^-)\xrightarrow{P}\frac43,\qquad
    \operatorname{GCV}_\lambda(\widetilde F_B)\xrightarrow{P}
    \frac43\left[\left(\frac23\right)^2+\left(\frac13\right)^2\right]
    =\frac{20}{27}.
\]
The derivative of the activation is bounded and Lipschitz continuous, and $c_2^\tau$ has a finite limit at zero. The fourth-moment bound gives uniform integrability of the squared responses, and $b_n=0$ satisfies the overlap condition. Theorem~\ref{thm:network-risk-transfer} therefore transfers the corrected limit to both the GCV and the conditional test error of $F_B$.

\newpage
\paragraph*{Numerical verification}
For Figure~\ref{fig:network-mean-gcv}, we set $q=e_1$ and ran 500 independent repetitions at each $d\in\{32,64,128,256,512,1024\}$.
Within each repetition, we used the same weights, inputs and responses for all three fits and the same $Z$ for both surrogates. We computed the finite-dimensional correction directly from $x_B$. Let $T=(w^\top q)^2\sim\operatorname{Beta}(1/2,(d-1)/2)$, $A=\mathbb E e^{-T/2}$ and $B=\mathbb E[Te^{-T/2}]$. For fixed $x_B$ write $p=q^\top x_B$. Conditional on $T$, the projection of $w$ onto $q^\perp$ is uniform on the sphere of radius $\sqrt{1-T}$ in that subspace. Hence
\[
  \mathbb E_w[(w^\top x_B)^2\mid T]
      =Tp^2+\frac{1-T}{d-1}(\|x_B\|_2^2-p^2).
\]
Substituting in the formula for $\mu$ gives
\[
 \sqrt2\,\mu(x_B)=B(p^2-1)+\frac{A-B}{d-1}
                      \bigl(\|x_B\|_2^2-p^2-(d-1)\bigr).
\]
We evaluated $A$ and $B$ by expanding $e^{-T/2}$ through degree 16 and using $\mathbb E T^{k+1}=\frac{2k+1}{d+2k}\mathbb E T^k$. Since $0\le T\le1$, the truncation error in either expectation is at most $2^{-17}/17!$.

We integrated out the fresh observation exactly. For $b=\widehat b_\lambda(F_B)$, set $H=\sum_{j=1}^d b_j s_j w_jw_j^\top$. For the feature vector $f_B$ on a fresh input, $b^\top f_B=c_0^\top b+(x_B^\top Hx_B-\operatorname{Tr}H)/\sqrt2$. The response is the sum of $(\|x_B\|_2^2-d)/\sqrt{2d}$ and $(2zq^\top x_B+z^2-1)/\sqrt{2d}$. The latter term has mean zero conditional on $x_B$ and unconditional variance $3/d$. Since $\operatorname{Var}(x_B^\top Mx_B)=2\|M\|_{\mathrm F}^2$ for symmetric $M$, the conditional test error used in each repetition is
\[
   \mathcal R_\lambda(F_B)
     =(c_0^\top b)^2+\left\|\frac{I_d}{\sqrt d}-H\right\|_{\mathrm F}^2+\frac3d.
\]

\clearpage
\subsection{Probability and Moment Bounds}
\label{app:supp-moment-bounds}

We establish the moment estimates used in the conditional comparison. For the generalized Hermite and Wick identities, we refer to Appendix~A of \citet{young2026features}.

For a random matrix \(Y\) and a sigma-field \(\mathcal H\), write
\[
    \|Y\|_{L^p(\,\cdot\mid\mathcal H)}
    =\mathbb E[\|Y\|_{\mathrm F}^p\mid\mathcal H]^{1/p}.
\]
For scalar variables, we use absolute value in this definition. The notation \(\|\cdot\|_{\mathrm{op}}\) denotes the operator norm, and \(\|\cdot\|_{\mathrm F}\) denotes the Frobenius norm.

\subsubsection{Conditional Gaussian Polynomials}

Conditioning fixes the Gaussian covariance and the polynomial coefficients. Hypercontractivity then controls higher moments through the second moment, with constants determined by the polynomial degree and moment order.

\begin{lemma}[Conditional Gaussian polynomial moments]
\label{lem:ge-gaussian-polynomial-moments}
Let $\mathcal H$ be a sigma-field. Under the conditional law given $\mathcal H$, let $Y$ be a centered Gaussian vector, and let $p(Y)$ be a polynomial of total degree at most $D$ with $\mathcal H$-measurable coefficients. For every $q\ge2$,
\[
    \|p(Y)\|_{L^q(\,\cdot\mid\mathcal H)}
    \le (q-1)^{D/2}
        \|p(Y)\|_{L^2(\,\cdot\mid\mathcal H)}.
\]
In particular, if every coordinate of $Z(Y)$ has degree at most $D$, then, simultaneously for every $\mathcal H$-measurable vector $v$,
\begin{equation}
\label{eq:ge-gaussian-polynomial-fourth-moment}
    \mathbb E\!\left[
        |v^\top Z(Y)|^4\mid\mathcal H
    \right]
    \le 3^{2D}
        \left(
            \mathbb E\!\left[
                |v^\top Z(Y)|^2\mid\mathcal H
            \right]
        \right)^2.
\end{equation}
\end{lemma}
\begin{proof}
Fix the conditioning information and write $Y=C^{1/2}g$, where $g$ is standard Gaussian and $C$ is the conditional covariance. The representation permits singular $C$, and $p(C^{1/2}g)$ has degree at most $D$. The Gaussian hypercontractivity inequality of \citet[Lemma~28, Appendix~B]{young2026features} therefore gives
\[
 \|p(C^{1/2}g)\|_{L^q}\le (q-1)^{D/2}\|p(C^{1/2}g)\|_{L^2}.
\]
The norms here use the conditional law. Taking $q=4$ and $p(Y)=v^\top Z(Y)$ gives \eqref{eq:ge-gaussian-polynomial-fourth-moment}.
\end{proof}

\subsubsection{Weighted Spherical Contractions}

The next estimate controls a tensor contraction against a spherical direction when its scalar coefficient is close to a constant. The $d^{-2}$ term controls the contraction's own variance, and the $\varepsilon^2/d$ term controls the contribution from coefficient fluctuations. Tensor inner products and Frobenius norms sum over all tensor coordinates.

\begin{lemma}[Weighted spherical contraction]
    \label{lem:fresh-response-spherical-traces}
Let $w$ be uniform on $\mathbb S^{d-1}$, where $d\ge1$, and let $S$ be a deterministic symmetric tensor of order $k\ge2$. Suppose a measurable function $a:\mathbb S^{d-1}\to\mathbb R$ and a deterministic number $a_*\in\mathbb R$ satisfy
    \[
        |a_*|\le C,
        \qquad
        \|a-a_*\|_{L^4(w)}\le C\varepsilon
    \]
for some $C<\infty$ and $\varepsilon\ge0$. Then
    \begin{equation}
        \label{eq:fresh-response-weighted-contraction}
        \operatorname{Var}_w\!\left(
            a(w)\langle S,w^{\otimes k}\rangle
        \right)
        \le
        C_k\left(
            \frac1{d^2}+\frac{\varepsilon^2}{d}
        \right)
        \|S\|_{\mathrm F}^2,
    \end{equation}
where $C_k$ depends only on $k$ and $C$.
\end{lemma}

\begin{proof}
Write
    \[
        Q_S(w)=\langle S,w^{\otimes k}\rangle.
    \]
The decomposition $aQ_S=a_*Q_S+(a-a_*)Q_S$ and the inequality $\operatorname{Var}(X+Y) \le2\operatorname{Var}(X)+2\operatorname{Var}(Y)$ give
    \[
        \begin{aligned}
            \operatorname{Var}_w(aQ_S)
            &\le
            2a_*^2\operatorname{Var}_w(Q_S)
            +
            2\operatorname{Var}_w((a-a_*)Q_S)\\
            &\le
            2a_*^2\operatorname{Var}_w(Q_S)
            +
            2\mathbb E_w\!\left[
                (a-a_*)^2Q_S^2
            \right].
        \end{aligned}
    \]
By H\"older's inequality,
    \[
        \begin{aligned}
            \mathbb E_w\!\left[
                (a-a_*)^2Q_S^2
            \right]
            &\le
            \left(
                \mathbb E_w\!\left[|a-a_*|^4\right]
            \right)^{1/2}
            \left(
                \mathbb E_w\!\left[|Q_S|^4\right]
            \right)^{1/2}\\
            &=
            \|a-a_*\|_{L^4(w)}^2
            \|Q_S\|_{L^4(w)}^2\\
            &\le
            C^2\varepsilon^2\|Q_S\|_{L^4(w)}^2.
        \end{aligned}
    \]
Consequently,
    \begin{equation}
        \label{eq:fresh-response-weighted-variance-reduction}
        \operatorname{Var}_w(aQ_S)
        \le
        2C^2\operatorname{Var}_w(Q_S)
        +
        2C^2\varepsilon^2\|Q_S\|_{L^4(w)}^2.
    \end{equation}
We bound the two quantities on the right separately.

First suppose $d\ge2$. Define the order-$(k-1)$ tensor $S[w]$ by
    \[
        (S[w])_{i_2,\ldots,i_k}
        =
        \sum_{i_1=1}^d
            S_{i_1,i_2,\ldots,i_k}w_{i_1}.
    \]
For every unit vector $v\in\mathbb R^d$, symmetry of $S$ gives
    \[
        \begin{aligned}
            v^\top\nabla Q_S(w)
            &=
            k\langle S,v\otimes w^{\otimes(k-1)}\rangle\\
            &=
            k\langle S[w],v\otimes w^{\otimes(k-2)}\rangle.
        \end{aligned}
    \]
Since $\|v\otimes w^{\otimes(k-2)}\|_{\mathrm F}=1$, Cauchy--Schwarz implies
    \[
        |v^\top\nabla Q_S(w)|
        \le k\|S[w]\|_{\mathrm F}.
    \]
Taking the supremum over unit vectors $v$, and then projecting onto the tangent space of the sphere, yields
    \[
        \|\nabla_{\mathbb S}Q_S(w)\|_2
        \le
        \|\nabla Q_S(w)\|_2
        \le
        k\|S[w]\|_{\mathrm F}.
    \]
Isotropy of $w$ gives
    \[
        \mathbb E_w\!\left[
            \|S[w]\|_{\mathrm F}^2
        \right]
        =
        \frac{\|S\|_{\mathrm F}^2}{d}.
    \]
The spherical Poincar\'e inequality therefore implies
    \[
        \begin{aligned}
            \operatorname{Var}_w(Q_S)
            &\le
            \frac1{d-1}
            \mathbb E_w\!\left[
                \|\nabla_{\mathbb S}Q_S(w)\|_2^2
            \right]\\
            &\le
            \frac{k^2}{d(d-1)}\|S\|_{\mathrm F}^2\\
            &\le
            \frac{2k^2}{d^2}\|S\|_{\mathrm F}^2.
        \end{aligned}
    \]

To bound the fourth moment, observe that
    \[
        Q_S(w)
        =
        \langle S[w],w^{\otimes(k-1)}\rangle,
        \qquad
        |Q_S(w)|\le\|S[w]\|_{\mathrm F}.
    \]
Define the matrix $A\in\mathbb R^{d\times d}$ by
    \[
        A_{ij}
        =
        \sum_{i_2,\ldots,i_k=1}^d
            S_{i,i_2,\ldots,i_k}
            S_{j,i_2,\ldots,i_k}.
    \]
This is a Gram matrix, so
    \[
        A\succeq0,
        \qquad
        \operatorname{Tr}A=\|S\|_{\mathrm F}^2,
        \qquad
        w^\top Aw=\|S[w]\|_{\mathrm F}^2.
    \]
The spherical fourth-moment identity gives
    \[
        \mathbb E_w\!\left[
            (w^\top Aw)^2
        \right]
        =
        \frac{
            (\operatorname{Tr}A)^2
            +2\operatorname{Tr}(A^2)
        }{d(d+2)}.
    \]
Since $A\succeq0$, we have $\operatorname{Tr}(A^2)\le(\operatorname{Tr}A)^2$. Thus
    \[
        \begin{aligned}
            \mathbb E_w\!\left[|Q_S(w)|^4\right]
            &\le
            \mathbb E_w\!\left[
                \|S[w]\|_{\mathrm F}^4
            \right]\\
            &=
            \mathbb E_w\!\left[
                (w^\top Aw)^2
            \right]\\
            &\le
            \frac{3}{d(d+2)}\|S\|_{\mathrm F}^4.
        \end{aligned}
    \]
Taking square roots gives
    \[
        \|Q_S\|_{L^4(w)}^2
        \le
        \frac{\sqrt3}{\sqrt{d(d+2)}}\|S\|_{\mathrm F}^2
        \le
        \frac{\sqrt3}{d}\|S\|_{\mathrm F}^2.
    \]

Substituting the variance and fourth-moment bounds into \eqref{eq:fresh-response-weighted-variance-reduction} yields
    \[
        \operatorname{Var}_w(aQ_S)
        \le
        \left(
            \frac{4C^2k^2}{d^2}
            +
            \frac{2\sqrt3\,C^2\varepsilon^2}{d}
        \right)
        \|S\|_{\mathrm F}^2,
    \]
which proves the assertion for $d\ge2$.

When $d=1$, we have $w\in\{-1,1\}$ and $|Q_S(w)|=\|S\|_{\mathrm F}$. Hence
    \[
        \operatorname{Var}_w(Q_S)\le\|S\|_{\mathrm F}^2,
        \qquad
        \|Q_S\|_{L^4(w)}^2=\|S\|_{\mathrm F}^2.
    \]
Applying \eqref{eq:fresh-response-weighted-variance-reduction} gives the required bound in this case as well.
\end{proof}

\subsubsection{Conditionally Independent Sums}

The following fourth-moment estimate applies to sums of feature--mark outer products. It permits dependence within each observation tuple and uses conditional independence across observations to control the centered sum. In the replacement argument, $s_b$ selects the original or surrogate vector at observation $b$; the uniform bounds cover every selection and the omission of one observation.

\begin{lemma}[Fourth moments of the testing matrices]
    \label{lem:ge-fresh-testing-fourth-moments}
Let $\mathscr G_n$ be a sigma-field and write $\mathbb E_{\mathscr G_n}[\cdot]=\mathbb E[\cdot\mid\mathscr G_n]$. Let
    \[
        h_a^{(s)}\in\mathbb R^m,
        \qquad a\in[n],\ s\in\{0,1\},
        \qquad
        U_k\in\mathbb R^{n\times r_k},
        \qquad k\in[K],
    \]
where $K,r_1,\ldots,r_K$ are fixed independently of $n$. Suppose the tuples
    \[
        \left(
            h_a^{(0)},h_a^{(1)},
            (U_1)_{a,:},\ldots,(U_K)_{a,:}
        \right),
        \qquad a\in[n],
    \]
are independent conditional on $\mathscr G_n$.

Suppose there is a deterministic constant $C_0\ge1$, independent of $n$, such that $n/m\le C_0$ and
    \[
        \begin{aligned}
            \max_{\substack{a\in[n]\\s\in\{0,1\}}}
            \left\|
                \mathbb E_{\mathscr G_n}\!\left[
                    h_a^{(s)}(h_a^{(s)})^\top
                \right]
            \right\|_{\mathrm{op}}
            &\le C_0,\\
            \max_{\substack{a\in[n]\\s\in\{0,1\}}}
            \|h_a^{(s)}\|_{L^8(\,\cdot\mid\mathscr G_n)}
            &\le C_0\sqrt m,\\
            \max_{\substack{k\in[K]\\a\in[n]}}
            \|(U_k)_{a,:}^{\top}\|_{L^8(\,\cdot\mid\mathscr G_n)}
            &\le C_0
        \end{aligned}
    \]
almost surely.

Then there is a deterministic constant $C$, depending only on $C_0$, such that, for every deterministic choice $s_1,\ldots,s_n\in\{0,1\}$,
    \begin{align}
        \mathbb E_{\mathscr G_n}
        \left\|
            \frac1m\sum_{b=1}^n
                h_b^{(s_b)}(U_k)_{b,:}
        \right\|_{\mathrm F}^4
        &\le C,
        \label{eq:ge-fresh-testing-sum-fourth-moment}\\
        \mathbb E_{\mathscr G_n}
        \left\|
            \frac1m\sum_{\substack{b\in[n]\\b\ne a}}
                h_b^{(s_b)}(U_k)_{b,:}
        \right\|_{\mathrm F}^4
        &\le C
        \label{eq:ge-fresh-testing-deleted-fourth-moment}
    \end{align}
almost surely, uniformly over $k\in[K]$, $a\in[n]$, and the deterministic choices $(s_b)_{b=1}^n$.
\end{lemma}
\begin{proof}
Fix $k\in[K]$ and deterministic choices $s_1,\ldots,s_n\in\{0,1\}$. Define
    \[
        V_a=h_a^{(s_a)}(U_k)_{a,:},
        \qquad
        V_a^\circ=V_a-\mathbb E_{\mathscr G_n}[V_a],
        \qquad a\in[n].
    \]
Throughout the proof, $C$ denotes a deterministic constant depending only on $C_0$, which may increase between estimates.

We first bound the conditional mean of each summand. Fix $t\in[r_k]$ and $v\in\mathbb R^m$ with $\|v\|_2=1$. Cauchy--Schwarz gives
    \[
        \begin{aligned}
            \left|
                \mathbb E_{\mathscr G_n}\!\left[
                    (v^\top h_a^{(s_a)})(U_k)_{a,t}
                \right]
            \right|^2
            &\le
            \mathbb E_{\mathscr G_n}\!\left[
                (v^\top h_a^{(s_a)})^2
            \right]
            \mathbb E_{\mathscr G_n}\!\left[
                |(U_k)_{a,t}|^2
            \right]\\
            &=
            \left(
                v^\top
                \mathbb E_{\mathscr G_n}\!\left[
                    h_a^{(s_a)}(h_a^{(s_a)})^\top
                \right]v
            \right)
            \mathbb E_{\mathscr G_n}\!\left[
                |(U_k)_{a,t}|^2
            \right]\\
            &\le
            C_0\,\mathbb E_{\mathscr G_n}\!\left[
                |(U_k)_{a,t}|^2
            \right].
        \end{aligned}
    \]
The $t$th column of $\mathbb E_{\mathscr G_n}[V_a]$ is $\mathbb E_{\mathscr G_n}[h_a^{(s_a)}(U_k)_{a,t}]$. Its squared Euclidean norm is the supremum of its squared inner products with unit vectors. Taking this supremum and summing over $t$ therefore gives
    \[
        \begin{aligned}
            \|\mathbb E_{\mathscr G_n}[V_a]\|_{\mathrm F}^2
            &=
            \sum_{t=1}^{r_k}
            \sup_{\|v\|_2=1}
            \left|
                \mathbb E_{\mathscr G_n}\!\left[
                    (v^\top h_a^{(s_a)})(U_k)_{a,t}
                \right]
            \right|^2\\
            &\le
            C_0\,\mathbb E_{\mathscr G_n}\!\left[
                \|(U_k)_{a,:}^{\top}\|_2^2
            \right]\\
            &\le
            C_0
            \|(U_k)_{a,:}^{\top}\|_{L^8(\,\cdot\mid\mathscr G_n)}^2\\
            &\le C_0^3.
        \end{aligned}
    \]
This argument allows dependence between $h_a^{(s_a)}$ and $(U_k)_{a,:}$.

We next bound the fourth moment of each summand. Since $V_a$ is an outer product,
    \[
        \begin{aligned}
            \|V_a\|_{\mathrm F}^2
            &=
            \sum_{i=1}^m\sum_{t=1}^{r_k}
            \bigl|(h_a^{(s_a)})_i\bigr|^2
            |(U_k)_{a,t}|^2\\
            &=
            \|h_a^{(s_a)}\|_2^2
            \|(U_k)_{a,:}^{\top}\|_2^2.
        \end{aligned}
    \]
Applying H\"older with exponents $2$ and $2$ gives
    \[
        \begin{aligned}
            \|V_a\|_{L^4(\,\cdot\mid\mathscr G_n)}^4
            &=
            \mathbb E_{\mathscr G_n}\!\left[
                \|h_a^{(s_a)}\|_2^4
                \|(U_k)_{a,:}^{\top}\|_2^4
            \right]\\
            &\le
            \left(
                \mathbb E_{\mathscr G_n}\!\left[
                    \|h_a^{(s_a)}\|_2^8
                \right]
            \right)^{1/2}
            \left(
                \mathbb E_{\mathscr G_n}\!\left[
                    \|(U_k)_{a,:}^{\top}\|_2^8
                \right]
            \right)^{1/2}.
        \end{aligned}
    \]
Taking fourth roots and using the assumed eighth-moment bounds yields
    \[
        \begin{aligned}
            \|V_a\|_{L^4(\,\cdot\mid\mathscr G_n)}
            &\le
            \|h_a^{(s_a)}\|_{L^8(\,\cdot\mid\mathscr G_n)}
            \|(U_k)_{a,:}^{\top}\|_{L^8(\,\cdot\mid\mathscr G_n)}\\
            &\le C_0^2\sqrt m.
        \end{aligned}
    \]

Since $\mathbb E_{\mathscr G_n}[V_a]$ is $\mathscr G_n$-measurable, its conditional $L^4$ norm equals its Frobenius norm. The triangle inequality and the mean bound above give
    \[
        \begin{aligned}
            \|V_a^\circ\|_{L^4(\,\cdot\mid\mathscr G_n)}
            &\le
            \|V_a\|_{L^4(\,\cdot\mid\mathscr G_n)}
            +\|\mathbb E_{\mathscr G_n}[V_a]\|_{\mathrm F}\\
            &\le C_0^2\sqrt m+C_0^{3/2}\\
            &\le C\sqrt m.
        \end{aligned}
    \]
Consequently,
    \[
        \mathbb E_{\mathscr G_n}\!\left[
            \|V_a^\circ\|_{\mathrm F}^4
        \right]
        \le Cm^2.
    \]
Cauchy--Schwarz also gives
    \[
        \mathbb E_{\mathscr G_n}\!\left[
            \|V_a^\circ\|_{\mathrm F}^2
        \right]
        \le
        \left(
            \mathbb E_{\mathscr G_n}\!\left[
                \|V_a^\circ\|_{\mathrm F}^4
            \right]
        \right)^{1/2}
        \le Cm.
    \]

We now bound the fourth moment of the centered sum. Write $\langle A,B\rangle_{\mathrm F}=\operatorname{Tr}(A^\top B)$. The squared Frobenius norm expands as
    \[
        \left\|\sum_{a=1}^n V_a^\circ\right\|_{\mathrm F}^2
        =
        \sum_{a=1}^n\|V_a^\circ\|_{\mathrm F}^2
        +
        2\sum_{1\le a<b\le n}
            \langle V_a^\circ,V_b^\circ\rangle_{\mathrm F}.
    \]
Conditional on $\mathscr G_n$, the matrices $V_a^\circ$ are independent and centered. When the preceding expression is squared, any term containing an index exactly once therefore has expectation zero: after fixing the other matrices, that term is linear in a matrix with conditional mean zero. The remaining terms give
    \[
        \begin{aligned}
            \mathbb E_{\mathscr G_n}\!\left[
                \left\|\sum_{a=1}^n V_a^\circ\right\|_{\mathrm F}^4
            \right]
            &=
            \sum_{a=1}^n
                \mathbb E_{\mathscr G_n}\!\left[
                    \|V_a^\circ\|_{\mathrm F}^4
                \right]\\
            &\quad\quad\quad+
            2\sum_{1\le a<b\le n}
                \mathbb E_{\mathscr G_n}\!\left[
                    \|V_a^\circ\|_{\mathrm F}^2
                \right]
                \mathbb E_{\mathscr G_n}\!\left[
                    \|V_b^\circ\|_{\mathrm F}^2
                \right]\\
            &\quad\quad\quad+
            4\sum_{1\le a<b\le n}
                \mathbb E_{\mathscr G_n}\!\left[
                    \langle V_a^\circ,V_b^\circ
                    \rangle_{\mathrm F}^2
                \right].
        \end{aligned}
    \]
For $a\ne b$, Cauchy--Schwarz and independence give
    \[
        \begin{aligned}
            \mathbb E_{\mathscr G_n}\!\left[
                \langle V_a^\circ,V_b^\circ
                \rangle_{\mathrm F}^2
            \right]
            &\le
            \mathbb E_{\mathscr G_n}\!\left[
                \|V_a^\circ\|_{\mathrm F}^2
                \|V_b^\circ\|_{\mathrm F}^2
            \right]\\
            &=
            \mathbb E_{\mathscr G_n}\!\left[
                \|V_a^\circ\|_{\mathrm F}^2
            \right]
            \mathbb E_{\mathscr G_n}\!\left[
                \|V_b^\circ\|_{\mathrm F}^2
            \right].
        \end{aligned}
    \]
Hence
    \[
        \begin{aligned}
            \mathbb E_{\mathscr G_n}\!\left[
                \left\|\sum_{a=1}^n V_a^\circ\right\|_{\mathrm F}^4
            \right]
            &\le
            \sum_{a=1}^n
                \mathbb E_{\mathscr G_n}\!\left[
                    \|V_a^\circ\|_{\mathrm F}^4
                \right]\\
            &\quad\quad\quad\quad+
            6\sum_{1\le a<b\le n}
                \mathbb E_{\mathscr G_n}\!\left[
                    \|V_a^\circ\|_{\mathrm F}^2
                \right]
                \mathbb E_{\mathscr G_n}\!\left[
                    \|V_b^\circ\|_{\mathrm F}^2
                \right]\\
            &\le
            \sum_{a=1}^n
                \mathbb E_{\mathscr G_n}\!\left[
                    \|V_a^\circ\|_{\mathrm F}^4
                \right]
            +
            3\left(
                \sum_{a=1}^n
                    \mathbb E_{\mathscr G_n}\!\left[
                        \|V_a^\circ\|_{\mathrm F}^2
                    \right]
            \right)^2\\
            &\le C(n+n^2)m^2.
        \end{aligned}
    \]
Dividing by $m^4$ and using $n/m\le C_0$ gives
    \[
        \mathbb E_{\mathscr G_n}\!\left[
            \left\|
                \frac1m\sum_{a=1}^n V_a^\circ
            \right\|_{\mathrm F}^4
        \right]
        \le
        C\left(
            \frac n{m^2}+\frac{n^2}{m^2}
        \right)
        \le C.
    \]

The normalized sum of the conditional means satisfies
    \[
        \begin{aligned}
            \left\|
                \frac1m\sum_{a=1}^n\mathbb E_{\mathscr G_n}[V_a]
            \right\|_{\mathrm F}
            \le
            \frac1m\sum_{a=1}^n
                \|\mathbb E_{\mathscr G_n}[V_a]\|_{\mathrm F}\le C\frac nm
            \le C.
        \end{aligned}
    \]
Since $V_a=V_a^\circ+\mathbb E_{\mathscr G_n}[V_a]$, the triangle inequality now gives
    \[
        \begin{aligned}
            \left\|
                \frac1m\sum_{a=1}^n V_a
            \right\|_{L^4(\,\cdot\mid\mathscr G_n)}
            &\le
            \left\|
                \frac1m\sum_{a=1}^n V_a^\circ
            \right\|_{L^4(\,\cdot\mid\mathscr G_n)}
            +
            \left\|
                \frac1m\sum_{a=1}^n\mathbb E_{\mathscr G_n}[V_a]
            \right\|_{\mathrm F}\\
            &\le C.
        \end{aligned}
    \]
Taking fourth powers proves \eqref{eq:ge-fresh-testing-sum-fourth-moment}.

Finally, deleting any index $a\in[n]$ amounts to subtracting one summand. The triangle inequality gives
    \[
        \begin{aligned}
            \left\|
                \frac1m\sum_{\substack{b\in[n]\\b\ne a}}V_b
            \right\|_{L^4(\,\cdot\mid\mathscr G_n)}
            &\le
            \left\|
                \frac1m\sum_{b=1}^n V_b
            \right\|_{L^4(\,\cdot\mid\mathscr G_n)}
            +
            \frac1m\|V_a\|_{L^4(\,\cdot\mid\mathscr G_n)}\\
            &\le C+\frac C{\sqrt m}
            \\&\le C.
        \end{aligned}
    \]
Taking fourth powers proves \eqref{eq:ge-fresh-testing-deleted-fourth-moment}. All constants are independent of $k$, the deterministic choices $(s_b)_{b=1}^n$, and the deleted index $a$.
\end{proof}

\subsection{Proof of the Quadratic Spherical Kernel Estimate}
\label{app:quadratic-kernel-proof}

We prove Lemma~\ref{lem:ge-quadratic-kernel}. Let \(w_1^{(0)},\ldots,w_m^{(0)}\) be independent and uniform on \(\mathbb S^{d-1}\), and let \(W_0\) have rows \((w_j^{(0)})^\top\). Suppose that \(\Sigma_B\in\mathbb R^{d\times d}\) is deterministic and positive semidefinite, \(m=O(d)\), and \(\|\Sigma_B\|_{\mathrm{op}}=O(1)\). Let \(\rho\) be a deterministic sequence satisfying \(|\rho|=O(1)\). We establish, as \(d\to\infty\),
\[
    \left\|
        \left[
            \mathbf1_{\{i\ne j\}}
            \bigl(\rho^2(w_i^{(0)})^\top\Sigma_Bw_j^{(0)}\bigr)^2
        \right]_{i,j\le m}
        -\frac{\rho^4\operatorname{Tr}(\Sigma_B^2)}{d^2}
         \mathbf1_m\mathbf1_m^\top
    \right\|_{\mathrm{op}}=o_P(1).
\]
Throughout the proof, $\mathbb E_{W_0}$ averages over the independent spherical directions, and $\langle A,B\rangle_{\mathrm F}=\operatorname{Tr}(A^\top B)$ is the Frobenius inner product. The letter $C$ denotes a deterministic constant that is uniform in $d$ and $m$ under the stated bounds and may increase between estimates.

We decompose the kernel into its constant term, two terms involving a single centered outer product, and a term involving two centered outer products. Frobenius norm estimates control the two single-index terms. For the remaining off-diagonal Gram matrix, we bound the expected trace of its fourth power by grouping terms according to the number of distinct indices.

\begin{proof}[Proof of Lemma~\ref{lem:ge-quadratic-kernel}]
Since \(\Sigma_B\) is symmetric,
    \[
        \bigl(
            (w_i^{(0)})^\top\Sigma_Bw_j^{(0)}
        \bigr)^2
        =
        \operatorname{Tr}\!\left[
            \Sigma_Bw_i^{(0)}(w_i^{(0)})^\top
            \Sigma_Bw_j^{(0)}(w_j^{(0)})^\top
        \right].
    \]
In each outer product, substitute
    \[
        w_i^{(0)}(w_i^{(0)})^\top
        =
        \frac{I_d}{d}
        +
        \left(
            w_i^{(0)}(w_i^{(0)})^\top-\frac{I_d}{d}
        \right).
    \]
Multiplying the two sums inside the trace gives
    \begin{equation}
    \label{eq:short-quadratic-kernel-expansion}
        \begin{aligned}
            \bigl(
                (w_i^{(0)})^\top\Sigma_Bw_j^{(0)}
            \bigr)^2
            &=
            \frac{\operatorname{Tr}(\Sigma_B^2)}{d^2}\\
            &\qquad+
            \frac{
                (w_i^{(0)})^\top\Sigma_B^2w_i^{(0)}
                -\operatorname{Tr}(\Sigma_B^2)/d
            }{d}\\
            &\qquad+
            \frac{
                (w_j^{(0)})^\top\Sigma_B^2w_j^{(0)}
                -\operatorname{Tr}(\Sigma_B^2)/d
            }{d}\\
            &\qquad+
            \operatorname{Tr}\!\left[
                \Sigma_B
                \left(
                    w_i^{(0)}(w_i^{(0)})^\top-\frac{I_d}{d}
                \right)
                \Sigma_B
                \left(
                    w_j^{(0)}(w_j^{(0)})^\top-\frac{I_d}{d}
                \right)
            \right].
        \end{aligned}
    \end{equation}

We first bound the matrices formed by the second and third terms in \eqref{eq:short-quadratic-kernel-expansion}. For a deterministic symmetric matrix \(A\), \(\mathbb E_w[ww^\top]=I_d/d\) gives \(\mathbb E_w[w^\top Aw]=\operatorname{Tr}A/d\). Lemma~\ref{lem:fresh-response-spherical-traces}, specifically \eqref{eq:fresh-response-weighted-contraction}, applied with \(k=2\), \(S=A\), \(a=a_*=1\), and \(\varepsilon=0\), therefore gives
    \begin{equation}
    \label{eq:short-spherical-quadratic-moments}
        \mathbb E_w\!\left[
            \left|
                w^\top Aw-\frac{\operatorname{Tr}A}{d}
            \right|^2
        \right]
        \le \frac{C\|A\|_{\mathrm F}^2}{d^2}.
    \end{equation}
For \(A=\Sigma_B^2\), we get
    \[
        \|\Sigma_B^2\|_{\mathrm F}^2
        =
        \operatorname{Tr}(\Sigma_B^4)
        \le d\|\Sigma_B\|_{\mathrm{op}}^4
        =O(d).
    \]
Hence the matrix formed by the second term satisfies
    \[
        \begin{aligned}
            &\mathbb E_{W_0}
            \left\|
                \left[
                    \mathbf1_{\{i\ne j\}}
                    \frac{
                        (w_i^{(0)})^\top\Sigma_B^2w_i^{(0)}
                        -\operatorname{Tr}(\Sigma_B^2)/d
                    }{d}
                \right]_{i,j\le m}
            \right\|_{\mathrm F}^2
            \\
            &\qquad\qquad\qquad\qquad\qquad=
            \frac{m-1}{d^2}
            \sum_{i=1}^m
            \mathbb E_{W_0}\!\left[
                \left|
                    (w_i^{(0)})^\top\Sigma_B^2w_i^{(0)}
                    -\frac{\operatorname{Tr}(\Sigma_B^2)}{d}
                \right|^2
            \right]\\
            &\qquad\qquad\qquad\qquad\qquad\le
            \frac{Cm(m-1)}{d^4}
            \|\Sigma_B^2\|_{\mathrm F}^2\\
            &\qquad\qquad\qquad\qquad\qquad\le
            \frac{Cm^2}{d^3}\\
            &\qquad\qquad\qquad\qquad\qquad=o(1).
        \end{aligned}
    \]
The equality counts the \(m-1\) off-diagonal entries in each row. The first inequality uses \eqref{eq:short-spherical-quadratic-moments}; the final limit follows from the assumption $m=O(d)$.

Markov's inequality shows that this matrix has Frobenius norm \(o_P(1)\), and hence operator norm \(o_P(1)\). The matrix formed by the third term is its transpose and has the same norms. Multiplication by the common factor \(\rho^4\) preserves these bounds because \(|\rho|=O(1)\).
    
It remains to control the last term in \eqref{eq:short-quadratic-kernel-expansion}. Set
    \[
        \mathcal Z_j
        =
        \Sigma_B^{1/2}
        \left(
            w_j^{(0)}(w_j^{(0)})^\top-\frac{I_d}{d}
        \right)
        \Sigma_B^{1/2}.
    \]
The matrices $\mathcal Z_j$ are independent and centered, since $\mathbb E_{W_0}[w_j^{(0)}(w_j^{(0)})^\top]=I_d/d$. By cyclicity of the trace,
    \[
        \operatorname{Tr}\!\left[
            \Sigma_B
            \left(
                w_i^{(0)}(w_i^{(0)})^\top-\frac{I_d}{d}
            \right)
            \Sigma_B
            \left(
                w_j^{(0)}(w_j^{(0)})^\top-\frac{I_d}{d}
            \right)
        \right]
        =
        \langle\mathcal Z_i,\mathcal Z_j\rangle_{\mathrm F}.
    \]
Let $\mathsf K\in\mathbb R^{m\times m}$ have entries
    \[
        \mathsf K_{ij}
        =
        \mathbf1_{\{i\ne j\}}
        \langle\mathcal Z_i,\mathcal Z_j\rangle_{\mathrm F}.
    \]
Since $\mathsf K$ is symmetric, its eigenvalues $\theta_1,\ldots,\theta_m$ are real, and
    \[
        \|\mathsf K\|_{\operatorname{op}}^4
        =
        \max_{i\le m}|\theta_i|^4
        \le
        \sum_{i=1}^m\theta_i^4
        =
        \operatorname{Tr}(\mathsf K^4).
    \]
We therefore bound the expectation of
    \begin{equation}
        \label{eq:short-gram-fourth-trace}
        \operatorname{Tr}(\mathsf K^4)
        =
        \sum_{i,j,k,\ell=1}^m
        \mathsf K_{ij}\mathsf K_{jk}
        \mathsf K_{k\ell}\mathsf K_{\ell i}.
    \end{equation}
Since $\mathsf K_{ii}=0$, a nonzero summand must have $i\ne j$, $j\ne k$, $k\ne\ell$, and $\ell\ne i$. We consider separately the terms containing two, three, and four distinct indices.

    \paragraph*{Two distinct indices}
The restrictions on the indices force $i=k$ and $j=\ell$. Since the $\mathcal Z_j$ are independent and identically distributed, the contribution of these terms to $\mathbb E_{W_0}[\operatorname{Tr}(\mathsf K^4)]$ is
    \[
        \sum_{i\ne j}\mathbb E_{W_0}[\mathsf K_{ij}^4]
        =
        m(m-1)\,
        \mathbb E_{W_0}\!\left[
            |\langle\mathcal Z_1,\mathcal Z_2\rangle_{\mathrm F}|^4
        \right].
    \]
We bound this fourth moment by conditioning on $\mathcal Z_1$.

For a deterministic symmetric matrix $A$,
    \[
        \langle\mathcal Z_2,A\rangle_{\mathrm F}
        =
        (w_2^{(0)})^\top
        \Sigma_B^{1/2}A\Sigma_B^{1/2}w_2^{(0)}
        -
        \frac{\operatorname{Tr}(\Sigma_BA)}{d}.
    \]
Applying \eqref{eq:short-spherical-quadratic-moments} to $\Sigma_B^{1/2}A\Sigma_B^{1/2}$ gives
    \[
        \mathbb E_{W_0}\!\left[
            |\langle\mathcal Z_2,A\rangle_{\mathrm F}|^2
        \right]
        \le
        \frac{C}{d^2}
        \|\Sigma_B^{1/2}A\Sigma_B^{1/2}\|_{\mathrm F}^2
        \le
        \frac{C}{d^2}\|A\|_{\mathrm F}^2.
    \]
The scalar $\langle\mathcal Z_2,A\rangle_{\mathrm F}$ is a polynomial of degree at most two in $w_2^{(0)}$. Spherical hypercontractivity \citep[Lemma~19]{mei2022generalizationa} therefore yields
    \begin{equation}
        \label{eq:short-outer-product-fourth-moment}
        \mathbb E_{W_0}\!\left[
            |\langle\mathcal Z_2,A\rangle_{\mathrm F}|^4
        \right]
        \le
        81\left(
            \mathbb E_{W_0}\!\left[
                |\langle\mathcal Z_2,A\rangle_{\mathrm F}|^2
            \right]
        \right)^2
        \le
        \frac{C}{d^4}\|A\|_{\mathrm F}^4.
    \end{equation}

Conditional on $\mathcal Z_1$, independence gives $\mathcal Z_2$ its original distribution. We may therefore apply \eqref{eq:short-outer-product-fourth-moment} with the fixed conditional value $A=\mathcal Z_1$ to obtain
    \begin{equation}
        \label{eq:short-conditional-outer-product-fourth-moment}
        \mathbb E_{W_0}\!\left[
            |\langle\mathcal Z_1,\mathcal Z_2\rangle_{\mathrm F}|^4
            \,\middle|\,\mathcal Z_1
        \right]
        \le \frac{C}{d^4}\|\mathcal Z_1\|_{\mathrm F}^4.
    \end{equation}

To bound the right-hand side, recall that
    \[
        \mathcal Z_1
        =
        \Sigma_B^{1/2}
        \left(
            w_1^{(0)}(w_1^{(0)})^\top-\frac{I_d}{d}
        \right)
        \Sigma_B^{1/2}.
    \]
Since $\|w_1^{(0)}\|_2=1$ and $\Sigma_B$ has uniformly bounded operator norm,
    \begin{equation}
        \label{eq:short-centered-outer-product-bound}
        \|\mathcal Z_1\|_{\mathrm F}
        \le
        \|\Sigma_B\|_{\operatorname{op}}
        \left\|
            w_1^{(0)}(w_1^{(0)})^\top-\frac{I_d}{d}
        \right\|_{\mathrm F}
        =
        \|\Sigma_B\|_{\operatorname{op}}\sqrt{1-\frac1d}
        \le C.
    \end{equation}
Taking expectations in \eqref{eq:short-conditional-outer-product-fourth-moment} and using \eqref{eq:short-centered-outer-product-bound} yields
    \[
        \mathbb E_{W_0}\!\left[
            |\langle\mathcal Z_1,\mathcal Z_2\rangle_{\mathrm F}|^4
        \right]
        \le
        \frac{C}{d^4}
        \mathbb E_{W_0}\!\left[\|\mathcal Z_1\|_{\mathrm F}^4\right]
        \le \frac{C}{d^4}.
    \]
Thus the two-index contribution satisfies
    \[
        \sum_{i\ne j}\mathbb E_{W_0}[\mathsf K_{ij}^4]
        \le \frac{Cm(m-1)}{d^4}.
    \]

    \paragraph*{Three distinct indices}
Exactly one of $i=k$ and $j=\ell$ holds. If $i=k$, the summand in \eqref{eq:short-gram-fourth-trace} becomes
    \[
        \mathsf K_{ij}\mathsf K_{ji}
        \mathsf K_{i\ell}\mathsf K_{\ell i}
        =
        \mathsf K_{ij}^2\mathsf K_{i\ell}^2,
    \]
where $i,j,\ell$ are distinct. Cauchy--Schwarz gives
    \[
        \mathbb E_{W_0}\!\left[
            \mathsf K_{ij}^2\mathsf K_{i\ell}^2
        \right]
        \le
        \left(
            \mathbb E_{W_0}[\mathsf K_{ij}^4]\,
            \mathbb E_{W_0}[\mathsf K_{i\ell}^4]
        \right)^{1/2}
        \le \frac{C}{d^4}.
    \]
The last inequality uses the fourth-moment bound obtained from \eqref{eq:short-conditional-outer-product-fourth-moment} and \eqref{eq:short-centered-outer-product-bound}, which applies to every pair of distinct indices. There are $m$ choices for $i$, $m-1$ choices for $j$, and $m-2$ choices for $\ell$. Thus this case contributes at most $Cm(m-1)(m-2)/d^4$.

If $j=\ell$, the summand becomes $\mathsf K_{ij}^2\mathsf K_{jk}^2$. The same Cauchy--Schwarz estimate applies, and there are again $m(m-1)(m-2)$ terms. Each three-index summand belongs to exactly one of these two cases. Therefore the total three-index contribution is at most
    \[
        \frac{2Cm(m-1)(m-2)}{d^4}.
    \]

    \paragraph*{Four distinct indices}
Fix distinct $i,j,k,\ell$. We must bound
    \[
        \mathbb E_{W_0}\!\left[
            \mathsf K_{ij}\mathsf K_{jk}
            \mathsf K_{k\ell}\mathsf K_{\ell i}
        \right].
    \]
We average over $\mathcal Z_j$ and $\mathcal Z_\ell$ through the covariance operator of a centered outer product. Define
    \[
        \mathcal C(A)
        =
        \mathbb E_{W_0}\!\left[
            \langle\mathcal Z_1,A\rangle_{\mathrm F}
            \mathcal Z_1
        \right]
    \]
for symmetric matrices $A$. The operator $\mathcal C$ records the second moments of $\mathcal Z_1$ in the space of symmetric matrices. Independence and the common distribution of the $\mathcal Z_j$ give
        \[
        \begin{aligned}
            \mathbb E_{W_0}\!\left[
                \mathsf K_{ij}\mathsf K_{jk}
                \,\middle|\,\mathcal Z_i,\mathcal Z_k
            \right]
            &=
            \left\langle
                \mathcal Z_k,\,
                \mathbb E_{W_0}\!\left[
                    \langle\mathcal Z_j,\mathcal Z_i\rangle_{\mathrm F}
                    \mathcal Z_j
                    \,\middle|\,\mathcal Z_i,\mathcal Z_k
                \right]
            \right\rangle_{\mathrm F}
            =
            \langle\mathcal Z_k,\mathcal C(\mathcal Z_i)\rangle_{\mathrm F},\\
            \mathbb E_{W_0}\!\left[
                \mathsf K_{k\ell}\mathsf K_{\ell i}
                \,\middle|\,\mathcal Z_i,\mathcal Z_k
            \right]
            &=
            \left\langle
                \mathcal Z_k,\,
                \mathbb E_{W_0}\!\left[
                    \langle\mathcal Z_\ell,\mathcal Z_i\rangle_{\mathrm F}
                    \mathcal Z_\ell
                    \,\middle|\,\mathcal Z_i,\mathcal Z_k
                \right]
            \right\rangle_{\mathrm F}
            =
            \langle\mathcal Z_k,\mathcal C(\mathcal Z_i)\rangle_{\mathrm F}.
        \end{aligned}
    \]
Conditional on $\mathcal Z_i,\mathcal Z_k$, the two products depend respectively on the independent matrices $\mathcal Z_j$ and $\mathcal Z_\ell$. Their conditional expectations therefore multiply, yielding
    \begin{equation}
        \label{eq:short-four-cycle-conditional}
        \mathbb E_{W_0}\!\left[
            \mathsf K_{ij}\mathsf K_{jk}
            \mathsf K_{k\ell}\mathsf K_{\ell i}
            \,\middle|\,\mathcal Z_i,\mathcal Z_k
        \right]
        =
        \left|
            \langle\mathcal Z_k,
                \mathcal C(\mathcal Z_i)\rangle_{\mathrm F}
        \right|^2.
    \end{equation}
Taking expectations in \eqref{eq:short-four-cycle-conditional} and using the tower property yields
    \begin{equation}
        \label{eq:short-four-cycle-reduction}
        \mathbb E_{W_0}\!\left[
            \mathsf K_{ij}\mathsf K_{jk}
            \mathsf K_{k\ell}\mathsf K_{\ell i}
        \right]
        =
        \mathbb E_{W_0}\!\left[
            \left|
                \langle\mathcal Z_k,
                    \mathcal C(\mathcal Z_i)\rangle_{\mathrm F}
            \right|^2
        \right].
    \end{equation}

We next bound $\|\mathcal C(A)\|_{\mathrm F}$. The second-moment estimate already obtained from \eqref{eq:short-spherical-quadratic-moments} states that
    \begin{equation}
        \label{eq:short-outer-product-second-moment}
        \mathbb E_{W_0}\!\left[
            |\langle\mathcal Z_1,A\rangle_{\mathrm F}|^2
        \right]
        \le \frac{C}{d^2}\|A\|_{\mathrm F}^2
    \end{equation}
for every deterministic symmetric matrix $A$. For such an $A$, the matrix $\mathcal C(A)$ is also deterministic and symmetric. By its definition, Cauchy--Schwarz, and \eqref{eq:short-outer-product-second-moment},
     \[
        \begin{aligned}
            \|\mathcal C(A)\|_{\mathrm F}^2
            &=
            \langle\mathcal C(A),\mathcal C(A)\rangle_{\mathrm F}\\
            &=
            \left\langle
                \mathbb E_{W_0}\!\left[
                    \langle\mathcal Z_1,A\rangle_{\mathrm F}
                    \mathcal Z_1
                \right],
                \mathcal C(A)
            \right\rangle_{\mathrm F}\\
            &=
            \mathbb E_{W_0}\!\left[
                \langle\mathcal Z_1,A\rangle_{\mathrm F}
                \langle\mathcal Z_1,\mathcal C(A)\rangle_{\mathrm F}
            \right]\\
            &\le
            \left(
                \mathbb E_{W_0}\!\left[
                    |\langle\mathcal Z_1,A\rangle_{\mathrm F}|^2
                \right]
                \mathbb E_{W_0}\!\left[
                    |\langle\mathcal Z_1,\mathcal C(A)\rangle_{\mathrm F}|^2
                \right]
            \right)^{1/2}\\
            &\le
            \frac{C}{d^2}\|A\|_{\mathrm F}
            \|\mathcal C(A)\|_{\mathrm F},
        \end{aligned}
    \]
where the first inequality is Cauchy--Schwarz, and the second applies \eqref{eq:short-outer-product-second-moment} to $A$ and $\mathcal C(A)$. Dividing by $\|\mathcal C(A)\|_{\mathrm F}$ when it is nonzero gives
    \begin{equation}
        \label{eq:short-covariance-action-bound}
        \|\mathcal C(A)\|_{\mathrm F}
        \le \frac{C}{d^2}\|A\|_{\mathrm F}.
    \end{equation}
This inequality also holds when $\mathcal C(A)=0$.
Returning to \eqref{eq:short-four-cycle-reduction}, condition on $\mathcal Z_i$ and apply \eqref{eq:short-outer-product-second-moment} with $A=\mathcal C(\mathcal Z_i)$. Taking expectations and using \eqref{eq:short-covariance-action-bound} gives
    \[
        \begin{aligned}
            \mathbb E_{W_0}\!\left[
                \left|
                    \langle\mathcal Z_k,
                        \mathcal C(\mathcal Z_i)\rangle_{\mathrm F}
                \right|^2
            \right]
            &\le
            \frac{C}{d^2}
            \mathbb E_{W_0}\!\left[
                \|\mathcal C(\mathcal Z_i)\|_{\mathrm F}^2
            \right]\\
            &\le
            \frac{C}{d^6}
            \mathbb E_{W_0}\!\left[
                \|\mathcal Z_i\|_{\mathrm F}^2
            \right]
            \le \frac{C}{d^6},
        \end{aligned}
    \]
where the last inequality uses \eqref{eq:short-centered-outer-product-bound}. There are $m(m-1)(m-2)(m-3)$ ordered choices of four distinct indices, so their total contribution is at most
    \[
        \frac{Cm(m-1)(m-2)(m-3)}{d^6}.
    \]

Combining the contributions from two, three, and four distinct indices gives
    \[
        \mathbb E_{W_0}\!\left[
            \operatorname{Tr}(\mathsf K^4)
        \right]
        \le
        C\left(
            \frac{m^2}{d^4}
            +\frac{m^3}{d^4}
            +\frac{m^4}{d^6}
        \right)
        =O(d^{-1}),
    \]
where the last equality uses the assumption $m=O(d)$. Thus, for every $\varepsilon>0$, Markov's inequality gives
    \[
        \mathbb P\!\left(
            \|\mathsf K\|_{\operatorname{op}}>\varepsilon
        \right)
        \le
        \frac{
            \mathbb E_{W_0}\!\left[
                \operatorname{Tr}(\mathsf K^4)
            \right]
        }{\varepsilon^4}
        \longrightarrow0.
    \]
Hence $\|\mathsf K\|_{\operatorname{op}}=o_P(1)$.

With the bound on $\mathsf K$ established, we return to \eqref{eq:short-quadratic-kernel-expansion} to combine the three fluctuation bounds. Multiplying by $\rho^4\mathbf1_{\{i\ne j\}}$ and collecting the entries gives
    \[
        \begin{aligned}
            \left[
                \mathbf1_{\{i\ne j\}}
                \bigl(
                    \rho^2(w_i^{(0)})^\top\Sigma_Bw_j^{(0)}
                \bigr)^2
            \right]_{i,j\le m}
            &=
            \frac{\rho^4\operatorname{Tr}(\Sigma_B^2)}{d^2}
            \left[\mathbf1_{\{i\ne j\}}\right]_{i,j\le m}\\
            &\quad+
            \frac{\rho^4}{d}
            \left[
                \mathbf1_{\{i\ne j\}}
                \left(
                    (w_i^{(0)})^\top\Sigma_B^2w_i^{(0)}
                    -\frac{\operatorname{Tr}(\Sigma_B^2)}{d}
                \right)
            \right]_{i,j\le m}\\
            &\quad+
            \frac{\rho^4}{d}
            \left[
                \mathbf1_{\{i\ne j\}}
                \left(
                    (w_j^{(0)})^\top\Sigma_B^2w_j^{(0)}
                    -\frac{\operatorname{Tr}(\Sigma_B^2)}{d}
                \right)
            \right]_{i,j\le m}\\
            &\quad+\rho^4\mathsf K.
        \end{aligned}
    \]
The middle two terms have already been shown to have Frobenius norm $o_P(1)$, and hence operator norm $o_P(1)$. The fourth-moment calculation above also gives $\|\mathsf K\|_{\operatorname{op}}=o_P(1)$. Since $|\rho|=O(1)$, the last term satisfies
    \[
        \|\rho^4\mathsf K\|_{\operatorname{op}}
        =
        \rho^4\|\mathsf K\|_{\operatorname{op}}
        =o_P(1).
    \]
The first term is the target rank-one matrix with its diagonal removed. The diagonal correction has operator norm $O(d^{-1})$, as the following calculation shows. Since
    \[
        \left[\mathbf1_{\{i\ne j\}}\right]_{i,j\le m}
        =\mathbf1_m\mathbf1_m^\top-I_m,
    \]
their difference is
    \[
        \frac{\rho^4\operatorname{Tr}(\Sigma_B^2)}{d^2}
        \left[\mathbf1_{\{i\ne j\}}\right]_{i,j\le m}
        -
        \frac{\rho^4\operatorname{Tr}(\Sigma_B^2)}{d^2}
        \mathbf1_m\mathbf1_m^\top
        =
        -\frac{\rho^4\operatorname{Tr}(\Sigma_B^2)}{d^2}I_m.
    \]
Its operator norm satisfies
    \[
        \left\|
            \frac{\rho^4\operatorname{Tr}(\Sigma_B^2)}{d^2}I_m
        \right\|_{\operatorname{op}}
        =
        \frac{\rho^4\operatorname{Tr}(\Sigma_B^2)}{d^2}
        \le
        \frac{\rho^4\|\Sigma_B\|_{\operatorname{op}}^2}{d}
        =O(d^{-1}).
    \]
Combining this with the bounds on the other three terms and applying the triangle inequality proves the claimed kernel approximation.
\end{proof}

\subsection{Moments of Fresh Neural-Network Feature Rows}
\label{supp:feature-row-moments}

We use the feature maps, probe classes, and assumptions of Sections~\ref{subsec:network-model} and~\ref{subsec:network-comparison}. Conditional on the first-stage information $\mathscr G_n$, the $a$th rows of $F_B^\circ$ and $\widetilde F_B^\circ$ describe the original and surrogate centered features of the same fresh observation. We compare their covariances, their first moments when multiplied by a mark from that observation, and the variances of their quadratic forms.

\subsubsection{Conditional Covariance of a Reference Row}
\label{supp:row-covariance}

\begin{proof}[Proof of Lemma~\ref{lem:ge-fresh-covariance}]
Fix \(a\in[n]\) and \(i,j\in[m]\). By Lemma~\ref{lem:ge-fresh-centering}, both feature matrices have conditionally centered rows, so their conditional covariance entries are conditional second moments. For the original features, recall that
    \[
        (F_B^\circ)_{a,j}
        =
        \sum_{k=1}^L \widetilde c_{k,j}
        \operatorname{He}_k^{\bar\tau_j}
        \!\left(\rho\widetilde x_{B,a}^\top w_j^{(0)}\right).
    \]
Conditional on \(\mathscr G_n\), the two Gaussian inputs have variances \(\bar\tau_i^2,\bar\tau_j^2\) and covariance
    \[
        \operatorname{Cov}\!\left(
            \rho\widetilde x_{B,a}^\top w_i^{(0)},
            \rho\widetilde x_{B,a}^\top w_j^{(0)}
            \,\middle|\,\mathscr G_n
        \right)
        =
        \rho^2(w_i^{(0)})^\top\Sigma_Bw_j^{(0)}.
    \]
The generalized Hermite covariance identity of \citet[Proposition~17, Appendix~A]{young2026features} therefore gives
    \begin{equation}
    \label{eq:short-original-covariance-entry}
        \begin{aligned}
            &\operatorname{Cov}\!\left(
                (F_B^\circ)_{a,i},(F_B^\circ)_{a,j}
                \,\middle|\,\mathscr G_n
            \right)\\
            &\qquad\qquad\qquad\qquad\qquad=
            \sum_{k,\ell=1}^L
            \widetilde c_{k,i}\widetilde c_{\ell,j}
            \mathbf1_{\{k=\ell\}}\,k!\,
            \bigl(
                \rho^2(w_i^{(0)})^\top\Sigma_Bw_j^{(0)}
            \bigr)^k\\
            &\qquad\qquad\qquad\qquad\qquad=
            \sum_{k=1}^L k!\,
            \widetilde c_{k,i}\widetilde c_{k,j}
            \bigl(
                \rho^2(w_i^{(0)})^\top\Sigma_Bw_j^{(0)}
            \bigr)^k.
        \end{aligned}
    \end{equation}
For the surrogate features, the definition gives
    \[
        (\widetilde F_B^\circ)_{a,j}
        =
        \rho\widetilde c_{1,j}
        \widetilde x_{B,a}^\top w_j^{(0)}
        +\widetilde c_{>1,j}(z_j)_a
        +(\boldsymbol\mu_n)_a,
        \qquad
        \widetilde c_{>1,j}^{\,2}
        =
        \sum_{k=2}^L k!\,
        \bar\tau_j^{2k}\widetilde c_{k,j}^{\,2}.
    \]
The Gaussian noises are independent of the fresh input and of one another, with
    \[
        \mathbb E\!\left[
            (z_i)_a(z_j)_a
            \,\middle|\,\mathscr G_n
        \right]
        =\mathbf1_{\{i=j\}}.
    \]
Their cross terms with the linear features and \((\boldsymbol\mu_n)_a\) vanish by independence and centering. The remaining cross terms vanish because Lemma~\ref{lem:ge-fresh-centering} gives
    \[
        \mathbb E\!\left[
            \rho\widetilde c_{1,i}
            \widetilde x_{B,a}^\top w_i^{(0)}
            (\boldsymbol\mu_n)_a
            \,\middle|\,\mathscr G_n
        \right]
        =
        \rho\widetilde c_{1,i}(w_i^{(0)})^\top
        \mathbb E\!\left[
            \widetilde x_{B,a}(\boldsymbol\mu_n)_a
            \,\middle|\,\mathscr G_n
        \right]
        =0.
    \]
Multiplying the two surrogate entries and taking their conditional expectation therefore yields
    \begin{equation}
    \label{eq:short-surrogate-covariance-entry}
        \begin{aligned}
            \operatorname{Cov}\!\left(
                (\widetilde F_B^\circ)_{a,i},
                (\widetilde F_B^\circ)_{a,j}
                \,\middle|\,\mathscr G_n
            \right)
            &=
            \rho^2\widetilde c_{1,i}\widetilde c_{1,j}
            (w_i^{(0)})^\top\Sigma_Bw_j^{(0)}\\
            &\qquad\qquad+
            \mathbf1_{\{i=j\}}
            \sum_{k=2}^L k!\,
            \bar\tau_i^{2k}\widetilde c_{k,i}^{\,2}
            +
            \mathbb E\!\left[
                |(\boldsymbol\mu_n)_a|^2
                \,\middle|\,\mathscr G_n
            \right].
        \end{aligned}
    \end{equation}

The first term in \eqref{eq:short-surrogate-covariance-entry} equals the \(k=1\) term in \eqref{eq:short-original-covariance-entry}. When \(i=j\), the remaining original terms also match the surrogate noise variance, since
    \[
        \sum_{k=2}^L k!\,
        \widetilde c_{k,i}^{\,2}
        \bigl(
            \rho^2(w_i^{(0)})^\top\Sigma_Bw_i^{(0)}
        \bigr)^k
        =
        \sum_{k=2}^L k!\,
        \widetilde c_{k,i}^{\,2}\bar\tau_i^{2k}
        =
        \widetilde c_{>1,i}^{\,2}.
    \]
Thus the remaining terms are the off-diagonal higher-degree contributions and the covariance of the shared mean correction. Subtracting the two covariance formulas gives
    \begin{multline}
    \label{eq:short-covariance-identity}
        \operatorname{Cov}\!\left(
            (F_B^\circ)_{a,:}^{\top}
            \,\middle|\,\mathscr G_n
        \right)
        -
        \operatorname{Cov}\!\left(
            (\widetilde F_B^\circ)_{a,:}^{\top}
            \,\middle|\,\mathscr G_n
        \right)
        \\
        =
        \left[
            \mathbf1_{\{i\ne j\}}
            \sum_{k=2}^L k!\,
            \widetilde c_{k,i}\widetilde c_{k,j}
            \bigl(
                \rho^2(w_i^{(0)})^\top
                \Sigma_Bw_j^{(0)}
            \bigr)^k
        \right]_{i,j\le m}
        -
        \mathbb E\!\left[
            |(\boldsymbol\mu_n)_a|^2
            \,\middle|\,\mathscr G_n
        \right]\mathbf1_m\mathbf1_m^\top.
    \end{multline}
We will show that the degree-two matrix and the population variance have the same leading rank-one contribution. Every higher-degree matrix will be negligible.

If \(L<2\), both terms on the right of \eqref{eq:short-covariance-identity} vanish, and the population-correction moment bound is immediate. The second term is zero as
    \[
        \mu(x_B)
        =
        \sum_{\substack{2\le k\le L\\k\ \mathrm{even}}}
        \mathbb E_w\!\left[
            \widetilde c_k(w)
            \operatorname{He}_k^{\bar\tau(w)}
            \!\left(\rho x_B^\top w\right)
        \right]
    \]
is empty. The separate covariance bounds proved at the end also apply in this case. For the covariance comparison below, suppose \(L\ge2\).

    \paragraph*{The degree-two contribution}
The $k=2$ term in \eqref{eq:short-covariance-identity} is
    \[
        2\left[
            \mathbf1_{\{i\ne j\}}
            \widetilde c_{2,i}\widetilde c_{2,j}
            \bigl(
                \rho^2(w_i^{(0)})^\top\Sigma_Bw_j^{(0)}
            \bigr)^2
        \right]_{i,j\le m}.
    \]
To estimate this matrix using Lemma~\ref{lem:ge-quadratic-kernel}, we insert the factors $2\widetilde c_{2,i}\widetilde c_{2,j}$ into its kernel comparison. Multiplying each $(i,j)$ entry by $\widetilde c_{2,i}\widetilde c_{2,j}$ is multiplication on both sides by the diagonal matrix with entries $\widetilde c_{2,1},\ldots,\widetilde c_{2,m}$. By Lemma~\ref{lem:ge-fresh-coefficients}, this diagonal matrix has operator norm at most $C_L$. The operator-norm error therefore increases by at most the factor $2C_L^2$, giving
    \begin{equation}
        \label{eq:short-degree-two-kernel-comparison}
        \begin{aligned}
        &
        \left\|
            \left[
                2\mathbf1_{\{i\ne j\}}
                \widetilde c_{2,i}\widetilde c_{2,j}
                \bigl(
                    \rho^2(w_i^{(0)})^\top\Sigma_Bw_j^{(0)}
                \bigr)^2
            \right]_{i,j\le m}
            -
            \frac{2\rho^4\operatorname{Tr}(\Sigma_B^2)}{d^2}
            \left[
                \widetilde c_{2,i}\widetilde c_{2,j}
            \right]_{i,j\le m}
        \right\|_{\operatorname{op}}
        \\
        &\qquad\qquad\qquad\qquad\qquad\qquad\qquad\qquad\qquad\qquad\qquad\qquad\qquad\qquad=o_P(1).
        \end{aligned}
    \end{equation}

We next replace the coefficients in the resulting rank-one matrix by their spherical average. For every $i,j$,
    \[
        \begin{aligned}
            \widetilde c_{2,i}\widetilde c_{2,j}
            -\bigl(\mathbb E_w[\widetilde c_2(w)]\bigr)^2
            &=
            \widetilde c_{2,i}
            \bigl(
                \widetilde c_{2,j}
                -\mathbb E_w[\widetilde c_2(w)]
            \bigr)\\
            &\qquad\qquad+
            \mathbb E_w[\widetilde c_2(w)]
            \bigl(
                \widetilde c_{2,i}
                -\mathbb E_w[\widetilde c_2(w)]
            \bigr).
        \end{aligned}
    \]
Lemma~\ref{lem:ge-fresh-coefficients} therefore gives
    \[
        \max_{i,j\le m}
        \left|
            \widetilde c_{2,i}\widetilde c_{2,j}
            -\bigl(\mathbb E_w[\widetilde c_2(w)]\bigr)^2
        \right|
        \le
        2C_L\max_{j\le m}
        \left|
            \widetilde c_{2,j}
            -\mathbb E_w[\widetilde c_2(w)]
        \right|
        =o_P(1).
    \]
The operator norm of an $m\times m$ matrix is at most its Frobenius norm, which is at most $m$ times its largest absolute entry. Hence
    \[
        \begin{aligned}
            &\left\|
                \frac{2\rho^4\operatorname{Tr}(\Sigma_B^2)}{d^2}
                \left(
                    \left[
                        \widetilde c_{2,i}\widetilde c_{2,j}
                    \right]_{i,j\le m}
                    -
                    \bigl(\mathbb E_w[\widetilde c_2(w)]\bigr)^2
                    \mathbf1_m\mathbf1_m^\top
                \right)
            \right\|_{\operatorname{op}}\\
            &\qquad\qquad\qquad\le
            \frac{2m\rho^4\operatorname{Tr}(\Sigma_B^2)}{d^2}
            \max_{i,j\le m}
            \left|
                \widetilde c_{2,i}\widetilde c_{2,j}
                -\bigl(\mathbb E_w[\widetilde c_2(w)]\bigr)^2
            \right|
            =o_P(1).
        \end{aligned}
    \]
For the last equality, the maximum is $o_P(1)$ and the prefactor satisfies
    \[
        \frac{2m\rho^4\operatorname{Tr}(\Sigma_B^2)}{d^2}
        \le
        2\rho^4\|\Sigma_B\|_{\operatorname{op}}^2\frac{m}{d}
        =O(1),
    \]
by \eqref{eq:proportional} and the bound on $\rho$ in Section~\ref{subsec:network-model}.

Combining this estimate with \eqref{eq:short-degree-two-kernel-comparison} gives
    \begin{equation}
        \label{eq:short-weighted-quadratic-kernel}
        \begin{aligned}
        &
        \left\|
            2\left[
                \mathbf1_{\{i\ne j\}}
                \widetilde c_{2,i}\widetilde c_{2,j}
                \bigl(
                    \rho^2(w_i^{(0)})^\top\Sigma_Bw_j^{(0)}
                \bigr)^2
            \right]_{i,j\le m}
            -
            2\bigl(\mathbb E_w[\widetilde c_2(w)]\bigr)^2
            \frac{\rho^4\operatorname{Tr}(\Sigma_B^2)}{d^2}
            \mathbf1_m\mathbf1_m^\top
        \right\|_{\operatorname{op}}
        \\
        &\qquad\qquad\qquad\qquad\qquad\qquad\qquad\qquad\qquad\qquad\qquad\qquad\qquad\qquad=o_P(1).
        \end{aligned}
    \end{equation}

    \paragraph*{The higher-degree contributions}
Fix $3\le k\le L$. The coefficient bound in Lemma~\ref{lem:ge-fresh-coefficients} and the bound on $\rho$ in Section~\ref{subsec:network-model} give
    \begin{equation}
        \label{eq:short-higher-degree-frobenius-reduction}
        \begin{aligned}
            &\mathbb E_{W_0}\!\left[
                \left\|
                    \left[
                        \mathbf1_{\{i\ne j\}}\,k!\,
                        \widetilde c_{k,i}\widetilde c_{k,j}
                        \bigl(
                            \rho^2(w_i^{(0)})^\top
                            \Sigma_Bw_j^{(0)}
                        \bigr)^k
                    \right]_{i,j\le m}
                \right\|_{\mathrm F}^2
            \right]\\
            &\qquad\qquad\qquad\qquad\qquad=
            \sum_{i\ne j}
            \mathbb E_{W_0}\!\left[
                \left|
                    k!\,\widetilde c_{k,i}\widetilde c_{k,j}
                    \bigl(
                        \rho^2(w_i^{(0)})^\top
                        \Sigma_Bw_j^{(0)}
                    \bigr)^k
                \right|^2
            \right]\\
            &\qquad\qquad\qquad\qquad\qquad\le
            C_k\sum_{i\ne j}
            \mathbb E_{W_0}\!\left[
                \left|
                    (w_i^{(0)})^\top\Sigma_Bw_j^{(0)}
                \right|^{2k}
            \right].
        \end{aligned}
    \end{equation}

We now bound each moment on the right. For $i\ne j$, independence ensures that, conditional on $w_i^{(0)}$, the weight $w_j^{(0)}$ remains uniform on $\mathbb S^{d-1}$. Spherical isotropy therefore gives
    \[
        \mathbb E_{W_0}\!\left[
            \left|
                (w_i^{(0)})^\top\Sigma_Bw_j^{(0)}
            \right|^2
            \,\middle|\,w_i^{(0)}
        \right]
        =
        \frac{\|\Sigma_Bw_i^{(0)}\|_2^2}{d}
        \le
        \frac{\|\Sigma_B\|_{\operatorname{op}}^2}{d}
        \le \frac{C}{d}.
    \]
Conditional on $w_i^{(0)}$, the inner product is a polynomial of degree one in $w_j^{(0)}$. Spherical hypercontractivity \citep[Lemma~19]{mei2022generalizationa}, with exponent $2k$, yields
    \[
        \begin{aligned}
            \mathbb E_{W_0}\!\left[
                \left|
                    (w_i^{(0)})^\top\Sigma_Bw_j^{(0)}
                \right|^{2k}
                \,\middle|\,w_i^{(0)}
            \right]
            &\le
            (2k-1)^k
            \left(
                \mathbb E_{W_0}\!\left[
                    \left|
                        (w_i^{(0)})^\top\Sigma_Bw_j^{(0)}
                    \right|^2
                    \,\middle|\,w_i^{(0)}
                \right]
            \right)^k\\
            &\le \frac{C_k}{d^k}.
        \end{aligned}
    \]
Taking expectations gives the same unconditional bound. Substituting it into \eqref{eq:short-higher-degree-frobenius-reduction} bounds the expected squared Frobenius norm by
    \[
        \frac{C_km(m-1)}{d^k}
        =O(d^{2-k})
        =o(1),
    \]
since $m\asymp d$ by \eqref{eq:proportional} and $k\ge3$. Markov's inequality therefore shows that each higher-degree matrix has Frobenius norm $o_P(1)$, and hence operator norm $o_P(1)$.

Since $L$ is fixed, the sum over $3\le k\le L$ also has operator norm $o_P(1)$; this sum is empty when $L=2$. Combining this conclusion with \eqref{eq:short-weighted-quadratic-kernel} gives
    \begin{equation}
        \label{eq:short-offdiag-leading}
        \left\|
            \begin{aligned}
            &
            \left[
                \mathbf1_{\{i\ne j\}}
                \sum_{k=2}^L k!\,
                \widetilde c_{k,i}\widetilde c_{k,j}
                \bigl(
                    \rho^2(w_i^{(0)})^\top
                    \Sigma_Bw_j^{(0)}
                \bigr)^k
            \right]_{i,j\le m}
            \\
            &\qquad\qquad-
            2\bigl(\mathbb E_w[\widetilde c_2(w)]\bigr)^2
            \frac{\rho^4\operatorname{Tr}(\Sigma_B^2)}{d^2}
            \mathbf1_m\mathbf1_m^\top
            \end{aligned}
        \right\|_{\operatorname{op}}
        =o_P(1).
    \end{equation}

    \paragraph*{The population variance}
We next show that the conditional variance of $(\boldsymbol\mu_n)_a$ matches the scalar coefficient in \eqref{eq:short-offdiag-leading}, with error $o(d^{-1})$.

Lemma~\ref{lem:ge-fresh-centering} gives
    \[
        (\boldsymbol\mu_n)_a
        =
        \sum_{\substack{2\le k\le L\\k\ \mathrm{even}}}
        \mathbb E_w\!\left[
            \widetilde c_k(w)
            \operatorname{He}_k^{\bar\tau(w)}
            \!\left(\rho\widetilde x_{B,a}^\top w\right)
        \right].
    \]
To expand its square, take independent spherical weights \(w,v\), independent of \(\mathscr G_n\) and the fresh input. The coefficient bound in Lemma~\ref{lem:ge-fresh-coefficients} and finite Gaussian moments justify interchanging the expectations. This gives
    \[
        \begin{aligned}
            &\mathbb E\!\left[
                |(\boldsymbol\mu_n)_a|^2
                \,\middle|\,\mathscr G_n
            \right]\\
            &\quad=
            \sum_{\substack{2\le k,\ell\le L\\
                            k,\ell\ \mathrm{even}}}
            \mathbb E_{w,v}\!\left[
                \widetilde c_k(w)\widetilde c_\ell(v)
                \mathbb E\!\left[
                    \operatorname{He}_k^{\bar\tau(w)}
                    \!\left(\rho\widetilde x_{B,a}^\top w\right)
                    \operatorname{He}_\ell^{\bar\tau(v)}
                    \!\left(\rho\widetilde x_{B,a}^\top v\right)
                    \,\middle|\,\mathscr G_n,w,v
                \right]
            \right].
        \end{aligned}
    \]
Conditional on \(w,v,\mathscr G_n\), the two preactivations are centered Gaussian, with respective variances \(\bar\tau(w)^2,\bar\tau(v)^2\) and covariance
    \[
        \operatorname{Cov}\!\left(
            \rho\widetilde x_{B,a}^\top w,\,
            \rho\widetilde x_{B,a}^\top v
            \,\middle|\,\mathscr G_n,w,v
        \right)
        =\rho^2w^\top\Sigma_Bv.
    \]
The generalized Hermite covariance identity of \citet[Proposition~17, Appendix~A]{young2026features} therefore gives
    \[
        \begin{aligned}
            &\mathbb E\!\left[
                \operatorname{He}_k^{\bar\tau(w)}
                \!\left(\rho\widetilde x_{B,a}^\top w\right)
                \operatorname{He}_\ell^{\bar\tau(v)}
                \!\left(\rho\widetilde x_{B,a}^\top v\right)
                \,\middle|\,\mathscr G_n,w,v
            \right]\\
            &\qquad\qquad\qquad\qquad\qquad\qquad\qquad=
            \mathbf1_{\{k=\ell\}}\,k!
            \bigl(\rho^2w^\top\Sigma_Bv\bigr)^k.
        \end{aligned}
    \]
Substituting this into the double sum leaves only matching degrees:
    \begin{equation}
        \label{eq:short-population-variance-expansion}
        \mathbb E\!\left[
            |(\boldsymbol\mu_n)_a|^2
            \,\middle|\,\mathscr G_n
        \right]
        =
        \sum_{\substack{2\le k\le L\\k\ \mathrm{even}}}
        k!\rho^{2k}
        \mathbb E_{w,v}\!\left[
            \widetilde c_k(w)\widetilde c_k(v)
            (w^\top\Sigma_Bv)^k
        \right].
    \end{equation}

For the degree-two term in \eqref{eq:short-population-variance-expansion}, we first compute the kernel average. Independence and spherical isotropy give
    \[
        \mathbb E_{w,v}\!\left[
            (w^\top\Sigma_Bv)^2
        \right]
        =
        \frac{\mathbb E_w[w^\top\Sigma_B^2w]}{d}
        =
        \frac{\operatorname{Tr}(\Sigma_B^2)}{d^2}.
    \]

Spherical hypercontractivity \citep[Lemma~19]{mei2022generalizationa}, applied conditionally on \(w\) to the linear function \(v\mapsto w^\top\Sigma_Bv\), gives, for every fixed \(p\ge2\),
    \begin{equation}
        \label{eq:short-auxiliary-spherical-moments}
        \begin{aligned}
            \mathbb E_{w,v}\!\left[
                |w^\top\Sigma_Bv|^p
            \right]
            &\le
            (p-1)^{p/2}
            \mathbb E_w\!\left[
                \left(
                    \frac{\|\Sigma_Bw\|_2^2}{d}
                \right)^{p/2}
            \right]\\
            &\le C_p d^{-p/2}.
        \end{aligned}
    \end{equation}
Here the last step uses \(\|w\|_2=1\). In particular, taking \(p=4\) gives
    \[
        \left\|(w^\top\Sigma_Bv)^2\right\|_{L^2(w,v)}
        =
        \left(
            \mathbb E_{w,v}|w^\top\Sigma_Bv|^4
        \right)^{1/2}
        =O(d^{-1}).
    \]
We can now apply Cauchy--Schwarz. Since
    \[
        \mathbb E_{w,v}\!\left[(w^\top\Sigma_Bv)^2\right]
        =\frac{\operatorname{Tr}(\Sigma_B^2)}{d^2},
    \]
we obtain
    \begin{equation}
    \label{eq:short-population-quadratic-error}
        \begin{aligned}
            &\left|
                \mathbb E_{w,v}\!\left[
                    \widetilde c_2(w)\widetilde c_2(v)
                    (w^\top\Sigma_Bv)^2
                \right]
                -
                \bigl(\mathbb E_w[\widetilde c_2(w)]\bigr)^2
                \frac{\operatorname{Tr}(\Sigma_B^2)}{d^2}
            \right| \hfill \\
            &\quad\quad\quad =
            \left|
                \mathbb E_{w,v}\!\left[
                    \widetilde c_2(w)\widetilde c_2(v)
                    (w^\top\Sigma_Bv)^2
                \right]
                -
                \bigl(\mathbb E_w[\widetilde c_2(w)]\bigr)^2
                \mathbb E_{w,v}\!\left[
                    (w^\top\Sigma_Bv)^2
                \right]
            \right|\\
            &\quad\quad\quad=
            \left|
                \mathbb E_{w,v}\!\left[
                    \left(
                        \widetilde c_2(w)\widetilde c_2(v)
                        -
                        \bigl(\mathbb E_w[\widetilde c_2(w)]\bigr)^2
                    \right)
                    (w^\top\Sigma_Bv)^2
                \right]
            \right|\\
            &\quad\quad\quad\le
            \left\|
                \widetilde c_2(w)\widetilde c_2(v)
                -
                \bigl(\mathbb E_w[\widetilde c_2(w)]\bigr)^2
            \right\|_{L^2(w,v)}
            \left\|(w^\top\Sigma_Bv)^2\right\|_{L^2(w,v)} \\
            &\quad\quad\quad =o(d^{-1}).
        \end{aligned}
    \end{equation}
Multiplication by \(2\rho^4=O(1)\) gives the corresponding error for the degree-two contribution to the population variance.

For every even $k\ge4$, the coefficient bound in Lemma~\ref{lem:ge-fresh-coefficients}, \eqref{eq:short-auxiliary-spherical-moments}, and the bound on $\rho$ in Section~\ref{subsec:network-model} give
    \[
        \left|
            k!\rho^{2k}
            \mathbb E_{w,v}\!\left[
                \widetilde c_k(w)\widetilde c_k(v)
                (w^\top\Sigma_Bv)^k
            \right]
        \right|
        \le
        C_k\mathbb E_{w,v}\!\left[
            |w^\top\Sigma_Bv|^k
        \right]
        \le C_kd^{-k/2}
        =o(d^{-1}).
    \]
Summing the finitely many degrees in \eqref{eq:short-population-variance-expansion} proves
    \begin{equation}
        \label{eq:short-mean-variance}
        \mathbb E\!\left[
            |(\boldsymbol\mu_n)_a|^2
            \,\middle|\,\mathscr G_n
        \right]
        =
        2\bigl(\mathbb E_w[\widetilde c_2(w)]\bigr)^2
        \frac{\rho^4\operatorname{Tr}(\Sigma_B^2)}{d^2}
        +o(d^{-1})
        =O(d^{-1}).
    \end{equation}

We now combine \eqref{eq:short-offdiag-leading} and \eqref{eq:short-mean-variance}. Add and subtract their common leading rank-one term on the right-hand side of \eqref{eq:short-covariance-identity}. The triangle inequality gives
    \[
        \begin{aligned}
        &\left\|
            \operatorname{Cov}\!\left(
                (F_B^\circ)_{a,:}^{\top}
                \,\middle|\,\mathscr G_n
            \right)
            -
            \operatorname{Cov}\!\left(
                (\widetilde F_B^\circ)_{a,:}^{\top}
                \,\middle|\,\mathscr G_n
            \right)
        \right\|_{\operatorname{op}}\\
        &\qquad\qquad\qquad\le
        \left\|
            \begin{aligned}
            &
            \left[
                \mathbf1_{\{i\ne j\}}
                \sum_{k=2}^L k!\,
                \widetilde c_{k,i}\widetilde c_{k,j}
                \bigl(
                    \rho^2(w_i^{(0)})^\top
                    \Sigma_Bw_j^{(0)}
                \bigr)^k
            \right]_{i,j\le m}
            \\
            &\qquad\qquad\qquad-
            2\bigl(\mathbb E_w[\widetilde c_2(w)]\bigr)^2
            \frac{\rho^4\operatorname{Tr}(\Sigma_B^2)}{d^2}
            \mathbf1_m\mathbf1_m^\top
            \end{aligned}
        \right\|_{\operatorname{op}}\\
        &\qquad\qquad\qquad+
        \left|
            \mathbb E\!\left[
                |(\boldsymbol\mu_n)_a|^2
                \,\middle|\,\mathscr G_n
            \right]
            -
            2\bigl(\mathbb E_w[\widetilde c_2(w)]\bigr)^2
            \frac{\rho^4\operatorname{Tr}(\Sigma_B^2)}{d^2}
        \right|
        \|\mathbf1_m\mathbf1_m^\top\|_{\operatorname{op}}.
        \end{aligned}
    \]
The first term is \(o_P(1)\) by \eqref{eq:short-offdiag-leading}. The absolute value in the second term is \(o(d^{-1})\) by \eqref{eq:short-mean-variance}, while \(\|\mathbf1_m\mathbf1_m^\top\|_{\operatorname{op}} =m\asymp d\). Hence the second term is also \(o(1)\), proving that the conditional covariance difference converges to zero in operator norm.

    \paragraph*{The covariance norms}
We first bound the covariance of the original row. Lemma~\ref{lem:ge-initialization-operator-norm} gives
    \[
        \|\rho^2W_0\Sigma_BW_0^\top\|_{\operatorname{op}}
        =
        \|\rho W_0\Sigma_B^{1/2}\|_{\operatorname{op}}^2
        =O_P(1).
    \]
Also,
    \[
        \max_{j\le m}\bar\tau_j^2
        =
        \max_{j\le m}
        \rho^2(w_j^{(0)})^\top\Sigma_Bw_j^{(0)}
        \le \rho^2\|\Sigma_B\|_{\operatorname{op}}
        =O(1).
    \]

For each \(k\ge1\), the matrix with entries \(\bigl(\rho^2(w_i^{(0)})^\top \Sigma_Bw_j^{(0)}\bigr)^{k-1}\) is positive semidefinite by the Schur product theorem. Applying the positive-semidefinite Schur multiplier bound of \citet[Lemma~34, Appendix~B]{young2026features} gives
    \[
        \left\|
            \left[
                \bigl(
                    \rho^2(w_i^{(0)})^\top
                    \Sigma_Bw_j^{(0)}
                \bigr)^k
            \right]_{i,j\le m}
        \right\|_{\operatorname{op}}
        \le
        \left(\max_{j\le m}\bar\tau_j^2\right)^{k-1}
        \|\rho^2W_0\Sigma_BW_0^\top\|_{\operatorname{op}}
        =O_P(1).
    \]
For \(k=1\), the factor with exponent zero is understood as \(1\).

In \eqref{eq:short-original-covariance-entry}, multiplication by \(\widetilde c_{k,i}\widetilde c_{k,j}\) amounts to multiplying the degree-\(k\) matrix on both sides by the diagonal matrix of coefficients. Lemma~\ref{lem:ge-fresh-coefficients} bounds its operator norm by \(C_L\). Since \(L\) is fixed,
    \[
        \begin{aligned}
            &\left\|
                \operatorname{Cov}\!\left(
                    (F_B^\circ)_{a,:}^{\top}
                    \,\middle|\,\mathscr G_n
                \right)
            \right\|_{\operatorname{op}}\\
            &\quad\le
            \sum_{k=1}^L k!
            \left(\max_{j\le m}|\widetilde c_{k,j}|\right)^2
            \left(\max_{j\le m}\bar\tau_j^2\right)^{k-1}
            \|\rho^2W_0\Sigma_BW_0^\top\|_{\operatorname{op}}
            =O_P(1).
        \end{aligned}
    \]
Finally, the covariance comparison already proved gives
    \[
        \begin{aligned}
            &\left\|
                \operatorname{Cov}\!\left(
                    (\widetilde F_B^\circ)_{a,:}^{\top}
                    \,\middle|\,\mathscr G_n
                \right)
            \right\|_{\operatorname{op}}\\
            &\quad\le
            \left\|
                \operatorname{Cov}\!\left(
                    (F_B^\circ)_{a,:}^{\top}
                    \,\middle|\,\mathscr G_n
                \right)
            \right\|_{\operatorname{op}}
            +
            \left\|
                \operatorname{Cov}\!\left(
                    (F_B^\circ)_{a,:}^{\top}
                    \,\middle|\,\mathscr G_n
                \right)
                -
                \operatorname{Cov}\!\left(
                    (\widetilde F_B^\circ)_{a,:}^{\top}
                    \,\middle|\,\mathscr G_n
                \right)
            \right\|_{\operatorname{op}}
            =O_P(1).
        \end{aligned}
    \]
This proves the covariance-norm statement.

    \paragraph*{Higher moments of the population correction}
Conditional on \(\mathscr G_n\), the fresh input is Gaussian. Averaging its Hermite expansion over the auxiliary spherical weight leaves \((\boldsymbol\mu_n)_a\) a polynomial of total degree at most the fixed \(L\) in that Gaussian input. The multivariate Gaussian hypercontractivity bound therefore gives, for every fixed \(p\ge2\),
    \[
        \begin{aligned}
        \left(
            \mathbb E\!\left[
                |(\boldsymbol\mu_n)_a|^p
                \,\middle|\,\mathscr G_n
            \right]
        \right)^{1/p}
        &\le
        (p-1)^{L/2}
        \left(
            \mathbb E\!\left[
                |(\boldsymbol\mu_n)_a|^2
                \,\middle|\,\mathscr G_n
            \right]
        \right)^{1/2}\\
        &=O_P(d^{-1/2}),
        \end{aligned}
    \]
by \eqref{eq:short-mean-variance}. This proves the final assertion of the lemma.
\end{proof}

\subsubsection{First Marked Moments}
\label{supp:first-marked-moments}

A mark is a polynomial probe entry or a response clipped at a fixed level $M$. It is evaluated on the same fresh observation as the feature row. We write $\wick{X_1\cdots X_t}$ for a joint Wick product under the conditional Gaussian law given $\mathscr G_n$. For a centered Gaussian variable $X$ of conditional variance $\tau^2$, $\wick{X^k}=\operatorname{He}_k^\tau(X)$.

\begin{proof}[Proof of Lemma~\ref{lem:ge-fresh-first-marked-moments}]
    \leavevmode
    \paragraph*{Polynomial marks}
By assumption and Section~\ref{subsec:network-comparison}, each entry \(U_{a,s}\) is a polynomial in
    \[
        \widetilde z_a,
        \qquad
        \widetilde x_{B,a}^{\top}q,
        \qquad
        \frac{
            \widetilde x_{B,a}^{\top}b_n
        }{
            1+\|\Sigma_B^{1/2}b_n\|_2
        }.
    \]
Conditional on \(\mathscr G_n\), these coordinates are jointly centered Gaussian. The vectors \(w_j^{(0)}\) and \(b_n\) are fixed under this conditioning. Therefore,
    \[
        \operatorname{Cov}\!\left(
            \rho\widetilde x_{B,a}^{\top}w_j^{(0)},
            \widetilde x_{B,a}^{\top}q
            \,\middle|\,\mathscr G_n
        \right)
        =
        \rho(w_j^{(0)})^\top\Sigma_Bq.
    \]
The normalization involving \(b_n\) is also fixed, so
    \[
        \operatorname{Cov}\!\left(
            \rho\widetilde x_{B,a}^{\top}w_j^{(0)},
            \frac{
                \widetilde x_{B,a}^{\top}b_n
            }{
                1+\|\Sigma_B^{1/2}b_n\|_2
            }
            \,\middle|\,\mathscr G_n
        \right)
        =
        \frac{
            \rho(w_j^{(0)})^\top\Sigma_Bb_n
        }{
            1+\|\Sigma_B^{1/2}b_n\|_2
        }.
    \]
Applying the overlap bound \eqref{eq:ge-fresh-probe-overlap} together with the corresponding spherical concentration bound for the deterministic spike \(q\) in Section~\ref{subsec:network-comparison} shows that both conditional covariances are at most \(n^{-1/2+o(1)}\) in absolute value, uniformly over \(j\le m\), with probability \(1-o(1)\). Independence of the fresh bulk and spike coordinates gives
    \[
        \operatorname{Cov}\!\left(
            \rho\widetilde x_{B,a}^{\top}w_j^{(0)},
            \widetilde z_a
            \,\middle|\,\mathscr G_n
        \right)=0.
    \]
We first bound the entries of the conditional expectation in the first assertion. By the variance-matched expansion \eqref{eq:main-variance-matched-reference} and the surrogate definition in Section~\ref{subsec:network-comparison},
    \[
        (F_B^\circ)_{a,j}-(\widetilde F_B^\circ)_{a,j}
        =
        \sum_{k=2}^L
            \widetilde c_{k,j}
            \operatorname{He}_k^{\bar\tau_j}
            \!\left(
                \rho\widetilde x_{B,a}^{\top}w_j^{(0)}
            \right)
        -
        \widetilde c_{>1,j}(z_j)_a
        -
        (\boldsymbol\mu_n)_a.
    \]
The sum starts at \(k=2\) because the two features have the same degree-one term, \( \rho\widetilde c_{1,j} \widetilde x_{B,a}^{\top}w_j^{(0)} \). Conditional on \(\mathscr G_n\), the surrogate noise \((z_j)_a\) is centered and independent of \(U_{a,s}\). Hence
    \[
        \mathbb E\!\left[
            (z_j)_aU_{a,s}
            \,\middle|\,\mathscr G_n
        \right]
        =
        \mathbb E\!\left[
            (z_j)_a
            \,\middle|\,\mathscr G_n
        \right]
        \mathbb E\!\left[
            U_{a,s}
            \,\middle|\,\mathscr G_n
        \right]
        =0.
    \]
Multiplying the feature difference by \(U_{a,s}\) and taking its conditional expectation therefore gives
    \begin{equation}
        \label{eq:ge-polynomial-first-moment-expansion}
        \begin{aligned}
            \mathbb E\!\left[
                \left(
                    (F_B^\circ)_{a,j}
                    -(\widetilde F_B^\circ)_{a,j}
                \right)U_{a,s}
                \,\middle|\,\mathscr G_n
            \right]
            &=
            \sum_{k=2}^L
                \widetilde c_{k,j}
                \mathbb E\!\left[
                    \operatorname{He}_k^{\bar\tau_j}
                    \!\left(
                        \rho\widetilde x_{B,a}^{\top}w_j^{(0)}
                    \right)
                    U_{a,s}
                    \,\middle|\,\mathscr G_n
                \right]\\
            &\qquad\qquad-
            \mathbb E\!\left[
                (\boldsymbol\mu_n)_aU_{a,s}
                \,\middle|\,\mathscr G_n
            \right].
        \end{aligned}
    \end{equation}

To bound the Hermite expectations in \eqref{eq:ge-polynomial-first-moment-expansion}, we expand each \(U_{a,s}\) into joint Wick products using the polynomial Wick expansion of \citet[Lemma~23, Appendix~A]{young2026features} conditionally on \(\mathscr G_n\). Its three source coordinates have conditional variances
    \[
        \begin{aligned}
            \operatorname{Var}\!\left(
                \widetilde z_a
                \,\middle|\,\mathscr G_n
            \right)
            &=1,\\
            \operatorname{Var}\!\left(
                \widetilde x_{B,a}^{\top}q
                \,\middle|\,\mathscr G_n
            \right)
            &=q^\top\Sigma_Bq
            \le\|\Sigma_B\|_{\operatorname{op}},\\
            \operatorname{Var}\!\left(
                \frac{
                    \widetilde x_{B,a}^{\top}b_n
                }{
                    1+\|\Sigma_B^{1/2}b_n\|_2
                }
                \,\middle|\,\mathscr G_n
            \right)
            &=
            \frac{
                \|\Sigma_B^{1/2}b_n\|_2^2
            }{
                (1+\|\Sigma_B^{1/2}b_n\|_2)^2
            }
            \le1.
        \end{aligned}
    \]
Equation~\eqref{eq:bulk-covariance-bound} therefore gives a deterministic variance bound independent of \(n\). The probe degrees are bounded and their coefficients are jointly \(O_P(1)\) by Section~\ref{subsec:network-comparison}. The resulting Wick expansion consequently has a bounded number of terms with jointly \(O_P(1)\) coefficients, uniformly over the chosen probe columns and \(a\in[n]\).

We therefore evaluate the expectation against one such Wick product. For nonnegative integers \(\ell_1,\ell_2,\ell_3\), the repeated-argument identity and Wick isometry of \citet[Lemma~22, Appendix~A]{young2026features} give
    \begin{equation}
        \label{eq:ge-polynomial-Wick-pairing}
        \begin{aligned}
            &\mathbb E_{\widetilde x_{B,a},\,\widetilde z_a}\!\left[
                \operatorname{He}_k^{\bar\tau_j}
                \!\left(
                    \rho\widetilde x_{B,a}^{\top}w_j^{(0)}
                \right)
                \wick{
                    \widetilde z_a^{\ell_1}
                    \bigl(\widetilde x_{B,a}^{\top}q\bigr)^{\ell_2}
                    \left(
                        \frac{
                            \widetilde x_{B,a}^{\top}b_n
                        }{
                            1+\|\Sigma_B^{1/2}b_n\|_2
                        }
                    \right)^{\ell_3}
                }
                \,\middle|\,\mathscr G_n
            \right]\\
            &\quad\quad\quad=
            \begin{cases}
                \displaystyle
                k!\,
                \bigl(
                    \rho(w_j^{(0)})^\top\Sigma_Bq
                \bigr)^{\ell_2}
                \left(
                    \frac{
                        \rho(w_j^{(0)})^\top\Sigma_Bb_n
                    }{
                        1+\|\Sigma_B^{1/2}b_n\|_2
                    }
                \right)^{\ell_3},
                & \ell_1=0,\ \ell_2+\ell_3=k,\\[1ex]
                0,
                & \text{otherwise}.
            \end{cases}
        \end{aligned}
    \end{equation}
    Indeed, Wick products of different degrees are orthogonal. When their degrees agree, each of the \(k\) copies of the feature input must pair with one probe coordinate. Any pairing with \(\widetilde z_a\) contributes zero by independence of the fresh bulk and spike coordinates. If \(\ell_1=0\), all \(k!\) pairings give the same product of the two bulk covariances, yielding \eqref{eq:ge-polynomial-Wick-pairing}.

    Summing over the Wick expansion of \(U_{a,s}\) gives, uniformly over \(a\), \(s\), and \(j\),
    \begin{equation}
        \label{eq:ge-polynomial-Hermite-moment-bound}
        \begin{aligned}
            &\left|
                \mathbb E_{\widetilde x_{B,a},\,\widetilde z_a}\!\left[
                    \operatorname{He}_k^{\bar\tau_j}
                    \!\left(
                        \rho\widetilde x_{B,a}^{\top}w_j^{(0)}
                    \right)
                    U_{a,s}
                    \,\middle|\,\mathscr G_n
                \right]
            \right|
            \\
            &\qquad\qquad\qquad\qquad\le
            O_P(1)
            \left(
                \left|
                    \rho(w_j^{(0)})^\top\Sigma_Bq
                \right|
                +
                \frac{
                    \left|
                        \rho(w_j^{(0)})^\top\Sigma_Bb_n
                    \right|
                }{
                    1+\|\Sigma_B^{1/2}b_n\|_2
                }
            \right)^k \\
            &\qquad\qquad\qquad\qquad=
            O_P\!\left(n^{-k/2+o(1)}\right).
        \end{aligned}
    \end{equation}
    The final bound follows from the overlap bound \eqref{eq:ge-fresh-probe-overlap} and the corresponding bound for the deterministic spike \(q\) in Section~\ref{subsec:network-comparison}.

        We now bound the sum of the positive-degree terms in \eqref{eq:ge-polynomial-first-moment-expansion}. Lemma~\ref{lem:ge-fresh-coefficients}, equation~\eqref{eq:short-global-coeff}, gives \(|\widetilde c_{k,j}|\le C_L\). Consequently,
    \begin{equation}
        \label{eq:ge-polynomial-feature-mark-bound}
        \begin{aligned}
            &\left|
                \sum_{k=2}^L
                    \widetilde c_{k,j}
                    \mathbb E_{\widetilde x_{B,a},\,\widetilde z_a}\!\left[
                        \operatorname{He}_k^{\bar\tau_j}
                        \!\left(
                            \rho\widetilde x_{B,a}^{\top}w_j^{(0)}
                        \right)
                        U_{a,s}
                        \,\middle|\,\mathscr G_n
                    \right]
            \right|
            \\
            &\qquad\qquad\qquad\qquad\qquad\le
            C_L\sum_{k=2}^L
                \left|
                    \mathbb E_{\widetilde x_{B,a},\,\widetilde z_a}\!\left[
                        \operatorname{He}_k^{\bar\tau_j}
                        \!\left(
                            \rho\widetilde x_{B,a}^{\top}w_j^{(0)}
                        \right)
                        U_{a,s}
                        \,\middle|\,\mathscr G_n
                    \right]
                \right|\\
            &\qquad\qquad\qquad\qquad\qquad=
            O_P\!\left(
                \sum_{k=2}^L n^{-k/2+o(1)}
            \right)
            \\
            &\qquad\qquad\qquad\qquad\qquad=
            O_P\!\left(n^{-1+o(1)}\right),
        \end{aligned}
    \end{equation}
    uniformly over \(a\), \(s\), and \(j\). The first asymptotic bound uses \eqref{eq:ge-polynomial-Hermite-moment-bound}; the second follows because \(L\) is fixed and every degree in the sum is at least two.

    Substituting \eqref{eq:ge-polynomial-feature-mark-bound} into \eqref{eq:ge-polynomial-first-moment-expansion} yields
    \[
        \begin{aligned}
            &\left|
                \mathbb E_{\widetilde x_{B,a},\,\widetilde z_a,\,(z_j)_a}
                \!\left[
                    \left(
                        (F_B^\circ)_{a,j}
                        -(\widetilde F_B^\circ)_{a,j}
                    \right)U_{a,s}
                    \,\middle|\,\mathscr G_n
                \right]
            \right| \\
            &\qquad\qquad\qquad\qquad\qquad\le
            O_P\!\left(n^{-1+o(1)}\right)
            +
            \left|
                \mathbb E_{\widetilde x_{B,a},\,\widetilde z_a}\!\left[
                    (\boldsymbol\mu_n)_a U_{a,s}
                    \,\middle|\,\mathscr G_n
                \right]
            \right|.
        \end{aligned}
    \]
It remains to bound the last conditional expectation.

We first write the remaining expectation using the even-degree expansion of \(\mu\) proved in Lemma~\ref{lem:ge-fresh-centering}. Let \(w\) be uniform on \(\mathbb S^{d-1}\), independently of \(\mathscr G_n\) and the fresh observation. Then
    \[
        \begin{aligned}
            &\mathbb E_{\widetilde x_{B,a},\,\widetilde z_a}\!\left[
                (\boldsymbol\mu_n)_a U_{a,s}
                \,\middle|\,\mathscr G_n
            \right] \\
            &\qquad\qquad=
            \sum_{\substack{2\le k\le L\\k\ \mathrm{even}}}
                \mathbb E_w\!\left[
                    \widetilde c_k(w)
                    \mathbb E_{\widetilde x_{B,a},\,\widetilde z_a}\!\left[
                        \operatorname{He}_k^{\bar\tau(w)}
                        \!\left(
                            \rho\widetilde x_{B,a}^{\top}w
                        \right)
                        U_{a,s}
                        \,\middle|\,\mathscr G_n,w
                    \right]
                    \,\middle|\,\mathscr G_n
                \right].
        \end{aligned}
    \]
The exchange of expectations is justified by Cauchy--Schwarz: the coefficient bound in Lemma~\ref{lem:ge-fresh-coefficients}, equation~\eqref{eq:short-global-coeff}, and the matched Hermite second-moment identity bound the feature second moments uniformly in \(w\), while \(U_{a,s}\) has a finite conditional second moment.

For each fixed \(w\), the Wick calculation in \eqref{eq:ge-polynomial-Wick-pairing} applies with \(w_j^{(0)}\) replaced by \(w\). Taking absolute values in the preceding display and using the same coefficient bound therefore gives
    \begin{equation}
        \label{eq:ge-polynomial-population-reduction}
        \begin{aligned}
            &\left|
                \mathbb E_{\widetilde x_{B,a},\,\widetilde z_a}\!\left[
                    (\boldsymbol\mu_n)_a U_{a,s}
                    \,\middle|\,\mathscr G_n
                \right]
            \right| \\
            &\qquad\qquad\qquad\le
            O_P(1)
            \sum_{\substack{2\le k\le L\\k\ \mathrm{even}}}
                \mathbb E_w\!\left[
                    \left(
                        |\rho w^\top\Sigma_Bq|
                        +
                        \frac{
                            |\rho w^\top\Sigma_Bb_n|
                        }{
                            1+\|\Sigma_B^{1/2}b_n\|_2
                        }
                    \right)^k
                    \,\middle|\,\mathscr G_n
                \right].
        \end{aligned}
    \end{equation}
The \(O_P(1)\) factor depends on the probe's Wick coefficients and the fixed degrees. It is uniform over \(a,s\) and independent of the auxiliary weight \(w\).

To bound these spherical expectations, we first note that
    \[
        \|\rho\Sigma_Bq\|_2
        \le |\rho|\|\Sigma_B\|_{\operatorname{op}}
        \le C
    \]
and
    \[
        \frac{
            \|\rho\Sigma_Bb_n\|_2
        }{
            1+\|\Sigma_B^{1/2}b_n\|_2
        }
        \le
        |\rho|\|\Sigma_B^{1/2}\|_{\operatorname{op}}
        \frac{
            \|\Sigma_B^{1/2}b_n\|_2
        }{
            1+\|\Sigma_B^{1/2}b_n\|_2
        }
        \le C.
    \]
By the preceding vector-norm bounds and \(\|w\|_2=1\), the quantity inside parentheses in \eqref{eq:ge-polynomial-population-reduction} is at most \(2C\). Taking \(C\ge1\), for \(2\le k\le L\) we obtain
    \[
        \begin{aligned}
            &\mathbb E_w\!\left[
                \left(
                    |\rho w^\top\Sigma_Bq|
                    +
                    \frac{
                        |\rho w^\top\Sigma_Bb_n|
                    }{
                        1+\|\Sigma_B^{1/2}b_n\|_2
                    }
                \right)^k
                \,\middle|\,\mathscr G_n
            \right]
            \\
            &\qquad\qquad\qquad\qquad\le
            (2C)^{k-2}\,
            \mathbb E_w\!\left[
                \left(
                    |\rho w^\top\Sigma_Bq|
                    +
                    \frac{
                        |\rho w^\top\Sigma_Bb_n|
                    }{
                        1+\|\Sigma_B^{1/2}b_n\|_2
                    }
                \right)^2
                \,\middle|\,\mathscr G_n
            \right]\\
            &\qquad\qquad\qquad\qquad\le
            2(2C)^{k-2}\,
            \mathbb E_w\!\left[
                |\rho w^\top\Sigma_Bq|^2
                +
                \frac{
                    |\rho w^\top\Sigma_Bb_n|^2
                }{
                    (1+\|\Sigma_B^{1/2}b_n\|_2)^2
                }
                \,\middle|\,\mathscr G_n
            \right]\\
            &\qquad\qquad\qquad\qquad=
            \frac{2(2C)^{k-2}\rho^2}{d}
            \left(
                \|\Sigma_Bq\|_2^2
                +
                \frac{
                    \|\Sigma_Bb_n\|_2^2
                }{
                    (1+\|\Sigma_B^{1/2}b_n\|_2)^2
                }
            \right)\\
            &\qquad\qquad\qquad\qquad\le
            \frac{2(2C)^{L-2}\rho^2}{d}
            \left(
                \|\Sigma_B\|_{\operatorname{op}}^2
                +
                \|\Sigma_B\|_{\operatorname{op}}
            \right) \\
            &\qquad\qquad\qquad\qquad\le \frac{C_L}{d}.
        \end{aligned}
    \]
The first inequality uses the uniform bound by \(2C\), the second uses \((a+b)^2\le2(a^2+b^2)\), and the equality uses spherical isotropy, \(\mathbb E_w[ww^\top]=I_d/d\). Substituting this estimate into \eqref{eq:ge-polynomial-population-reduction} and using that \(L\) is fixed proves
    \begin{equation}
        \label{eq:ge-polynomial-population-mark-bound}
        \max_{a\in[n],\,s\in[r]}
        \left|
            \mathbb E_{\widetilde x_{B,a},\,\widetilde z_a}\!\left[
                (\boldsymbol\mu_n)_a U_{a,s}
                \,\middle|\,\mathscr G_n
            \right]
        \right|
        =O_P(d^{-1}).
    \end{equation}
Combining the bounds for the Hermite terms and the population correction gives
    \[
        \begin{aligned}
            &\left|
                \mathbb E_{\widetilde x_{B,a},\,\widetilde z_a,\,(z_j)_a}
                \!\left[
                    \left(
                        (F_B^\circ)_{a,j}
                        -(\widetilde F_B^\circ)_{a,j}
                    \right)U_{a,s}
                    \,\middle|\,\mathscr G_n
                \right]
            \right| \\
            &\qquad\qquad\qquad\qquad\qquad\le
            O_P\!\left(n^{-1+o(1)}\right)
            +
            \left|
                \mathbb E_{\widetilde x_{B,a},\,\widetilde z_a}\!\left[
                    (\boldsymbol\mu_n)_a U_{a,s}
                    \,\middle|\,\mathscr G_n
                \right]
            \right| \\
            &\qquad\qquad\qquad\qquad\qquad\le O_P\!\left(n^{-1+o(1)}\right) + O_P(d^{-1}). 
        \end{aligned}
    \]
The preceding estimates hold uniformly over \(a\in[n]\), \(j\in[m]\), and \(s\in[r]\). Therefore,
    \[
        \begin{aligned}
            \max_{a\in[n]}
            \left\|
                \mathbb E\!\left[
                    \left\{
                        (F_B^\circ)_{a,:}^{\top}
                        -
                        (\widetilde F_B^\circ)_{a,:}^{\top}
                    \right\}U_{a,:}
                    \,\middle|\,\mathscr G_n
                \right]
            \right\|_{\mathrm F}&\le
            \sqrt{mr}\,
            \left(
                O_P\!\left(n^{-1+o(1)}\right)
                +
                O_P(d^{-1})
            \right)\\
            &=
            O_P\!\left(n^{-1/2+o(1)}\right)
            \\
            &=
            o_P(1),
        \end{aligned}
    \]
where we used \(m\asymp d\asymp n\) and the fact that \(r\) is fixed. This proves the first marked-moment assertion for polynomial probes.

    \paragraph*{Clipped-response marks}
Fix \(0<M<\infty\), and let \(w\) be an independent uniform spherical weight. We may assume \(L\ge2\), since the claim is immediate when \(L=1\).

For \(2\le k\le L\), define
    \[
        S_k
        =
        \mathbb E\!\left[
            \widetilde y_a^{(M)}
            \wick{
                (\rho\widetilde x_{B,a})^{\otimes k}
            }
            \,\middle|\,\mathscr G_n
        \right],
    \]
where the \((i_1,\ldots,i_k)\)-entry of the Wick tensor is
    \[
        \left[
            \wick{
                (\rho\widetilde x_{B,a})^{\otimes k}
            }
        \right]_{i_1,\ldots,i_k}
        =
        \wick{
            \prod_{\ell=1}^k
                (\rho\widetilde x_{B,a})_{i_\ell}
        }.
    \]
Symmetry of joint Wick products makes \(S_k\) symmetric. The fresh inputs and label noises are independent of \(\mathscr G_n\) and identically distributed across observations, so \(S_k\) is deterministic and common to all rows. The repeated-argument identity and multilinearity from \citet[Lemma~22, Appendix~A]{young2026features} give
    \[
        \operatorname{He}_k^{\bar\tau(w)}
        \!\left(\rho\widetilde x_{B,a}^{\top}w\right)
        =
        \left\langle
            \wick{
                (\rho\widetilde x_{B,a})^{\otimes k}
            },
            w^{\otimes k}
        \right\rangle.
    \]
Multiplying by \(\widetilde y_a^{(M)}\) and taking conditional expectation therefore gives
    \[
        \mathbb E\!\left[
            \operatorname{He}_k^{\bar\tau(w)}
            \!\left(\rho\widetilde x_{B,a}^{\top}w\right)
            \widetilde y_a^{(M)}
            \,\middle|\,\mathscr G_n,w
        \right]
        =
        \langle S_k,w^{\otimes k}\rangle.
    \]

To bound \(\|S_k\|_{\mathrm F}\), Cauchy--Schwarz and \(|\widetilde y_a^{(M)}|\le M\) give
    \[
        \begin{aligned}
            \|S_k\|_{\mathrm F}^2
            &=
            \mathbb E\!\left[
                \widetilde y_a^{(M)}
                \left\langle
                    S_k,
                    \wick{
                        (\rho\widetilde x_{B,a})^{\otimes k}
                    }
                \right\rangle
                \,\middle|\,\mathscr G_n
            \right]\\
            &\le
            M\left(
                \mathbb E\!\left[
                    \left\langle
                        S_k,
                        \wick{
                            (\rho\widetilde x_{B,a})^{\otimes k}
                        }
                    \right\rangle^2
                    \,\middle|\,\mathscr G_n
                \right]
            \right)^{1/2}.
        \end{aligned}
    \]
Since the Gaussian vector \(\rho\widetilde x_{B,a}\) has covariance \(\rho^2\Sigma_B\), the Wick isometry of \citet[Lemma~22, Appendix~A]{young2026features} yields
    \[
        \begin{aligned}
            \mathbb E\!\left[
                \left\langle
                    S_k,
                    \wick{
                        (\rho\widetilde x_{B,a})^{\otimes k}
                    }
                \right\rangle^2
                \,\middle|\,\mathscr G_n
            \right]
            &=
            k!\left\langle
                S_k,(\rho^2\Sigma_B)^{\otimes k}S_k
            \right\rangle\\
            &\le
            k!|\rho|^{2k}
            \|\Sigma_B\|_{\operatorname{op}}^k
            \|S_k\|_{\mathrm F}^2.
        \end{aligned}
    \]
Substituting this bound and dividing by \(\|S_k\|_{\mathrm F}\) when it is nonzero gives
    \[
        \|S_k\|_{\mathrm F}
        \le
        M\sqrt{k!}\,|\rho|^k
        \|\Sigma_B\|_{\operatorname{op}}^{k/2}
        \le C_LM.
    \]
    
The variance concentration estimates \eqref{eq:short-full-variance-concentration} and \eqref{eq:short-bulk-variance-concentration} in the proof of Lemma~\ref{lem:ge-fresh-coefficients}, together with the uniform continuity recorded in \eqref{eq:fresh-ge-coefficient-regularity}, imply concentration of each \(\widetilde c_k(w)\) around its spherical mean. The global coefficient bound \eqref{eq:short-global-coeff} then gives the \(L^4(w)\) estimate
    \[
        \max_{2\le k\le L}
        \left\|
            \widetilde c_k
            -
            \mathbb E_w[\widetilde c_k]
        \right\|_{L^4(w)}
        =o(1).
    \]
Lemma~\ref{lem:fresh-response-spherical-traces}, specifically equation~\eqref{eq:fresh-response-weighted-contraction}, therefore yields
    \[
        \operatorname{Var}_w\!\left(
            \widetilde c_k(w)
            \langle S_k,w^{\otimes k}\rangle
        \right)
        =
        o(d^{-1}),
        \qquad 2\le k\le L.
    \]
By the variance-matched expansion \eqref{eq:main-variance-matched-reference} and the surrogate definition in Section~\ref{subsec:network-comparison},
    \[
        \begin{aligned}
            (F_B^\circ)_{a,j}
            -(\widetilde F_B^\circ)_{a,j}
            =
            \sum_{k=2}^L
                \widetilde c_{k,j}
                \operatorname{He}_k^{\bar\tau_j}
                \!\left(
                    \rho\widetilde x_{B,a}^{\top}w_j^{(0)}
                \right) -
            \widetilde c_{>1,j}(z_j)_a
            -(\boldsymbol\mu_n)_a.
        \end{aligned}
    \]
The sum starts at degree two because both features contain the same linear term \(\rho\widetilde c_{1,j} \widetilde x_{B,a}^{\top}w_j^{(0)}\).

Here \((z_j)_a\) is the Gaussian noise in the surrogate feature. Conditional on \(\mathscr G_n\), it is centered and independent of the response. Consequently,
    \[
        \mathbb E\!\left[
            (z_j)_a\widetilde y_a^{(M)}
            \,\middle|\,\mathscr G_n
        \right]
        =
        \mathbb E[(z_j)_a\mid\mathscr G_n]\,
        \mathbb E[\widetilde y_a^{(M)}\mid\mathscr G_n]
        =0.
    \]
Next, the population-correction expansion in the proof of Lemma~\ref{lem:ge-fresh-centering} gives
    \[
        \begin{aligned}
            \mathbb E\!\left[
                (\boldsymbol\mu_n)_a\widetilde y_a^{(M)}
                \,\middle|\,\mathscr G_n
            \right] =
            \sum_{\substack{
                2\le k\le L\\
                k\ \mathrm{even}
            }}
                \mathbb E_w\!\left[
                    \widetilde c_k(w)
                    \mathbb E\!\left[
                        \operatorname{He}_k^{\bar\tau(w)}
                        \!\left(
                            \rho\widetilde x_{B,a}^{\top}w
                        \right)
                        \widetilde y_a^{(M)}
                        \,\middle|\,\mathscr G_n,w
                    \right]
                \right].
        \end{aligned}
    \]
Exchanging the expectations is justified by the bounded response and the integrability of the Hermite terms. Substituting the tensor identity established above yields
    \[
        \mathbb E\!\left[
            (\boldsymbol\mu_n)_a\widetilde y_a^{(M)}
            \,\middle|\,\mathscr G_n
        \right]
        =
        \sum_{k=2}^L
            \mathbb E_w\!\left[
                \widetilde c_k(w)
                \langle S_k,w^{\otimes k}\rangle
            \right].
    \]
The coefficient satisfies \(\widetilde c_k(-w)=\widetilde c_k(w)\). The tensor contraction satisfies \(\langle S_k,(-w)^{\otimes k}\rangle =(-1)^k\langle S_k,w^{\otimes k}\rangle\). For odd \(k\), their product has zero spherical expectation, so we may include those degrees in the sum.

Combining these identities gives
    \[
        \begin{aligned}
            \mathbb E\!\left[
                \left(
                    (F_B^\circ)_{a,j}
                    -(\widetilde F_B^\circ)_{a,j}
                \right)\widetilde y_a^{(M)}
                \,\middle|\,\mathscr G_n
            \right] =
            \sum_{k=2}^L
                \left\{
                    \widetilde c_{k,j}
                    \langle S_k,(w_j^{(0)})^{\otimes k}\rangle
                    -
                    \mathbb E_w\!\left[
                        \widetilde c_k(w)
                        \langle S_k,w^{\otimes k}\rangle
                    \right]
                \right\}.
        \end{aligned}
    \]

Each term in braces is a function of \(w_j^{(0)}\) minus its spherical mean. Since \(S_k\) is deterministic, \(\widetilde c_{k,j} =\widetilde c_k(w_j^{(0)})\), and \(w_j^{(0)}\) has the same law as \(w\),
    \[
        \begin{aligned}
            \mathbb E_{W_0}\!\left[
                \left|
                    \widetilde c_{k,j}
                    \langle S_k,(w_j^{(0)})^{\otimes k}\rangle
                    -
                    \mathbb E_w\!\left[
                        \widetilde c_k(w)
                        \langle S_k,w^{\otimes k}\rangle
                    \right]
                \right|^2
            \right]=
            \operatorname{Var}_w\!\left(
                \widetilde c_k(w)
                \langle S_k,w^{\otimes k}\rangle
            \right).
        \end{aligned}
    \]
Here \(\mathbb E_{W_0}\) averages over initialization after the conditional expectation over the fresh observation has been evaluated.

Apply Cauchy--Schwarz to the sum over the \(L-1\) degrees, then sum the squared entries over \(j\in[m]\). The preceding identity gives
    \[
        \begin{aligned}
            &\mathbb E_{W_0}\!\left[
                \left\|
                    \mathbb E\!\left[
                        \left\{
                            (F_B^\circ)_{a,:}^{\top}
                            -
                            (\widetilde F_B^\circ)_{a,:}^{\top}
                        \right\}\widetilde y_a^{(M)}
                        \,\middle|\,\mathscr G_n
                    \right]
                \right\|_2^2
            \right]\\
            &\qquad\qquad\qquad\qquad\qquad\le
            m(L-1)\sum_{k=2}^L
                \operatorname{Var}_w\!\left(
                    \widetilde c_k(w)
                    \langle S_k,w^{\otimes k}\rangle
                \right)
            =o(1).
        \end{aligned}
    \]
The last equality uses the previously established \(o(d^{-1})\) bound for each variance, the fixed degree \(L\), and \(m\asymp d\) from the proportional scaling \eqref{eq:proportional}.

The displayed formula for each conditional marked expectation is the same for every \(a\). Thus its maximum over \(a\in[n]\) equals its value for any one row, and Markov's inequality proves the desired convergence in probability. Joint convergence for a fixed finite collection of probes follows by a finite union bound.
\end{proof}

\subsubsection{Conditional Quadratic-Form Variance}
\label{supp:quadratic-form-variance}

\begin{proof}[Proof of Lemma~\ref{lem:ge-fresh-quadratic-concentration}]
Fix \(a\in[n]\), and abbreviate
    \[
        h=(F_B^\circ)_{a,:}^{\top},
        \qquad
        \widetilde h
        =(\widetilde F_B^\circ)_{a,:}^{\top}.
    \]
All expectations, variances, and \(L^p\) norms below are conditional on \(\mathscr G_n\), and all \(O_P(1)\) bounds are uniform in \(a\). By \eqref{eq:main-variance-matched-reference},
    \[
        h_i
        =
        f_i\!\left(
            \rho\widetilde x_{B,a}^{\top}w_i^{(0)}
        \right),
        \qquad
        f_i(t)
        =
        \sum_{k=1}^L
            \widetilde c_{k,i}
            \operatorname{He}_k^{\bar\tau_i}(t).
    \]
Since \(L\) is fixed, the coefficient bound \eqref{eq:short-global-coeff} in Lemma~\ref{lem:ge-fresh-coefficients}, the uniformly bounded input variances \(\bar\tau_i^2\), and Lemma~\ref{lem:ge-gaussian-polynomial-moments} give
    \[
        \max_{i\le m}
        \left\|
            f_i'\!\left(
                \rho\widetilde x_{B,a}^{\top}w_i^{(0)}
            \right)
        \right\|_{L^4}
        \le C.
    \]

Let \(S\in\mathbb R^{m\times m}\) be symmetric and \(\mathscr G_n\)-measurable. We first compute the gradient of \(h^\top Sh\) with respect to the fresh bulk input. Conditional on \(\mathscr G_n\), the matrix \(S\) is fixed under this differentiation. Expanding the quadratic form gives
    \[
        h^\top Sh
        =
        \sum_{i,j=1}^m S_{ij}h_i h_j.
    \]
Applying the product rule and collecting the terms multiplying each \(\nabla_{\widetilde x_{B,a}}h_i\), we obtain
    \[
        \begin{aligned}
            \nabla_{\widetilde x_{B,a}}(h^\top Sh)
            &=
            \sum_{i,j=1}^m S_{ij}
                \left(
                    h_j\nabla_{\widetilde x_{B,a}}h_i
                    +
                    h_i\nabla_{\widetilde x_{B,a}}h_j
                \right)\\
            &=
            \sum_{i=1}^m
                \left(
                    (Sh)_i+(S^\top h)_i
                \right)
                \nabla_{\widetilde x_{B,a}}h_i\\
            &=
            2\sum_{i=1}^m
                (Sh)_i
                \nabla_{\widetilde x_{B,a}}h_i.
        \end{aligned}
    \]
The last equality uses the symmetry of \(S\). Since \(h_i=f_i(\rho\widetilde x_{B,a}^{\top}w_i^{(0)})\), the chain rule gives
    \[
        \begin{aligned}
            \nabla_{\widetilde x_{B,a}}h_i
            &=
            f_i'\!\left(
                \rho\widetilde x_{B,a}^{\top}w_i^{(0)}
            \right)
            \nabla_{\widetilde x_{B,a}}
                \left(
                    \rho\widetilde x_{B,a}^{\top}w_i^{(0)}
                \right)\\
            &=
            \rho
            f_i'\!\left(
                \rho\widetilde x_{B,a}^{\top}w_i^{(0)}
            \right)
            w_i^{(0)}.
        \end{aligned}
    \]
Substituting this expression into the gradient of the quadratic form yields
    \[
        \nabla_{\widetilde x_{B,a}}(h^\top Sh)
        =
        2\rho
        \sum_{i=1}^m
            (Sh)_i
            f_i'\!\left(
                \rho\widetilde x_{B,a}^{\top}w_i^{(0)}
            \right)
            w_i^{(0)}.
    \]
We bound the squared norm of the gradient. Since \(W_0\) has rows \((w_i^{(0)})^\top\),
    \[
        \begin{aligned}
            \left\|
                \Sigma_B^{1/2}
                \nabla_{\widetilde x_{B,a}}(h^\top Sh)
            \right\|_2^2
            &=
            4\left\|
                (\rho W_0\Sigma_B^{1/2})^\top
                \left[
                    f_i'\!\left(
                        \rho\widetilde x_{B,a}^{\top}w_i^{(0)}
                    \right)
                    (Sh)_i
                \right]_{i=1}^m
            \right\|_2^2\\
            &\le
            4\|\rho W_0\Sigma_B^{1/2}\|_{\operatorname{op}}^2
            \sum_{i=1}^m
                f_i'\!\left(
                    \rho\widetilde x_{B,a}^{\top}w_i^{(0)}
                \right)^2
                (Sh)_i^2.
        \end{aligned}
    \]

Conditional on \(\mathscr G_n\), the fresh input remains Gaussian with covariance \(\Sigma_B\). Applying Gaussian Poincar\'e under the conditional law given \(\mathscr G_n\), and substituting the gradient bound above, gives
    \[
        \begin{aligned}
            \operatorname{Var}\!\left(
                h^\top Sh
                \,\middle|\,\mathscr G_n
            \right)
            &\le
            \mathbb E\!\left[
                \left\|
                    \Sigma_B^{1/2}
                    \nabla_{\widetilde x_{B,a}}(h^\top Sh)
                \right\|_2^2
                \,\middle|\,\mathscr G_n
            \right]\\
            &\le
            4\|\rho W_0\Sigma_B^{1/2}\|_{\operatorname{op}}^2
            \sum_{i=1}^m
                \mathbb E\!\left[
                    f_i'\!\left(
                        \rho\widetilde x_{B,a}^{\top}w_i^{(0)}
                    \right)^2
                    (Sh)_i^2
                    \,\middle|\,\mathscr G_n
                \right].
        \end{aligned}
    \]
The operator-norm factor is \(\mathscr G_n\)-measurable, so it can be taken outside the conditional expectation.
    
We apply Cauchy--Schwarz separately to each summand. The derivative fourth-moment bound established above gives
    \[
        \begin{aligned}
            \mathbb E\!\left[
                f_i'\!\left(
                    \rho\widetilde x_{B,a}^{\top}w_i^{(0)}
                \right)^2
                (Sh)_i^2
            \right]
            &\le
            \left\|
                f_i'\!\left(
                    \rho\widetilde x_{B,a}^{\top}w_i^{(0)}
                \right)
            \right\|_{L^4}^2
            \left(
                \mathbb E[(Sh)_i^4]
            \right)^{1/2}\\
            &\quad\le
            C\left(
                \mathbb E[(Sh)_i^4]
            \right)^{1/2}.
        \end{aligned}
    \]
Moreover, Lemma~\ref{lem:ge-initialization-operator-norm} bounds \(\|\rho W_0\Sigma_B^{1/2}\|_{\operatorname{op}}\) by \(O_P(1)\). Consequently,
    \[
        \operatorname{Var}(h^\top Sh)
        \le
        O_P(1)
        \sum_{i=1}^m
            \left(
                \mathbb E[(Sh)_i^4]
            \right)^{1/2}.
    \]

Each \((Sh)_i\) is a linear combination of the coordinates of \(h\), and hence a Gaussian polynomial of degree at most \(L\). Lemma~\ref{lem:ge-gaussian-polynomial-moments}, specifically equation~\eqref{eq:ge-gaussian-polynomial-fourth-moment}, applies under conditioning on \(\mathscr G_n\) and gives
    \[
        \left(
            \mathbb E[(Sh)_i^4]
        \right)^{1/2}
        \le
        3^L\mathbb E[(Sh)_i^2].
    \]
Since \(L\) is fixed, substituting this bound yields
    \[
        \operatorname{Var}(h^\top Sh)
        \le
        O_P(1)
        \sum_{i=1}^m\mathbb E[(Sh)_i^2]
        =
        O_P(1)\mathbb E[\|Sh\|_2^2].
    \]
Finally, \(h\) is conditionally centered by Lemma~\ref{lem:ge-fresh-centering}. Therefore,
    \[
        \begin{aligned}
            \mathbb E[\|Sh\|_2^2]
            &=
            \operatorname{Tr}\!\left(
                S\operatorname{Cov}(h\mid\mathscr G_n)S^\top
            \right)\\
            &\le
            \|\operatorname{Cov}(h\mid\mathscr G_n)\|_{\operatorname{op}}
            \|S\|_{\mathrm F}^2.
        \end{aligned}
    \]
Lemma~\ref{lem:ge-fresh-covariance} bounds this covariance operator norm by \(O_P(1)\), proving
    \[
        \operatorname{Var}(h^\top Sh)
        \le O_P(1)\|S\|_{\mathrm F}^2.
    \]
All \(O_P(1)\) factors above depend only on \(\mathscr G_n\) and are uniform in \(a\) and \(S\).

For the surrogate, write
    \[
        \widetilde h=g_0+\mu\mathbf1_m,
        \qquad
        \mu=(\boldsymbol\mu_n)_a,
    \]
where \(g_0\) is its conditionally centered Gaussian part, with coordinates
    \[
        (g_0)_i
        =
        \rho\widetilde c_{1,i}
        \widetilde x_{B,a}^{\top}w_i^{(0)}
        +
        \widetilde c_{>1,i}(z_i)_a,
        \qquad i\in[m].
    \]
Conditional on \(\mathscr G_n\), the coefficients and weights are fixed, and the \((z_i)_a\) are independent standard Gaussians, independent of \(\widetilde x_{B,a}\). Thus the two terms have additive covariances, with the noise term contributing a diagonal matrix. Consequently,
    \[
        \begin{aligned}
            \left\|
                \operatorname{Cov}(g_0\mid\mathscr G_n)
            \right\|_{\operatorname{op}}
            &\le
            \left(
                \max_{i\le m}|\widetilde c_{1,i}|
            \right)^2
            \|\rho W_0\Sigma_B^{1/2}\|_{\operatorname{op}}^2
            +
            \max_{i\le m}\widetilde c_{>1,i}^{\,2}\\
            &=O_P(1).
        \end{aligned}
    \]
Here Lemma~\ref{lem:ge-initialization-operator-norm} controls the weight-matrix norm. The coefficient bound \eqref{eq:short-global-coeff} controls both coefficient factors, since
    \[
        \widetilde c_{>1,i}^{\,2}
        =
        \sum_{k=2}^L
            k!\,\bar\tau_i^{2k}\widetilde c_{k,i}^{\,2},
    \]
\(L\) is fixed, and the variances \(\bar\tau_i^2\) are uniformly bounded. Applying \citet[Eq.~(379)]{petersen2012matrix} under the conditional law given \(\mathscr G_n\) gives
    \[
        \begin{aligned}
            \operatorname{Var}\!\left(
                g_0^\top Sg_0
                \,\middle|\,\mathscr G_n
            \right)
            &=
            \operatorname{Tr}\!\left[
                S\operatorname{Cov}(g_0\mid\mathscr G_n)
                (S+S^\top)
                \operatorname{Cov}(g_0\mid\mathscr G_n)
            \right]\\
            &\qquad\qquad+
            \mathbb E[g_0\mid\mathscr G_n]^\top
            (S+S^\top)
            \operatorname{Cov}(g_0\mid\mathscr G_n)
            (S+S^\top)
            \mathbb E[g_0\mid\mathscr G_n].
        \end{aligned}
    \]
Since \(g_0\) is conditionally centered, \(\mathbb E[g_0\mid\mathscr G_n]=0\), so the second term vanishes. Using \(S^\top=S\), we obtain
    \[
        \operatorname{Var}\!\left(
            g_0^\top Sg_0
            \,\middle|\,\mathscr G_n
        \right)
        =
        2\operatorname{Tr}\!\left[
            S\operatorname{Cov}(g_0\mid\mathscr G_n)
            S\operatorname{Cov}(g_0\mid\mathscr G_n)
        \right].
    \]
By cyclicity of the trace and symmetry of \(S\), this becomes
    \[
        \begin{aligned}
            \operatorname{Var}\!\left(
                g_0^\top Sg_0
                \,\middle|\,\mathscr G_n
            \right)
            &=
            2\left\|
                \operatorname{Cov}(g_0\mid\mathscr G_n)^{1/2}
                S
                \operatorname{Cov}(g_0\mid\mathscr G_n)^{1/2}
            \right\|_{\mathrm F}^2\\
            &\le
            2\left\|
                \operatorname{Cov}(g_0\mid\mathscr G_n)
            \right\|_{\operatorname{op}}^2
            \|S\|_{\mathrm F}^2\\
            &=
            O_P(1)\|S\|_{\mathrm F}^2,
        \end{aligned}
    \]
where the last step uses the covariance bound established above. Recall that \(\mu=(\boldsymbol\mu_n)_a\) and \(\widetilde h=g_0+\mu\mathbf1_m\). Since \(S\) is symmetric, expanding the quadratic form gives
    \[
        \widetilde h^\top S\widetilde h-g_0^\top Sg_0
        =
        2\mu\mathbf1_m^\top Sg_0
        +
        \mu^2\mathbf1_m^\top S\mathbf1_m.
    \]
We bound the two terms separately. First, H\"older gives
    \[
        \|\mu\mathbf1_m^\top Sg_0\|_{L^2(\,\cdot\mid\mathscr G_n)}
        \le
        \|\mu\|_{L^4(\,\cdot\mid\mathscr G_n)}
        \|\mathbf1_m^\top Sg_0\|_{L^4(\,\cdot\mid\mathscr G_n)}.
    \]
The first factor satisfies
    \[
        \|\mu\|_{L^4(\,\cdot\mid\mathscr G_n)}
        =
        O_P(d^{-1/2})
    \]
by the \(p=4\) assertion of Lemma~\ref{lem:ge-fresh-covariance}.

To bound the second factor, observe that \(\mathbf1_m^\top Sg_0\) is centered Gaussian conditional on \(\mathscr G_n\). Its fourth moment is therefore three times the square of its variance:
    \[
        \mathbb E\!\left[
            (\mathbf1_m^\top Sg_0)^4
            \,\middle|\,\mathscr G_n
        \right]
        =
        3\left(
            (S\mathbf1_m)^\top
            \operatorname{Cov}(g_0\mid\mathscr G_n)
            (S\mathbf1_m)
        \right)^2.
    \]
Taking fourth roots and using the covariance operator-norm bound established above yields
    \[
        \begin{aligned}
            \|\mathbf1_m^\top Sg_0\|_{L^4(\,\cdot\mid\mathscr G_n)}
            &\le
            3^{1/4}
            \|\operatorname{Cov}(g_0\mid\mathscr G_n)\|_{\operatorname{op}}^{1/2}
            \|S\mathbf1_m\|_2\\
            &=
            O_P(1)\|S\mathbf1_m\|_2.
        \end{aligned}
    \]
Substituting the two fourth-moment bounds into H\"older's inequality gives
    \[
        \|\mu\mathbf1_m^\top Sg_0\|_{L^2(\,\cdot\mid\mathscr G_n)}
        \le
        O_P(d^{-1/2})\|S\mathbf1_m\|_2.
    \]

For the second term in the expansion, note that
    \[
        \|\mu^2\|_{L^2(\,\cdot\mid\mathscr G_n)}
        =
        \|\mu\|_{L^4(\,\cdot\mid\mathscr G_n)}^2
        =
        O_P(d^{-1}).
    \]
Since \(\mathbf1_m^\top S\mathbf1_m\) is \(\mathscr G_n\)-measurable, it follows that
    \[
        \|\mu^2\mathbf1_m^\top S\mathbf1_m\|_{L^2(\,\cdot\mid\mathscr G_n)}
        \le
        O_P(d^{-1})|\mathbf1_m^\top S\mathbf1_m|.
    \]
The triangle inequality now gives
    \[
        \left\|
            \widetilde h^\top S\widetilde h-g_0^\top Sg_0
        \right\|_{L^2(\,\cdot\mid\mathscr G_n)}
        \le
        O_P(1)\left(
            d^{-1/2}\|S\mathbf1_m\|_2
            +
            d^{-1}|\mathbf1_m^\top S\mathbf1_m|
        \right).
    \]

It remains to bound the two deterministic matrix expressions. Since \(\|\mathbf1_m\|_2=\sqrt m\),
    \[
        \|S\mathbf1_m\|_2
        \le
        \sqrt m\,\|S\|_{\operatorname{op}}
        \le
        \sqrt m\,\|S\|_{\mathrm F}.
    \]
Cauchy--Schwarz then gives
    \[
        |\mathbf1_m^\top S\mathbf1_m|
        \le
        \sqrt m\,\|S\mathbf1_m\|_2
        \le
        m\|S\|_{\mathrm F}.
    \]
Substituting these bounds yields
    \[
        \left\|
            \widetilde h^\top S\widetilde h-g_0^\top Sg_0
        \right\|_{L^2(\,\cdot\mid\mathscr G_n)}
        \le
        O_P(1)\left(
            \sqrt{\frac md}+\frac md
        \right)\|S\|_{\mathrm F}.
    \]
By the proportional scaling \eqref{eq:proportional}, \(m\asymp d\), so
    \[
        \left\|
            \widetilde h^\top S\widetilde h-g_0^\top Sg_0
        \right\|_{L^2(\,\cdot\mid\mathscr G_n)}
        \le
        O_P(1)\|S\|_{\mathrm F}.
    \]

Finally, since the variance is bounded by the second moment,
    \[
        \begin{aligned}
            \operatorname{Var}\!\left(
                \widetilde h^\top S\widetilde h
                \,\middle|\,\mathscr G_n
            \right) \le
            2\operatorname{Var}\!\left(
                g_0^\top Sg_0
                \,\middle|\,\mathscr G_n
            \right)
            +
            2\left\|
                \widetilde h^\top S\widetilde h-g_0^\top Sg_0
            \right\|_{L^2(\,\cdot\mid\mathscr G_n)}^2.
        \end{aligned}
    \]
Both terms on the right are bounded by \(O_P(1)\|S\|_{\mathrm F}^2\). Combining this with the original-row bound proves
    \begin{equation}
        \label{eq:ge-fresh-quadratic-frobenius-bound}
        \operatorname{Var}\!\left(
            h^\top Sh
            \,\middle|\,\mathscr G_n
        \right)
        +
        \operatorname{Var}\!\left(
            \widetilde h^\top S\widetilde h
            \,\middle|\,\mathscr G_n
        \right)
        \le
        O_P(1)\|S\|_{\mathrm F}^2.
    \end{equation}
The \(O_P(1)\) factor depends only on \(\mathscr G_n\) and is uniform in \(a\) and \(S\).
\end{proof}

\subsection{Verification of the Conditional Comparison Assumptions}
\label{supp:fresh-comparison-inputs}

Lemma~\ref{lem:ge-fresh-comparison-inputs} applies the six conditions of Assumption~\ref{def:abstract-ge-assumptions} to the matrices $H=\sqrt{m/n}\,(F_B^\circ)^\top$ and $\widetilde H=\sqrt{m/n}\,(\widetilde F_B^\circ)^\top$. Each column represents one fresh observation. Its mark is the corresponding row of $U_k$, and the resulting testing matrices are $Z_k=m^{-1}HU_k$ and $\widetilde Z_k=m^{-1}\widetilde H U_k$. The other testing matrices are $B_j/\sqrt m$ and are fixed by the first-stage information $\mathscr G_n$. We first collect bounds on a common event in $\mathscr G_n$ and then verify the six conditions there.

\begin{proof}[Proof of Lemma~\ref{lem:ge-fresh-comparison-inputs}]
Write $\mathbb E_{\mathscr G_n}$ for conditional expectation given $\mathscr G_n$, and set
    \[
        h_a^{(0)}=H_{:,a},
        \qquad
        h_a^{(1)}=\widetilde H_{:,a},
        \qquad a\in[n].
    \]
If the response probe is included, one of the chosen matrices is
    \[
        U_k=\widetilde y^{(M)}\in\mathbb R^{n\times1},
        \qquad r_k=1,
    \]
with the same clipped response used in both models. Empty maxima are interpreted as zero. Lemma~\ref{lem:ge-fresh-centering} gives conditional centering of the feature columns. The tuples
    \[
        \left(
            h_a^{(0)},h_a^{(1)},
            (U_1)_{a,:},\ldots,(U_K)_{a,:}
        \right),
        \qquad a\in[n],
    \]
are independent conditional on $\mathscr G_n$. This includes the clipped-response mark, which is a function of the corresponding fresh input $\widetilde x_a$ and label noise $\widetilde\varepsilon_a$. Consequently, conditioning additionally on $\mathcal F_{a,n}$ preserves the conditional law of the tuple at index $a$.

Conditional on $\mathscr G_n$, the initialization weights and variance-matched coefficients are fixed. By the variance-matched expansion \eqref{eq:main-variance-matched-reference}, each coordinate of the centered reference column $h_a^{(0)}$ is a finite sum of Hermite polynomials of degrees $1,\ldots,L$ in linear functions of $\widetilde x_{B,a}$. It is therefore a polynomial of degree at most $L$ in $\widetilde x_{B,a}$.

The surrogate column $h_a^{(1)}$ contains linear terms in $\widetilde x_{B,a}$ and the auxiliary Gaussian noise entries $(z_1)_a,\ldots,(z_m)_a$, together with the correction $\mu(\widetilde x_{B,a})$. This correction is defined by averaging the finite Hermite expansion over an auxiliary initialization weight. The averaged coefficients therefore give a polynomial of degree at most $L$. Each coordinate of $h_a^{(1)}$ is also a polynomial of uniformly bounded degree in these Gaussian variables.

By the polynomial-probe definition in Section~\ref{subsec:network-comparison}, each polynomial probe entry $(U_k)_{a,t}$ is a polynomial of uniformly bounded degree in $(\widetilde x_{B,a},\widetilde z_a)$, with coefficients fixed conditional on $\mathscr G_n$. Choose a fixed $D$ bounding the degrees of both feature maps and all polynomial probes in the chosen family. The conditional Gaussian polynomial bound in Lemma~\ref{lem:ge-gaussian-polynomial-moments} then gives
    \[
        \|p\|_{L^8(\,\cdot\mid\mathscr G_n)}
        \le
        7^{D/2}\|p\|_{L^2(\,\cdot\mid\mathscr G_n)}
    \]
for every scalar polynomial $p$ of degree at most $D$ in these Gaussian variables, with $\mathscr G_n$-measurable coefficients. For each polynomial probe $U_k$, the proof of Lemma~\ref{lem:ge-fresh-marked-moments} establishes
    \[
        \max_{a\in[n]}\max_{t\in[r_k]}
        \mathbb E\!\left[
            |(U_k)_{a,t}|^2
            \,\middle|\,\mathscr G_n
        \right]
        =O_P(1).
    \]
Applying the preceding hypercontractive inequality to each coordinate gives
    \[
        \max_{a\in[n]}\max_{t\in[r_k]}
        \|(U_k)_{a,t}\|_{L^8(\,\cdot\mid\mathscr G_n)}
        =O_P(1).
    \]
Since $r_k$ is fixed, the same bound holds for the conditional $L^8$ norm of $(U_k)_{a,:}^{\top}$. For the clipped-response probe, boundedness gives directly
    \[
        \|(U_k)_{a,:}^{\top}\|_{L^8(\,\cdot\mid\mathscr G_n)}
        =
        \left(
            \mathbb E_{\mathscr G_n}\!\left[
                |\widetilde y_a^{(M)}|^8
            \right]
        \right)^{1/8}
        \le M.
    \]
Because the probe family is finite, we conclude that
    \[
        \max_{k\in[K]}\max_{a\in[n]}
        \|(U_k)_{a,:}^{\top}\|_{L^8(\,\cdot\mid\mathscr G_n)}
        =O_P(1).
    \]
The size condition for feature-generated probes in Section~\ref{subsec:network-comparison}, together with the conditional eighth-moment bound just established, gives
    \[
        \max_{j\in[J]}\frac{\|B_j\|_{\mathrm F}}{\sqrt m}
        +
        \max_{\substack{k\in[K]\\a\in[n]}}
        \|(U_k)_{a,:}^{\top}\|_{L^8(\,\cdot\mid\mathscr G_n)}
        =O_P(1).
    \]
Choose a $\mathscr G_n$-measurable random variable $\mathcal K_n\ge1$, bounded in probability, that dominates the quantity on the left.

Since the columns are conditionally centered, Lemma~\ref{lem:ge-fresh-covariance} and $m/n\asymp1$ allow us to enlarge $\mathcal K_n$ so that
    \[
        \max_{\substack{a\in[n]\\s\in\{0,1\}}}
        \left\|
            \mathbb E_{\mathscr G_n}[
                h_a^{(s)}(h_a^{(s)})^\top
            ]
        \right\|_{\mathrm{op}}
        \le \mathcal K_n.
    \]
Likewise, Lemma~\ref{lem:ge-fresh-quadratic-concentration} allows us to enlarge $\mathcal K_n$ further so that
    \[
        \operatorname{Var}\!\left(
            (h_a^{(s)})^\top S h_a^{(s)}
            \,\middle|\,\mathscr G_n
        \right)
        \le
        \mathcal K_n\|S\|_{\mathrm F}^2
    \]
simultaneously for all $a\in[n]$, $s\in\{0,1\}$, and symmetric $\mathscr G_n$-measurable matrices $S$. After these enlargements, $\mathcal K_n$ remains $\mathscr G_n$-measurable and satisfies $\mathcal K_n=O_P(1)$.

Fix $\varepsilon>0$. Choose a deterministic $t_\varepsilon\ge1$ such that
    \[
        \limsup_{n\to\infty}
        \mathbb P(\mathcal K_n>t_\varepsilon)
        \le \min\{\varepsilon,1/4\},
    \]
and define
    \[
        E_{n,\varepsilon}
        =\{\mathcal K_n\le t_\varepsilon\}.
    \]
These events are $\mathscr G_n$-measurable and satisfy
    \[
        \limsup_{n\to\infty}
        \mathbb P(E_{n,\varepsilon}^c)\le\varepsilon,
        \qquad
        \mathbb P(E_{n,\varepsilon})\ge\frac12
        \quad\text{for all sufficiently large }n.
    \]
For all sufficiently large $n$, we verify the six conditions under $\mathbb P(\,\cdot\mid E_{n,\varepsilon})$. Since $E_{n,\varepsilon}\in\mathscr G_n\subseteq\mathcal F_{a,n}$, the conditional laws given these sigma-fields agree with those under the original law on $E_{n,\varepsilon}$. Constants $C_\varepsilon$ below are deterministic and independent of $n$ and the observation index.

    \paragraph*{\ref{item:abstract-ge-cc2} Conditional moment bounds}
\hypertarget{comparison-moment-bounds}{Fix} $a\in[n]$, $s\in\{0,1\}$, and a $\mathscr G_n$-measurable vector $v\in\mathbb R^m$. The scalar $v^\top h_a^{(s)}$ is a polynomial of degree at most $D$ in the Gaussian variables described above. Hypercontractivity and the second-moment matrix bound give
    \[
        \begin{aligned}
            \|v^\top h_a^{(s)}\|_{L^8(\,\cdot\mid\mathscr G_n)}
            &\le
            7^{D/2}
            \left(
                v^\top
                \mathbb E_{\mathscr G_n}\!\left[
                    h_a^{(s)}(h_a^{(s)})^\top
                \right]v
            \right)^{1/2}\\
            &\le
            7^{D/2}\sqrt{t_\varepsilon}\,\|v\|_2
            \\&\le C_\varepsilon\|v\|_2.
        \end{aligned}
    \]
By conditional independence, the same estimate holds given $\mathcal F_{a,n}$ for every $\mathcal F_{a,n}$-measurable vector $v$. Adding the bounds for $s=0,1$ establishes \eqref{eq:abstract-ge-directional-moments}.

Applying the directional bound to each coordinate and using the triangle inequality gives
    \[
        \begin{aligned}
            \|h_a^{(s)}\|_{L^8(\,\cdot\mid\mathcal F_{a,n})}^2
            &\le
            \sum_{i=1}^m
                \|(h_a^{(s)})_i\|_{L^8(\,\cdot\mid\mathcal F_{a,n})}^2\\
            &\le C_\varepsilon m.
        \end{aligned}
    \]
Taking square roots and adding the two model bounds establishes \eqref{eq:abstract-ge-column-moments} with row dimension $m$.

The probe bounds established above and conditional independence give
    \[
        \|(U_k)_{a,:}^{\top}\|_{L^8(\,\cdot\mid\mathcal F_{a,n})}
        \le t_\varepsilon,
        \qquad k\in[K],\ a\in[n].
    \]
This includes the clipped-response probe, whose bound follows directly from $|\widetilde y_a^{(M)}|\le M$. The coefficient vector is the same in both models, so their two norms sum to at most $2t_\varepsilon$. This establishes \eqref{eq:abstract-ge-coefficient-moments}. Choosing a single deterministic constant covering these bounds verifies \ref{item:abstract-ge-cc2} of Assumption~\ref{def:abstract-ge-assumptions}.

    \paragraph*{\ref{item:abstract-ge-cc1} Measurability, invertibility, and integrability}
For $\ell\in\{0,\ldots,n\}$, the feature matrix after replacing the first $\ell$ columns is
    \[
        H^{[\ell]}
        =
        \bigl[
            h_1^{(1)},\ldots,h_\ell^{(1)},
            h_{\ell+1}^{(0)},\ldots,h_n^{(0)}
        \bigr].
    \]
The corresponding testing matrix for probe $k$ is
    \[
        Z_k^{[\ell]}
        =
        \frac1m
        \left(
            \sum_{b=1}^{\ell}h_b^{(1)}(U_k)_{b,:}
            +
            \sum_{b=\ell+1}^{n}h_b^{(0)}(U_k)_{b,:}
        \right),
        \qquad k\in[K].
    \]
Empty sums are interpreted as zero. In particular,
    \[
        H^{[0]}=H,
        \qquad
        H^{[n]}=\widetilde H,
        \qquad
        Z_k^{[0]}=Z_k,
        \qquad
        Z_k^{[n]}=\widetilde Z_k.
    \]
The normalized common testing matrices $B_j/\sqrt m$ remain unchanged at every replacement step.

At step $a\in[n]$, remove the column being replaced and its contribution to each testing matrix. This gives
    \[
        H_{\langle a\rangle}
        =
        \bigl[
            h_1^{(1)},\ldots,h_{a-1}^{(1)},
            h_{a+1}^{(0)},\ldots,h_n^{(0)}
        \bigr]
    \]
and
    \[
        Y_{k,a}
        =
        \frac1m
        \left(
            \sum_{b=1}^{a-1}h_b^{(1)}(U_k)_{b,:}
            +
            \sum_{b=a+1}^{n}h_b^{(0)}(U_k)_{b,:}
        \right).
    \]
Thus the decomposition \eqref{eq:abstract-ge-current-testing-decomposition} takes the form
    \[
        \begin{aligned}
            Z_k^{[a-1]}
            &=Y_{k,a}+\frac1m h_a^{(0)}(U_k)_{a,:},\\
            Z_k^{[a]}
            &=Y_{k,a}+\frac1m h_a^{(1)}(U_k)_{a,:}.
        \end{aligned}
    \]
Every column and probe row appearing in $H_{\langle a\rangle}$ and $Y_{k,a}$ has index different from $a$. By the definition of $\mathcal F_{a,n}$, both matrices are therefore $\mathcal F_{a,n}$-measurable. The normalized common testing matrices are also $\mathcal F_{a,n}$-measurable because they are $\mathscr G_n$-measurable.

The matrices
    \[
        \frac1m H_{\langle a\rangle}
            H_{\langle a\rangle}^{\top}+\lambda I_m
        \qquad\text{and}\qquad
        \frac1m H^{[\ell]}(H^{[\ell]})^\top+\lambda I_m
    \]
are bounded below by $\lambda I_m$. \hypertarget{comparison-resolvent-bounds}{Since} $\lambda>0$, their inverses
    \[
        \begin{aligned}
            S_a
            &=
            \left(
                \frac1m H_{\langle a\rangle}
                    H_{\langle a\rangle}^{\top}
                +\lambda I_m
            \right)^{-1},\\
            R^{[\ell]}
            &=
            \left(
                \frac1m H^{[\ell]}(H^{[\ell]})^\top
                +\lambda I_m
            \right)^{-1}
        \end{aligned}
    \]
exist and satisfy
    \[
        \|S_a\|_{\mathrm{op}}\le\lambda^{-1},
        \qquad
        \|R^{[\ell]}\|_{\mathrm{op}}\le\lambda^{-1}.
    \]
Moreover, for either $s\in\{0,1\}$,
    \[
        S_a^{-1}
        +\frac1m h_a^{(s)}(h_a^{(s)})^\top
        \succeq\lambda I_m.
    \]
This verifies the invertibility requirements at each replacement step.

We next verify integrability. On $E_{n,\varepsilon}$, the normalized common testing matrices satisfy
    \[
        \mathbb E_{\mathscr G_n}\!\left[
            \left\|\frac{B_j}{\sqrt m}\right\|_{\mathrm F}^4
        \right]
        =
        \frac{\|B_j\|_{\mathrm F}^4}{m^2}
        \le t_\varepsilon^4,
        \qquad j\in[J].
    \]
Conditional independence and the \hyperlink{comparison-moment-bounds}{moment bounds} established above when verifying \ref{item:abstract-ge-cc2} allow us to apply Lemma~\ref{lem:ge-fresh-testing-fourth-moments}. Its assumptions require eighth-moment bounds on the marks, so it also applies when $U_k=\widetilde y^{(M)}$. For a fixed $\ell$, choose $s_b=1$ when $b\le\ell$ and $s_b=0$ when $b>\ell$. The sum in equation~\eqref{eq:ge-fresh-testing-sum-fourth-moment} is then exactly $Z_k^{[\ell]}$. Hence
    \[
        \mathbb E_{\mathscr G_n}\!\left[
            \|Z_k^{[\ell]}\|_{\mathrm F}^4
        \right]
        \le C_\varepsilon,
        \qquad
        k\in[K],\quad \ell\in\{0,\ldots,n\}.
    \]

Fix $\ell\in\{0,\ldots,n\}$ and choose any two testing matrices $P_1,P_2$ from
    \[
        \left\{
            \frac{B_j}{\sqrt m}:j\in[J]
        \right\}
        \cup
        \left\{
            Z_k^{[\ell]}:k\in[K]
        \right\}.
    \]
The preceding estimates bound the conditional fourth moments of both $P_1$ and $P_2$. The bound on $R^{[\ell]}$ and Cauchy--Schwarz therefore give
    \[
        \begin{aligned}
            \mathbb E_{\mathscr G_n}\!\left[
                \|P_1^\top R^{[\ell]}P_2\|_{\mathrm F}^2
            \right]
            &\le
            \lambda^{-2}
            \mathbb E_{\mathscr G_n}\!\left[
                \|P_1\|_{\mathrm F}^2\|P_2\|_{\mathrm F}^2
            \right]\\
            &\le
            \lambda^{-2}
            \left(
                \mathbb E_{\mathscr G_n}\!\left[\|P_1\|_{\mathrm F}^4\right]
            \right)^{1/2}
            \left(
                \mathbb E_{\mathscr G_n}\!\left[\|P_2\|_{\mathrm F}^4\right]
            \right)^{1/2}\\
            &\le C_\varepsilon.
        \end{aligned}
    \]
The trace quantity at the same step satisfies
    \[
        0\le
        \frac1m\operatorname{Tr}\bigl(R^{[\ell]}\bigr)
        \le
        \|R^{[\ell]}\|_{\mathrm{op}}
        \le\lambda^{-1}.
    \]

Each quantity $\Psi^{[\ell]}$ in the abstract comparison is one of these bilinear forms or the displayed normalized trace. It therefore has a finite conditional second moment. Cauchy--Schwarz gives
    \[
        \mathbb E_{\mathscr G_n}\!\left[
            \|\Psi^{[\ell]}\|_{\mathrm F}
        \right]
        \le
        \left(
            \mathbb E_{\mathscr G_n}\!\left[
                \|\Psi^{[\ell]}\|_{\mathrm F}^2
            \right]
        \right)^{1/2}
        <\infty.
    \]
At $\ell=0$ and $\ell=n$, these quantities are precisely the two endpoints, by \eqref{eq:abstract-ge-endpoint-interpolation}. Thus every $\Psi^{[\ell]}$ is conditionally integrable and both endpoints are conditionally square-integrable. This verifies \ref{item:abstract-ge-cc1} of Assumption~\ref{def:abstract-ge-assumptions}.

    \paragraph*{\ref{item:abstract-ge-cc3} Averaged resolvent stability}
The matrix for the trace comparisons is $I_m$, whose operator norm is one. Thus \eqref{eq:abstract-ge-local-size-envelope} becomes
    \[
        L_{a,n}
        =
        2
        +\max_{j\in[J]}\frac{\|B_j\|_{\mathrm F}}{\sqrt m}
        +\max_{k\in[K]}\|Y_{k,a}\|_{\mathrm F},
        \qquad a\in[n],
    \]
where $Y_{k,a}$ is the deleted testing matrix defined in the verification of \ref{item:abstract-ge-cc1}.

Lemma~\ref{lem:ge-fresh-testing-fourth-moments}, specifically equation~\eqref{eq:ge-fresh-testing-deleted-fourth-moment}, applies with $s_b=1$ for $b<a$ and $s_b=0$ for $b\ge a$. The deleted sum is then exactly $Y_{k,a}$, so
    \[
        \mathbb E_{\mathscr G_n}\!\left[
            \|Y_{k,a}\|_{\mathrm F}^4
        \right]
        \le C_\varepsilon,
        \qquad k\in[K],\ a\in[n].
    \]
On $E_{n,\varepsilon}$, we also have
    \[
        \max_{j\in[J]}
        \frac{\|B_j\|_{\mathrm F}}{\sqrt m}
        \le t_\varepsilon.
    \]
Using $(x+y)^4\le8(x^4+y^4)$ for $x,y\ge0$, we obtain
    \[
        \begin{aligned}
            \mathbb E_{\mathscr G_n}\!\left[L_{a,n}^4\right]
            &\le
            8(2+t_\varepsilon)^4
            +
            8\,\mathbb E_{\mathscr G_n}\!\left[
                \max_{k\in[K]}\|Y_{k,a}\|_{\mathrm F}^4
            \right]\\
            &\le
            8(2+t_\varepsilon)^4
            +
            8\sum_{k=1}^K
                \mathbb E_{\mathscr G_n}\!\left[
                    \|Y_{k,a}\|_{\mathrm F}^4
                \right]\\
            &\le C_\varepsilon,
            \qquad a\in[n],
        \end{aligned}
    \]
where the last bound uses that $K$ is fixed.

By \eqref{eq:abstract-ge-local-resolvent-envelope} and the \hyperlink{comparison-resolvent-bounds}{bound on $S_a$} established above when verifying \ref{item:abstract-ge-cc1},
    \[
        \rho_{a,n}
        =
        1\vee\|S_a\|_{\mathrm{op}}
        \le 1\vee\lambda^{-1}.
    \]
Since $H$ has $n$ columns, the definition \eqref{eq:abstract-ge-averaged-resolvent-size} gives
    \[
        \begin{aligned}
            \mathfrak R_{p,n}^{\,2}
            &=
            \frac1n\sum_{a=1}^n
                \mathbb E_{\mathscr G_n}\!\left[
                    L_{a,n}^4\rho_{a,n}^{2p}
                \right]\\
            &\le
            (1\vee\lambda^{-1})^{2p}
            \frac1n\sum_{a=1}^n
                \mathbb E_{\mathscr G_n}\!\left[L_{a,n}^4\right]\\
            &\le C_\varepsilon,
            \qquad p\in\{2,3\}.
        \end{aligned}
    \]
Thus $\mathfrak R_{2,n}$ and $\mathfrak R_{3,n}$ are finite almost surely and bounded in probability under $\mathbb P(\,\cdot\mid E_{n,\varepsilon})$. This verifies \ref{item:abstract-ge-cc3} of Assumption~\ref{def:abstract-ge-assumptions} with $t_n=1$.

    \paragraph*{\ref{item:abstract-ge-cc4} Conditional moment matching}
We first establish convergence of the matching errors under the original probability law. By conditional independence, the current-column moments given $\mathcal F_{a,n}$ equal those given $\mathscr G_n$. We therefore compute the three errors using $\mathbb E_{\mathscr G_n}$.

The raw second-moment error in \eqref{eq:abstract-ge-raw-matching-error} is
    \[
        \varepsilon_{a,n}
        =
        \left\|
            \mathbb E_{\mathscr G_n}\!\left[
                h_a^{(0)}(h_a^{(0)})^\top
                -
                h_a^{(1)}(h_a^{(1)})^\top
            \right]
        \right\|_{\mathrm{op}}.
    \]
The conditional second-moment matrices are the same for every $a$, since the feature maps are evaluated on identically distributed fresh inputs and surrogate noises. Scaling a feature row to a column of $H$ multiplies its second-moment matrix by $m/n$. Lemma~\ref{lem:ge-fresh-covariance}, conditional centering, and $m/n=O(1)$ therefore give
    \[
        \max_{a\in[n]}\varepsilon_{a,n}
        \xrightarrow{P}0.
    \]

For the first marked moments, the coefficient vector is $(U_k)_{a,:}^{\top}$ in both models. Hence \eqref{eq:abstract-ge-first-matching-error} becomes
    \[
        \begin{aligned}
            \Delta_{1,a,n}
            &=
            \max_{k\in[K]}
            \left\|
                \mathbb E_{\mathscr G_n}\!\left[
                    (h_a^{(0)}-h_a^{(1)})(U_k)_{a,:}
                \right]
            \right\|_{\mathrm F}\\
            &=
            \sqrt{\frac mn}
            \max_{k\in[K]}
            \left\|
                \mathbb E_{\mathscr G_n}\!\left[
                    \left\{
                        (F_B^\circ)_{a,:}^{\top}
                        -
                        (\widetilde F_B^\circ)_{a,:}^{\top}
                    \right\}
                    (U_k)_{a,:}
                \right]
            \right\|_{\mathrm F}.
        \end{aligned}
    \]
The first conclusion of Lemma~\ref{lem:ge-fresh-marked-moments} applies to each chosen polynomial or clipped-response probe. Since $K$ is fixed and $\sqrt{m/n}$ is bounded,
    \[
        \max_{a\in[n]}\Delta_{1,a,n}
        \xrightarrow{P}0.
    \]

For the second marked moments, the block matrices in \eqref{eq:abstract-ge-second-coefficient-moment-surrogate} have blocks indexed by the feature coordinates. Each block has entries indexed by the coordinates of the two probes. Their squared Frobenius norm therefore sums over both sets of coordinates. Reordering these finite sums in \eqref{eq:abstract-ge-second-matching-error} gives
    \[
        \Delta_{2,a,n}^{\,2}
        =
        \frac1m
        \max_{k,\ell\in[K]}
        \sum_{t=1}^{r_k}\sum_{u=1}^{r_\ell}
        \left\|
            \mathbb E_{\mathscr G_n}\!\left[
                \left\{
                    h_a^{(0)}(h_a^{(0)})^\top
                    -
                    h_a^{(1)}(h_a^{(1)})^\top
                \right\}
                (U_k)_{a,t}(U_\ell)_{a,u}
            \right]
        \right\|_{\mathrm F}^2.
    \]
For fixed $k,\ell,t,u$, the displayed Frobenius norm divided by $\sqrt m$ is $m/n$ times the quantity controlled by the second conclusion of Lemma~\ref{lem:ge-fresh-marked-moments}. That conclusion is uniform over $a$ and includes the mixed marks $\widetilde y_a^{(M)}(U_k)_{a,t}$ and the squared-response mark $(\widetilde y_a^{(M)})^2$. Since $K,r_1,\ldots,r_K$ are fixed and $m/n$ is bounded,
    \[
        \max_{a\in[n]}\Delta_{2,a,n}
        \xrightarrow{P}0.
    \]

The formulas above also show that $\varepsilon_{a,n}$, $\Delta_{1,a,n}$, and $\Delta_{2,a,n}$ are $\mathscr G_n$-measurable. Their conditional second moments in \eqref{eq:abstract-ge-raw-matching-error}, \eqref{eq:abstract-ge-first-matching-error}, and \eqref{eq:abstract-ge-second-matching-error} equal their squares. Consequently,
    \[
        \begin{aligned}
            \varepsilon_n^2
            &=\frac1n\sum_{a=1}^n\varepsilon_{a,n}^2,\\
            \Delta_{1,n}^2
            &=\frac1n\sum_{a=1}^n\Delta_{1,a,n}^2,\\
            \Delta_{2,n}^2
            &=\frac1n\sum_{a=1}^n\Delta_{2,a,n}^2.
        \end{aligned}
    \]
Bounding each average by its largest summand gives
    \[
        \varepsilon_n+\Delta_{1,n}+\Delta_{2,n}
        \le
        \max_{a\in[n]}\varepsilon_{a,n}
        +
        \max_{a\in[n]}\Delta_{1,a,n}
        +
        \max_{a\in[n]}\Delta_{2,a,n}
        \xrightarrow{P}0.
    \]

This convergence also holds under $\mathbb P(\,\cdot\mid E_{n,\varepsilon})$. Indeed, for every $\delta>0$, the bound $\mathbb P(E_{n,\varepsilon})\ge1/2$ gives, for all sufficiently large $n$,
    \[
        \begin{aligned}
            \mathbb P\!\left(
                \varepsilon_n+\Delta_{1,n}+\Delta_{2,n}>\delta
                \,\middle|\,E_{n,\varepsilon}
            \right)
            \le
            2\,\mathbb P\!\left(
                \varepsilon_n+\Delta_{1,n}+\Delta_{2,n}>\delta
            \right) \longrightarrow0.
        \end{aligned}
    \]
This verifies \ref{item:abstract-ge-cc4} of Assumption~\ref{def:abstract-ge-assumptions} with $t_n=1$.

    \paragraph*{\ref{item:abstract-ge-cc5} Quadratic-form concentration}
With row dimension $m$, the quadratic form in \eqref{eq:abstract-ge-current-quadratic-form} is
    \[
        q_a(h_a^{(s)})
        =
        \frac1m(h_a^{(s)})^\top S_a h_a^{(s)},
        \qquad s\in\{0,1\}.
    \]
Since the squared $L^2$ norm of a centered random variable is its variance, \eqref{eq:abstract-ge-pointwise-denominator-concentration} gives
    \[
        \chi_{a,n}^2
        =
        \max_{s\in\{0,1\}}
        \operatorname{Var}\!\left(
            q_a(h_a^{(s)})
            \,\middle|\,\mathcal F_{a,n}
        \right).
    \]
The matrix $S_a$ is $\mathcal F_{a,n}$-measurable, and the current column retains its conditional law given $\mathscr G_n$. The uniform variance bound in Lemma~\ref{lem:ge-fresh-quadratic-concentration} therefore gives
    \[
        \begin{aligned}
            \operatorname{Var}\!\left(
                (h_a^{(s)})^\top S_a h_a^{(s)}
                \,\middle|\,\mathcal F_{a,n}
            \right)
            &\le
            \mathcal K_n\|S_a\|_{\mathrm F}^2\\
            &\le
            t_\varepsilon\|S_a\|_{\mathrm F}^2
        \end{aligned}
    \]
on $E_{n,\varepsilon}$, for both $s=0$ and $s=1$. Therefore,
    \[
        \begin{aligned}
            \chi_{a,n}^2
            &=
            \frac1{m^2}
            \max_{s\in\{0,1\}}
            \operatorname{Var}\!\left(
                (h_a^{(s)})^\top S_a h_a^{(s)}
                \,\middle|\,\mathcal F_{a,n}
            \right)\\
            &\le
            \frac{t_\varepsilon}{m^2}\|S_a\|_{\mathrm F}^2\\
            &\le
            \frac{t_\varepsilon}{m^2}
            m\|S_a\|_{\mathrm{op}}^2\\
            &\le
            \frac{t_\varepsilon}{\lambda^2m},
        \end{aligned}
    \]
where the last inequality uses the \hyperlink{comparison-resolvent-bounds}{bound on $S_a$} established above when verifying \ref{item:abstract-ge-cc1}.

Since $E_{n,\varepsilon}\in\mathscr G_n$, the same upper bound holds for $\mathbb E_{\mathscr G_n}[\chi_{a,n}^2]$ on $E_{n,\varepsilon}$. Thus \eqref{eq:abstract-ge-denominator-concentration} gives
    \[
        \chi_n^2
        =
        \frac1n\sum_{a=1}^n
            \mathbb E_{\mathscr G_n}\!\left[\chi_{a,n}^2\right]
        \le
        \frac{t_\varepsilon}{\lambda^2m}
        \longrightarrow0.
    \]
Consequently, $\chi_n\xrightarrow{P}0$ under $\mathbb P(\,\cdot\mid E_{n,\varepsilon})$. This verifies \ref{item:abstract-ge-cc5} of Assumption~\ref{def:abstract-ge-assumptions} with $t_n=1$.

    \paragraph*{\ref{item:abstract-ge-cc6} Endpoint concentration}
We first consider the endpoint quantities formed from $H$. For $a\in[n]$, define the deleted resolvent and deleted column-dependent testing matrices by
    \[
        \begin{aligned}
            \mathcal Q_0^{\circ,(-a)}
            &=
            \left(
                \frac1m\sum_{\substack{b\in[n]\\b\ne a}}
                    h_b^{(0)}(h_b^{(0)})^\top
                +\lambda I_m
            \right)^{-1},\\
            Z_k^{(-a)}
            &=
            \frac1m\sum_{\substack{b\in[n]\\b\ne a}}
                h_b^{(0)}(U_k)_{b,:},
            \qquad k\in[K].
        \end{aligned}
    \]
Choose two testing matrices $P_1,P_2$, each belonging to
    \[
        \left\{
            \frac{B_j}{\sqrt m}:j\in[J]
        \right\}
        \cup
        \left\{
            Z_k:k\in[K]
        \right\}.
    \]
For each $\ell\in\{1,2\}$, define its deleted version by
    \[
        P_\ell^{(-a)}
        =
        \begin{cases}
            B_j/\sqrt m,
                & \text{if }P_\ell=B_j/\sqrt m,\\
            Z_k^{(-a)},
                & \text{if }P_\ell=Z_k.
        \end{cases}
    \]
Thus, a normalized common testing matrix is unchanged, while a column-dependent testing matrix loses the contribution of observation $a$. Both $P_1^{(-a)}$ and $P_2^{(-a)}$, as well as the deleted resolvent $\mathcal Q_0^{\circ,(-a)}$, are $\mathcal F_{a,n}$-measurable. Moreover,
    \[
        \|\mathcal Q_0^{\circ,(-a)}\|_{\mathrm{op}}
        \le \lambda^{-1}.
    \]

The bilinear endpoint quantity and its deleted version are
    \[
        \Psi
        =
        P_1^\top\mathcal Q_0^\circ P_2,
        \qquad
        \Psi^{(-a)}
        =
        (P_1^{(-a)})^\top
        \mathcal Q_0^{\circ,(-a)}P_2^{(-a)}.
    \]
On $E_{n,\varepsilon}$, the bounds on the normalized common testing matrices and Lemma~\ref{lem:ge-fresh-testing-fourth-moments}, specifically equation~\eqref{eq:ge-fresh-testing-deleted-fourth-moment}, give
    \[
        \mathbb E_{\mathscr G_n}\!\left[
            \|P_1^{(-a)}\|_{\mathrm F}^4
        \right]
        +
        \mathbb E_{\mathscr G_n}\!\left[
            \|P_2^{(-a)}\|_{\mathrm F}^4
        \right]
        \le C_\varepsilon.
    \]

Apply Lemma~\ref{lem:abstract-ge-affine-resolvent}, specifically \eqref{eq:abstract-ge-affine-resolvent-identity}, with deleted resolvent $\mathcal Q_0^{\circ,(-a)}$, deleted testing matrices $P_1^{(-a)},P_2^{(-a)}$, and current column $h_a^{(0)}$. The coefficient vector is zero for a normalized common testing matrix and $(U_k)_{a,:}^{\top}$ for the testing matrix $Z_k$. The denominator in that identity contains the factor
    \[
        1+
        \frac1m
        (h_a^{(0)})^\top
        \mathcal Q_0^{\circ,(-a)}h_a^{(0)}
        \ge 1.
    \]
The numerator estimate in Lemma~\ref{lem:abstract-ge-conditional-numerator-sizes}, specifically \eqref{eq:abstract-ge-affine-numerator-size}, uses only the conditional moment bounds in \ref{item:abstract-ge-cc2} and the norms of the deleted resolvent and testing matrices. Applying that estimate to the matrices above therefore gives
    \[
        \mathbb E\!\left[
            \|\Psi-\Psi^{(-a)}\|_{\mathrm F}^2
            \,\middle|\,\mathcal F_{a,n}
        \right]
        \le
        \frac{C_\varepsilon}{m^2}
        \left(
            1+\|P_1^{(-a)}\|_{\mathrm F}
            +\|P_2^{(-a)}\|_{\mathrm F}
        \right)^4.
    \]
Taking conditional expectation given $\mathscr G_n$ and using the fourth-moment bounds above yields
    \begin{equation}
        \label{eq:ge-fresh-endpoint-deletion-bound}
        \mathbb E_{\mathscr G_n}\!\left[
            \|\Psi-\Psi^{(-a)}\|_{\mathrm F}^2
        \right]
        \le \frac{C_\varepsilon}{m^2}.
    \end{equation}

For the normalized-trace endpoint, set
    \[
        \Psi=\frac1m\operatorname{Tr}\mathcal Q_0^\circ,
        \qquad
        \Psi^{(-a)}
        =
        \frac1m\operatorname{Tr}
            \mathcal Q_0^{\circ,(-a)}.
    \]
Lemma~\ref{lem:abstract-ge-affine-resolvent}, specifically \eqref{eq:abstract-ge-trace-identity}, and Lemma~\ref{lem:abstract-ge-conditional-numerator-sizes}, specifically \eqref{eq:abstract-ge-trace-numerator-size}, applied with trace matrix $I_m$, give
    \[
        \mathbb E\!\left[
            |\Psi-\Psi^{(-a)}|^2
            \,\middle|\,\mathcal F_{a,n}
        \right]
        \le \frac{C_\varepsilon}{m^2}.
    \]
Hence \eqref{eq:ge-fresh-endpoint-deletion-bound} also holds for the normalized trace.

We now use a martingale decomposition to bound the conditional variance of $\Psi$. Let $\mathscr H_{0,n}=\mathscr G_n$ and, for $a\in[n]$, define
    \[
        \mathscr H_{a,n}
        =
        \mathscr G_n
        \vee
        \bigvee_{b=1}^a
        \left(
            \sigma(h_b^{(0)})
            \vee
            \sigma(h_b^{(1)})
            \vee
            \bigvee_{k\in[K]}\sigma((U_k)_{b,:})
        \right).
    \]
These sigma-fields reveal the observation tuples in order. Define the successive changes in the conditional expectation of $\Psi$ by
    \[
        D_a
        =
        \mathbb E\!\left[
            \Psi\,\middle|\,\mathscr H_{a,n}
        \right]
        -
        \mathbb E\!\left[
            \Psi\,\middle|\,\mathscr H_{a-1,n}
        \right].
    \]
Since $\Psi$ is $\mathscr H_{n,n}$-measurable,
    \[
        \Psi-\mathbb E_{\mathscr G_n}[\Psi]
        =\sum_{a=1}^n D_a.
    \]
The tower property gives
    \[
        \mathbb E\!\left[
            D_a\,\middle|\,\mathscr H_{a-1,n}
        \right]=0.
    \]
If $b<a$, then $D_b$ is $\mathscr H_{a-1,n}$-measurable, so
    \[
        \begin{aligned}
            \mathbb E_{\mathscr G_n}\!\left[
                \langle D_a,D_b\rangle_{\mathrm F}
            \right]
            &=
            \mathbb E_{\mathscr G_n}\!\left[
                \left\langle
                    \mathbb E\!\left[
                        D_a\,\middle|\,\mathscr H_{a-1,n}
                    \right],
                    D_b
                \right\rangle_{\mathrm F}
            \right]\\
            &=0.
        \end{aligned}
    \]
Consequently,
    \[
        \mathbb E_{\mathscr G_n}\!\left[
            \|\Psi-\mathbb E_{\mathscr G_n}[\Psi]\|_{\mathrm F}^2
        \right]
        =
        \sum_{a=1}^n
        \mathbb E_{\mathscr G_n}\!\left[
            \|D_a\|_{\mathrm F}^2
        \right].
    \]

The deleted quantity $\Psi^{(-a)}$ depends only on $\mathscr G_n$ and the observation tuples with indices different from $a$. Their conditional independence therefore gives
    \[
        \mathbb E\!\left[
            \Psi^{(-a)}\,\middle|\,\mathscr H_{a,n}
        \right]
        =
        \mathbb E\!\left[
            \Psi^{(-a)}\,\middle|\,\mathscr H_{a-1,n}
        \right].
    \]
Writing $\delta_a=\Psi-\Psi^{(-a)}$, we obtain
    \[
        D_a
        =
        \mathbb E\!\left[
            \delta_a\,\middle|\,\mathscr H_{a,n}
        \right]
        -
        \mathbb E\!\left[
            \delta_a\,\middle|\,\mathscr H_{a-1,n}
        \right].
    \]
When the squared Frobenius norm of this difference is expanded, the tower property identifies the expected cross term with the expected squared norm of the second conditional expectation. Thus,
    \[
        \begin{aligned}
            \mathbb E_{\mathscr G_n}\!\left[
                \|D_a\|_{\mathrm F}^2
            \right]
            &=
            \mathbb E_{\mathscr G_n}\!\left[
                \left\|
                    \mathbb E\!\left[
                        \delta_a\,\middle|\,\mathscr H_{a,n}
                    \right]
                \right\|_{\mathrm F}^2
            \right] -
            \mathbb E_{\mathscr G_n}\!\left[
                \left\|
                    \mathbb E\!\left[
                        \delta_a\,\middle|\,\mathscr H_{a-1,n}
                    \right]
                \right\|_{\mathrm F}^2
            \right]\\
            &\le
            \mathbb E_{\mathscr G_n}\!\left[
                \|\delta_a\|_{\mathrm F}^2
            \right]\\
            &\le \frac{C_\varepsilon}{m^2},
        \end{aligned}
    \]
where the first inequality follows from Jensen's inequality and the last from \eqref{eq:ge-fresh-endpoint-deletion-bound}. Summing over $a$ gives
    \[
        \begin{aligned}
            \mathbb E_{\mathscr G_n}\!\left[
                \|\Psi-\mathbb E_{\mathscr G_n}[\Psi]\|_{\mathrm F}^2
            \right]
            &\le
            \frac{C_\varepsilon n}{m^2}\\
            &\le
            \frac{C_\varepsilon}{m}.
        \end{aligned}
    \]

Replacing $h_b^{(0)}$ by $h_b^{(1)}$ throughout gives the same bound for each endpoint formed from $\widetilde H$: the conditional moment bounds, deleted testing-matrix bounds, and conditional independence used above hold for both models. Since $\mathcal E_n$ is a fixed finite family, summing these bounds according to \eqref{eq:abstract-ge-endpoint-concentration} yields
    \[
        \omega_n^2
        \le \frac{C_\varepsilon}{m}
        \longrightarrow 0.
    \]
This verifies \ref{item:abstract-ge-cc6} of Assumption~\ref{def:abstract-ge-assumptions} under $\mathbb P(\,\cdot\mid E_{n,\varepsilon})$.

All six conditions therefore hold under $\mathbb P(\,\cdot\mid E_{n,\varepsilon})$ with $t_n=1$.
\end{proof}

\clearpage
\phantomsection
\addcontentsline{toc}{section}{References}
\setlength{\bibhang}{0.8em}
\bibliography{preprint}

\end{document}